\RequirePackage{fix-cm}
\documentclass[smallextended,nospthms]{svjour3}

\makeatletter
\newif\ifsnjnl
\@ifclassloaded{sn-jnl}{\snjnltrue}{\snjnlfalse}
\makeatother

\usepackage{amsmath}  
\usepackage{amssymb}  
\usepackage{amsthm}   
\usepackage{accents}  
\usepackage{mathtools}  
\usepackage{nicematrix} 

\ifsnjnl\else
    \usepackage{newtxtext}
    \usepackage{newtxmath}
\fi
\usepackage{bm}  

\usepackage{algpseudocode}  
\algrenewcommand\algorithmicrequire{\textbf{Input:}}
\algrenewcommand\algorithmicensure{\textbf{Output:}}
\usepackage{algorithm}  

\usepackage{array}  
\usepackage{multirow}  
\usepackage{booktabs}  
\usepackage{tikz}

\usepackage{enumitem}  
\usepackage{url}  
\makeatletter
\@ifpackageloaded{natbib}{}{\usepackage[numbers,sort&compress]{natbib}}
\@ifpackageloaded{hyperref}{\usepackage{xr}}{\usepackage{xr-hyper}}
\@ifpackageloaded{hyperref}{}{\usepackage{hyperref}}  
\makeatother
\newcommand*{\auxdependency}[1]{\IfFileExists{#1.aux}{}{\typeout{No file #1.aux.}}}

\usepackage{geometry}  
\usepackage[depth=2]{bookmark}  
\usepackage[acronym, nonumberlist, style=long, toc]{glossaries}

\makeatletter
\let\orcidlogo\@undefined
\makeatother
\usepackage{orcidlink}

\usepackage[normalem]{ulem}

\AtBeginDocument{\setlength{\glsdescwidth}{0.7\textwidth}}

\usetikzlibrary{arrows.meta}
\usetikzlibrary{tikzmark}  

\bookmarksetup{
  numbered,
  addtohook={
    \ifnum\bookmarkget{level}>1
      \bookmarksetup{numbered=false}
    \fi
  },
}
\hypersetup{
  colorlinks=true,      
  linkcolor=darkred,    
  citecolor=darkblue,   
  urlcolor=blue,        
  filecolor=blue,       
  pdftitle={Gradient descent algorithm for lower-level constrained bilevel optimisation},
  pdfauthor={Ward, S. J. and Zemkoho, A. B., and Ahipasaoglu, S. D.},
  pdfsubject={Mathematical Programming},
  pdfkeywords={Bilevel optimisation, Hypergradient, Approximate implicit differentiation, Semismooth functions, Generalised Jacobian, Machine learning}
}

\ifsnjnl
    \makeatletter
    \let\snjnl@endtable\endtable
    \renewenvironment{table}[1][]{%
        \if\relax\detokenize{#1}\relax\begin{tableorg}\else\begin{tableorg}[#1]\fi
        \ifx\endtable\float@endH
            \let\endtableorg\float@endH
            \let\endtable\snjnl@endtable
        \fi
        \begin{center}
        \begin{threeparttable}
        \tablebodyfont
        \renewcommand\footnotetext[2][]{{\removelastskip\vskip3pt%
        \let\tablebodyfont\tablefootnotefont%
        \hskip0pt\if!##1!\else{\smash{$^{##1}$}}\fi##2\par}}%
    }{\snjnl@endtable}
    \makeatother
\else
    \makeatletter
    \renewcommand{\@biblabel}[1]{#1.}
    \makeatother
    
    \usepackage{etoolbox}
    \makeatletter
    \patchcmd{\@maketitle}
        {\advance\rightskip by-\rubricwidth}
        {\advance\rightskip by-\linewidth}
        {}{\PackageWarning{packages}{Could not widen the svjour3 author line}}
    \makeatother
\fi

\makeatletter
\@ifundefined{burl}{}{}
\makeatother
\providecommand{\Newlabel}[2]{}

\definecolor{colour_mu}{rgb}{0.8, 0, 0}
\definecolor{colour_data}{rgb}{0.00, 0.35, 0.70}

\definecolor{darkred}{rgb}{0.6,0,0}
\definecolor{darkblue}{rgb}{0,0,0.5}
\definecolor{darkgreen}{rgb}{0,0.4,0}

\newcommand*{\R}{\mathbb{R}}  
\newcommand*{\N}{\mathbb{N}}  

\newcommand{\aaa}{{\boldsymbol{a}}}
\newcommand{\xxx}{{\boldsymbol{x}}}
\newcommand{\yyy}{{\boldsymbol{y}}}
\newcommand{\zzz}{{\boldsymbol{z}}}
\newcommand{\xibold}{{\boldsymbol{\xi}}}

\makeatletter
\newcommand*{\rom}[1]{\expandafter\@slowromancap\romannumeral #1@}

\newcommand{\inv}{{\hspace{-.05em}-\hspace{-.05em}1}}

\newcommand{\innerBig}[2]{\Big\langle#1\Big|#2\Big\rangle}

\newcommand{\Dx}{\nabla_{\hspace{-.2em}\xxx}{}}   
\newcommand{\Dxy}{\nabla^2_{\hspace{-.2em}\xxx\yyy}{}}  
\newcommand{\Dy}{\nabla_{\hspace{-.2em}\yyy}{}}   
\newcommand{\Dyy}{\nabla^2_{\hspace{-.2em}\yyy\yyy}{}}   

\newcommand{\Bouligand}{{\text{\normalfont B}}}
\newcommand{\Clarke}{{\text{\normalfont C}}}

\newcommand{\subDx@Clarke}{\partial^{\Clarke}_{\xxx}}
\newcommand{\subDy@Clarke}{\partial^{\Clarke}_{\yyy}}
\newcommand{\subDx@Bouligand}{\partial^{\Bouligand}_{\xxx}}
\newcommand{\subDy@Bouligand}{\partial^{\Bouligand}_{\yyy}}

\newcommand{\CompSub}[2]{\eth^{#2}#1}
\newcommand{\compositMap}{composite mapping}
\newcommand{\CompositMap}{Composite mapping}

\newcommand{\hgApprox}{\widetilde{h}}
\newcommand{\HgTrue}{h(\leader^t,\AaaTrue)}
\newcommand{\HgApprox}{\hgApprox(\leader^t)}

\newcommand{\leader}{\boldsymbol{x}}

\newcommand{\follower}{\boldsymbol{y}}
\newcommand{\followerTrue}{\accentset{\ast}{\boldsymbol{y}}}
\newcommand{\followerApprox}{\widetilde{\boldsymbol{y}}}

\newcommand{\graphmap}{\Gamma}

\newcommand{\vvv}{\boldsymbol{v}}
\newcommand{\vvvTrue}{\accentset{\ast}{\boldsymbol{v}}}
\newcommand{\vvvApprox}{\widetilde{\boldsymbol{v}}}

\newcommand{\AaaTrue}{\accentset{\ast}{A}}
\newcommand{\AaaApprox}{\widetilde{A}}

\newcommand{\blockrow}[2]{\begin{bmatrix}#1 & #2\end{bmatrix}}

\newcommand{\ubar}[1]{\underaccent{\bar}{#1}}
\newcommand*{\ablue}[1]{{\alpha#1}}
\newcommand*{\mupper}[1]{{\bar{\lambda}#1}}
\newcommand*{\mlower}[1]{{\ubar{\lambda}#1}}
\newcommand*{\abluebold}[1]{{\boldsymbol\alpha#1}}
\newcommand*{\mupperbold}[1]{{\bar{\boldsymbol\lambda}#1}}
\newcommand*{\mlowerbold}[1]{{\ubar{\boldsymbol\lambda}#1}}
\newcommand*{\muu}[1]{{\mu#1}}

\makeatletter
\@ifpackageloaded{newtxmath}{%
    \let\varlambda\lambdaup
}{%
    \DeclareSymbolFont{upgreekletters}{U}{txmia}{m}{it}%
    \SetSymbolFont{upgreekletters}{bold}{U}{txmia}{bx}{it}%
    \DeclareMathSymbol{\varlambda}{\mathord}{upgreekletters}{"15}%
}
\makeatother

\newcommand*{\dataSymbol}{X}     
\newcommand*{\dataMatSymbol}{X}  
\newcommand*{\targetSymbol}{c}   

\newcommand*{\dataColour}[1]{\textcolor{colour_data}{#1}}

\newcommand*{\data}{\dataColour{\boldsymbol{\dataSymbol}}}         
\newcommand*{\dataMat}{\dataColour{\dataMatSymbol}}               
\newcommand*{\targetVec}{\dataColour{\boldsymbol{\targetSymbol}}} 
\newcommand*{\target}{\dataColour{\targetSymbol}}                 
\newcommand*{\dataBar}{\dataColour{\bar{\boldsymbol{\dataSymbol}}}}      
\newcommand*{\dataMatBar}{\dataColour{\bar{\dataMatSymbol}}}             
\newcommand*{\targetVecBar}{\dataColour{\bar{\boldsymbol{\targetSymbol}}}}
\newcommand*{\targetBar}{\dataColour{\bar{\targetSymbol}}}               

\def\checkmark{\tikz\fill[scale=0.4](0,.35) -- (.25,0) -- (1,.7) -- (.25,.15) -- cycle;} 

\newcounter{assumption}
\renewcommand{\theassumption}{\textup{A\arabic{assumption}}}
\newcommand{\ass}[1]{%
  \refstepcounter{assumption}%
  \label{#1}%
  \textup{$(\theassumption)$}%
}
\newcommand{\aidformula}{{\eqref{eq:system_linear_equations}\nobreakdash{--}\eqref{eq:hypergradient}}}%
\makeglossaries
\glsdisablehyper
\newacronym{CG}{CG}{Conjugate Gradient method}
\newacronym{SSOSC}{SSOSC}{Strong Second-Order Sufficient Condition}
\newacronym{AID}{AID}{Approximate Implicit Differentiation}
\newacronym{GAID}{GAID}{Generalised Approximate Implicit Differentiation}
\newacronym{LICQ}{LICQ}{Linear Independence Constraint Qualification}
\newacronym{ITD}{ITD}{Iterative Differentiation}
\newacronym{KKT}{KKT}{Karush--Kuhn--Tucker}
\newacronym{NCP}{NCP}{Nonlinear Complementarity Problem}
\newacronym{NLP}{NLP}{Nonlinear Program}

\ifsnjnl\else
    \newtheoremstyle{springerplain}
        {7pt plus 2pt minus 4pt}{7pt plus 2pt minus 4pt}%
        {\itshape}{}{\bfseries}{}{5pt}{}
    \newtheoremstyle{springerdefinition}
        {7pt plus 2pt minus 4pt}{7pt plus 2pt minus 4pt}%
        {\normalfont}{}{\bfseries}{}{5pt}{}
    \newtheoremstyle{springerremark}
        {7pt plus 2pt minus 4pt}{7pt plus 2pt minus 4pt}%
        {\normalfont}{}{\itshape}{}{5pt}{}
    
\fi

\ifsnjnl\theoremstyle{thmstyleone}\else\theoremstyle{springerplain}\fi
\newtheorem{theorem}{Theorem}
\newtheorem{lemma}[theorem]{Lemma}
\newtheorem{proposition}[theorem]{Proposition}
\newtheorem{corollary}[theorem]{Corollary}

\ifsnjnl\theoremstyle{thmstylethree}\else\theoremstyle{springerdefinition}\fi
\newtheorem{definition}[theorem]{Definition}

\ifsnjnl\theoremstyle{thmstyletwo}\else\theoremstyle{springerremark}\fi
\newtheorem{remark}[theorem]{Remark}
\newtheorem{example}[theorem]{Example}

\DeclareMathOperator*{\argmin}{argmin}

\DeclareMathOperator*{\loss}{Loss}
\DeclareMathOperator*{\conv}{conv}
\DeclareMathOperator*{\minimise}{minimise}

\DeclareMathOperator*{\subjectto}{subject~to}

\DeclareMathOperator*{\FB}{FB}
\DeclareMathOperator*{\graph}{graph}
\DeclareMathOperator*{\diag}{diag}

\newcommand{\FdErrMax}{\ensuremath{2.9\times10^{-10}}}

\newcommand{\SvmSemismoothSlope}{2.00}
\newcommand{\SvmSemismoothContrastSlope}{1.01}

\newcommand{\ElasticSemismoothSlope}{2.00}
\newcommand{\ElasticSemismoothContrastSlope}{1.00}

\newcommand{\SelectCases}{32}
\newcommand{\SelectKinks}{16}

\newcommand{\SelectSelectedExact}{32}

\newcommand{\SelectProductExact}{10}

\newcommand{\SelectJumpMedian}{\ensuremath{4.0\times10^{-2}}}

\newcommand{\SvmTolEpsOneSlope}{1.02}
\newcommand{\SvmTolEpsTwoSlope}{1.06}
\newcommand{\ElasticTolEpsOneSlope}{1.00}
\newcommand{\ElasticTolEpsTwoSlope}{0.97}

\newcommand{\TargetPercent}{95}
\newcommand{\SmallInstances}{40}

\newcommand{\SmallImplicitNear}{30}
\newcommand{\SmallImplicitTies}{0.4\%}

\newcommand{\SmallKktPenSecondNear}{27}

\newcommand{\SmallKktRelSecondNear}{23}

\newcommand{\SmallGamNear}{31}

\newcommand{\SmallBsgNear}{28}

\newcommand{\SvmSmallDims}{(2,122)}

\newcommand{\SvmSmallImplicitTimeMedian}{\ensuremath{1.60}}

\newcommand{\SvmSmallImplicitStep}{1}

\newcommand{\SvmSmallKktPenFirstStep}{1}

\newcommand{\SvmSmallKktRelFirstStep}{1}

\newcommand{\SvmSmallValueFirstStep}{1}

\newcommand{\SvmSmallGamTimeMedian}{\ensuremath{0.92}}

\newcommand{\SvmSmallGamStep}{81}

\newcommand{\SvmSmallBsgStep}{1}

\newcommand{\ElasticSmallDims}{(25,96)}

\newcommand{\ElasticSmallImplicitStep}{1}

\newcommand{\ElasticSmallKktPenFirstStep}{1}

\newcommand{\ElasticSmallKktRelFirstStep}{1}

\newcommand{\ElasticSmallValueFirstStep}{1}

\newcommand{\ElasticSmallGamStep}{243}

\newcommand{\ElasticSmallBsgStep}{1}

\newcommand{\PoisonSmallDims}{(800,11)}

\newcommand{\PoisonSmallBudget}{10}

\newcommand{\PoisonSmallImplicitTimeMedian}{\ensuremath{2.53}}

\newcommand{\PoisonSmallImplicitStep}{0.1}

\newcommand{\PoisonSmallKktPenFirstStep}{0.03}

\newcommand{\PoisonSmallKktRelFirstStep}{0.1}

\newcommand{\PoisonSmallValueFirstStep}{27}

\newcommand{\PoisonSmallGamTimeMedian}{\ensuremath{0.36}}

\newcommand{\PoisonSmallGamStep}{2187}

\newcommand{\PoisonSmallBsgStep}{0.1}

\newcommand{\RepresentationSmallDims}{(186,14)}

\newcommand{\RepresentationSmallImplicitStep}{0.1}

\newcommand{\RepresentationSmallKktPenFirstStep}{0.01}

\newcommand{\RepresentationSmallKktRelFirstStep}{0.01}

\newcommand{\RepresentationSmallValueFirstStep}{0.3}

\newcommand{\RepresentationSmallGamStep}{1}

\newcommand{\RepresentationSmallBsgStep}{0.1}

\newcommand{\UpperScaledInstances}{20}
\newcommand{\UpperScaledBudget}{60}

\newcommand{\UpperScaledImplicitSolved}{60\%}
\newcommand{\UpperScaledKktPenFirstSolved}{50\%}

\newcommand{\UpperScaledGamSolved}{70\%}
\newcommand{\UpperScaledBsgSolved}{60\%}

\newcommand{\UpperLargeImplicitMsPerIterMedian}{60}

\newcommand{\UpperLargeKktPenSecondItersMedian}{10}
\newcommand{\UpperLargeKktPenSecondMsPerIterMedian}{6555}

\newcommand{\UpperLargeKktRelSecondItersMedian}{12}
\newcommand{\UpperLargeKktRelSecondMsPerIterMedian}{5455}

\newcommand{\PoisonMediumDims}{(128\,000,11)}

\newcommand{\PoisonLargeNx}{1\,024\,000}
\newcommand{\PoisonLargeNy}{11}
\newcommand{\PoisonLargeDims}{(1\,024\,000,11)}

\newcommand{\RepresentationMediumNx}{122\,886}

\newcommand{\RepresentationMediumDims}{(122\,886,14)}

\newcommand{\RepresentationLargeNx}{983\,046}
\newcommand{\RepresentationLargeNy}{14}
\newcommand{\RepresentationLargeDims}{(983\,046,14)}

\newcommand{\RepresentationLargeImplicitTimeMedian}{\ensuremath{3.85}}

\newcommand{\RepresentationLargeImplicitMsPerIterMedian}{96}

\newcommand{\RepresentationLargeGamTimeMedian}{\ensuremath{4.94}}

\newcommand{\RepresentationLargeGamMsPerIterMedian}{385}

\newcommand{\LowerScaledBudget}{120}

\newcommand{\LowerScaledImplicitSolved}{75\%}

\newcommand{\LowerScaledKktRelSecondSolved}{33\%}

\newcommand{\LowerScaledGamSolved}{30\%}
\newcommand{\LowerScaledBsgSolved}{40\%}

\newcommand{\LowerSyntheticInstances}{20}

\newcommand{\LowerRealInstances}{40}

\newcommand{\LowerRealImplicitSolved}{75\%}

\newcommand{\LowerRealKktRelSecondSolved}{25\%}

\newcommand{\LowerRealGamSolved}{25\%}

\newcommand{\LowerRealBsgSolved}{32\%}

\newcommand{\LowerLargeImplicitMsPerIterMedian}{341}

\newcommand{\LowerLargeKktRelSecondMsPerIterMedian}{113\,168}

\newcommand{\LowerLargeBsgMsPerIterMedian}{19\,811}

\newcommand{\SvmMediumNy}{1002}
\newcommand{\SvmMediumDims}{(2,1002)}

\newcommand{\SvmLargeDims}{(2,10\,002)}

\newcommand{\ElasticMediumDims}{(501,2000)}

\newcommand{\ElasticLargeNx}{5001}
\newcommand{\ElasticLargeNy}{20\,000}
\newcommand{\ElasticLargeDims}{(5001,20\,000)}

\newcommand{\ScaledInstances}{80}

\newcommand{\ElasticSmallImplicitProductsPerIterMedian}{19}
\newcommand{\ElasticSmallBsgProductsPerIterMedian}{178}

\newcommand{\ElasticSmallGamLineSearchShare}{83\%}

\newcommand{\SvmSmallImplicitProductsPerIterMedian}{79}
\newcommand{\SvmSmallBsgProductsPerIterMedian}{244}

\newcommand{\RepresentationScaledGamSystemsPerIterMedian}{64}

\newcommand{\SvmScaledImplicitProductsPerIterMedian}{60}
\newcommand{\SvmScaledBsgProductsPerIterMedian}{2022}

\newcommand{\SvmScaledGamSystemsPerIterMedian}{32}

\newcommand{\ElasticScaledImplicitProductsPerIterMedian}{18}
\newcommand{\ElasticScaledBsgProductsPerIterMedian}{2636}

\newcommand{\additionalTitle}{Additional material for: \paperTitle}
\newcommand{\additionalTitleRunning}{Additional material: \paperTitleShort}

\newcommand{\additionalmaterialpagehook}{}

\makeatletter

\newcommand{\additionalnumbering}{%
    \setcounter{section}{0}%
    \setcounter{subsection}{0}%
    \setcounter{subsubsection}{0}%
    \setcounter{equation}{0}%
    \setcounter{figure}{0}%
    \setcounter{table}{0}%
    \setcounter{theorem}{0}
    \setcounter{footnote}{0}%
    \setcounter{algorithm}{0}%
    \gdef\thesection{S\arabic{section}}%
    \gdef\theequation{S\arabic{equation}}%
    \gdef\thefigure{S\arabic{figure}}%
    \gdef\thetable{S\arabic{table}}%
    \gdef\thetheorem{S\arabic{theorem}}%
    \gdef\thealgorithm{S\arabic{algorithm}}%
    \gdef\theHsection{S.\arabic{section}}%
    \gdef\theHequation{S.\arabic{equation}}%
    \gdef\theHfigure{S.\arabic{figure}}%
    \gdef\theHtable{S.\arabic{table}}%
    \gdef\theHtheorem{S.\arabic{theorem}}%
    \gdef\theHalgorithm{S.\arabic{algorithm}}%
}

\newcommand{\makeadditionaltitle}{%
    \thispagestyle{empty}%
    \begingroup
    \normalfont
    \ifsnjnl\else
        \vskip19.5pt
    \fi
    \setbox\@tempboxa=\vbox{%
        \hrule\@height2mm\@width\z@
        \pretolerance=10000
        \rightskip=0pt plus 4cm
        {\LARGE\bfseries\noindent\ignorespaces\additionalTitle\par}%
        \vskip17pt\relax
        {\ifsnjnl\bfseries\else\authorfont\fi
        \rightskip=0pt plus 4cm minus 3mm
        \def\and{\unskip\nobreak\enskip{\boldmath$\cdot$}\enskip\ignorespaces}%
        \noindent\ignorespaces\paperAuthors\vskip7.23pt}%
    }%
    \ifsnjnl
        \unvbox\@tempboxa
        \vskip5.2mm
    \else
        \@tempdima=\headerboxheight
        \advance\@tempdima by-\ht\@tempboxa
        \unvbox\@tempboxa
        \ifdim\@tempdima>\z@
            \vrule width\z@ height\@tempdima\par
        \fi
        \vskip5.2mm
    \fi
    \endgroup
    \ifsnjnl\else
        \markboth{\the\authorrunning}{\additionalTitleRunning}%
        \gdef\footnoterule{\kern-3\p@\hrule\@width38mm\kern2.6\p@}%
    \fi
    \global\@minipagetrue
    \global\everypar{\global\@minipagefalse\global\everypar{}}%
}

\newcommand{\startadditionalmaterial}{%
    \clearpage
    \setcounter{page}{1}%
    \additionalmaterialpagehook
    \normalsize\normalfont
    \raggedbottom  
    \glsresetall   
    \additionalnumbering
    \makeadditionaltitle
}

\makeatother

\auxdependency{main}
\auxdependency{additional_material}

\makeatletter
\AtBeginDocument{%
    \immediate\write\@auxout{\string\gdef\string\@extra@binfo{}}%
}
\newcommand{\preprintbibliography}[2]{
    \immediate\write\@auxout{\string\gdef\string\@extra@binfo{#2}}%
    \IfFileExists{#1.bbl}
        {\input{#1.bbl}}
        {\typeout{No file #1.bbl.}%
         \PackageWarningNoLine{preprint}{#1.bbl not found: build #1.tex first}}%
}
\newcommand{\preprintpageprefix}{\texorpdfstring{}{S}}

\let\preprintorigmakeheadbox\makeheadbox
\renewcommand{\makeheadbox}{%
    \setbox\z@\hbox{\preprintorigmakeheadbox}%
    \hbox to\wd\z@{\vrule\@width\z@\@height\ht\z@\@depth\dp\z@\hss}%
}
\patchcmd{\@maketitle}
    {\hrule\@height0.35mm}
    {\hrule\@height0.35mm\@width\z@}
    {}{\PackageWarning{preprint}{Could not hide the svjour3 title rule}}
\renewcommand{\additionalmaterialpagehook}{%
    \gdef\@extra@b@citeb{@S}%
    \gdef\thepage{\protect\preprintpageprefix\arabic{page}}%
    \pdfbookmark[0]{Additional material}{additionalmaterial}%
}
\makeatother

\begin{document}

\newcommand{\ispreprint}{}  
\newcommand{\paperTitle}{%
Gradient descent algorithm for lower-level constrained bilevel optimisation%
}
\newcommand{\paperTitleShort}{Bilevel gradient descent with lower-level constraints}
\newcommand{\paperTitleNote}{%
No components have been submitted to any other journal beyond a preprint on arXiv \textcolor{red}{doi:10.48550/arXiv.XXXX.XXXXX}.%
}

\ifsnjnl
    \title[\paperTitleShort]{\paperTitle}
\else
    \journalname{Mathematical Programming}
    \ifdefined\ispreprint
        \title{\paperTitle}
    \else
        \title{\paperTitle\thanks{\paperTitleNote}}
    \fi
    \titlerunning{\paperTitleShort}
    \date{Received: date / Accepted: date}
\fi


\newcommand{\paperAuthors}{%
    Samuel J. Ward\,\orcidlink{0009-0001-3084-7099} \and
    Alain B. Zemkoho\,\orcidlink{0000-0003-1265-4178} \and
    Selin D. Ahipa\c{s}ao\u{g}lu\,\orcidlink{0000-0003-1371-315X}%
}

\ifsnjnl
    \author*[1]{\fnm{Samuel J.} \sur{Ward}\,\orcidlink{0009-0001-3084-7099}}%
        \email{S.Ward@soton.ac.uk}
    \author[1]{\fnm{Alain B.} \sur{Zemkoho}\,\orcidlink{0000-0003-1265-4178}}%
        \email{A.B.Zemkoho@soton.ac.uk}
    \author[1]{\fnm{Selin D.} \sur{Ahipa\c{s}ao\u{g}lu}\,\orcidlink{0000-0003-1371-315X}}%
        \email{S.D.Ahipasaoglu@soton.ac.uk}
    \affil[1]{%
        \orgdiv{School of Mathematical Sciences}, \orgname{University of Southampton},
        \orgaddress{\city{Southampton}, \postcode{SO17 1BJ}, \country{United Kingdom}}%
    }
\else
    \expandafter\author\expandafter{\paperAuthors}
    \authorrunning{S. Ward et al.}
    \institute{%
        S. Ward (corresponding author) \and A. Zemkoho \and S. Ahipa\c{s}ao\u{g}lu \at
        School of Mathematical Sciences, University of Southampton,
        Southampton, SO17 1BJ, United Kingdom\\
        \email{S.Ward@soton.ac.uk, A.B.Zemkoho@soton.ac.uk, S.D.Ahipasaoglu@soton.ac.uk}%
    }
\fi

\date{preprint}  

\newcommand{\paperAbstract}{%
Finding a descent direction for a bilevel program is very difficult, because its feasible set depends on the optimality of the lower-level problem. A popular way to overcome this challenge is the Approximate Implicit Differentiation (AID) approach: the lower-level problem is first solved inexactly, and the hypergradient is then computed via the implicit function theorem. AID has good theoretical convergence rates and is well suited to parallelisation. However, it has typically been developed only for bilevel programs with unconstrained lower-level problems whose optimal solution mappings are differentiable. We drop both assumptions. Without differentiability, the hypergradient may not exist. We therefore introduce a mechanism for computing a generalised gradient within AID, together with a framework guaranteeing that it lies in the Clarke subdifferential of the implicit objective. We then derive a necessary and sufficient condition on the generalised Jacobians involved, along with an algorithmic procedure for selecting Jacobians that satisfy it. Together, these results extend AID to constrained lower-level problems with nonsmooth optimal solution mappings. Under a strong semismoothness assumption, we establish a gradient descent convergence rate to Clarke stationarity of the same order as in the unconstrained case. We also prove that our assumptions hold for four well-known machine learning applications. Numerical experiments compare our approach with the Karush--Kuhn--Tucker and value function reformulations, and other algorithms from the literature. Our method is competitive on small- and medium-scale problems, but significantly outperforms them once the lower-level problem is scaled up to tens of thousands of variables.
}

\newcommand{\paperKeywords}{%
    Bilevel optimisation\kwsep
    Hypergradient\kwsep
    Approximate implicit differentiation\kwsep
    Semismooth functions\kwsep
    Generalised Jacobian\kwsep
    Machine learning
}
\newcommand{\paperMSC}{90C29 \kwsep   90C30 \kwsep 90C33\kwsep 90C31\kwsep 49J52\kwsep 65K10}

\ifsnjnl
    \newcommand{\kwsep}{, }
    \abstract{\paperAbstract}
    \pacs[MSC Classification]{\paperMSC}
\else
    \newcommand{\kwsep}{ \and }
    \let\svjourMakeTitle\maketitle
    \renewcommand{\maketitle}{%
        \svjourMakeTitle
        \begin{abstract}
            \paperAbstract
            \keywords{\paperKeywords}
            \subclass{\paperMSC}
        \end{abstract}%
    }
\fi
\maketitle


\section{Introduction}
\label{sec:introduction}

The bilevel program 
is a potent structure for modelling many machine learning problems (cf. \cite{Bennett2006,Franceschi2018}) and a wide range of other problems, including engineering, finance, and transportation \cite{dempe2020bilevel}. 
Let $\leader\in\R^{n_x}$ (resp.\ $\follower\in\R^{n_y}$) denote the upper-level (resp.\ lower-level) variable, while $\mathcal{X}\subseteq\R^{n_x}$ and~$\mathcal{Y}(\leader)\subseteq\R^{n_y}$ (for $\leader\in \mathcal{X}$) correspond to the upper- and lower-level feasible sets. Furthermore, considering the upper- and lower-level objective functions $f$ and $g$ (both defined from $\mathbb{R}^{n_x}\times \mathbb{R}^{n_y}$ to $\mathbb{R}$), respectively, our focus is on the \emph{bilevel program}
\begin{equation}
\label{eq:bilevel}
\tag{BP}
\begin{aligned}
\minimise_{\leader,\follower} \quad 
&f\left(\leader,\follower\right)\\
\subjectto \quad
& \leader\in \mathcal{X},\; \follower \in \argmin_{\follower'}\Big\{g\left(\leader,\follower' \right): \follower'\in\mathcal{Y}(\leader)\Big\}.
\end{aligned}
\end{equation}
Problem \eqref{eq:bilevel} will be said to be  \emph{unconstrained} if the feasible sets are~$\mathcal{X}=\R^{n_x}$ and~$\mathcal{Y}(\leader)=\R^{n_y}$ for all~$\leader\in\mathcal{X}$.  
This work will be dedicated to bilevel programs with \emph{constrained lower-level problems}; i.e., we assume throughout the paper that~$\mathcal{X}$ is an open set, for example~$\mathcal{X}=\R^{n_x}$, and  we have functions $u_1,\dots,u_p$ and $v_1,\dots,v_q$, all defined from $\mathbb{R}^{n_x}\times \mathbb{R}^{n_y}$ to $\mathbb{R}$, such that the lower-level feasible set is defined by
\begin{equation}\label{eq:Y(x)const}
    \mathcal{Y}(\leader) \coloneqq
        \left\{
            \follower\in\R^{n_y}\left|\,
            \begin{array}{ll}
            u_i(\leader,\follower)\geq0 \text{ for } i=1,\dots,p\\[0.5ex]
            v_j(\leader,\follower)=0 \text{ for } j=1,\dots,q
            \end{array}\right.
        \right\}.
\end{equation}
Our problem \eqref{eq:bilevel} will also be assumed to be smooth; i.e., $f$ is continuously differentiable, and $g$, $u$ and $v$ are twice continuously differentiable throughout the text. 

There is a large literature on the \gls{KKT} reformulation (see e.g.~\citep{DempeDutta2012}) and value function reformulation (see e.g.~\citep{DempeMordukhovichZemkoho2012}) of  \eqref{eq:bilevel} and their corresponding solution methods to deal with lower-level constraints.
In our numerical experiments we draw comparisons to both. 
However, this paper focuses on the theory and methods surrounding the implicit function reformulation for which the machine learning literature, for the most part, has focused only on unconstrained bilevel programs.

To introduce the implicit function reformulation of  \eqref{eq:bilevel}, suppose that the~$\argmin$ mapping in the problem is single-valued for each~$\leader\in\mathcal{X}$; then we can write the lower-level optimal solution implicitly as
\begin{equation}
\label{eq:y(x)}
    {}y(\leader)\coloneqq\argmin_{\quad\;\;\follower'}\left\{g\left(\leader,\follower' \right): \follower'\in\mathcal{Y}(\leader)\right\}.
\end{equation} 
This uniqueness holds when, for example,~$g$ is strictly convex in~$\follower$ and~$\mathcal{Y}(\leader)$ is convex and compact.
We can then write~\eqref{eq:bilevel} as a single-level program (cf.~\cite[Chapter~7]{Shimizu2012}) in the following way:
\begin{equation*}
\begin{aligned}
    \minimise_{\leader}\quad &\mathcal{F}{(\leader)}\coloneqq{}f\left(\leader, {}y(\leader)\right)\\
    \subjectto\quad &\leader\in\mathcal{X}.
\end{aligned}
\end{equation*}
One of the main focus points of this paper is to efficiently compute approximations of the gradient of the function $\mathcal{F}$, which is commonly referred to in the literature as the \emph{hypergradient}. Denoting such an approximation at a point $\leader$ by $\hgApprox(\leader)$, we will subsequently study its use in the classical bilevel gradient descent method, which updates the current iterate~$\leader^t$ by
\[
\leader^{t+1}=\leader^{t}-\eta\,\hgApprox(\leader^t) \; \mbox{ for } \;t=1,2,3, \dots \; \mbox{ with a step size } \; \eta>0.
\]

In the unconstrained-lower-level case, the recent literature is rich with the development of \gls{AID} and \gls{ITD} based approaches~\cite{
Domke2012,
Pedregosa2016,
Grazzi2020,
Lorraine2020,
Ji2021,
Hong2023%
}.
Both approaches
use the chain rule for~$\mathcal{F}(\leader)=f(\leader,y(\leader))$, and both replace~$y(\leader)$ by an approximate lower-level solution; they differ in how they approximate the derivative of~$y(\cdot)$.
\gls{AID} differentiates the lower-level optimality condition $\Dy g(\leader,\follower)=0$.
By the implicit function theorem~$\nabla y(\cdot)=-\Dyy g(\leader,\follower)^{-1}\Dxy g(\leader,\follower)$ at the computed point~$\follower\approx y(\leader)$.
\gls{ITD} instead fixes a lower-level method, runs~$N$ of its iterations to obtain~$\follower^N(\leader)$, and differentiates the map~$\leader\mapsto\follower^N(\leader)$ by automatic differentiation, that is, by applying the chain rule backwards through every iteration.
Therefore \gls{AID} only needs the final point~$\follower$, which may be produced by any lower-level solver, whereas \gls{ITD} requires every step of the chosen solver to be a differentiable function that can be unrolled into one long chain rule.
When dealing with lower-level constraints, this requirement on the solver is restrictive both theoretically and practically because the steps of, for example, projections, changes of active set, or the inner solves of interior-point methods, may be nonsmooth and impractical to unroll and we cannot directly use well-tested implementations out-the-box.  For example, IPOPT~\cite{Wachter2006} or Knitro~\cite{Byrd2006}  cannot be used directly.
Therefore \gls{AID} is a more natural approach in our setting.
Comparisons between \gls{AID} and \gls{ITD} for unconstrained lower-level problems are given in~\cite{Grazzi2020,Ji2021}, and we do not repeat them here.
The focus of this paper is to extend \gls{AID} to bilevel programs with lower-level constraints.
We call the resulting method for approximating the hypergradient \emph{\gls{GAID}}, and bilevel gradient descent with the hypergradients that it calculates is Algorithm~\ref{alg:GAID}.

In the sequel, $\phi:\mathcal{X}\times\R^{n_y}\rightarrow\R^{n_y}$ is called a \emph{stationarity function} of the lower-level problem if it holds that~$\phi(\leader,\follower)=\boldsymbol{0}_{n_y}$ when~$\follower=y(\leader)$.
If there are no lower-level constraints, this stationarity function is simply $\phi(\leader,\follower)=-\Dy g(\leader,\follower)$.
For a convex lower-level problem with constraints there is more than one way to build it.
One option is to choose $\phi$ as the residual of the projected-gradient fixed-point equation, $\phi(\leader,\follower)=\follower-P_{\mathcal{Y}}\bigl(\follower-\Dy g(\leader,\follower)\bigr)$, where~$P_{\mathcal{Y}}$ is the projection onto a lower-level feasible set that does not depend on~$\leader$, and is denoted by $\mathcal{Y}$.
A second option is to stack the \gls{KKT} conditions of the lower-level problem, with the complementarity between each constraint~$u_i\geq0$ and its Lagrange multiplier~$\lambda_i\geq0$ written as an equation such as~$\min\{\lambda_i,u_i\}=0$ for $i=1, \ldots, p$; the lower-level variable then carries the multipliers alongside the primal solution, and~$y(\cdot)$ is the primal-dual solution mapping (see Subsection~\ref{sec:kkt_stationarity}).

Each $\phi$ option requires careful consideration.
We use this function as a common language to relate all of the works reviewed in Subsection~\ref{sec:related_work}; note that 
Blondel et al.~\cite{Blondel2022} at Google has already built a general-purpose implicit differentiation software library which allows the user to input any~$\phi$ ($F$ in their notation) as a Python function, thus generalising in the same way as we do.
However, Blondel et al.~\cite{Blondel2022} and the other cited papers leave many theoretical questions open.
Most importantly, they assume directly that the implicit function theorem is valid without giving assumptions under which it holds.
We quote: ``\ldots theoretically only applies to settings where the implicit function theorem is valid\ldots''~\cite[Section~2.2]{Blondel2022}. 
In this paper we provide both assumptions under which it holds and counterexamples for when it fails.

\subsection{Summary of contributions}
\label{sec:contributions}
Although our bilevel program \eqref{eq:bilevel} is smooth, the lower-level solution mapping~$y(\cdot)$ \eqref{eq:y(x)} may be non-differentiable, as it is well known to have kinks where the active set of constraints changes, and may also be nonsmooth in the unconstrained case; see~\cite{Ralph1995,Dempe2002}.
Therefore, the implicitly defined function~$\mathcal{F}$ may also be non-differentiable.
We call an element of the Clarke subdifferential~$\partial^{\Clarke}\mathcal{F}(\leader)$ of~$\mathcal{F}$ at a point~$\leader$ a \emph{generalised hypergradient}.
This is important to keep in mind because we are building towards an algorithm that converges to a Clarke stationary point.
To calculate such a generalised hypergradient, we take generalised Jacobians of the stationarity function~$\phi$ of the lower-level problem.

Overall, the functions $y(\cdot)$, $\mathcal{F}$ and~$\phi$ are generally nonsmooth objects in our setting. 
Picking a generalised Jacobian
$A=\blockrow{A_{\leader}}{A_{\follower}}\in \partial^{\Clarke}\phi(\leader,\follower)$, partitioned into column blocks with respect to~$\leader$ and~$\follower$, then applying the rules of implicit differentiation, a fundamental question is to know whether we have
\begin{equation}
    \label{eq:inclusion}
  \Dx f(\leader, \follower)
  - A_{\leader}^{\top} \bigl(A_{\follower}^{-1}\bigr)^{\top}
  \Dy f(\leader,\follower)
  \quad{\in}\quad
  \partial^\Clarke\mathcal{F}(\leader).
\end{equation}
Of course, this inclusion does not hold if the choice of $A=\blockrow{A_{\leader}}{A_{\follower}}$ from $\partial^{\Clarke}\phi(\leader,\follower)$ is not done carefully. In particular, Example~\ref{example:alice_mixes_rabbit} provides a very simple but instructive case where the inclusion~\eqref{eq:inclusion} fails.
% ...
We sketch it here.
Let~$x$ be a scalar, 
let the lower-level problem be to minimise~$\tfrac{1}{2}\|\boldsymbol{w}\|^2-x\,(w_1+w_2)$ over~$\boldsymbol{w}\in\R^2$ 
subject to~$\boldsymbol{w}\geq\boldsymbol{0}$, 
whose solution is~$w_1(x)=w_2(x)=\max\{x,0\}$, 
and let the upper-level objective be~$f(x,\boldsymbol{w})=\tfrac{1}{2}(x+1)^2+w_1-w_2$.
Then~$\mathcal{F}(x)=\tfrac{1}{2}(x+1)^2$ is differentiable and~$\partial^{\Clarke}\mathcal{F}(0)=\{1\}$.
At~$x=0$, both constraints are active with zero multipliers.
At this point, with a stationarity function~$\phi$ from the \gls{KKT} system, the set~$\partial^\Clarke \phi$ and the conservative Jacobians obtained from the chain rule both contain elements $A$ for which the left-hand side of~\eqref{eq:inclusion} is zero.
Furthermore, the procedure of Shi et al.~\cite{Shi2024}, which uses projections rather than the \gls{KKT} system, can also return zero.
Thus a `bad' selection from any of these constructions could wrongly certify~$x=0$ as a stationary point of~$\mathcal{F}$.
% ...

The key milestones of this paper are therefore:
\begin{itemize}
    \item We introduce a careful way to select $A=\blockrow{A_{\leader}}{A_{\follower}}$ from $\partial^{\Clarke}\phi(\leader,\follower)$ such that inclusion \eqref{eq:inclusion} holds (see Definition~\ref{def:compatible}); moreover, as we prove in Theorem~\ref{thm:generalised_hypergradient}, this  selection process is sharp in the sense that it is equivalent to the fulfilment of inclusion  \eqref{eq:inclusion}. 
    \item An algorithmic scheme to select such `correct' elements for piecewise smooth stationarity functions $\phi$ using approximate lower-level solutions is proposed; this leads to \gls{GAID}, which calculates the hypergradient in an entirely matrix-free manner such that it can be parallelised on a~GPU.
    \item A convergence rate of Algorithm~\ref{alg:GAID}, our bilevel gradient descent method with the hypergradients of \gls{GAID}, to approximate Clarke stationary points, is subsequently established.
    \item Four machine learning applications that satisfy the theoretical assumptions of this paper are presented.
    \item The numerical experiments (see Figure~\ref{fig:exp_kinks}, in particular) show that choosing the correct elements from $\partial^{\Clarke}\phi(\leader,\follower)$ (i.e., such that \eqref{eq:inclusion} holds) leads to reduced approximation errors in \gls{GAID} and improved convergence speed.
\end{itemize}

In the following subsection we review related works, describing each in terms of the stationarity function~$\phi$ distinguishing them and the corresponding generalised Jacobians selected. 
A key observation is that these works either assume that~$\phi$ is differentiable at the lower-level solution, or admit generalised Jacobians for which~\eqref{eq:inclusion} can fail, and so they cannot ensure the computation of a  Clarke stationary point via the corresponding gradient descent method.

\subsection{Related work}
\label{sec:related_work}

We anchor our review of the literature in how each paper constructs $\phi$, the resulting Jacobians~$A=\blockrow{A_{\leader}}{A_{\follower}}$ and how it computes the left-hand side of~\eqref{eq:inclusion}.
Table~\ref{tab:related_work_phi} describes each work in these terms.
When~$\phi$ is continuously differentiable near~$(\leader,y(\leader))$ and~$A_{\follower}$ is nonsingular, the classical implicit function theorem applies automatically and the left-hand side of~\eqref{eq:inclusion} is the gradient~$\nabla\mathcal{F}(\leader)$.
All of these works, and ours, therefore agree wherever their stationarity functions are differentiable at a point~$(\leader,y(\leader))$ a with lower-level optimal solution~$y(\leader)$.
The points of interest are therefore the kinks of~$y(\cdot)$ where the papers disagree.

\newcommand{\faintmidrule}{%
  \addlinespace[2pt]%
  \arrayrulecolor{black!25}%
  \midrule[0.2pt]%
  \arrayrulecolor{black}%
  \addlinespace[2pt]%
}
\begin{table}[t]
    \centering
    \small
    \setlength{\tabcolsep}{4pt}
    \caption{The related works framed in terms of a stationarity function~$\phi$ and which Jacobians~$A$ of~$\phi$ are selected for implicit differentiation~\eqref{eq:inclusion}, written in the notation of this paper}
    \label{tab:related_work_phi}
    \begin{tabular}{@{}>{\raggedright\arraybackslash}p{3.0cm}>{\raggedright\arraybackslash}p{4.9cm}>{\raggedright\arraybackslash}p{3.0cm}>{\raggedright\arraybackslash}p{3.1cm}@{}}
    \toprule
    Work
    & Stationarity function~$\phi(\leader,\follower)$
    & Selection of Jacobian~$A$
    & In the case where strict complementarity fails\\
    \midrule
    % ...
    Unconstrained literature \newline 
    e.g.~\cite{Ghadimi2018,Ji2021,Arbel2022,Hong2023,Yang2021}
    & $\phi(\leader,\follower) \coloneq -\Dy g(\leader,\follower)$
    & $\nabla\phi$
    & Cannot occur\\
    \faintmidrule
    % ...
    Grazzi et al.~\cite{Grazzi2020}
    & $\phi(\leader,\follower) \coloneq\follower-\varphi(\leader,\follower)$,\newline
    with~$\varphi(\leader,\cdot)$ a smooth contraction
    & $\nabla\phi$
    & Cannot occur\\
    \faintmidrule
        % ...   
    Amos and Kolter~\cite{Amos2017optnet}; and\newline
    Giovannelli et al.~\cite{Giovannelli2025}
    & $%
    \phi(\leader,\follower) \coloneq 
    \begin{bmatrix}
    \nabla_{\boldsymbol{w}}\mathcal{L}(\leader,\boldsymbol{w},\boldsymbol{\lambda})\\
    \boldsymbol{\lambda} \times u(\leader,\boldsymbol{w})
    \end{bmatrix}
    $
    \newline
    i.e.\ complementarity as products
    & $\nabla\phi$
    & $A_{\follower}$ is singular\\
    \faintmidrule
    % ...
    Blondel et al.~\cite{Blondel2022}
    & $\phi$ continuously differentiable near the solution
    & $\nabla\phi$
    & Excluded by assumption\\
    \faintmidrule
    % ...
    Bertrand et al.~\cite{Bertrand2022}
    & $\phi(\leader,\follower)\coloneq\follower-\operatorname{prox}\bigl(\follower-\eta\Dy g(\leader,\follower)\bigr)$
    & $\nabla\phi$
    & Excluded by assumption\\
    \faintmidrule  
    % ...
    Shi et al.~\cite{Shi2024}
    & $\phi(\leader,\follower) \coloneq\follower-P_{\mathcal{Y}}\bigl(\follower-\eta\Dy g(\leader,\follower)\bigr)$
    & Every element of~$\partial^{\Clarke}P_{\mathcal{Y}}$
    & May return a vector outside~$\partial^{\Clarke}\mathcal{F}(\leader)$\\
    \faintmidrule  
    % ...
    Xu and Zhu~\cite{Xu_2023}
    & $
    \phi(\leader,\follower) \coloneq 
        \begin{bmatrix}
    \nabla_{\boldsymbol{w}}\mathcal{L}(\leader,\boldsymbol{w},\boldsymbol{\lambda})\\
    \min\{\boldsymbol{\lambda},\,u(\leader,\boldsymbol{w})\}
    \end{bmatrix}
    $ \newline
    i.e.\ complementarity through \acrshort{NCP} function
    & Every branch of every minimum
    & May return~$\boldsymbol{0}$ at a non-stationary point\\
    \faintmidrule  
    % ...
    Bolte et al.~\cite{Bolte2021}; and \newline Grazzi et al.~\cite{Grazzi2024}
    & $\phi$ that is path-differentiable
    & Every element of a conservative Jacobian
    & May return a vector outside~$\partial^{\Clarke}\mathcal{F}(\leader)$\\
    \faintmidrule 
    % ...
    This paper
    & $\phi$ satisfying the assumptions of Subsection~\ref{sec:assumptions}
    & Only elements of $\partial^{\Clarke}\phi$, according to Definition~\ref{def:compatible}
    & Returns an element of~$\partial^{\Clarke}\mathcal{F}(\leader)$\\
    \bottomrule
    \end{tabular}
\end{table}

In the unconstrained works~\cite{Ghadimi2018,Ji2021,Arbel2022,Hong2023,Yang2021,Grazzi2020} of the first two rows of Table~\ref{tab:related_work_phi} there are no kinks, our assumptions reduce to theirs (see Subsection~\ref{sec:assumptions}) and our convergence rates are of the same order.

%
%
%
%
%
%
Several established papers differentiate a stationarity function of a constrained lower-level problem under assumptions that make the solution mapping~$y(\cdot)$~\eqref{eq:y(x)} differentiable.
Amos and Kolter~\cite{Amos2017optnet}, for quadratic programs, and Giovannelli et al.~\cite{Giovannelli2025}, for general nonlinear lower-level problems, differentiate the square \gls{KKT} system in the decision variables and the multipliers, as in Subsection~\ref{sec:kkt_stationarity}, but with the complementarity between the constraint~$u_i\geq0$ and its Lagrange multiplier~$\lambda_i$ written as the product~$\lambda_iu_i=0$ rather than through a \gls{NCP} function.
The resulting linear system is singular wherever strict complementarity fails.
Giovannelli et al.\ therefore assume strict complementarity at every parameter, which fixes the active set along any connected parameter set, making the lower-level feasible set an equality-constrained set in disguise, and also excludes situations like the one in Subsection~\ref{sup:weakly_active} of the additional material, where strict complementarity fails at every parameter although the implicit objective is smooth.
Blondel et al.~\cite{Blondel2022} assume directly that~$\phi$ is continuously differentiable near the solution, and Bertrand et al.~\cite{Bertrand2022}, who treat lower-level problems such as the Lasso and the elastic net through the residual of the proximal-gradient fixed-point equation, likewise work under assumptions that make~$y(\cdot)$ differentiable.
All of these assumptions exclude the parameters at which the active set changes, which are the kinks of~$\mathcal{F}$ and could often be its minimisers.
It is also important to note that where strict complementarity fails, by contrast, the generalised Jacobians of our~$\phi$ remain nonsingular in their~$\follower$-block under a regularity condition.



We now focus our attention on the recent two works~\cite{Shi2024,Xu_2023} that do not assume differentiability of the lower-level optimal solution function~$y(\cdot)$ given in~\eqref{eq:y(x)}.
Shi et al.~\cite{Shi2024} differentiate the projected-gradient map~$T(\leader,\follower)=P_{\mathcal{Y}}\bigl(\follower-\eta\Dy{}g(\leader,\follower)\bigr)$, whose fixed points are the solutions of a strongly convex lower-level problem, where the feasible set~$\mathcal{Y}$ does not depend on~$\leader$.
Their stationarity function is therefore the residual~$\phi(\leader,\follower)=\follower-T(\leader,\follower)$, which for~$\eta=1$, is the projected-gradient residual of Section~\ref{sec:introduction} that we use ourselves in two of our applications.
In a similar manner to this paper, they form their adjoint system from elements of the Clarke generalised Jacobian of~$P_{\mathcal{Y}}$.
However, they allow every element of~$\partial^{\Clarke}P_{\mathcal{Y}}$ to be entered into the \gls{AID} formula and assert that the output is in~$\partial^{\Clarke}\mathcal{F}(\leader)$.
This is not always true.
We provide a counterexample to this claim in Example~\ref{example:alice_mixes_rabbit}, based on the example sketched in Subsection~\ref{sec:contributions}.

Xu and Zhu's paper~\cite{Xu_2023} is the closest to ours.
They study the lower-level feasible set~\eqref{eq:Y(x)const} with a strongly convex lower-level objective, convex inequality and affine equality constraints, and \gls{LICQ}, but without strict complementarity.
They do not write a stationarity function, but the matrix of each linear system that they solve is the Jacobian of one piece of the \gls{KKT} stationarity function with complementarity conditions written as~$\min\{\lambda_i,u_i\}=0$, hence, still fitting within our $\phi$ notation.
Where strict complementarity holds, our generalised hypergradient is a singleton and aligns with theirs.
Where strict complementarity fails, some constraint is weakly active, so that~$\min\{\lambda_i,u_i\}$ sits at its kink, and deciding whether to treat that constraint as active amounts to choosing one of the two branches of the minimum; that is, an element of~$\partial^{\Bouligand}\phi$. In their paper, 
Xu and Zhu try every such choice.
When~$k$ constraints may switch within a ball of radius~$\epsilon$ they solve~$2^k$ linear systems, one per candidate active set, and step along the minimum-norm element of the convex hull of the resulting hypergradients, which Example~\ref{example:alice_mixes_rabbit} shows can vanish at a point that is not Clarke stationary.

Against these papers, we motivate the need for a more robust, unified treatment of the hypergradient calculations in the presence of non-differentiability.


The question of which generalised Jacobians of a nonsmooth stationarity function~$\phi$ may be used in~\eqref{eq:inclusion} is also addressed by the conservative calculus of Bolte et al., who introduced conservative Jacobians to model what automatic differentiation computes for nonsmooth functions~\cite{BoltePauwels2021}.
Bolte et al. extended this to implicit functions~\cite[Theorem~2]{Bolte2021}. 
As observed by the authors themselves, the problem is \emph{``\dots one cannot hope for [their implicit function theorem] to provide Clarke Jacobians in general, even if the input(s) are Clarke Jacobians themselves \dots''}~\cite[Remark~1]{Bolte2021}.
Example~\ref{example:alice_mixes_rabbit} demonstrates this at a parameter where the active set changes, so that~$y(\cdot)$ has a kink.
There the conservative gradient of~$\mathcal{F}$ obtained from~\cite[Theorem~4.2]{Bolte2024} is the interval~$[0,2]$ whereas the Clarke subgradient is~$\partial^{\Clarke}\mathcal{F}(0)=\{1\}$.
Since conservative gradients agree with the gradient almost everywhere~\cite[Theorem~1]{Bolte2021}, such `bad' elements make a set of measure zero, and Bolte et al.\ obtain Clarke-critical limit points of stochastic gradient descent only for almost every initialisation and step-size scaling~\cite[Theorem~3]{Bolte2021}.
However, at a given parameter, this may still be problematic. 
In Example~\ref{example:alice_mixes_rabbit} it would declare the non-stationary point~$x=0$ stationary.
This gap is what our paper addresses.

\subsection{Outline}
\label{sec:outline}
The outline of the paper is as follows.
Section~\ref{sec:preliminaries} recalls some generalised Jacobian calculus and studies how the chain rule behaves for the composition of two Lipschitz functions.
Section~\ref{sec:methodology} characterises elements~$A\in\partial^{\Clarke}\phi(\leader,\follower)$ that ensure the corresponding chain rule returns an element of~$\partial^{\Clarke}\mathcal{F}(\leader)$. Subsequently, we show that it is necessary and sufficient for inclusion \eqref{eq:inclusion} to hold under our choice of the matrix $A$.
Subsections~\ref{sec:piecewise} and~\ref{sec:kkt_stationarity} turn this construction into a practical selection rule, to be used in Algorithm~\ref{alg:GAID}, in the case where~$\phi$ is piecewise smooth and built from the lower-level KKT system, respectively.
In both these cases, the theoretical assumptions reduce to ones that are more easily verified.

Section~\ref{sec:AID_convergence} then uses the selection rules from  the previous section to provide a gradient descent algorithm in which the hypergradients are guaranteed to be elements of~$\partial^{\Clarke}\mathcal{F}(\leader)$, and proves a rate of convergence to a Clarke stationary point.
Section~\ref{sec:applications} verifies the theoretical assumptions for four applications in machine learning.
Section~\ref{sec:numerical_experiments} tests our method on a range of instances of these applications with up to 20~thousand constrained lower-level variables and over a~million upper-level parameters, a scale rarely attempted for constrained bilevel programs, and outperforms its competitors.

\newcommand{\func}{F}
\section{Preliminaries}
\label{sec:preliminaries}

Throughout this section we will define properties for a vector-valued function~$\func:\mathcal{X}\times\mathcal{Y}\rightarrow\R^m$ whose domain is the product of two sets~$\mathcal{X}\subseteq\R^{n_x}$ and~$\mathcal{Y}\subseteq\R^{n_y}$.
This mirrors the notation of the bilevel program and will allow us to distinguish between properties that hold only with respect to the upper- or lower-level decision variables.
The concepts discussed here will either be cited explicitly or can otherwise be found in the classical monographs of Clarke~\cite{Clarke1983} and Rockafellar~\cite{Rockafellar1998}.

We begin by defining, for any point~$(\hat{\leader},\bar{\follower})\in\mathcal{X}\!\times\!
\mathcal{Y}$, the
\MakeLinkTarget*{%
def:directional_derivative%
}{%
\emph{directional derivative} of the function $F$ at the point $(\hat{\leader},\bar{\follower})$%
}
w.r.t.~$\leader$ in the direction~$\xibold\in\R^{n_x}$ as
\begin{equation*}
    \func_{\leader}'(\hat{\leader},\bar{\follower}; \xibold)
    \;\coloneqq\;
    \lim_{t\searrow0}
    \frac{
        \func\left(\hat{\leader}+ t\xibold,\bar{\follower}\right)-\func\left(\hat{\leader},\bar{\follower}\right)
    }{
        t
    },
\end{equation*}
whenever the limit exists.
Differentiability here is meant in the Fr\'echet sense; the Jacobian of $F$ w.r.t. the first variable at~$\hat{\leader}$ for fixed~$\bar{\follower}$ is $\Dx\func(\hat{\leader},\bar{\follower})\in\R^{m\times n_x}$ and is such that we have $\func_{\leader}'(\hat{\leader},\bar{\follower};\xibold)=\Dx\func(\hat{\leader},\bar{\follower})\xibold$.
We say that~$\func$ is \emph{smooth}~($C^1$) w.r.t.~$\leader$ if this Jacobian is continuous, and \emph{$L$\nobreakdash-smooth} if it is moreover $L$\nobreakdash-Lipschitz in~$\leader$, uniformly over~$\follower$.

\begin{remark}
    \label{remark:row_vs_colum_vectors}
    For real-valued functions the same preliminaries can be used directly by setting~$m=1$.
    In this case, to be consistent with the following Jacobian notation, $\Dx \func$ should be a $1\times n_x$ matrix (i.e.\ a row vector).
    However, the overwhelming convention is for $\Dx \func$ to be an $n_x \times 1$ column vector.
    We shall adhere to this convention for real-valued functions though it results in additional transposes appearing in our equations.
\end{remark}

Subsection~\ref{sec:non_differentiable_functions} recalls the generalised Jacobians and the semismoothness of Lipschitz functions, and Subsection~\ref{sec:generalised_Jacobian_calculus} the calculus of the \compositMap{} on which the hypergradient of Section~\ref{sec:methodology} rests.

\subsection{Non-differentiable functions}
\label{sec:non_differentiable_functions}

We now consider the case where~$\func$ is not differentiable but Lipschitz.
We say~$\func$ is 
\MakeLinkTarget*{%
def:Lipschitz%
}{%
\emph{$K$-Lipschitz continuous}%
}
w.r.t.~$\leader$,
on a set~$U\subset\mathcal{X}\subseteq\R^{n_x}$,
uniformly over~$\follower$,
iff there exists a constant~$K>0$ such that 
for all fixed~$\bar{\follower}\in\mathcal{Y}$, 
for all~$\leader_1,\leader_2\in U$, we have the following
\begin{equation*}
\left\|\func(\leader_1,\bar{\follower})-\func(\leader_2,\bar{\follower})\right\|
\leq
K\|\leader_1-\leader_2\|.
\end{equation*}

Let $\func$ be $K$\nobreakdash-Lipschitz continuous w.r.t.~$\leader$ on~$U$ as above.
By Rademacher's theorem $\func$ is differentiable almost everywhere, in the sense of the Lebesgue measure, on~$U$. 
Fix~$\bar{\follower}\in\mathcal{Y}$ and let $\mathcal{D}_{\func}\subseteq U$ be the set of points where $\func(\cdot,\bar{\follower})$ is differentiable.
The set of partial  
\MakeLinkTarget*{%
def:Bouligand_generalised-Jacobian%
}{%
\emph{Bouligand generalised Jacobians}%
}
of~$\func(\cdot, \bar{\follower})$ at~$\hat{\leader}\in U$ is defined as
\begin{equation}
    \label{eq:Bouligand}
    \partial_{\leader}^{\Bouligand}\func(\hat{\leader}, \bar{\follower}) \coloneqq \left\{
        A\in\R^{m\times n_x}:\; 
        \exists \{\leader^k\}_{k=1,2,\dots}\subseteq \mathcal{D}_{\func}
        \text{ with } \leader^k\rightarrow\hat{\leader},\;
        A=\lim_{k\rightarrow\infty} \Dx \func\left(\leader^k, \bar{\follower}\right)
    \right\}
\end{equation}
and the set of partial 
\MakeLinkTarget*{%
def:Clarke_generalised_Jacobian%
}{%
\emph{Clarke generalised Jacobians}%
}
of $\func(\cdot, \bar{\follower})$ at $\hat{\leader}$ is defined as the convex hull,
\begin{equation}
    \label{eq:Clarke}
    \partial_{\leader}^{\Clarke} \func(\hat{\leader}, \bar{\follower}) \coloneqq 
    \conv\left({
        \partial_{\leader}^{\Bouligand}\func(\hat{\leader}, \bar{\follower})
    }\right).
    % ...
\end{equation}
% ...
We make some remarks on these definitions:
\begin{enumerate}[
    label=(\roman*),
    leftmargin=\parindent,
]
% ...
\item The generalised Jacobian of Bouligand is always a subset of Clarke's: $\partial^{\Bouligand}_{\leader} \func\subseteq \partial^{\Clarke}_{\leader} \func$.
Both are compact subsets of $\R^{m\times n_x}$ but Clarke's is additionally convex.
We also remark that if~$\func(\cdot, \bar{\follower})$ is continuously differentiable on a neighbourhood of~$\hat{\leader}$, then
\[
\partial^{\Bouligand}_{\leader} \func(\hat{\leader},\bar{\follower}) = \partial^{\Clarke}_{\leader}  \func(\hat{\leader},\bar{\follower})  = \bigl\{\nabla_{\leader}  \func(\hat{\leader},\bar{\follower}) \bigr\}.
\]
% ...
\item As necessary, in the sequel, we will also use the \emph{full} generalised Jacobian; that is, namely, $\partial^{\Clarke} \func\equiv\partial^{\Clarke}_{(\leader,\follower)} \func$. Keep in mind that the full generalised Jacobian need not be the product of the partial generalised Jacobians, and the two may even be incomparable~\cite[Example~2.5.2]{Clarke1983}.
% ...
\item In the case that $\func$ is real-valued, i.e.\ $m=1$, we call the sets~\eqref{eq:Bouligand} and~\eqref{eq:Clarke} the \emph{\Bouligand-subdifferential} and \emph{\Clarke-subdifferential}, respectively, and elements from these sets are referred to as \emph{\Bouligand-subgradients} and \emph{\Clarke-subgradients},  respectively. Furthermore, in this real-valued case,  we follow the convention of representing the elements as $n_x$~dimensional column vectors rather than $1\times n_x$ matrices. 
\end{enumerate}

We say that $\func$ is
\MakeLinkTarget*{%
def:semismooth%
}{%
\emph{semismooth}%
}
w.r.t.~$\leader$ on $U\subseteq\mathcal{X}$ 
for fixed $\bar{\follower}$ 
iff 
for every $\hat{\leader}\in U$, 
for every vector $\xibold\in\R^{n_x}$, 
for every sequence of vectors~$\xibold^k\rightarrow\xibold$, 
for every sequence of positive scalars~$t^k\searrow0$ and
for every sequence of generalised Jacobians~$A^k\in \partial^{\Clarke}_{\leader} \func(\hat{\leader} + t^k\xibold^k,\bar{\follower})$, 
the sequence $A^k \xibold^k$ converges~\cite{Mifflin1997,Qi1993}.
Under this semismooth assumption we have, by \cite[Proposition 2.1]{Qi1993}, that $\func(\cdot, \bar{\follower})$ is directionally differentiable and that the classical directional derivative is given by
\begin{equation*}
    \func_{\leader}'(\hat{\leader},\bar{\follower};\xibold)
    \,=\,
    \lim_{k\rightarrow\infty} A^k\xibold^k.
\end{equation*}
We say $\func$ is 
$M$\nobreakdash-\MakeLinkTarget*{%
def:strongly_semismooth%
}{%
\emph{strongly semismooth}%
} 
or \emph{1{\textsuperscript{st}}-order semismooth}
w.r.t.~$\leader$,
on an open set $U\subset\mathcal{X}$
uniformly over~$\follower$,
iff
for all~$\bar{\follower}\in\mathcal{Y}$ and all~$\hat{\leader}\in{}U$ there exists a radius~$\delta(\hat{\leader})>0$ such that
for all perturbations~$\xibold$ with~$\|\xibold\|<\delta(\hat{\leader})$,
and for all~$A\in\partial^{\Clarke}_{\leader} \func(\hat{\leader}+\xibold{},\bar{\follower})$, we have
\begin{equation}
    \label{eq:strongly_semismooth}
    \|A\xibold{} - \func_{\leader}' (\hat{\leader}, \bar{\follower}; \xibold{})\| \leq M\|\xibold{}\|^2.
\end{equation}
The modulus $M$ is sometimes neglected and the definition given in big-Oh notation and~\eqref{eq:strongly_semismooth} then reads $A\xibold{} - \func_{\leader}' (\hat{\leader}, \bar{\follower}; \xibold{})=\mathcal{O}\left(\|\xibold{}\|^{2}\right)$.
If $\func$ is $L$\nobreakdash-smooth w.r.t.~$\leader$, then condition~\eqref{eq:strongly_semismooth} holds with $M=L$, since then $A=\Dx\func(\hat{\leader}+\xibold,\bar{\follower})$ and $\|A\xibold-\Dx\func(\hat{\leader},\bar{\follower})\xibold\|\leq L\|\xibold\|^2$; mere differentiability gives only the $o(\|\xibold\|)$ remainder of semismoothness.
These properties allow us to form linear approximations of $\func$, analogous to the first-order Taylor approximation.
Suppose that, for some open set $U\subset\mathcal{X}$, the function $\func$ is locally Lipschitz continuous and directionally differentiable w.r.t.~$\leader$ on $U$; then
for all $(\hat{\leader},\bar{\follower})\in U\!\times\!\mathcal{Y}$,
and for all $A\in\partial^{\Clarke}_{\leader}{\func(\hat{\leader}+\xibold, \bar{\follower})}$
the linear approximation
\begin{equation}
    \label{eq:qi_linear_approx}
    \func(\hat{\leader}+\xibold,\bar{\follower})
    =
    \func(\hat{\leader},\bar{\follower})+
    A\xibold + 
    r_{\hat{\leader}}(\xibold)
\end{equation}
has a remainder $r$ satisfying
\begin{itemize}
    \itemsep0em 
    \item $r_{\hat{\leader}}(\xibold)=o(\|\xibold\|)$ if and only if $\func$ is \hyperlink{def:semismooth}{semismooth} at $\hat{\leader}$;
    \item $r_{\hat{\leader}}(\xibold)=\mathcal{O}(\|\xibold\|^2)$ if and only if $\func$ is \hyperlink{def:strongly_semismooth}{strongly semismooth} at $\hat{\leader}$.
\end{itemize}
% ...
\noindent
The components of this theorem were first proved by~\cite{Qi1993} and~\cite{Pang1993}.

We define, according to Qi and Sun~\cite{Qi1993}, that~$\func$ is
\MakeLinkTarget*{%
def:BD_regular%
}{%
\emph{BD\nobreakdash-regular}%
}
(resp.\ \emph{CD\nobreakdash-regular}) w.r.t.~$\leader$ at~$\hat{\leader}$ for fixed~$\bar{\follower}$ iff it is semismooth there and every~$A\in\partial^{\Bouligand}_{\leader}\func(\hat{\leader},\bar{\follower})$ (resp.\ $A\in\partial^{\Clarke}_{\leader}\func(\hat{\leader},\bar{\follower})$) is nonsingular.
If $\func$ is CD-regular at $\hat{\leader}$ then there is a neighbourhood $N(\hat{\leader})$ of $\hat{\leader}$ and a constant $\varpi$ such that for any $\leader' \in N(\hat{\leader})$ and any $A \in \partial^{\Clarke}_{\leader} \func(\leader', \bar{\follower})$, $A$ is nonsingular and
\begin{equation}
    \label{thm:bounded_Jacobian}
    \|A^\inv{}\|\leq\varpi.
\end{equation}

\subsection{Generalised Jacobian calculus}
\label{sec:generalised_Jacobian_calculus}

First we present the well-known 
\MakeLinkTarget*{def:generalised_Jacobian_chain_rule}{\emph{generalised Jacobian chain rule}}
\citep[Theorem 2.6.6]{Clarke1983}. 
Let~$\func\coloneqq g\circ h$, where~$h:\R^n\rightarrow \R^m$ is Lipschitz near~$\hat{\leader}$ and~$g:\R^m\rightarrow\R$ is Lipschitz near~$h(\hat{\leader})$.
Then~$\func$ is Lipschitz near~$\hat{\leader}$ and we have 
\begin{equation}
    \label{eq:generalised_Jacobian_chain_rule}
    \partial^{\Clarke} \func(\hat{\leader}) \subseteq
    \conv \Bigl(
        \partial^{\Clarke} g\bigl(h(\hat{\leader})\bigr)^\top \partial^{\Clarke} h(\hat{\leader})
    \Bigr).
\end{equation}
% ...
If in addition, $g$ is continuously differentiable near $h(\hat{\leader})$, then the inclusion in Equation~\eqref{eq:generalised_Jacobian_chain_rule} becomes set equality and the $\conv$ operator becomes superfluous.

Next we present the 
\MakeLinkTarget*{def:generalised_implicit_function_theorem}\emph{generalised implicit function theorem}
\cite[p.~256]{Clarke1983}.
Let the function~$\func:\mathcal{X}\times\mathcal{Y}\rightarrow\R^{n_y}$ be Lipschitz near~$(\hat{\leader},\hat{\follower})$, and suppose that every~$\follower$\nobreakdash-column block of a matrix in the full generalised Jacobian~$\partial^{\Clarke}\func(\hat{\leader},\hat{\follower})$ is nonsingular.  
Consider the equation~$\func(\leader,\follower)=\boldsymbol{0}_{n_y}$.
Then there exists a 
neighbourhood~$N(\hat{\leader})$
of~$\hat{\leader}$ and a Lipschitz function~$y:N(\hat{\leader})\rightarrow\R^{n_y}$ such that~$y(\hat{\leader})=\hat{\follower}$ and such that for every~$\leader$ in~$N(\hat{\leader})$ we have $\func(\leader, y(\leader))=\boldsymbol{0}_{n_y}$.  
In other terms the residual along the implicit branch,
\begin{equation}
    \label{eq:implicit_function_theorem}
    \varphi(\leader)\coloneqq\func\bigl(\leader, y(\leader)\bigr)\equiv\boldsymbol{0}_{n_y}
    \quad\text{ on }N(\hat{\leader}),
\end{equation}
vanishes identically, so it is differentiable there with~$\nabla\varphi\equiv\boldsymbol{0}_{n_y\times n_x}$.
It is this identically vanishing composition that Subsection~\ref{sec:generalised_hypergradient} differentiates.

Both of the results, \eqref{eq:generalised_Jacobian_chain_rule} and~\eqref{eq:implicit_function_theorem} are one directional inclusions however to study the question inclusion posed in~\eqref{eq:inclusion} we require the opposite direction.
Given an outer subgradient~$\aaa\in\partial^{\Bouligand} g(h(\hat{\leader}))$ we shall want to find an inner generalised Jacobian~$B\in\partial^{\Bouligand} h(\hat{\leader})$ that is compatible with it, in the sense that the product~$\aaa^\top B$ reproduces the derivative of the composition.
This is not possible for every~$\aaa$.
A subgradient of~$g$ may be witnessed only by sequences that approach~$h(\hat{\leader})$ from outside the image of~$h$, and it then records the behaviour of~$g$ on a piece that the composition never encounters.
The mixed generalised Jacobians of the stationarity function in Example~\ref{example:alice_mixes_rabbit} of Subsection~\ref{sec:examples} are of this kind.
The remedy is to restrict attention to those subgradients that the composition can actually see.
% ...
Recall the set $\mathcal{D}_{\func}$ involved in the definition of the Bouligand subdifferential that contains the set of points where the function of interest is differentiable.
In a similar fashion we define
\begin{equation}
    \label{eq:composite_witness_set}
    \mathcal{D}_{g,h}
    \coloneqq
    \left\{
        \leader'\in\R^n:\;
        h\text{ is differentiable at }\leader'
        \;\text{ and }\;
        g\text{ is differentiable at }h(\leader')
    \right\},
\end{equation}
for the functions $g$ and $h$, as the set of parameters from which a `witness' sequence may be drawn where the chain rule holds strictly at each point.
% ...
\newpage
\begin{definition}
\label{def:composite_subdifferential}
Let~$h:\R^n\rightarrow\R^m$ be Lipschitz near~$\hat{\leader}$ and let~$g:\R^m\rightarrow\R^l$ be Lipschitz near~$h(\hat{\leader})$.
The \emph{\compositMap{}} of~$g$ and~$h$ is the set of generalised Jacobians of~$g$ such that
\begin{equation}
    \label{eq:composite_subdifferential}
    \CompSub{g}{h}\left(\hat{\leader}\right)
    \coloneqq
    \left\{
        A\in\R^{l\times m}:\;
        \begin{array}{l}
        \exists\,\{\leader^k\}_{k=1,2,\dots}\subseteq \mathcal{D}_{g,h}\;
        \text{ with }
        \leader^k\rightarrow\hat{\leader}\;
        \text{ and }
         \nabla g\bigl(h(\leader^k)\bigr)\rightarrow A
        \end{array}
    \right\}.
\end{equation}
When~$l=1$ the elements are, by the convention of Subsection~\ref{sec:non_differentiable_functions}, written as column vectors~$\aaa\in\R^{m}$.
\end{definition}
% ...
Comparing the \compositMap{}~\eqref{eq:composite_subdifferential} of $g$ and $h$ at $\hat{\leader}$ with the Bouligand~\eqref{eq:Bouligand} and Clarke~\eqref{eq:Clarke} subdifferentials of $g$ at $h(\hat{\leader})$, we see they form supersets in that order
\begin{equation}
    \label{eq:composite_inclusions}
    \CompSub{g}{h}\bigl(\hat{\leader}\bigr)\,\subseteq\,
    \partial^{\Bouligand}g\bigl(h(\hat{\leader})\bigr)\,\subseteq\,
    \partial^{\Clarke}g\bigl(h(\hat{\leader})\bigr).
\end{equation}
The inclusions may be strict, as Example~\ref{example:alice_mixes_rabbit} shows, and the \compositMap{} may even be empty when the image of~$h$ meets the non-differentiability set of~$g$ at every nearby point, as in the example of Subsection~\ref{sup:weakly_active} of the additional material.
In Subsection~\ref{sec:assumptions} we impose an assumption on the bilevel program that rules this degeneracy out.
% ...
We record its calculus.
% ...
\begin{proposition}
\label{thm:composite_calculus}
Let~$h:\R^n\rightarrow\R^m$ be Lipschitz near~$\hat{\leader}$ and let~$g,g_1,g_2:\R^m\rightarrow\R$ be Lipschitz near~$h(\hat{\leader})$, with~$L_g$ a Lipschitz modulus of~$g$ there.
Then the following hold.
\begin{enumerate}[
    label=(\roman*),
    leftmargin=2\parindent,
    itemsep=.5em
]
\item\label{item:composite_compact}
$\CompSub{g}{h}(\hat{\leader})$ is a closed subset of the ball~$\left\{\aaa\in\R^m:\|\aaa\|\leq L_g\right\}$, and hence compact.
% ...
\item\label{item:composite_nonempty}
$\CompSub{g}{h}(\hat{\leader})\neq\emptyset$ if and only if~$\hat{\leader}$ lies in the closure of~$\mathcal{D}_{g,h}$.
% ...
\item\label{item:composite_smooth}
If~$g$ is continuously differentiable near~$h(\hat{\leader})$ then~$\CompSub{g}{h}(\hat{\leader})=\bigl\{\nabla g(h(\hat{\leader}))\bigr\}$.
\item\label{item:composite_submersion}
If~$h$ is continuously differentiable near~$\hat{\leader}$ and~$\nabla h(\hat{\leader})\in\R^{m\times n}$ has rank~$m$, then~$\CompSub{g}{h}(\hat{\leader})=\partial^{\Bouligand}g(h(\hat{\leader}))$.
% ...
\item\label{item:composite_scalar}
$\CompSub{(\lambda g)}{h}(\hat{\leader})=\lambda\,\CompSub{g}{h}(\hat{\leader})$ for every~$\lambda\in\R\setminus\{0\}$.
% ...
\item\label{item:composite_sum}
If~$g_2$ is continuously differentiable near~$h(\hat{\leader})$ then
$
    \CompSub{(g_1+g_2)}{h}(\hat{\leader})
    =
    \CompSub{g_1}{h}(\hat{\leader})+\nabla g_2\bigl(h(\hat{\leader})\bigr).
$
% ...
\item\label{item:composite_osc}
The set-valued map~$\leader'\mapsto\CompSub{g}{h}(\leader')$ is locally bounded near~$\hat{\leader}$ and has closed graph there.
\end{enumerate}
\end{proposition}

Each part follows from the definition and the proof is given in Appendix~\ref{app:composite_calculus}.
% ...
Next we give the chain rule.
It runs in the opposite direction to~\eqref{eq:generalised_Jacobian_chain_rule}: rather than bounding~$\partial^{\Clarke}\func(\hat{\leader})$ from above, it produces elements of it.
% ...
\begin{proposition}
\label{thm:composite_chain_rule}
Let~$\func\coloneqq g\circ h$ where~$h:\R^n\rightarrow \R^m$ is Lipschitz near~$\hat{\leader}$ and~$g:\R^m\rightarrow\R^l$ is Lipschitz near~$h(\hat{\leader})$.
Then for each~$A\in\CompSub{g}{h}(\hat{\leader})$ there exists~$B\in\partial^{\Bouligand} h(\hat{\leader})$ such that
\begin{equation}
    \label{eq:composite_chain_rule}
    AB\in\partial^{\Bouligand}\func(\hat{\leader}).
\end{equation}
When~$l=1$ and the elements are written as column vectors~$\aaa$, this reads~$\aaa^\top B\in\partial^{\Bouligand}\func(\hat{\leader})$.
\end{proposition}


\begin{proof}
    Fix~$A\in\CompSub{g}{h}(\hat{\leader})$ and let~$\{\leader^k\}_{k=1,2,\dots}\rightarrow\hat{\leader}$ be a witness sequence for it, as in Definition~\ref{def:composite_subdifferential}: $h$ is differentiable at each~$\leader^k$, $g$ is differentiable at each~$h(\leader^k)$, and~$\nabla g(h(\leader^k))\rightarrow A$.
    The composition~$\func$ is then differentiable at~$\leader^k$, and the classical chain rule gives
    \begin{equation}
        \label{eq:classical_chain_rule_at_witness}
        \nabla \func(\leader^k)
        =
        \nabla g\bigl(h(\leader^k)\bigr)\,\nabla h(\leader^k).
    \end{equation}
    The function~$h$ is Lipschitz near~$\hat{\leader}$ with some modulus~$K_h$, so~$\|\nabla h(\leader^k)\|\leq K_h$, and by Bolzano--Weierstrass a subsequence satisfies~$\nabla h(\leader^{k_j})\rightarrow B$, with~$B\in\partial^{\Bouligand}h(\hat{\leader})$ by the definition~\eqref{eq:Bouligand}.
    Passing to the limit in~\eqref{eq:classical_chain_rule_at_witness} along this subsequence gives~$\nabla\func(\leader^{k_j})\rightarrow AB$, a limit of Jacobians of~$\func$ at points of differentiability converging to~$\hat{\leader}$, hence an element of~$\partial^{\Bouligand}\func(\hat{\leader})$.
\end{proof}


Example~\ref{example:alice_mixes_rabbit} in Subsection~\ref{sec:examples} shows, for the \gls{KKT} stationarity function of a strongly convex quadratic lower-level problem, that the restriction to the \compositMap{} cannot be dropped: it is the composite generalised Jacobians that lead to a well-posed formula for the hypergradient.


\section{Generalised hypergradient}
\label{sec:methodology}

Here, we present the basic tools that will enable us to efficiently extend the bilevel gradient descent method to problems with lower-level constraints.
Subsection~\ref{sec:stationarity_function} introduces the stationarity function~$\phi$, while 
Subsection~\ref{sec:assumptions} enumerates the assumptions called upon by the various theorems. As for 
Subsection~\ref{sec:generalised_hypergradient}, it defines the subset, denoted $\mathcal{S}(\leader)\subseteq\partial^{\Clarke}\phi(\leader,{}y(\leader))$, whose elements, when inputted into the chain rule, belong to $\partial^{\Clarke}\mathcal{F}(\leader)$ for $\leader\in \mathcal{X}$.
We then consider two special cases:
Subsection~\ref{sec:piecewise} for the case where $\phi$ is piecewise smooth and
Subsection~\ref{sec:kkt_stationarity} when $\phi$ is built from the \gls{KKT} conditions.
In these special cases, the aforementioned assumptions are easier to verify and we give a specific selection algorithm to compute elements from $\mathcal{S}(\leader)$.
Each of the two subsections contains a proposition giving conditions under which the assumptions hold: on the pieces of~$\phi$ in the first, and on the lower-level program, \gls{LICQ} and the \gls{SSOSC}, in the second, which is an instance of the first.

\subsection{Stationarity function}
\label{sec:stationarity_function}
Recall from Section~\ref{sec:introduction} that a \emph{stationarity function} for the lower-level program is a function $\phi:\mathcal{X}\times\R^{n_y}\rightarrow\R^{n_y}$ whose zero-level set is the graph of the lower-level solution mapping~$y:\mathcal{X}\rightarrow\R^{n_y}$; hence, we can write
% ...
\begin{equation}
    \label{eq:graph_characterisation}
    \graph y(\cdot)=\left\{(\leader,\follower)\in\mathcal{X}\times\R^{n_y}:\phi(\leader,\follower)=\boldsymbol{0}_{n_y}\right\}.
\end{equation}
Note that~$\follower$ that need not be the same as the decision variable of~\eqref{eq:bilevel}, as in Subsection~\ref{sec:kkt_stationarity}, it will carry the Lagrange multipliers of the lower-level constraints alongside the primal solution, and the mapping~$y(\cdot)$ is then the corresponding primal-dual solution mapping.
Subsection~\ref{sec:kkt_stationarity} explains the nuance of this setup.
% ...
When~$\follower$ is the primal lower-level variable itself and the lower-level program is convex, then \eqref{eq:graph_characterisation} is described by the more familiar form of a first-order optimality condition; that is, for $(\leader,\follower)\in\mathcal{X}\times\R^{n_y}$,
\begin{equation}
    \label{property:zeros}
  \phi(\leader,\follower)=\boldsymbol{0}_{n_y} \iff -\Dy{}g(\leader,\follower)\in\mathcal{N}_{\mathcal{Y}(\leader)}(\follower),
\end{equation}
where $\mathcal{N}_{\mathcal{Y}(\leader)}(\follower)\coloneqq\{\boldsymbol{d}\in\R^{n_y}:\langle\boldsymbol{d},\follower'-\follower\rangle\leq0\ \forall\follower'\in\mathcal{Y}(\leader)\}$ is the normal cone to the convex set~$\mathcal{Y}(\leader)$ at~$\follower$.
% ...
The assumption that $\phi$ is $L$\nobreakdash-smooth would be too strong as most stationarity functions will have some complementarity aspect.
Therefore we write our proofs under the weaker assumption that $\phi$ is strongly semismooth in~$(\leader,\follower)$ along the graph of the solution mapping. 
In Subsection~\ref{sec:piecewise} we show that every piecewise smooth~$\phi$ whose pieces have Lipschitz continuous derivatives near the graph, which includes all four of our applications, satisfies this assumption.
% ...
Note that for an unconstrained lower-level program with~$g$ convex in~$\follower$ it suffices to take $\phi(\leader,\follower)=-\Dy g(\leader, \follower)$. 

\subsection{Assumptions}
\label{sec:assumptions}
Here, we introduce key assumptions that will be needed to establish the main results in the sequel. 
The first assumption is standard in the literature, and imposed in all the papers that we compare our work with.
\begin{quote}
\ass{ass:f}\hspace{.5em}The function~$f:\mathcal{X}\times\R^{n_y}\rightarrow\R$ is differentiable in both~$\leader$ and~$\follower$, and $\Dx{}f$ is~$\bar{L}_{f_x}$\nobreakdash-Lipschitz w.r.t.~$\leader$ and~$L_{f_x}$\nobreakdash-Lipschitz w.r.t.~$\follower$, while $\Dy{}f$ is~$\bar{L}_{f_y}$\nobreakdash-Lipschitz w.r.t.~$\leader$ and~$L_{f_y}$\nobreakdash-Lipschitz w.r.t.~$\follower$.
Furthermore, $\|\Dy{}f(\leader,\follower)\|\leq C_{f_y}$ uniformly on the graph~$\{(\leader,y(\leader)):\leader\in\mathcal{X}\}$.
\end{quote}
The remaining assumptions all trade a hypothesis on the lower-level objective~$g$ for a weaker one on the stationarity function~$\phi$, which can accommodate lower-level constraints.
However, we do not explicitly assume that~$g$ is strongly convex, as is the case in most of the literature, and the lower-level feasible set may carry constraints that are active at the solution.
\begin{quote}
\ass{ass:solution_map}\hspace{.5em}For every~$\leader\in\mathcal{X}$, the lower-level program has a unique solution~${}y(\leader)$, and the solution mapping~${}y(\cdot):\mathcal{X}\rightarrow\R^{n_y}$ is~$K_y$\nobreakdash-Lipschitz.
\end{quote}
The Lipschitz hypothesis here is verified in one of two ways.
Either locally, by checking that the lower-level problem satisfies~\gls{SSOSC} and~\gls{LICQ} at a reference point~\cite{Robinson1980}, in which case~$\mathcal{X}$ is the local neighbourhood.
Or globally on the whole of~$\mathcal{X}$, by Proposition~\ref{thm:piecewise_smooth} for a piecewise smooth~$\phi$, by Proposition~\ref{thm:kkt_stationarity_admissible} for the \gls{KKT} stationarity function, or, under a global error bound on~$\phi$, by Lemma~\ref{thm:global_lipschitz_solution_map} of the additional material.
None of these explicitly requires strong convexity of~$g$, although they reproduce the familiar modulus~$K_y=C_{\phi_x}/\mu_g$ of~\cite[Lemma~2.2]{Ghadimi2018} when the lower-level program is unconstrained and~$\mu_g$\nobreakdash-strongly convex.
The requirement that the optimal lower-level solution is unique is extended to the corresponding Lagrange multipliers at an optimal \gls{KKT} point; see Subsection~\ref{sec:kkt_stationarity}.

\begin{figure}[t]
\centering
\colorlet{cTube}{blue!55!black}
\begin{tikzpicture}[x=22mm,y=20mm,>=latex,every node/.style={font=\footnotesize},
    declare function={
        yy(\t)=(\t<1.5)*(1.0+0.5*\t-0.08*\t*\t)
              +and(\t>=1.5,\t<2.8)*(1.57-0.6*(\t-1.5)+0.1*(\t-1.5)*(\t-1.5))
              +(\t>=2.8)*(0.959+0.1*(\t-2.8));
        rho=0.25;
    }]
    \fill[cTube!12] plot[domain=0:4,samples=161] (\x,{yy(\x)+rho})
        -- plot[domain=4:0,samples=161] (\x,{yy(\x)-rho}) -- cycle;
    \draw[cTube!60,thin] plot[domain=0:4,samples=161] (\x,{yy(\x)+rho});
    \draw[cTube!60,thin] plot[domain=0:4,samples=161] (\x,{yy(\x)-rho});
    \draw[->] (-0.15,0.4) -- (4.3,0.4) node[below left] {$\leader$};
    \draw[->] (-0.15,0.4) -- (-0.15,2.05) node[below left] {$\follower$};
    \draw[very thick] plot[domain=0:4,samples=161] (\x,{yy(\x)});
    \node[anchor=west] at (4.02,{yy(4)}) {$\graph{}y(\cdot)$};
    \draw[cTube,<->,thick] (0.6,{yy(0.6)}) -- (0.6,{yy(0.6)+rho})
        node[midway,left] {$\rho$};
    \node[cTube,anchor=south] at (0.45,{yy(0.45)+rho+0.08}) {Tube};
    \draw[gray!90,densely dotted] (2.2,0.4) -- (2.2,{yy(2.2)+rho});
    \draw[gray!90] (2.2,0.37) -- (2.2,0.43) node[pos=0,below] {$\leader$};

    \filldraw[fill=black,draw=black,thick] (2.2,{yy(2.2)}) circle (1.5pt)
        node[above right,inner sep=1pt,align=center]{%
            \text{Graph point }\\%
            $\zzz=\bigl(\leader,{}y(\leader)\bigr)$%
        };

    \filldraw[fill=cTube,draw=cTube,thick] (2.2,{yy(2.2)-0.17}) circle (1.5pt)
        node[cTube,left,yshift=-4pt,align=center]{%
            \text{Approx.}\\%
            $(\leader,\followerApprox)$%
        };
\end{tikzpicture}
\caption{The, likely nonsmooth, graph of ${}y(\cdot)$ is the feasible set of the bilevel program.
Assumptions~$(\ref{ass:phi_semismooth})$--$(\ref{ass:nondegeneracy})$ only concern graph points~$\zzz=(\leader,{}y(\leader))$.
Assumption~$(\ref{ass:selection})$ concerns a tube of $(\leader,\followerApprox)$ with~$\|\followerApprox-{}y(\leader)\|\leq\rho$ i.e. the lower-level solution is inexact}
\label{fig:graph_tube}
\end{figure}
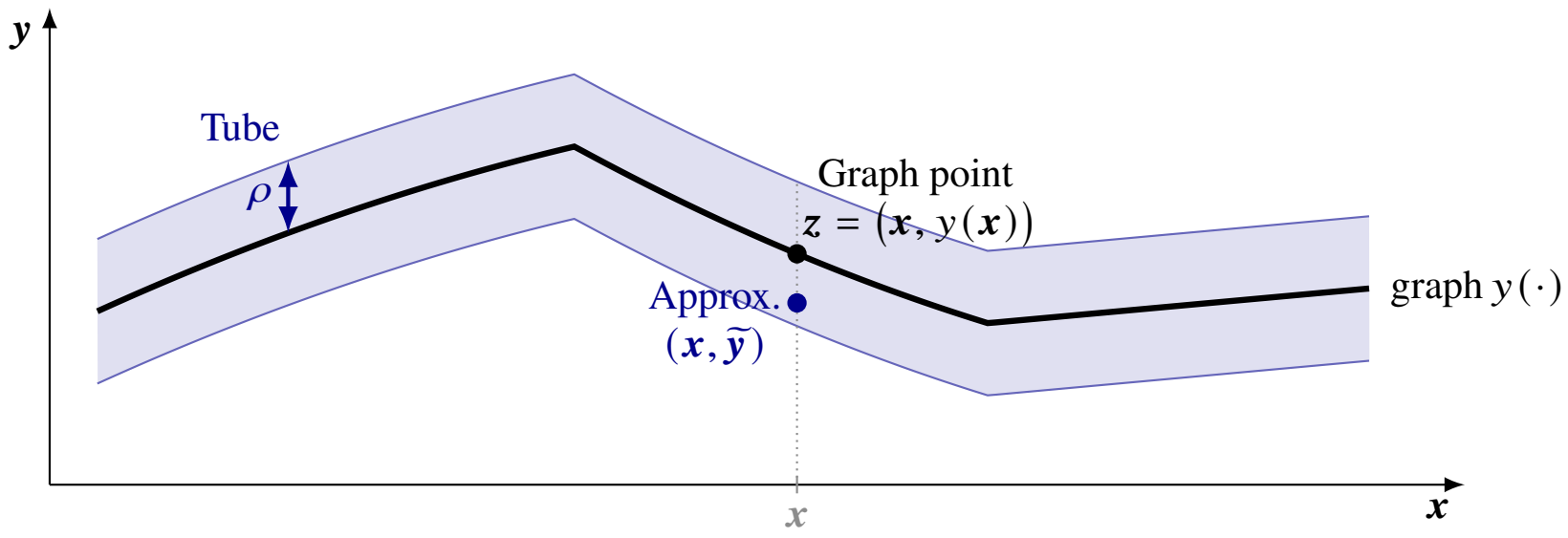

Let~$\phi:\mathcal{X}\times\R^{n_y}\rightarrow\R^{n_y}$ be a stationarity function for the lower-level program, in the sense of~\eqref{eq:graph_characterisation}.
Write~$\zzz\coloneqq(\leader,{}y(\leader))$ for a graph point and $\zzz'\coloneqq(\leader',{}y(\leader'))$ for a nearby graph point; see Figure~\ref{fig:graph_tube}.

We assume $\phi$ is strongly semismooth jointly in~$(\leader,\follower)$, but only along the graph of the solution mapping.
Each generalised Jacobian~$A\in\partial^{\Bouligand}\phi(\leader,\follower)$ is an $n_y\times(n_x+n_y)$ matrix that we partition as 
$A=\blockrow{A_{\leader}}{A_{\follower}}$, 
where 
$A_{\leader}\in\R^{n_y\times n_x}$
and
$A_{\follower}\in\R^{n_y\times n_y}$,
so that~$A(\zzz'-\zzz)=A_{\leader}(\leader'-\leader)+A_{\follower}\left({}y(\leader')-{}y(\leader)\right)$.
The following assumption states strong semismoothness in the remainder form~\eqref{eq:qi_linear_approx}, imposed only at graph points.

\begin{quote}
\ass{ass:phi_semismooth}\hspace{.5em}
$\phi$ is locally Lipschitz and \hyperlink{def:strongly_semismooth}{$M_{\phi}$\nobreakdash-strongly semismooth}.
More precisely, we require that
there exist a semismooth modulus~$M_{\phi}$, a constant~$C_{\phi_x}$
and, for every~$\leader\in\mathcal{X}$, a radius~$\delta_{\phi}(\leader)>0$ small enough that the open ball of that radius about~$\leader$ lies in~$\mathcal{X}$,
such that firstly, 
$\|A_{\leader}\|\leq C_{\phi_x}$ for every~$A\in\partial^{\Bouligand}\phi(\zzz)$
 and secondly,
for every nearby~$\leader'\in\mathcal{X}$ with~$\|\leader'-\leader\|<\delta_{\phi}(\leader)$
and every generalised Jacobian~$A\in\partial^{\Bouligand}\phi(\zzz')$ at the displaced point,
\begin{equation}
    \label{eq:phi_semismooth_residual}
    \left\|\phi(\zzz')-\phi(\zzz)-A(\zzz'-\zzz)\right\|\leq M_{\phi}\left\|\zzz'-\zzz\right\|^2.
\end{equation}
\end{quote}
The Jacobian must be taken at~$\zzz'$ and not at~$\zzz$ because, at a kink of the graph, $\partial^{\Bouligand}\phi(\zzz)$ contains the Jacobians of pieces that the graph leaves in the direction~$\zzz'-\zzz$, and for those the left-hand side of~\eqref{eq:phi_semismooth_residual} is of first order in~$\|\zzz'-\zzz\|$.
% ...
The next assumption provides the regularity that makes the linear system~\eqref{eq:system_linear_equations} solvable, and it is the assumption from which the constant~$\varpi$ comes.
\begin{quote}
\ass{ass:regular}\hspace{.5em}
There exists a constant~$\varpi$ such that
for every~$\leader\in\mathcal{X}$
and every~$A=\blockrow{A_{\leader}}{A_{\follower}}\in\partial^{\Bouligand}\phi(\leader,{}y(\leader))$, 
the block~$A_{\follower}$ is nonsingular with~$\|A_{\follower}^{\inv}\|\leq\varpi$.
\end{quote}
Assumption~(\ref{ass:regular}) is analogous to \hyperlink{def:BD_regular}{BD\nobreakdash-regularity}~\cite{Qi1993}, but somewhat different.
Whereas BD\nobreakdash-regularity classically enforces nonsingularity of the whole Jacobian of a square system,
the full Jacobian of~$\phi$ is not square, and the nonsingularity is enforced only on the $\follower$\nobreakdash-blocks~$A_{\follower}$ of the Bouligand Jacobian of~$\phi$.
Furthermore, BD\nobreakdash-regularity at a point only yields a bound~\eqref{thm:bounded_Jacobian} on some neighbourhood of it, whereas~(\ref{ass:regular}) requires a single bound~$\varpi$ at every graph point~$\left(\leader,y(\leader)\right)$, uniformly in~$\leader$.
% ...
The next assumption keeps the set of composite generalised Jacobians non-empty at every parameter.
To introduce it, collect the parameters at which both the solution mapping and the stationarity function are differentiable,
\begin{equation}
    \label{eq:good_set}
    \mathcal{D}
    \coloneqq
    \left\{
        \leader\in\mathcal{X}:\;
        {}y(\cdot)\text{ is differentiable at }\leader
        \;\text{ and }\;
        \phi\text{ is differentiable at }\left(\leader,{}y(\leader)\right)
    \right\}.
\end{equation}
\begin{quote}
\ass{ass:nondegeneracy}\hspace{.5em}
The set~$\mathcal{D}$ is dense in~$\mathcal{X}$.
\end{quote}
% ...
We remark that if the lower-level program satisfies~\gls{LICQ}, \gls{SSOSC} and strict complementarity at~$\left(\leader,{}y(\leader)\right)$, then its active set is locally constant and so we have~$\leader\in\mathcal{D}$~\cite{Fiacco1976}.
% ...
In practice~$y(\leader)$ is only known approximately, so a generalised Jacobian
has to be selected at points of the tube
\begin{equation*}
    \mathcal{T}_{\rho}\coloneqq\bigl\{(\leader,\followerApprox)\in\mathcal{X}\times\R^{n_y}:
    \|\followerApprox-{}y(\leader)\|\leq\rho\bigr\}
\end{equation*}
about the graph, see Figure~\ref{fig:graph_tube}.
The final assumption concerns a selection, that is the topic of the following subsections, nevertheless we list the assumption here for completeness.
\begin{quote}
\ass{ass:selection}\hspace{.5em}
There are a radius~$\rho>0$ 
and constants~$L_{\phi_x},L_{\phi_y}$ such that,
for every~$(\leader,\followerApprox)\in\mathcal{T}_{\rho}$,
the selected matrix~$\AaaApprox=\blockrow{\AaaApprox_{\leader}}{\AaaApprox_{\follower}}$ (e.g. Algorithm~\ref{alg:selection})
satisfies~$\|\AaaApprox_{\leader}\|\leq C_{\phi_x}$ and~$\|\AaaApprox_{\follower}^{\inv}\|\leq\varpi$,
and there exists some~$A=\blockrow{A_{\leader}}{A_{\follower}}\in\CompSub{\phi}{\graphmap}(\leader)$ such that
\begin{equation*}
    \|\AaaApprox_{\leader}-A_{\leader}\|\leq L_{\phi_x}\|\followerApprox-{}y(\leader)\|
    \;\;\text{ and }\;\;
    \|\AaaApprox_{\follower}-A_{\follower}\|\leq L_{\phi_y}\|\followerApprox-{}y(\leader)\|.
\end{equation*}
\end{quote}
This assumption is related to the outer Lipschitz continuity or calmness of~\cite{Dontchev2009,Rockafellar1998}.
For piecewise smooth~$\phi$, Proposition~\ref{thm:piecewise_smooth} shows that it is automatically met.

We have surveyed the assumptions of many prominent 
papers~\cite{Ghadimi2018,Grazzi2020,Ji2021,Arbel2022,Hong2023,Yang2021,Shi2024}
in the development of \gls{AID}\nobreakdash-style algorithms.
Table~\ref{tab:Lipschitz_assumptions} of the additional material sets them beside our own, each in its own notation.
The comparison is anchored at the special case that our setting generalises, $\phi=-\Dy{}g$ in the first row of Table~\ref{tab:related_work_phi}, where all assumptions reduce to ones already made in the literature.
In particular the constants~$C_{\phi_x}$ and~$M_{\phi}$ of~$(\ref{ass:phi_semismooth})$ and~$L_{\phi_x}$, $L_{\phi_y}$ of~$(\ref{ass:selection})$ reduce to the bound and the Lipschitz moduli that the other papers assume for the second derivatives of the lower-level objective.

Notice that we do not assume that $g$ is $\mu$\nobreakdash-strongly convex.
Such an assumption is often used to lower-bound the Hessian $\mu I \preceq\Dyy g(\leader,\follower)$ or upper-bound its inverse $\Dyy g(\leader,\follower)^\inv \preceq \frac{1}{\mu}I$.
We have assumed a similar bound, namely $\|A_{\follower}^\inv\|\leq\varpi$, rather than taking it as a consequence of strong convexity.
In our convergence rates~$\varpi$ therefore takes the place of~$1/\mu$.

\subsection{Generalised hypergradient}
\label{sec:generalised_hypergradient}
We now come to the task that was set out in Equation~\eqref{eq:inclusion} at the beginning of the paper.
Fix~$\leader\in\mathcal{X}$, write~$\follower\coloneqq{}y(\leader)$, and let~$A=\blockrow{A_{\leader}}{A_{\follower}}\in\partial^{\Clarke}\phi(\leader,\follower)$.
The AID formula generates a hypergradient as follows:
% ...
\begin{alignat}{3}
    % ...
        \label{eq:system_linear_equations}
        &\text{Solve for } \vvv\in\R^{n_y}\text{:}\qquad
        &&A_{\follower}^\top \vvv = \nabla_{\follower} f\left({\leader}, \follower\right)\\
    % ...
        \label{eq:hypergradient}
        &\text{Return: }\qquad
        &&h({\leader},A)\coloneqq
        \Dx{} f\left({\leader}, \follower\right) -  A_{\leader}^\top \vvv
\end{alignat}
% ...
The crucial question of this subsection, introduced earlier in~\eqref{eq:inclusion}, is: For which~$A$ does~$h(\leader,A)$ belong to~$\partial^{\Clarke}\mathcal{F}(\leader)$?
Not every element of~$\partial^{\Clarke}\phi$ will work, as Example~\ref{example:alice_mixes_rabbit} in Subsection~\ref{sec:examples} demonstrates.
When~$A_{\follower}$ is nonsingular the system~\eqref{eq:system_linear_equations} has a unique solution~$\vvv$, and eliminating it from~\eqref{eq:hypergradient} leaves
\begin{equation}
    \label{eq:B_A}
    h(\leader,A)
    =
    \Dx{}f(\leader,\follower)+
    \left(-A_{\follower}^{-1}A_{\leader}\right)^\top\,\Dy{}f(\leader,\follower).
\end{equation}
For ease of notion we will sometimes write $B_A\coloneqq-A_{\follower}^{-1}A_{\leader}\in\R^{n_y\times n_x}$.
Comparing with the classical chain rule for~$\mathcal{F}$, the matrix $B_A$ plays the role of the Jacobian~$\nabla y(\leader)$ of the solution mapping.
We can now see that the answer to our question is that $B_A$ must act on~$\Dy{}f(\leader,\follower)$ in the same way as a generalised Jacobian of the solution mapping $B\in\partial^\Clarke y(\leader)$ does, in the following sense.
% ...
\begin{definition}
\label{def:compatible}
Let~$\leader\in\mathcal{X}$ and write~$\follower\coloneqq{}y(\leader)$.
Define the set of
\MakeLinkTarget*{%
def:implicit-differentiation-compatible%
}{%
\emph{implicit differentiation compatible}%
}
generalised Jacobians of $\phi$ as
\begin{equation}
    \label{eq:choice_of_AB}
    \mathcal{S}(\leader)\coloneqq
    \left\{
        A=\blockrow{A_{\leader}}{A_{\follower}}\in\partial^{\Clarke}\phi(\leader,\follower)\left|\;
        \begin{array}{l}
            A_{\follower}\text{ is nonsingular and }\\[.75ex]
            \left(-A_{\follower}^{-1}A_{\leader}\right)^\top\,\Dy{}f(\leader,\follower)
            \in
            \partial^{\Clarke}{}y(\leader)^\top\,\Dy{}f(\leader,\follower)
        \end{array}\right.
    \right\}.
\end{equation}
\end{definition}
% ...
Read~\eqref{eq:choice_of_AB} as the nonsmooth counterpart of implicit differentiation, which is commonly used when $y(\cdot)$ is smooth.
Obviously, an~$A\in\partial^{\Clarke}\phi(\leader,\follower)$ with~$A_{\follower}$ nonsingular belongs to~$\mathcal{S}(\leader)$ if
\begin{equation}
    \label{eq:pairing}
    \exists B\in\partial^{\Clarke}{}y(\leader) \;\mbox{ such that }\; A_{\leader} + A_{\follower} B=\boldsymbol{0}_{n_y\times n_x},
\end{equation}
since then~$B=B_A$.
The above is sufficient but not necessary.
Suppose for a moment that $\phi$ were continuously differentiable near~$(\leader,\follower)$ with~$\Dy{}\phi(\leader,\follower)$ nonsingular and ${}y(\cdot)$ continuously differentiable near~$\leader$.
Then~$\mathcal{S}(\leader)$ would be the singleton~$\{\nabla\phi(\leader,\follower)\}$, paired with~$B_A=\nabla{}y(\leader)$, which is the setting of~\cite{Amos2017optnet,Bertrand2020,Blondel2022,Grazzi2020}.
In particular, in the unconstrained case~$\phi=-\Dy{}g$ with~$\Dyy g(\leader,\follower)$ nonsingular, as strong convexity guarantees, $\mathcal{S}(\leader)=\bigl\{-\blockrow{\Dxy g(\leader,\follower)}{\Dyy g(\leader,\follower)}\bigr\}$, and the equality in~\eqref{eq:pairing} reduces to
\[
    \Dxy g(\leader,\follower)+\Dyy g(\leader,\follower)\,\nabla{}y(\leader)=\boldsymbol{0}_{n_y\times n_x},
\]
the identity behind the hypergradients of~\cite{Ghadimi2018,Grazzi2020,Ji2021,Arbel2022,Hong2023,Yang2021}.
The following result generalises this.

% ...
\begin{theorem}
    \label{thm:generalised_hypergradient}
    Let~$(\ref{ass:f})$--$(\ref{ass:phi_semismooth})$ hold,
    let~$\leader\in\mathcal{X}$
    and~$\follower={}y(\leader)$.
    Then for every~$A=\blockrow{A_{\leader}}{A_{\follower}}\in\partial^{\Clarke}\phi(\leader,\follower)$ with~$A_{\follower}$ nonsingular,
    \[
        h(\leader,A)\in\partial^{\Clarke}\mathcal{F}(\leader)
        \quad \mbox{ if and only if }\quad
        A\in \mathcal{S}(\leader).
    \]
\end{theorem}


\begin{proof}
Fix~$\hat{\leader}\in\mathcal{X}$, the point~$\leader$ of the theorem, and let~$\hat{\follower}\coloneqq{}y(\hat{\leader})$.
We first want to show that the composition of the graph map~$\leader\mapsto\left(\leader,{}y(\leader)\right)$ with the continuously differentiable upper-level objective function~$f$ gives the set equality
\begin{equation}
    \label{eq:chain_rule_1}
    \partial^{\Clarke}\mathcal{F}(\hat{\leader})
    \;=\;
    \Dx{}f(\hat{\leader}, \hat{\follower})
    + \partial^{\Clarke}{}y(\hat{\leader})^\top\, \Dy{}f(\hat{\leader}, \hat{\follower}),
\end{equation}
where the set transpose~$\partial^{\Clarke}{}y(\hat{\leader})^\top\coloneqq\left\{B^\top: B\in\partial^{\Clarke}{}y(\hat{\leader})\right\}$ and the set addition~$+$ are both understood elementwise.
% ...
The inclusion~$\subseteq$ is the generalised Jacobian chain rule~\eqref{eq:generalised_Jacobian_chain_rule} of~\cite[Theorem 2.6.6]{Clarke1983}.
Note here that the generalised Jacobians of the graph map at~$\hat{\leader}$ are the matrices~$\bigl(\begin{smallmatrix}I\\ B\end{smallmatrix}\bigr)$ with~$I$ the identity matrix and~$B\in\partial^{\Clarke}{}y(\hat{\leader})$.
% ...
Next we show the inclusion~$\supseteq$.
% ...
Take first any~$B\in\partial^{\Bouligand}{}y(\hat{\leader})$, with a witness sequence~$\leader^k\rightarrow\hat{\leader}$ where~${}y(\cdot)$ is differentiable at each~$\leader^k$ and~$\nabla{}y(\leader^k)\rightarrow B$ as in the
\hyperlink{def:Bouligand_generalised-Jacobian}{Bouligand} definition.
% ...
Then~$\mathcal{F}$ is differentiable at each~$\leader^k$ since it is a composition of a differentiable map with a~$C^1$ map, and so the classical chain rule applies~$\nabla\mathcal{F}\left(\leader^k\right)=\Dx{}f\left(\leader^k,{}y(\leader^k)\right)+\nabla{}y(\leader^k)^\top\Dy{}f\left(\leader^k,{}y(\leader^k)\right)$.
Taking the limit as~$k\rightarrow\infty$, and using the continuity of~$\nabla f$ and of~${}y(\cdot)$, the right-hand side converges to~$\Dx{}f(\hat{\leader},\hat{\follower})+B^\top\Dy{}f(\hat{\leader},\hat{\follower})$, which is therefore an element of~$\partial^{\Bouligand}\mathcal{F}(\hat{\leader})$ by the definition; see~\eqref{eq:Bouligand}.
% ...
Now note that the map~$B\mapsto\Dx{}f+B^\top\Dy{}f$ is affine, so it commutes with taking convex hulls and carries~$\partial^{\Clarke}{}y(\hat{\leader})=\conv\partial^{\Bouligand}{}y(\hat{\leader})$ into~$\conv\partial^{\Bouligand}\mathcal{F}(\hat{\leader})=\partial^{\Clarke}\mathcal{F}(\hat{\leader})$, which gives us the inclusion~$\supseteq$ and so~\eqref{eq:chain_rule_1}.
The transposes in equation~\eqref{eq:chain_rule_1} come from $\nabla_{\follower} f(\hat{\leader},\hat{\follower})$ being, by convention, an $n_y$-dimensional column vector whereas the chain rule supplies it as a $1\times n_y$ matrix.

Let $B_A=-A_{\follower}^{\inv}A_{\leader}$ be defined the same as in~\eqref{eq:B_A}, and recall that $\vvv{}$ is the solution of~\eqref{eq:system_linear_equations}, unique because~$A_{\follower}$ is nonsingular.
Pre-multiplying the definition of~$B_A$ first by~$A_{\follower}$ and then by~$\vvv{}^\top$ giving
\begin{align*}
    -A_{\leader} &= A_{\follower} B_A,\\
    -\vvv{}^\top A_{\leader}
    &= \vvv{}^\top A_{\follower} B_A
    = \Dy{} f\left(\hat{\leader},\hat{\follower}\right)^\top B_A,
\end{align*}
the final equality because we can substitute~$\vvv^\top A_{\follower}=\left(A_{\follower}^\top\vvv\right)^\top=\Dy{}f(\hat{\leader},\hat{\follower})^\top$.

\noindent
Transposing then gives~$-A_{\leader}^\top\vvv=B_A^\top\Dy{}f(\hat{\leader},\hat{\follower})$, so that the AID formula~\aidformula{} returns
\begin{equation*}
    h(\hat{\leader},A)
    =
    \Dx{}f\left(\hat{\leader}, \hat{\follower}\right)
    -A_{\leader}^\top\vvv
    =
    \Dx{}f\left(\hat{\leader}, \hat{\follower}\right)
    +B_A^\top\Dy{}f(\hat{\leader},\hat{\follower}),
\end{equation*}
which is~\eqref{eq:B_A}.
Substituting this into \eqref{eq:chain_rule_1} and cancelling~$\Dx{}f(\hat{\leader},\hat{\follower})$ from both sides gives, as required,
\begin{equation*}
    h(\hat{\leader},A)\in\partial^{\Clarke}\mathcal{F}(\hat{\leader})
    \quad\Longleftrightarrow\quad
    B_A^\top\Dy{}f(\hat{\leader},\hat{\follower})
    \;\in\;
    \partial^{\Clarke}{}y(\hat{\leader})^\top\,\Dy{}f(\hat{\leader},\hat{\follower})
    \quad\Longleftrightarrow\quad
    A\in \mathcal{S}(\hat{\leader}),
\end{equation*}
the second equivalence being Definition~\ref{def:compatible}.
\end{proof}

The set~$\mathcal{S}(\leader)$ is defined relative to the three functions $f(\cdot, \cdot)$, $\phi(\cdot, \cdot)$ and $y(\cdot)$, but it depends on~$f$ only through the vector~$\Dy{}f(\leader,\follower)$.
Asking that~$A$ be compatible for every upper-level objective at once removes this dependence, at the price of a stronger condition.
For~$\leader\in\mathcal{X}$ and~$\follower={}y(\leader)$ define
\begin{equation}
    \label{eq:compatible_all_r}
    \mathcal{S}'(\leader)
    \coloneqq
    \left\{
        A=\blockrow{A_{\leader}}{A_{\follower}}\in\partial^{\Clarke}\phi(\leader,\follower)\left|\;
        \begin{array}{l}
            A_{\follower}\text{ is nonsingular and }\\[.75ex]
            \left(-A_{\follower}^{\inv}A_{\leader}\right)^\top\,\boldsymbol{r}\in\partial^{\Clarke}{}y(\leader)^\top\,\boldsymbol{r}\quad \forall\boldsymbol{r}\in \R^{n_y}
        \end{array}\right.
    \right\},
\end{equation}
which contains no reference to~$f$ and is contained in~$\mathcal{S}(\leader)$ for every~$f$.
\begin{corollary}
\label{thm:compatible_independently_of_f}
Considering the lower-level problem and the corresponding function~$\phi$ satisfy~$(\ref{ass:solution_map})$--$(\ref{ass:phi_semismooth})$, let~$\leader\in\mathcal{X}$ and let~$\follower={}y(\leader)$.
Then for every~$A=\blockrow{A_{\leader}}{A_{\follower}}\in\partial^{\Clarke}\phi(\leader,\follower)$ with~$A_{\follower}$ nonsingular,
\begin{equation*}
    % ...
    h(\leader,A)\in\partial^{\Clarke}\mathcal{F}(\leader)
    \quad
    \forall f \text{ satisfying } (\ref{ass:f})
    % ...
    \qquad
    \text{if and only if}
    \qquad
    % ...
    A\in \mathcal{S}'(\leader),
\end{equation*}
where~$h$ and~$\mathcal{F}$ on the left are formed with the objective~$f$.
\end{corollary}

\begin{proof}
% ...
For the forwards direction $(\implies)$, let~$\boldsymbol{r}\in\R^{n_y}$ be given and choose~$f(\leader,\follower)=\boldsymbol{r}^\top\follower$, which satisfies~$(\ref{ass:f})$ with~$C_{f_y}=\|\boldsymbol{r}\|$ and all four Lipschitz moduli zero.
Since~$\Dy{}f\equiv\boldsymbol{r}$, Theorem~\ref{thm:generalised_hypergradient} gives~$A\in \mathcal{S}(\leader)$ for this~$f$, that is~$B_A^\top\boldsymbol{r}\in\partial^{\Clarke}{}y(\leader)^\top\boldsymbol{r}$; as~$\boldsymbol{r}$ was arbitrary, $A\in \mathcal{S}'(\leader)$.
% ...
For the backwards direction ($\impliedby$), let~$f$ satisfying~$(\ref{ass:f})$ be given and take~$\boldsymbol{r}=\Dy{}f(\leader,\follower)$ in~\eqref{eq:compatible_all_r}; this gives~$A\in \mathcal{S}(\leader)$, and Theorem~\ref{thm:generalised_hypergradient} gives~$h(\leader,A)\in\partial^{\Clarke}\mathcal{F}(\leader)$.
\end{proof}

Definition~\ref{def:compatible}, Theorem~\ref{thm:generalised_hypergradient} and Corollary~\ref{thm:compatible_independently_of_f} provide us implicit differentiation in the most general sense, but are all written in terms of~$\partial^{\Clarke}{}y(\leader)$, which is not readily available from an algorithmic perspective.
The remainder of this subsection shows that the composite mapping of Definition~\ref{def:composite_subdifferential} can supply elements of~$\mathcal{S}'(\leader)\subseteq \mathcal{S}(\leader)$ and the following subsection uses this to show how to compute them.

Apply Definition~\ref{def:composite_subdifferential} to our context by taking the inner function to be the graph map~$\graphmap:\leader\mapsto\left(\leader,{}y(\leader)\right)$ and the outer function to be~$\phi$.
The witness set~\eqref{eq:composite_witness_set} of this pair is the set~$\mathcal{D}$ already defined in the assumptions~\eqref{eq:good_set}.
Fix~$\hat{\leader}\in\mathcal{X}$. Thus, here, the composite mapping at~$\hat{\leader}$ is
\begin{equation}
    \label{eq:composite_jacobian}
    \CompSub{\phi}{\graphmap}\left(\hat{\leader}\right)
    =
    \left\{
        A\in\R^{n_y\times(n_x+n_y)}:\;
        \exists\,\{\leader^k\}_{k=1,2,\dots}\subseteq\mathcal{D}
        \text{ with }
        \leader^k\rightarrow\hat{\leader}
        \text{ and }
        \nabla\phi\left(\leader^k,{}y(\leader^k)\right)\rightarrow A
    \right\},
\end{equation}
where the limits of the full Jacobian of~$\phi$ are taken along the graph.
By~\eqref{eq:composite_inclusions} it is a subset of~$\partial^{\Bouligand}\phi(\hat{\leader},{}y(\hat{\leader}))$.
When~$\phi$ is piecewise smooth, the piecewise analysis of Ralph and Scholtes~\cite{Ralph1997} identifies this set:
$\CompSub{\phi}{\graphmap}\left(\hat{\leader}\right)$ is exactly the set of Jacobians of the \emph{essentially active selection functions} of~$\phi$~\citep[Definition~2 and Lemma~3]{Ralph1997} that can be reached as limits along the graph of~${}y(\cdot)$; cf.~\citep[Remark~15]{Ralph1997}.

\begin{proposition}
\label{thm:composite_is_compatible}
Let~$\leader\in\mathcal{X}$.
Under~$(\ref{ass:solution_map})$--$(\ref{ass:regular})$, we have
$\CompSub{\phi}{\graphmap}\left(\leader\right)\subseteq \mathcal{S}'(\leader) \subseteq \mathcal{S}(\leader)$.
\end{proposition}

\begin{proof}
The composition~$\phi\circ\graphmap$ is identically equal to zero ($\equiv\boldsymbol{0}$) on~$\mathcal{X}$ by construction~\eqref{eq:graph_characterisation},
and~$\mathcal{X}$ is open, so~$\phi\circ\graphmap$ vanishes on a neighbourhood of~$\leader$ and~$\partial^{\Bouligand}(\phi\circ\graphmap)(\leader)=\{\boldsymbol{0}\}$.
Hence, by Proposition~\ref{thm:composite_chain_rule},
for each~$A\in\CompSub{\phi}{\graphmap}(\leader)$,
there exists some~$B\in\partial^{\Bouligand}\graphmap(\leader)$
with~$AB=\boldsymbol{0}$.
The Jacobians of~$\graphmap$ are~$\bigl(\begin{smallmatrix}I\\ \nabla{}y(\cdot)\end{smallmatrix}\bigr)$ at the points where~$y(\cdot)$ is differentiable, 
so in general~$B=\bigl(\begin{smallmatrix}I\\ B_{\follower}\end{smallmatrix}\bigr)$ 
with~$B_{\follower}\in\partial^{\Bouligand}{}y(\leader)$, 
and~$AB=A_{\leader}+A_{\follower}B_{\follower}=\boldsymbol{0}$, which is exactly the condition of~\eqref{eq:pairing}.
Since~$A\in\partial^{\Bouligand}\phi(\leader,{}y(\leader))$ by~\eqref{eq:composite_inclusions}, its block~$A_{\follower}$ is nonsingular by~$(\ref{ass:regular})$, hence~$-A_{\follower}^{\inv}A_{\leader}=B_{\follower}\in\partial^{\Clarke}{}y(\leader)$, so that~$(-A_{\follower}^{\inv}A_{\leader})^\top\boldsymbol{r}\in\partial^{\Clarke}{}y(\leader)^\top\boldsymbol{r}$ for every~$\boldsymbol{r}\in\R^{n_y}$, that is~$A\in \mathcal{S}'(\leader)$; the inclusion~$\mathcal{S}'(\leader)\subseteq \mathcal{S}(\leader)$ is the choice~$\boldsymbol{r}=\Dy{}f(\leader,{}y(\leader))$.
\end{proof}
% ...
\begin{corollary}
\label{thm:compatible_exists}
Under~$(\ref{ass:solution_map})$, $(\ref{ass:phi_semismooth})$ and~$(\ref{ass:nondegeneracy})$ we have $\CompSub{\phi}{\graphmap}(\leader)\neq\emptyset$ for every~$\leader\in\mathcal{X}$.
\end{corollary}

\begin{proof}
By~$(\ref{ass:nondegeneracy})$ every~$\leader\in\mathcal{X}$ lies in the closure of~$\mathcal{D}$, the graph map~$\graphmap$ is Lipschitz by~$(\ref{ass:solution_map})$, and~$\phi$ is locally Lipschitz by~$(\ref{ass:phi_semismooth})$, so Proposition~\ref{thm:composite_calculus}\ref{item:composite_nonempty} applies.
\end{proof}
% ...
Let us review what we have so far.
Theorem~\ref{thm:generalised_hypergradient} requires us to carefully choose a generalised Jacobian in $\partial^{\Clarke}\phi$ such that it satisfies~\eqref{eq:choice_of_AB}. Only then can we ensure the hypergradient is in $\partial^{\Clarke}\mathcal{F}$.
Proposition~\ref{thm:composite_is_compatible} tells us that the one provided by the composite mapping will suffice,
and Corollary~\ref{thm:compatible_exists} tells us that this set is non-empty.
The following rule begins to suggest how to compute such an element.
\begin{definition}
\label{def:selection_rule}
Fix~$\hat{\leader}\in\mathcal{X}$. For a direction~$\boldsymbol{d}\in\R^{n_x}\setminus\{\boldsymbol{0}\}$, we define the \emph{selection rule} at~$\hat{\leader}$ as 
\begin{equation}
    \label{eq:selection_rule}
    A(\hat{\leader};\boldsymbol{d})
    \coloneqq
    \lim_{t\searrow0}
    \nabla\phi\bigl(\hat{\leader}+t\boldsymbol{d},\;{}y(\hat{\leader}+t\boldsymbol{d})\bigr).
\end{equation}
\end{definition}
% ...
Whenever the limit~\eqref{eq:selection_rule} exists along points of~$\mathcal{D}$, it lies in~$\CompSub{\phi}{\graphmap}(\hat{\leader})$.
This can be seen by noticing that~$\leader^k=\hat{\leader}+t_k\boldsymbol{d}$ is a witness sequence for it in the sense of~\eqref{eq:composite_jacobian}, and Proposition~\ref{thm:composite_is_compatible} applies ensuring that $A(\hat{\leader};\boldsymbol{d})$ is \hyperlink{def:implicit-differentiation-compatible}{implicit differentiation compatible}.
In the case where $\phi$ is continuously differentiable on a neighbourhood of the graph point, by Proposition~\ref{thm:composite_calculus}\ref{item:composite_smooth} the limit equals~$\nabla\phi(\hat{\leader},{}y(\hat{\leader}))$.
This is exactly what automatic differentiation returns and so no alteration is required.
Thus, overall we have
\[
A(\hat{\leader};\boldsymbol{d})
\;\in\; \CompSub{\phi}{\graphmap}(\hat{\leader})
\;\subseteq\; \mathcal{S}'(\hat{\leader})
\;\subseteq\; \mathcal{S}(\hat{\leader}).
\]

% ...
Finally we divert from the narrative to make a side remark.
Assumption~$(\ref{ass:nondegeneracy})$ is sufficient for the above, ensuring that~$\mathcal{S}'(\leader)$, and hence~$\mathcal{S}(\leader)$, are non-empty, but it is not necessary, and it is worth recording one common situation that it does not cover.
\begin{corollary}
\label{thm:constant_solution_compatible}
Suppose that $y(\cdot)$ is constant on a neighbourhood of~$\leader\in\mathcal{X}$.
Then we have
\[
   \mathcal{S}'(\leader)=\bigl\{A\in\partial^{\Clarke}\phi\left(\leader,{}y(\leader)\right):A_{\follower}\text{ is nonsingular and }A_{\leader}=\boldsymbol{0}\bigr\},
\]
whether or not~$(\ref{ass:nondegeneracy})$ holds.
In particular~$\mathcal{S}(\leader)$ and~$\mathcal{S}'(\leader)$ are both the set of all~$A\in\partial^{\Clarke}\phi\left(\leader,{}y(\leader)\right)$ with~$A_{\follower}$ nonsingular if~$\phi$ does not depend on~$\leader$ near the graph point.
\end{corollary}

\begin{proof}
The solution mapping is differentiable near~$\leader$ with~$\nabla{}y(\cdot)\equiv\boldsymbol{0}$, so~$\partial^{\Clarke}{}y(\leader)=\{\boldsymbol{0}\}$ and the condition in~\eqref{eq:compatible_all_r} reads~$(-A_{\follower}^{\inv}A_{\leader})^\top\boldsymbol{r}=\boldsymbol{0}$ for every~$\boldsymbol{r}\in\R^{n_y}$, that is~$-A_{\follower}^{\inv}A_{\leader}=\boldsymbol{0}$, which for~$A_{\follower}$ nonsingular is~$A_{\leader}=\boldsymbol{0}$.
This gives the equality, and~$\mathcal{S}'(\leader)\subseteq \mathcal{S}(\leader)$ holds for every~$f$ by the choice~$\boldsymbol{r }=\Dy{}f(\leader,{}y(\leader))$.
If~$\phi$ does not depend on~$\leader$ near the graph point, every~$A\in\partial^{\Clarke}\phi(\leader,{}y(\leader))$ has~$A_{\leader}=\boldsymbol{0}$, and~$\mathcal{S}(\leader)$ consists of elements with~$A_{\follower}$ nonsingular by definition.
\end{proof}


This subsection should be compared to the existing implicit function theorems for nonsmooth equations.
Clarke's theorem, recalled in Subsection~\ref{sec:generalised_Jacobian_calculus}, gives a Lipschitz solution mapping but no derivative for it.
Robinson's theorem~\cite[Corollary~3.4]{Robinson1991} and Dontchev's extension~\cite[Theorem~2.4 and Corollary~2.10]{Dontchev1995} give, under strong regularity~\cite{Robinson1980} (e.g.\ \gls{SSOSC} and~\gls{LICQ}), and for~$\phi(\cdot, \cdot)$ smooth in $\leader$, the directional derivative of $y(\cdot)$ in the direction $\boldsymbol{d}$
\begin{equation}
    \label{eq:robinson_dontchev}
    {}y'(\leader;\boldsymbol{d})
    =
    \bigl(\phi'_{\follower}(\leader,\follower;\,\cdot\,)\bigr)^{-1}
    \bigl[-\Dx{}\phi(\leader,\follower)\boldsymbol{d}\bigr].
\end{equation}
However~$\phi'_{\follower}(\leader,\follower;\,\cdot\,)$, the partial directional derivative of~$\phi$ in~$\follower$, is in general not linear.
The map~$\boldsymbol{d}\mapsto{}y'(\leader;\boldsymbol{d})$ therefore has no adjoint, so a hypergradient built from it costs one piecewise linear solve per direction, $n_x$ in all, instead of the single linear solve~\eqref{eq:system_linear_equations}.
Definition~\ref{def:compatible} closes this gap by identifying the elements of~$\partial^{\Clarke}\phi$ that supply a single matrix for that solve.\par

\subsection{Piecewise smooth stationarity functions}
\label{sec:piecewise}
% ...
This subsection deals with the specific case where $\phi$ is piecewise smooth, which is the case for all four applications of Section~\ref{sec:applications}.
This is a very useful structure because all of the assumptions of Subsection~\ref{sec:assumptions} reduce to assumptions on the individual pieces of $\phi$.
Furthermore, the selection of a generalised Jacobian~$A$ by the selection rule~\eqref{eq:selection_rule} reduces to selecting the right piece.

A continuous function~$\phi:O\rightarrow\R^{n_y}$ on an open set~$O$ is \emph{piecewise smooth}~\cite[Definition~2]{Ralph1997}\cite{Scholtes2012} if there are finitely many smooth \emph{pieces}~$\phi^J:O\rightarrow\R^{n_y}$, $J\in\mathcal{J}$,
such that $\phi(\zzz)\in\left\{\phi^J(\zzz):J\in\mathcal{J}\right\}$ for every $\zzz\in{}O$.
We then say a piece is \emph{active} at a point $\zzz$ if $\phi^J(\zzz)=\phi(\zzz)$.

The active piece of a piecewise smooth function is not to be confused with the active constraints of the constraint set, though, as we will see, the two concepts are related.

In our applications each row of~$\phi$ with a kink selects among a few smooth branches, numbered the same way throughout: for~$\min\{a,b\}$, branch~$1$ is~$a$ and branch~$2$ is~$b$; for a projection onto an interval, branches~$1$, $2$ and~$3$ are the lower bound, no projection and the upper bound.
A piece is a choice of one branch in each such row, so we index it by the vector~$J=(J_1,J_2,\dots)$ of chosen branch numbers, and~$\mathcal{J}$ is a product; $n$~projections give~$\mathcal{J}=\{1,2,3\}^n$ and~$p$~minima give~$\mathcal{J}=\{1,2\}^p$.
For example, a lower-level program with objective~$g$ and feasible set~$\mathcal{Y}=[0,1]^{n_y}$ has a stationarity function with~$3^{n_y}$ pieces,
\begin{equation}
    \label{eq:pieces_project_example}
    \phi(\leader,\follower)=
    \follower-P_{\mathcal{Y}}\bigl(\follower-\Dy{}g(\leader,\follower)\bigr)
    \qquad
    \phi^J_i=
    \begin{cases}
        y_i           & \text{if } J_i=1,\\
        \nabla_{y_i}g & \text{if } J_i=2,\\
        y_i-1         & \text{if } J_i=3,
    \end{cases}
    \qquad
    J\in\{1,2,3\}^{n_y}.
\end{equation}
Consider a point and an index $i$ with~$y_i=\nabla_{y_i}g=0$.
Both~$\phi^J$ with $J_i=1$ 
and~$\phi^{J'}$ with $J'_i=2$ 
are active, and each can contribute its Jacobian to~$\partial^{\Bouligand}\phi$, i.e.\ $\nabla\phi^{J}, \nabla\phi^{J'}\in\partial^{\Bouligand}\phi$.
Only a piece that stays active along the graph as~$\leader$ moves gives a composite generalised Jacobian, so computing one is a matter of choosing the right piece.
Two other piecewise stationarity functions are given explicitly later; see~\eqref{eq:kkt_pieces} and~\eqref{eq:svm_pieces}.

Suppose a single piece~$J$ is active at the graph points of~$\leader+t\boldsymbol{d}$ for all small~$t>0$.
These points then lie in~$\mathcal{D}$ with~$\nabla\phi=\nabla\phi^J$ there, so the limit~\eqref{eq:selection_rule} is~$\nabla\phi^J(\leader,{}y(\leader))$, which automatic differentiation computes~\citep{Khan2013}; the rule~\eqref{eq:selection_rule} is the lexicographic rule of~\cite{Nesterov2005}.
Algorithm~\ref{alg:selection} finds such a piece from an approximate solution~$\followerApprox$.
% ...
\begin{algorithm}[H]
\begin{algorithmic}[1]
\setlength{\itemsep}{4pt}
    \Require{Upper-level iterate~$\leader$, approximate lower-level solution~$\followerApprox$, direction~$t\boldsymbol{d}$, tie tolerance~$\tau>0$.}

    \State\label{line:sel_branch}
    Let $J$ be the index of an active piece $\phi^J$ at $(\leader, \followerApprox)$.

    \If{%
    any operator contributing to the piecewise nature of~$\phi$ (e.g.\ $\min\{a_i,b_i\}$) is near a tie (e.g.\ $|a_i-b_i|\leq\tau$)%
    }\label{line:sel_ties}
        \State\label{line:sel_resolve}
        Find~$\followerApprox_{\leader+t\boldsymbol{d}}$ an approximate solution of the lower-level program~$y(\leader+t\boldsymbol{d})$, warm-started from~$\followerApprox$.
        \State\label{line:sel_tie_break}
        Let $J'$ be the index of an active piece $\phi^{J'}$ at~$(\leader+t\boldsymbol{d},\followerApprox_{\leader+t\boldsymbol{d}})$.
    \EndIf

    \Ensure{Choose $\AaaApprox=\nabla\phi^{J'}(\leader,\followerApprox)$, computed by automatic differentiation.}
\end{algorithmic}
\caption{Selection rule~\eqref{eq:selection_rule} for a piecewise smooth~$\phi$}
\label{alg:selection}
\end{algorithm}
% ...
Whenever line~\ref{line:sel_ties} finds no tie, the piece of line~\ref{line:sel_branch} is the only one active at~$(\leader,\followerApprox)$ and hence, by continuity, at the graph points of~$\leader+t\boldsymbol{d}$ for all small~$t>0$.

The following Proposition~\ref{thm:piecewise_smooth} makes only assumptions on the individual pieces~$\phi^J$, yet this is enough to satisfy assumptions~$(\ref{ass:solution_map})$--$(\ref{ass:selection})$ on the whole of~$\phi$ including its kinks.

\begin{proposition}
\label{thm:piecewise_smooth}
Let~$\mathcal{X}$ be convex, and let~$\phi$ be a piecewise smooth stationarity function whose solution mapping~${}y(\cdot)$ is single-valued and continuous.
Suppose there are constants~$\rho$, $\varpi$, $C_{\phi_x}$ and~$L_{\phi}$ such that, for every~$\leader\in\mathcal{X}$, every piece~$\phi^J$ active at~$(\leader,{}y(\leader))$ and every~$\followerApprox$ with~$\|\followerApprox-{}y(\leader)\|\leq\rho$,
\begin{equation}
    \label{eq:piece_conditions}
    \bigl\|\Dy{}\phi^J(\leader,\followerApprox)^{\inv}\bigr\|\leq\varpi,
    \qquad
    \bigl\|\Dx{}\phi^J(\leader,\followerApprox)\bigr\|\leq C_{\phi_x},
\end{equation}
and that every~$\nabla\phi^J$ is~$L_{\phi}$\nobreakdash-Lipschitz along segments of the tube~$\{(\leader,\followerApprox):\|\followerApprox-{}y(\leader)\|\leq\rho\}$, with~$\Dx{}\phi^J$ and~$\Dy{}\phi^J$ being~$L_{\phi_x}$- and~$L_{\phi_y}$\nobreakdash-Lipschitz in~$\follower$ there, where~$L_{\phi_x},L_{\phi_y}\leq L_{\phi}$.
Then:
\begin{enumerate}[label=(\roman*),leftmargin=2\parindent]
\itemsep0em
    \item
    \label{item:pw_lipschitz}
    $(\ref{ass:solution_map})$ holds with~$K_y=\varpi C_{\phi_x}$.
    \item
    \label{item:pw_semismooth}
    $(\ref{ass:phi_semismooth})$ holds with~$M_{\phi}=\tfrac{1}{2}L_{\phi}$.
    \item
    \label{item:nonsingular}
    $(\ref{ass:regular})$ holds.
    \item
    \label{item:pw_dense}
    $(\ref{ass:nondegeneracy})$ holds if the parameters~$\leader$ at which only one piece is active at~$(\leader,{}y(\leader))$ are dense in~$\mathcal{X}$.
    \item
    \label{item:pw_selection}
    $(\ref{ass:selection})$ holds if line~\ref{line:A} of Algorithm~\ref{alg:GAID} returns~$\AaaApprox=\nabla\phi^J(\leader,\followerApprox)$ where~$\phi^J$ is the only piece active at~$(\leader+t\boldsymbol{d},{}y(\leader+t\boldsymbol{d}))$ for all small~$t>0$.
\end{enumerate}
\end{proposition}
% ...

\begin{proof}

The proof uses two standard facts about a piecewise smooth~$\phi$~\cite{Scholtes2012}:
\begin{enumerate}[label=(F\arabic*),leftmargin=2\parindent]
\itemsep0em
    \item
    \label{item:pw_fact_jacobian}
    Every~$A\in\partial^{\Bouligand}\phi(\zzz)$ equals~$\nabla\phi^J(\zzz)$ for some piece~$\phi^J$ active at~$\zzz$;
    % ...
    \item
    \label{item:pw_fact_usc}
    Every~$\hat{\zzz}\in O$ has a neighbourhood in which every piece active there is also active at~$\hat{\zzz}$.
\end{enumerate}

Fix~$\hat{\leader}\in\mathcal{X}$, 
let~$\hat{\follower}\coloneqq{}y(\hat{\leader})$, and
let~$\phi^J$ be any piece active at~$(\hat{\leader},\hat{\follower})$.

Since $\hat{\follower}$ is a lower-level optimal solution we have that the stationarity function is zero~$\phi^J(\hat{\leader},\hat{\follower})=\phi(\hat{\leader},\hat{\follower})=\boldsymbol{0}$.
Furthermore $\Dy\phi^J(\hat{\leader},\hat{\follower})$ is nonsingular by \eqref{eq:piece_conditions} with~$\followerApprox=\hat{\follower}$.
Thus the implicit function theorem gives a neighbourhood~$U^J$ of~$\hat{\leader}$, a neighbourhood~$V^J$ of~$(\hat{\leader},\hat{\follower})$ and a continuously differentiable function $y^J(\cdot):U^J\rightarrow\R^{n_y}$ with $y^J(\hat{\leader})=\hat{\follower}$ and $\nabla{}y^J=-(\Dy\phi^J)^{-1}\Dx{}\phi^J$, such that the zero set of~$\phi^J$ in~$V^J$ is the graph of~$y^J(\cdot)$.

There are finitely many such pieces, so by fact~\ref{item:pw_fact_usc} and the continuity of~$y(\cdot)$ there exists some neighbourhood~$N(\hat{\leader})$ of~$\hat{\leader}$, contained in every~$U^J$, such that for every~$\leader\in N(\hat{\leader})\cap\mathcal{X}$ the point~$(\leader,{}y(\leader))$ lies in every~$V^J$ and in the neighbourhood of fact~\ref{item:pw_fact_usc}.
Then
\begin{equation}
    \label{eq:pw_local}
    \forall \leader\in N(\hat{\leader})\cap\mathcal{X},
    \quad
    \forall J\in\mathcal{J}, 
    \qquad
    \phi^J\text{ is active at }(\leader,{}y(\leader))
    \quad\implies\quad
    \begin{array}{l}
    \phi^J\text{ is active at }(\hat{\leader},\hat{\follower})\\
    \;\text{ and }\;
    {}y(\leader)=y^J(\leader).
    \end{array}
\end{equation}
The first conclusion is fact~\ref{item:pw_fact_usc}; given it, $\phi^J(\leader,{}y(\leader))=\boldsymbol{0}$ places~$(\leader,{}y(\leader))$ in the zero set of~$\phi^J$ in~$V^J$, which is the graph of~$y^J(\cdot)$, and this is the second.
The above says that on~$N(\hat{\leader})\cap\mathcal{X}$ the solution mapping is made up of finitely many continuously differentiable maps~$y^J(\cdot)$, all of which pass through~$\hat{\follower}$ at~$\hat{\leader}$.
So $y(\cdot)$ is a continuous selection of the~$y^J(\cdot)$ on the open set~$N(\hat{\leader})\cap\mathcal{X}$, hence piecewise smooth and locally Lipschitz there.

First \ref{item:pw_lipschitz} requires us to prove that $y(\cdot)$ is $K_y$\nobreakdash-Lipschitz.
Since we have established $y$ is piecewise smooth on $N(\hat{\leader})\cap\mathcal{X}$, fact~\ref{item:pw_fact_jacobian} applies to it.
Every element of~$\partial^{\Bouligand}y(\hat{\leader})$ 
equals~$\nabla{}y^J(\hat{\leader})$ 
for one of these~$y^J(\cdot)$ with~$y^J(\hat{\leader})=y(\hat{\leader})$.
Each such~$\phi^J$ is active at~$(\hat{\leader},\hat{\follower})$, so applying the bound of~\eqref{eq:piece_conditions} gives
\begin{equation*}
    \bigl\|\nabla{}y^J(\hat{\leader})\bigr\|
    \leq
    \bigl\|\Dy{}\phi^J(\hat{\leader},\hat{\follower})^{\inv}\bigr\|\,\bigl\|\Dx{}\phi^J(\hat{\leader},\hat{\follower})\bigr\|
    \leq
    \varpi C_{\phi_x}
    =
    K_y.
\end{equation*}
It remains to pass from this pointwise bound to a Lipschitz bound.
As~$\hat{\leader}\in\mathcal{X}$ was arbitrary and~$\partial^{\Clarke}y(\hat{\leader})=\conv\partial^{\Bouligand}y(\hat{\leader})$~\cite[Definition~2.6.1]{Clarke1983}, and the norm bound passes to convex combinations, it follows that
\begin{equation}
    \label{eq:pw_clarke_bound}
    \|B\|\leq K_y
    \qquad\text{for every }B\in\partial^{\Clarke}y(\leader)\text{ and every }\leader\in\mathcal{X}.
\end{equation}
Now let~$\leader_0,\leader_1\in\mathcal{X}$.
The segment~$[\leader_0,\leader_1]$ lies in~$\mathcal{X}$ by convexity and is compact, so, $\mathcal{X}$ being open, it has an open convex neighbourhood~$U$ (the points within some small distance~$r>0$ of the segment) whose closure lies in~$\mathcal{X}$.
A locally Lipschitz map is Lipschitz on every compact set, so~${}y(\cdot)$ is Lipschitz on~$U$, and applying Clarke's mean value theorem~\cite[Proposition~2.6.5]{Clarke1983} on~$U$ gives
\begin{equation*}
    {}y(\leader_1)-{}y(\leader_0)
    \in
    \conv\Bigl\{B(\leader_1-\leader_0):\;B\in\partial^{\Clarke}y(\leader),\;\leader\in[\leader_0,\leader_1]\Bigr\}.
\end{equation*}
By~\eqref{eq:pw_clarke_bound} every vector in this set has norm at most~$K_y\|\leader_1-\leader_0\|$, and so does every convex combination of them.
Hence~$\|{}y(\leader_1)-{}y(\leader_0)\|\leq K_y\|\leader_1-\leader_0\|$, so~${}y(\cdot)$ is~$K_y$\nobreakdash-Lipschitz on~$\mathcal{X}$, which is~$(\ref{ass:solution_map})$.

Second \ref{item:pw_semismooth} requires~$\phi$ to be locally Lipschitz, which holds as~$\phi$ is piecewise smooth, and a bound $\|A_{\leader}\|\leq C_{\phi_x}$, which is inherited directly from the bound~\eqref{eq:piece_conditions} with~$\followerApprox={}y(\leader)$ applying fact~\ref{item:pw_fact_jacobian}, and it also requires us to establish residual~\eqref{eq:phi_semismooth_residual} which is more involved.
Choose a radius function~$\delta_{\phi}(\leader)>0$ small enough that the open ball of radius~$\delta_{\phi}(\leader)$ about~$\leader$ lies in~$\mathcal{X}$ and in~$N(\leader)$, the neighbourhood of~\eqref{eq:pw_local} with~$\leader$ in place of~$\hat{\leader}$, and that~$2K_y\delta_{\phi}(\leader)\leq\rho$ for all $\leader\in\mathcal{X}$.
Now pick two graph points~$\zzz_0=(\leader_0,y(\leader_0))$ and $\zzz_1=(\leader_1,y(\leader_1))$ with~$\|\leader_1-\leader_0\|<\delta_{\phi}(\leader_0)$.
For $s\in[0,1]$ consider the convex combination~$\leader_s\coloneqq\leader_0+s(\leader_1-\leader_0)$.
The segment~$[\zzz_0,\zzz_1]$ lies in the tube, because by~\ref{item:pw_lipschitz} its point above~$\leader_s$ is at distance
\begin{equation*}
    \bigl\|(1-s){}y(\leader_0)+s{}y(\leader_1)-{}y(\leader_s)\bigr\|
    \leq
    (1-s)\bigl\|{}y(\leader_0)-{}y(\leader_s)\bigr\|+s\bigl\|{}y(\leader_1)-{}y(\leader_s)\bigr\|
    \leq
    2s(1-s)K_y\|\leader_1-\leader_0\|
    \leq
    \rho
\end{equation*}
from~${}y(\leader_s)$.
Now let~$A\in\partial^{\Bouligand}\phi(\zzz_1)$.
By~\ref{item:pw_fact_jacobian}, $A=\nabla\phi^J(\zzz_1)$ for some piece~$\phi^J$ active at~$\zzz_1$, and by~\eqref{eq:pw_local} this piece is also active at~$\zzz_0$.
So~$\phi^J$ agrees with~$\phi$ at both ends of the segment, and
\begin{equation*}
    \phi(\zzz_1)-\phi(\zzz_0)-A(\zzz_1-\zzz_0)
    =
    \int_0^1\bigl(\nabla\phi^J(\zzz_0+s(\zzz_1-\zzz_0))-\nabla\phi^J(\zzz_1)\bigr)(\zzz_1-\zzz_0)\,\mathrm{d}s.
\end{equation*}
As~$\nabla\phi^J$ is~$L_{\phi}$\nobreakdash-Lipschitz along~$[\zzz_0,\zzz_1]$, the integrand has norm at most~$L_{\phi}(1-s)\|\zzz_1-\zzz_0\|^2$, so the right-hand side has norm at most~$\tfrac{1}{2}L_{\phi}\|\zzz_1-\zzz_0\|^2$.
This is~\eqref{eq:phi_semismooth_residual} with~$M_{\phi}=\tfrac{1}{2}L_{\phi}$.

For~\ref{item:nonsingular}, by~\ref{item:pw_fact_jacobian} every~$A\in\partial^{\Bouligand}\phi(\leader,{}y(\leader))$ equals~$\nabla\phi^J(\leader,{}y(\leader))$ for some piece~$\phi^J$ active at~$(\leader,{}y(\leader))$, so~$A_{\follower}=\Dy{}\phi^J(\leader,{}y(\leader))$ is nonsingular with~$\|A_{\follower}^{\inv}\|\leq\varpi$ by~\eqref{eq:piece_conditions}.

For~\ref{item:pw_dense}, suppose that~$\phi^J$ is the only piece active at~$(\hat{\leader},\hat{\follower})$.
By~\ref{item:pw_fact_usc}, no other piece is active on a neighbourhood of~$(\hat{\leader},\hat{\follower})$, so~$\phi=\phi^J$ there and~$\phi$ is differentiable at~$(\hat{\leader},\hat{\follower})$.
For~$\leader\in N(\hat{\leader})\cap\mathcal{X}$, the piece active at~$(\leader,{}y(\leader))$ is, by~\eqref{eq:pw_local}, also active at~$(\hat{\leader},\hat{\follower})$, so it is~$\phi^J$ and~${}y(\leader)=y^J(\leader)$.
Thus~${}y(\cdot)$ agrees with the smooth~$y^J(\cdot)$ near~$\hat{\leader}$ and is differentiable at~$\hat{\leader}$.
Hence~$\hat{\leader}\in\mathcal{D}$, so~$\mathcal{D}$ contains the set of parameters at which only one piece is active, which is dense by hypothesis.

For~\ref{item:pw_selection}, let~$\phi^J$ be the only piece active at the graph points of~$\hat{\leader}+t\boldsymbol{d}$ for all small~$t>0$.
By the argument of~\ref{item:pw_dense} with~$\hat{\leader}+t\boldsymbol{d}$ in place of~$\hat{\leader}$, these parameters lie in~$\mathcal{D}$, with~$\nabla\phi=\nabla\phi^J$ at their graph points, so by continuity of~$\nabla\phi^J$ and of~${}y(\cdot)$,
\begin{equation*}
    A\coloneqq\nabla\phi^J(\hat{\leader},{}y(\hat{\leader}))=\lim_{t\searrow0}\nabla\phi\bigl(\hat{\leader}+t\boldsymbol{d},{}y(\hat{\leader}+t\boldsymbol{d})\bigr)\in\CompSub{\phi}{\graphmap}(\hat{\leader}).
\end{equation*}
Letting~$t\searrow0$ in~$\phi^J=\phi$ at these graph points shows that~$\phi^J$ is active at~$(\hat{\leader},{}y(\hat{\leader}))$.
Hence, for every~$\followerApprox$ with~$\|\followerApprox-{}y(\hat{\leader})\|\leq\rho$, \eqref{eq:piece_conditions} applies to~$\AaaApprox=\nabla\phi^J(\hat{\leader},\followerApprox)$ and gives~$\|\AaaApprox_{\leader}\|\leq C_{\phi_x}$ and~$\|\AaaApprox_{\follower}^{\inv}\|\leq\varpi$.
Finally, the segment from~$(\hat{\leader},{}y(\hat{\leader}))$ to~$(\hat{\leader},\followerApprox)$ lies in the tube, along which~$\Dx{}\phi^J$ and~$\Dy{}\phi^J$ are~$L_{\phi_x}$- and~$L_{\phi_y}$\nobreakdash-Lipschitz in~$\follower$, so
\begin{equation*}
    \bigl\|\AaaApprox_{\leader}-A_{\leader}\bigr\|\leq L_{\phi_x}\bigl\|\followerApprox-{}y(\hat{\leader})\bigr\|
    \quad\text{and}\quad
    \bigl\|\AaaApprox_{\follower}-A_{\follower}\bigr\|\leq L_{\phi_y}\bigl\|\followerApprox-{}y(\hat{\leader})\bigr\|,
\end{equation*}
which is~$(\ref{ass:selection})$.

\end{proof}

\subsection{Stationarity functions from KKT conditions}
\label{sec:kkt_stationarity}

So far we have used the stationarity function~$\phi$ via its properties without explaining how to construct one for a constrained lower-level problem.
This subsection gives one possible route to do so.
The construction places Lagrange multipliers inside the lower-level variable, so that the mapping~${}y(\cdot)$ of~\eqref{eq:graph_characterisation} becomes a primal-dual solution mapping.
This requires great care as the assumptions of Subsection~\ref{sec:assumptions} become assumptions on the multipliers as well as on the primal solution.
Furthermore the description~\eqref{property:zeros} based on the normal cone no longer applies.
With the minimum as the \gls{NCP} function the resulting~$\phi$ is piecewise smooth, so this subsection is an instance of the previous one.
Its main result, Proposition~\ref{thm:kkt_stationarity_admissible},
take classical conditions on the lower-level program, \gls{LICQ} and the \gls{SSOSC}
and under these shows that the assumptions of Proposition~\ref{thm:piecewise_smooth}, an thus in turn the Assumptions~$(\ref{ass:solution_map})$--$(\ref{ass:selection})$ hold.
% ...
Throughout, the lower-level program is written in the parametric form of Section~\ref{sec:introduction}, its primal variable being written~$\boldsymbol{w}$ to keep it apart from the lower-level variable~$\follower$ that the algorithm sees,
\begin{equation}
\label{eq:lower_level_general}
\begin{aligned}
\minimise_{\boldsymbol{w}\in\R^{n_w}}\quad & g(\leader,\boldsymbol{w})\\
\subjectto\quad
& \boldsymbol{u}(\leader,\boldsymbol{w})\geq\boldsymbol{0}_p,
\qquad
\boldsymbol{v}(\leader,\boldsymbol{w})=\boldsymbol{0}_q,
\end{aligned}
\end{equation}
where, for each fixed~$\leader$, the objective~$g$ is convex in~$\boldsymbol{w}$, each~$u_i$ is concave in~$\boldsymbol{w}$ and each~$v_j$ is affine in~$\boldsymbol{w}$, so that~$\mathcal{Y}(\leader)$ is convex and~\eqref{eq:lower_level_general} is a convex program.
Its Lagrangian, for multipliers~$\boldsymbol{\lambda}\in\R^p$ of the inequalities and~$\boldsymbol{\mu}\in\R^q$ of the equalities, is
\begin{equation*}
    \mathcal{L}(\leader,\boldsymbol{w},\boldsymbol{\lambda},\boldsymbol{\mu})
    \coloneqq
    g(\leader,\boldsymbol{w})
    -\boldsymbol{\lambda}^\top\boldsymbol{u}(\leader,\boldsymbol{w})
    -\boldsymbol{\mu}^\top\boldsymbol{v}(\leader,\boldsymbol{w}),
\end{equation*}
and its \gls{KKT} conditions read
\begin{equation}
    \label{eq:kkt_general}
    \nabla_{\boldsymbol{w}}\mathcal{L}(\leader,\boldsymbol{w},\boldsymbol{\lambda},\boldsymbol{\mu})=\boldsymbol{0}_{n_w},
    \qquad
    \boldsymbol{0}\leq\boldsymbol{\lambda}\perp\boldsymbol{u}(\leader,\boldsymbol{w})\geq\boldsymbol{0},
    \qquad
    \boldsymbol{v}(\leader,\boldsymbol{w})=\boldsymbol{0}_q .
\end{equation}
% ...
The complementarity conditions of~\eqref{eq:kkt_general} are turned into equations by an \gls{NCP} function~$\pi:\R^2\rightarrow\R$ that should have the following property:
\begin{equation}
    \label{def:ncp_function}
    \pi(a,b)=0
    \quad\Longleftrightarrow\quad
    a\geq0,\quad b\geq0,\quad ab=0.
\end{equation}
% ...
One could use either the \emph{minimum} function or the \emph{Fischer--Burmeister} function~\citep{Fischer1992}, defined by 
\begin{equation*}
    \pi_{\min{}}(a,b)\coloneqq\min\{a,b\}
    \quad \mbox{ and } \quad 
    \pi_{\FB}(a,b)\coloneqq\sqrt{a^2+b^2}-a-b,
\end{equation*}
respectively. 
Both are globally Lipschitz and strongly semismooth on~$\R^2$~\citep{Fischer1992,Facchinei2003}.
The first is piecewise affine, so if the two pieces~$a$ and~$b$ are each smooth, we can build a stationarity function that is piecewise smooth and Proposition~\ref{thm:piecewise_smooth} applies.
The second is not piecewise smooth but has the property that~$\tfrac{1}{2}\pi_{\FB}^2$ is continuously differentiable everywhere, which is what makes it the usual choice for globalising a semismooth Newton method.
The product~$\pi(a,b)=ab$ used in~\cite{Amos2017optnet,Giovannelli2025} is not an \gls{NCP} function in the sense of~\eqref{def:ncp_function} and its gradient vanishes at~$(a,b)=(0,0)$ which is what makes the systems of those papers singular where strict complementarity fails.
From here on we take~$\pi=\pi_{\min}$.

Collect the primal variable and the multipliers into the single lower-level variable
\begin{equation}
    \label{eq:augmented_follower}
    \follower\coloneqq\left(\boldsymbol{w},\boldsymbol{\lambda},\boldsymbol{\mu}\right)\in\R^{n_y}
    \quad \mbox{ with }\quad 
    n_y=n_w+p+q,
\end{equation}
and define the \emph{\gls{KKT} stationarity function}
\begin{equation}
    \label{eq:kkt_stationarity_function}
    \tag{$\phi_{\text{KKT}}$}
    \phi(\leader,\follower)
    \coloneqq
    \begin{pmatrix}
        -\nabla_{\boldsymbol{w}}\mathcal{L}(\leader,\boldsymbol{w},\boldsymbol{\lambda},\boldsymbol{\mu})\\[2pt]
        \Bigl(\pi_{\min}\bigl(\lambda_i,\,u_i(\leader,\boldsymbol{w})\bigr)\Bigr)_{i=1}^{p}\\[2pt]
        -\boldsymbol{v}(\leader,\boldsymbol{w})
    \end{pmatrix}
    \in\R^{n_y}.
\end{equation}
In the unconstrained case, when~$p=q=0$, it reduces to~$\phi=-\Dy{}g$.

Three things change when~$\follower$ is read as~\eqref{eq:augmented_follower}, and it is worth being exact about each.
First, the solution mapping.
The zero set of~$\phi(\leader,\cdot)$ is the set of \gls{KKT} triples of~\eqref{eq:lower_level_general}, so the mapping~${}y(\cdot)$ whose graph~\eqref{eq:graph_characterisation} describes is the \emph{primal-dual} solution mapping
\begin{equation}
    \label{eq:primal_dual_map}
    {}y(\leader)\coloneqq\bigl(\boldsymbol{w}(\leader),\boldsymbol{\lambda}(\leader),\boldsymbol{\mu}(\leader)\bigr).
\end{equation}
Assumption~$(\ref{ass:solution_map})$ therefore asks that the \gls{KKT} triple, multipliers and decision variables, be unique for every~$\leader$ and Lipschitz in~$\leader$.
The tolerance~$\epsilon_1$ of \gls{GAID} is likewise measured in the augmented space, so the lower-level solver of line~\ref{line:solve_lower_level} must return the multipliers to accuracy~$\epsilon_1$ along with the primal solution.
Second, the objective.
The implicit objective is~$\mathcal{F}(\leader)=f(\leader,\boldsymbol{w}(\leader))$ whether or not~$\follower$ carries the multipliers, because~$f$ does not read them: the multiplier entries of~$\Dy{}f$ are zero, and the multipliers enter the hypergradient~\eqref{eq:hypergradient} only through the linear system~\eqref{eq:system_linear_equations}.
Third, the non-differentiability.
With~$\pi=\pi_{\min}$, the function~$\phi$ is differentiable at a graph point exactly when strict complementarity holds there (Lemma~\ref{thm:kkt_pointwise} below), so the good set~$\mathcal{D}$ of~\eqref{eq:good_set} is contained in the set of parameters at which every constraint is either inactive or carries a positive multiplier, and under the hypotheses of Proposition~\ref{thm:kkt_stationarity_admissible} it coincides with that set.

Many reformulations minimise over~$(\leader,\boldsymbol{w},\boldsymbol{\lambda},\boldsymbol{\mu})$ jointly and so treat the multipliers as explicit variables.
Benko and Mehlitz~\cite{Benko2021} call this ``a lightheaded approach which induces artificial locally optimal solutions''.
It is important to point out that this is not what we are proposing. 
In our system only~$\leader$ is minimised over, and the multipliers remain implicit variables, unknowns of a square system solved at fixed~$\leader$ that do not appear in the stationarity of~$\mathcal{F}$ to which we converge.

The \gls{KKT} stationarity function is then piecewise smooth.
We index the $\min\{\lambda_i, u_i\}$ operator taking the~$\lambda_i$ or~$u_i$ branch with~$J_i=1$ and~$J_i=2$ respectively. 
Recall that there are $p$ constraints so there are $2^p$ pieces and the pieces are indexed by $J\in\{1,2\}^p$ giving 
\begin{equation}
    \label{eq:kkt_pieces}
    \phi^J(\leader,\follower)
    =
    \begin{pmatrix}
        -\nabla_{\boldsymbol{w}}\mathcal{L}(\leader,\boldsymbol{w},\boldsymbol{\lambda},\boldsymbol{\mu})\\[2pt]
        \boldsymbol{m}\\[2pt]
        -\boldsymbol{v}(\leader,\boldsymbol{w})
    \end{pmatrix}
    \quad
    \text{where}
    \quad
    \boldsymbol{m}^J_i
    =
    \begin{cases}
        \lambda_i                   & \text{if } J_i=1,\\
        u_i(\leader,\boldsymbol{w}) & \text{if } J_i=2.
    \end{cases}
\end{equation}
These active pieces are closely related to the active constraints. 
For a \gls{KKT} triple let the \emph{active, strictly active and weakly active} index sets for the inequality constraints be defined as
\begin{equation*}
    \mathcal{A}=\{i: u_i(\leader,\boldsymbol{w})=0\},
    \quad
    \mathcal{A}_+=\{i: u_i(\leader,\boldsymbol{w})=0,\lambda_i>0\},
    \quad
    \text{and}
    \quad
    \mathcal{A}_0=\{i: u_i(\leader,\boldsymbol{w})=0,\lambda_i=0\}.
\end{equation*}
Our aim is to exchange the piecewise assumptions of Proposition~\ref{thm:piecewise_smooth} for standard constraint qualifications. 
We say $\follower$ is \emph{strictly complementary} if~$\mathcal{A}_0=\emptyset$.
We say \gls{LICQ} holds at~$\boldsymbol{w}$ if the gradients~$\nabla_{\boldsymbol{w}}u_i(\leader,\boldsymbol{w})$, $i\in\mathcal{A}$, and~$\nabla_{\boldsymbol{w}}v_j(\leader,\boldsymbol{w})$, $j=1,\dots,q$, are linearly independent.
We say the \gls{SSOSC} holds at~$\follower$ if~$\boldsymbol{d}^\top\nabla^2_{\boldsymbol{w}\boldsymbol{w}}\mathcal{L}(\leader,\boldsymbol{w},\boldsymbol{\lambda},\boldsymbol{\mu})\,\boldsymbol{d}>0$ for every~$\boldsymbol{d}\neq\boldsymbol{0}$ orthogonal to~$\nabla_{\boldsymbol{w}}u_i(\leader,\boldsymbol{w})$ for~$i\in\mathcal{A}_+$ and to~$\nabla_{\boldsymbol{w}}v_j(\leader,\boldsymbol{w})$ for~$j=1,\dots,q$~\cite{Robinson1980}.
% ...
The following lemma brings this all together.

\begin{lemma}
\label{thm:kkt_pointwise}
Let~$g,\boldsymbol{u},\boldsymbol{v}$ be twice continuously differentiable, let~\eqref{eq:lower_level_general} be convex as above, and fix~$\leader\in\R^{n_x}$.
\begin{enumerate}[label=(\roman*),leftmargin=2\parindent]
\itemsep0em
    % ...
    \item
    \label{item:kkt_zeros}
    $\phi(\leader,\follower)=\boldsymbol{0}_{n_y}$ if and only if~$\follower$ is a \gls{KKT} triple of~\eqref{eq:lower_level_general}; if the lower-level program has a solution at which \gls{LICQ} and the \gls{SSOSC} hold, $\follower$ is unique.
    % ...
    \item
    \label{item:kkt_pieces}
    Let~$\follower$ be a \gls{KKT} triple.
    \[
    \text{A piece }\phi^J\text{ is active at }(\leader,\follower)
    \quad
    \iff
    \quad
    \begin{cases}
        J_i=1\;\text{for}\;i\notin\mathcal{A}\\
        J_i=2\;\text{for}\;i\in\mathcal{A}_+\\
    \end{cases}
    \]
    so that~$2^{|\mathcal{A}_0|}$ pieces are active, and
    $\partial^{\Bouligand}\phi(\leader,\follower)=\bigl\{\nabla\phi^J(\leader,\follower):\phi^J\text{ is active at }(\leader,\follower)\bigr\}$.
    Moreover, $\phi$ is differentiable at~$(\leader,\follower)$ if and only if~$\follower$ is strictly complementary.
    % ...
    \item
    \label{item:kkt_regular}
    Let~$\follower$ be a \gls{KKT} triple.
    Then~$\Dy{}\phi^J(\leader,\follower)$ is nonsingular for every piece~$\phi^J$ active at~$(\leader,\follower)$ if and only if \gls{LICQ} holds at~$\boldsymbol{w}$ and the \gls{SSOSC} holds at~$\follower$.
\end{enumerate}
\end{lemma}

\begin{proof}
All three items are standard results.
Item~\ref{item:kkt_zeros} first claim follows from the defining property~\eqref{def:ncp_function} of~\gls{NCP} functions and its second claim is textbook~\cite[Theorem~12.1]{Nocedal2006} and~\cite[Theorem~12.6]{Nocedal2006}.
% ...
For item~\ref{item:kkt_pieces} see~\cite[Section~5]{Izmailov2003}.
% ...
For item~\ref{item:kkt_regular}, the nonsingularity of $\nabla_{\follower}\phi^J(\leader,\follower)$ is the quasi-regularity of~\cite[(8)]{Izmailov2003}, which implies \gls{LICQ} and is implied by \gls{LICQ} together with the \gls{SSOSC}~\cite[Section~2]{Izmailov2003}.
It is easy to show convexity makes the \gls{SSOSC} necessary as well.
\end{proof}

\begin{proposition}
\label{thm:kkt_stationarity_admissible}
Let~$\mathcal{X}$ be open, bounded and convex, and~$g,\boldsymbol{u},\boldsymbol{v}$ be twice continuously differentiable with locally Lipschitz second derivatives, and let~\eqref{eq:lower_level_general} be convex. 
Suppose that, for every~$\leader$ in the closure~$\overline{\mathcal{X}}$ of~$\mathcal{X}$, the lower-level program has a solution at which \gls{LICQ} and the \gls{SSOSC} hold.
Then~\eqref{eq:kkt_stationarity_function} is a piecewise smooth stationarity function whose solution mapping, the primal-dual mapping~\eqref{eq:primal_dual_map}, is single-valued and continuous, the hypotheses of Proposition~\ref{thm:piecewise_smooth} hold for some constants~$\rho$, $\varpi$, $C_{\phi_x}$ and~$L_{\phi}$, and:
\begin{enumerate}[label=(\roman*),leftmargin=2\parindent]
\itemsep0em
    \item
    \label{item:kkt_lipschitz}
    $(\ref{ass:solution_map})$ holds with~$K_y=\varpi C_{\phi_x}$.
    \item
    \label{item:kkt_semismooth}
    $(\ref{ass:phi_semismooth})$ holds with~$M_{\phi}=\tfrac{1}{2}L_{\phi}$.
    \item
    \label{item:kkt_nonsingular}
    $(\ref{ass:regular})$ holds.
    \item
    \label{item:kkt_dense}
    $(\ref{ass:nondegeneracy})$ holds if and only if the parameters at which the lower-level program is strictly complementary are dense in~$\mathcal{X}$.
    \item
    \label{item:kkt_selection}
    $(\ref{ass:selection})$ holds if line~\ref{line:A} of Algorithm~\ref{alg:GAID} returns~$\AaaApprox=\nabla\phi^J(\leader,\followerApprox)$ where the lower-level program is strictly complementary at~$\leader+t\boldsymbol{d}$ for every small~$t>0$, and~$J_i=2$ exactly for the constraints active there.
\end{enumerate}
\end{proposition}


\begin{proof}
\label{proof:kkt_stationarity_admissible}
By Lemma~\ref{thm:kkt_pointwise}\ref{item:kkt_zeros}, $\phi$ is a stationarity function with solution mapping~\eqref{eq:primal_dual_map} on~$\overline{\mathcal{X}}$, and it is piecewise smooth with the pieces~\eqref{eq:kkt_pieces}.
\gls{LICQ} and the \gls{SSOSC} make each~${}y(\hat{\leader})$, $\hat{\leader}\in\overline{\mathcal{X}}$, a strongly regular solution of the \gls{KKT} conditions, so by Robinson's implicit function theorem~\cite{Robinson1980} and the uniqueness in Lemma~\ref{thm:kkt_pointwise}\ref{item:kkt_zeros}, ${}y(\cdot)$ is continuous near~$\hat{\leader}$.
Hence~${}y(\cdot)$ is continuous on~$\overline{\mathcal{X}}$, which is compact because~$\mathcal{X}$ is bounded, and its graph~$\mathcal{G}$ over~$\overline{\mathcal{X}}$ is compact.
The constants then come from a standard compactness argument.
Every~$\hat{\zzz}\in\mathcal{G}$ has a ball~$B(\hat{\zzz},r)$ such that every piece active at a point of the ball is active at~$\hat{\zzz}$ and, by Lemma~\ref{thm:kkt_pointwise}\ref{item:kkt_regular} and continuity, every piece~$\phi^J$ active at~$\hat{\zzz}$ satisfies~$\|\Dy{}\phi^J(\zzz)^{\inv}\|\leq2\|\Dy{}\phi^J(\hat{\zzz})^{\inv}\|$ and~$\|\Dx{}\phi^J(\zzz)\|\leq1+\|\Dx{}\phi^J(\hat{\zzz})\|$ for~$\zzz$ in the ball.
Finitely many of the balls of half these radii cover~$\mathcal{G}$, and taking~$\rho$ as the smallest half radius and~$\varpi$, $C_{\phi_x}$ as the largest bounds gives~\eqref{eq:piece_conditions}.
As~${}y(\cdot)$ is bounded on~$\overline{\mathcal{X}}$, the tube~$\mathcal{T}_{\rho}$ is bounded, and the locally Lipschitz derivatives~$\nabla\phi^J$ are Lipschitz on its convex hull with a common modulus~$L_{\phi}\geq L_{\phi_x},L_{\phi_y}$.
So Proposition~\ref{thm:piecewise_smooth} applies, and its items~\ref{item:pw_lipschitz}--\ref{item:nonsingular} are items~\ref{item:kkt_lipschitz}--\ref{item:kkt_nonsingular}.
For~\ref{item:kkt_dense}, Lemma~\ref{thm:kkt_pointwise}\ref{item:kkt_pieces} and the proof of Proposition~\ref{thm:piecewise_smooth}\ref{item:pw_dense} show that~$\mathcal{D}$ is exactly the set of strictly complementary parameters, so~$(\ref{ass:nondegeneracy})$ is the density of this set.
For~\ref{item:kkt_selection}, take~$t_0>0$ small enough that, for~$t\in(0,t_0)$, the lower-level program is strictly complementary at~$\leader+t\boldsymbol{d}$ and, $\mathcal{X}$ being open, $\leader+t\boldsymbol{d}\in\mathcal{X}$.
By Lemma~\ref{thm:kkt_pointwise}\ref{item:kkt_pieces} a single piece~$\phi^{J(t)}$ is active at the graph point of~$\leader+t\boldsymbol{d}$, the one with~$J(t)_i=2$ exactly for the constraints active there.
As a piece active near a point is active at it and~${}y(\cdot)$ is continuous, $t\mapsto J(t)$ is locally constant, hence constant on~$(0,t_0)$, and Proposition~\ref{thm:piecewise_smooth}\ref{item:pw_selection} applies.
\end{proof}

For~$\pi_{\FB}$ the function~\eqref{eq:kkt_stationarity_function} is still strongly semismooth, since strong semismoothness is preserved under composition with maps that have locally Lipschitz derivatives~\citep{Fischer1992,Facchinei2003}, but it is not piecewise smooth, so neither Proposition~\ref{thm:piecewise_smooth} nor Algorithm~\ref{alg:selection} applies to it; a counterpart of Proposition~\ref{thm:kkt_stationarity_admissible} for~$\pi_{\FB}$ is future work.
Subsection~\ref{sup:dempe_dutta} of the additional material works through the famous example of Dempe and Dutta~\citep{DempeDutta2012} in this notation, and shows that the hypergradient is not trapped at the artificial local minimiser of the \gls{KKT} reformulation.

The multipliers enter the hypergradient through the linear system~\eqref{eq:system_linear_equations}.
Consider a strictly complementary solution with active set~$\mathcal{A}$ and inactive set~$\mathcal{I}$.
Partition~$\vvv=(\vvv_{\boldsymbol{w}},\vvv_{\mathcal{A}},\vvv_{\mathcal{I}},\vvv_{\boldsymbol{\mu}})$ conformally; the block~$\vvv_{\mathcal{I}}=-\nabla_{\boldsymbol{w}}\boldsymbol{u}_{\mathcal{I}}\vvv_{\boldsymbol{w}}$ decouples, and the rest of the system reads
\begin{equation}
    \label{eq:kkt_adjoint_system}
    \begin{pmatrix}
        -\nabla^2_{\boldsymbol{w}\boldsymbol{w}}\mathcal{L} & \nabla_{\boldsymbol{w}}\boldsymbol{u}_{\mathcal{A}}^\top & -\nabla_{\boldsymbol{w}}\boldsymbol{v}^\top\\
        \nabla_{\boldsymbol{w}}\boldsymbol{u}_{\mathcal{A}} & 0 & 0\\
        \nabla_{\boldsymbol{w}}\boldsymbol{v} & 0 & 0
    \end{pmatrix}
    \begin{pmatrix}\vvv_{\boldsymbol{w}}\\\vvv_{\mathcal{A}}\\\vvv_{\boldsymbol{\mu}}\end{pmatrix}
    =
    \begin{pmatrix}\nabla_{\boldsymbol{w}}f\\\boldsymbol{0}\\\boldsymbol{0}\end{pmatrix}.
\end{equation}
This is the adjoint of the sensitivity system given by Fiacco~\cite{Fiacco1976}, and the way the machine learning community computes derivatives of the solutions of constrained optimisation problems in practice, by differentiating the \gls{KKT} conditions written as equations; see~\citep{Amos2017optnet}.
By Lemma~\ref{thm:kkt_pointwise}\ref{item:kkt_regular} the matrix in~\eqref{eq:kkt_adjoint_system} is nonsingular if and only if \gls{LICQ} and the \gls{SSOSC} hold.
Without strict complementarity, the Jacobian of each of the~$2^{|\mathcal{A}_0|}$ active pieces lies in~$\partial^{\Bouligand}\phi(\leader,{}y(\leader))$ and gives a system of the same form, with~$\mathcal{A}$ replaced by the constraints whose minimum takes the branch~$u_i$.

A primal lower-level solver must be followed by a recovery of the multipliers, by least squares on the active set or by a semismooth Newton phase on~$\phi$ as in Subsection~\ref{sec:experiment_implementation}.
Carrying the multipliers adds no kinks beyond those of~$\boldsymbol{w}(\cdot)$, but it ties~$K_y$ and~$\varpi$ to the conditioning of the active constraint Jacobian in~\eqref{eq:kkt_adjoint_system}.

\begin{remark}[Multiplier-free stationarity functions]
\label{remark:natural_residual}
When the Euclidean projection~$P_{\mathcal{Y}(\leader)}$ is available in closed form, as it is for a box, the non-negative orthant, a ball or a simplex, the multipliers need not be carried at all.
The \emph{natural residual} of the associated variational inequality,
\begin{equation}
    \label{eq:natural_residual}
    \phi(\leader,\follower)
    \coloneqq
    \follower-P_{\mathcal{Y}(\leader)}\bigl(\follower-\Dy{}g(\leader,\follower)\bigr),
\end{equation}
carries no multipliers, so~$n_y=n_w$, and it satisfies the primal form~\eqref{property:zeros} verbatim.
With a step size~$\eta>0$ in front of~$\Dy{}g$ and a feasible set that does not depend on~$\leader$, it is the stationarity function of Shi et al.~\cite{Shi2024}.
For~$\mathcal{Y}(\leader)=\R^{n_y}_{\geq0}$ it is the componentwise minimum~$\phi_i=\min\bigl\{y_i,\,\Dy{}g(\leader,\follower)_i\bigr\}$.
Another way to think about it is~\eqref{eq:kkt_stationarity_function} with the multipliers of the bounds eliminated through substituting~$\boldsymbol{\lambda}=\Dy{}g$.
This idea is used for the SVM application in Subsection~\ref{sec:svm_tuning} which has lower-level box constraints intersected with a hyperplane.
It is also used in the representation learning application in Subsection~\ref{sec:representation_learning} where the projection is onto the simplex.
% ...
If~$\mathcal{Y}(\leader)$ is a polyhedron whose right-hand side depends smoothly on~$\leader$, the projection is piecewise affine~\cite{Scholtes2012}, so~\eqref{eq:natural_residual} is piecewise smooth, as in~\eqref{eq:pieces_project_example}, and Proposition~\ref{thm:piecewise_smooth} applies.
\end{remark}

%
%
\subsection{A key example}
\label{sec:examples}

Definition~\ref{def:compatible} cannot be weakened.
If you select a generalised Jacobian with nonsingular~$\follower$\nobreakdash-block outside of the set~$\mathcal{S}$, then by Theorem~\ref{thm:generalised_hypergradient} the AID formula~\aidformula{} returns a vector outside of~$\partial^{\Clarke}\mathcal{F}$, and such generalised Jacobians exist even for a strongly convex quadratic lower-level problem over a fixed polyhedral set, with the~\gls{KKT} stationarity function~\eqref{eq:kkt_stationarity_function}, and a bilevel program meeting every assumption we have made.
\begin{example}
\label{example:alice_mixes_rabbit}
    Let~$n_x=1$, let the upper-level objective be~$f(x,\boldsymbol{w})=\tfrac{1}{2}(x+1)^2+w_1-w_2$, and let the constrained lower-level be
    \begin{equation*}
        \minimise_{\boldsymbol{w}\in\R^2}\;
        g(x,\boldsymbol{w})\coloneqq\tfrac{1}{2}\|\boldsymbol{w}\|^2-x\,(w_1+w_2)
        \;\subjectto\;
        \boldsymbol{w}\geq\boldsymbol{0}_2.
    \end{equation*}
    The lower-level solution is~$w_1(x)=w_2(x)=\max\{x,0\}$.
    Thus we can write the implicit upper-level objective function~$\mathcal{F}(x)=\tfrac{1}{2}(x+1)^2$.
    Since this is differentiable, its Clarke subdifferential is the singleton~$\partial^{\Clarke}\mathcal{F}(x)=\{x+1\}$.
    The only stationary point of~$\mathcal{F}$ is at~$x=-1$.
    Introduce Lagrange multipliers~$\boldsymbol{\lambda}\in\R^2$ and take~$\pi=\pi_{\min}$.
    The~\gls{KKT} stationarity function~\eqref{eq:kkt_stationarity_function} and the primal-dual solution mapping~\eqref{eq:primal_dual_map} are, respectively,
    \begin{equation*}
        \phi(x,\follower)
        =
        \begin{pmatrix}
            x+\lambda_1-w_1\\
            x+\lambda_2-w_2\\
            \min\{\lambda_1,\,w_1\}\\
            \min\{\lambda_2,\,w_2\}
        \end{pmatrix}
       \; \mbox{ and }\;
        {}y(x)
        =
        \bigl(\max\{x,0\},\,\max\{x,0\},\,\max\{-x,0\},\,\max\{-x,0\}\bigr),
    \end{equation*}
    where~$\follower=(\boldsymbol{w},\boldsymbol{\lambda})\in\R^4$.
    The function~$\phi$ is piecewise affine with four pieces~$J\in\{1,2\}^2$, one for each choice of branches of the two~$\min$, each piece has a nonsingular~$\follower$-block, and a single piece is active at the graph point of every~$x\neq0$.
    Proposition~\ref{thm:piecewise_smooth} therefore applies with~$L_{\phi}=0$, and every assumption of Subsection~\ref{sec:assumptions} holds.
    % ...
    Now consider the generalised Jacobian~$A=(A_x, A_{\follower})\in\partial^\Bouligand\phi(x,\follower)$.
    Notice that for all parameters the block~$A_{x}=(1,1,0,0)^\top$ is constant.
    At~$x=0$ and the corresponding lower-level optimum $\boldsymbol{w}=\boldsymbol{0}_2$, both lower-level constraints are bi-active, and the~$\follower$-blocks of~$\partial^{\Bouligand}\phi(0,\boldsymbol{0}_4)$ are the four matrices~$A_{\follower}^{J_1J_2}$ obtained by letting each~$\min$ take its branch~$\lambda_i$ ($J_i=1$) or~$w_i$ ($J_i=2$).
    \begin{align*}
        &A^{11}_{\follower}
        \coloneqq
        \begin{pmatrix}
            -1&0&1&0\\
            0&-1&0&1\\
            \textcolor{blue}{0}&0&\textcolor{blue}{1}&0\\
            0&\textcolor{blue}{0}&0&\textcolor{blue}{1}
        \end{pmatrix},&
        &A^{22}_{\follower}
        \coloneqq
        \begin{pmatrix}
            -1&0&1&0\\
            0&-1&0&1\\
            \textcolor{blue}{1}&0&\textcolor{blue}{0}&0\\
            0&\textcolor{blue}{1}&0&\textcolor{blue}{0}
        \end{pmatrix},&
        &A^{21}_{\follower}
        \coloneqq
        \begin{pmatrix}
            -1&0&1&0\\
            0&-1&0&1\\
            \textcolor{red}{1}&0&\textcolor{red}{0}&0\\
            0&\textcolor{red}{0}&0&\textcolor{red}{1}
        \end{pmatrix},&
        &A^{12}_{\follower}
        \coloneqq
        \begin{pmatrix}
            -1&0&1&0\\
            0&-1&0&1\\
            \textcolor{red}{0}&0&\textcolor{red}{1}&0\\
            0&\textcolor{red}{1}&0&\textcolor{red}{0}
        \end{pmatrix}.&
    \end{align*}
    For~$x>0$ both~$\min$ take their~$\lambda$ branch, so~$\partial^{\Bouligand}\phi(x,\follower)=\left\{(A_x,A_{\follower}^{11})\right\}$,
    and for~$x<0$ both take their~$w$ branch, so~$\partial^{\Bouligand}\phi(x,\follower)=\left\{(A_x,A_{\follower}^{22})\right\}$.
    The \compositMap{} at zero therefore consists of only these two unanimous elements, $\CompSub{\phi}{\graphmap}(0)=\left\{(A_x,A_{\follower}^{11}), (A_x,A_{\follower}^{22})\right\}$, which, when plugged into the AID formula~\aidformula{}, both lead to the correct hypergradient~$h(0,A)=1$.

    Where it all goes wrong is with the mixed element~$A_{\follower}^{21}$.
    This is not compatible in the sense of Definition~\ref{def:compatible}.
    The only~$B$ with~$A_{x}+A_{\follower}^{21}B=\boldsymbol{0}_4$ is~$B=(0,1,-1,0)^\top$, whereas~$\partial^{\Clarke}{}y(0)=\{(t,t,t-1,t-1)^\top:t\in[0,1]\}$.
    Against~$\Dy{}f=(1,-1,0,0)^\top$ the former gives~$B^\top\Dy{}f=-1$ and the latter gives~$\partial^{\Clarke}{}y(0)^\top\Dy{}f=\{0\}$, so the membership in~\eqref{eq:choice_of_AB} fails.
    Plug~$A_{\follower}^{21}$ into the AID formula~\aidformula{}, and you get~$h\bigl(0,(A_x,A_{\follower}^{21})\bigr)=\nabla_{\hspace{-.2em}x}f+B^\top\Dy{}f=1+0-1=0$, which would certify~$x=0$ as a stationary point of~$\mathcal{F}$, which it is not.

    The same example meets the assumptions of Shi et al.~\cite{Shi2024} and of Xu and Zhu~\cite{Xu_2023}.
    At~$x=0$ both methods admit~$A_{\follower}^{21}$ under another name.
    % ...
    First consider~\cite{Shi2024}.
    At~$x=0$ their projected-gradient fixed point~\cite[Eq.~(4)]{Shi2024} projects~$\boldsymbol{0}_2$ onto~$\mathcal{Y}=\R^2_{\geq0}$, and they admit every element~$\partial^{\Clarke}P_{\mathcal{Y}}(\boldsymbol{0}_2)=\{\operatorname{diag}(h_1,h_2):h_1,h_2\in[0,1]\}$.
    The element~$\operatorname{diag}(0,1)$ fixes~$w_1$ and frees~$w_2$, as~$A_{\follower}^{21}$ does, and their AID formula~\cite[Eqs.~(11)--(12)]{Shi2024} then returns the hypergradient~$0$, which their analysis incorrectly places in~$\partial^{\Clarke}\mathcal{F}(0)=\{1\}$.
    Hence~$x=0$ is~$(\delta,0)$-stationary in their sense~\cite[Definition~3.5]{Shi2024} for every~$\delta>0$.

    Next consider~\cite{Xu_2023}.
    At~$x=0$ both constraints are bi-active, so their test~\cite[Eq.~(8)]{Xu_2023} leaves both constraints in the index set~$I^\epsilon(0)$ for every radius~$\epsilon$.
    Their set of representative gradients~\cite[Eq.~(5)]{Xu_2023} therefore comes from all four subsets~$S\subseteq\{1,2\}$ and each~$S$ corresponds to one~$A_{\follower}^{J_1J_2}$ in our notation.
    The subset~$S=\{1\}$ corresponds to~$A_{\follower}^{21}$ and contributes the value~$0$, so their Algorithm~1 started at~$x^0=0$ computes~$g^k=0$~\cite[Algorithm~1, line~9]{Xu_2023}, and from then on it shrinks its radius but never moves.
    Its only limit point,~$x=0$, is not Clarke stationary, contrary to~\cite[Theorem~3]{Xu_2023}.
    % ...
    Both failures stem from admitting every element of the Clarke generalised Jacobian of the function that defines the lower-level optimality conditions in the implicit-differentiation formula, and they motivate the careful selection of~$A$ that Definitions~\ref{def:composite_subdifferential} and~\ref{def:compatible} enforce.
\end{example}


\section{The GAID-based bilevel gradient descent algorithm and its convergence analysis}
\label{sec:AID_convergence}

This section introduces Algorithm~\ref{alg:GAID}, the bilevel gradient descent method, where every hypergradient is calculated by generalised approximate implicit differentiation (\acrshort{GAID}), which builds on the Jacobian selection of the previous section.
One of the novelties here is that the the convergence of Algorithm~\ref{alg:GAID} relies on a descent inequality for~$\mathcal{F}$, which comes from its strong semismoothness (Theorem~\ref{thm:F_is_strongly_semismooth}) rather than its $L$\nobreakdash-smoothness as in the existing literature.
After introducing this inequality, we bound the error of the hypergradient approximated by~\gls{GAID} (Theorem~\ref{thm:generalised_hypergradient_approximation_error_bound}).
Finally, we combine the strong semismoothness and error bound results into a convergence rate for Algorithm~\ref{alg:GAID} (Theorem~\ref{thm:deterministic_convergence_rate}).

\gls{GAID} builds on the standard \gls{AID}~\cite[Algorithm 1]{Ji2021}, where the lower-level problem at~$\leader^t$ is solved inexactly, to within a tolerance~$\epsilon_1$ of~${}y(\leader^t)$, and the linear system~\eqref{eq:system_linear_equations} is also solved inexactly to accuracy~$\epsilon_2$.
We do not enforce a particular solver or number of iterations for either task nor do we provide a schedule $\epsilon_1^t,\epsilon_2^t\searrow0$ as this has been done many times before~\cite{Grazzi2020,Ji2021}.
Another point of novelty of our approach is that the generalised Jacobians~$\AaaApprox=\blockrow{\AaaApprox_{\leader}}{\AaaApprox_{\follower}}$ are selected according to the mechanics of Section~\ref{sec:methodology}, which allows, for the first time in the \gls{AID} literature, convergence to Clarke stationarity.

\begin{algorithm}[H]
\newcommand{\GaidLine}[1]{\parbox[t]{\dimexpr\linewidth-\algorithmicindent-.6em\relax}{#1\strut}}
\begin{tikzpicture}[remember picture, overlay]
    \draw[black!55, fill=black!2, line width=.4pt, rounded corners=2pt]
        ([shift={(-.45em,2.4ex)}]pic cs:gaid-nw) rectangle ([shift={(.6em,-1.1ex)}]pic cs:gaid-se);
    \node[anchor=east, fill=white, inner xsep=2pt, inner ysep=1pt, text=black!70, font=\footnotesize\bfseries]
        at ([shift={(0em,2.4ex)}]perpendicular cs: horizontal line through={(pic cs:gaid-nw)}, vertical line through={(pic cs:gaid-se)}) {\acrshort{GAID}};
\end{tikzpicture}%
\begin{algorithmic}[1]
\setlength{\itemsep}{2pt}

    \Require{Starting point~$\leader^1\in\mathcal{X}$, step size~$\eta>0$ and tolerances~$\epsilon_1,\epsilon_2>0$.}

    \For{$t=1,2,3,\dots$}

    \State\label{line:solve_lower_level}\GaidLine{\tikzmark{gaid-nw}%
    Find $\followerApprox\in\R^{n_y}$ an approximate solution of the lower-level program such that $\|\followerApprox-{}y(\leader^{t})\|\leq\epsilon_1$.}

    \State\label{line:A}\GaidLine{%
    Choose a generalised Jacobian $\AaaApprox=\blockrow{\AaaApprox_{\leader}}{\AaaApprox_{\follower}}$ at the approximate lower-level solution, by the rule~\eqref{eq:selection_rule}.}

    \State \label{line:v}\GaidLine{%
    Find $\vvvApprox\in\R^{n_y}$ an approximate solution of the linear system~$\AaaApprox_{\follower}^\top\vvv=\Dy{}f(\leader^t,\followerApprox)$, such that
    $\left\|\vvvApprox- \bigl(\AaaApprox_{\follower}^\top\bigr)^\inv\Dy{}f(\leader^t,\followerApprox)\right\|\leq \epsilon_2$.}

    \State \label{line:automatic_differentiation}\GaidLine{%
    Calculate the vector-Jacobian product $\AaaApprox_{\leader}^\top\vvvApprox$ through automatic differentiation.}

    \State \label{line:hypergradient}\GaidLine{%
    Calculate hypergradient approximation $\hgApprox(\leader^t)=\Dx{} f\left(\leader^t, \followerApprox\right) -
    \AaaApprox_{\leader}^\top\vvvApprox.$\hfill\tikzmark{gaid-se}}

    \vspace{4pt}
    \State \label{line:update}
    Update the upper-level variables $\leader^{t+1}=\leader^{t}-\eta\,\hgApprox(\leader^t)$.

    \EndFor
\end{algorithmic}
\caption{\acrshort{GAID}~hypergradient based bilevel gradient descent}
\label{alg:GAID}
\end{algorithm}

In practice, $\phi$ will often be piecewise smooth rather than just semismooth (this was the topic of Subsection~\ref{sec:piecewise}), so the selection rule~\eqref{eq:selection_rule} can be replaced with the specific procedure provided by Algorithm~\ref{alg:selection}.
In this case, one call of \gls{GAID} costs the same as one call of the standard~\gls{AID}~\cite{Ghadimi2018,Grazzi2020,Ji2021}, plus one warm-started lower-level solve when a kink is nearby.

Let us now address the convergence of Algorithm~\ref{alg:GAID}.
For an unconstrained lower-level problem, the convergence~\cite{Ghadimi2018,Ji2021} relies on the fact that~$\mathcal{F}$ is differentiable and~$\nabla\mathcal{F}$ is $L$\nobreakdash-Lipschitz~\cite[Lemma~2.2]{Ghadimi2018}, which gives the descent inequality
\begin{equation}
    \label{eq:classical_descent}
    \mathcal{F}(\leader^{t+1})
    \leq
    \mathcal{F}(\leader^t)
    +\nabla\mathcal{F}(\leader^t)^\top
    \left(\leader^{t+1}-\leader^t\right)
    +\tfrac{L}{2}\left\|\leader^{t+1}-\leader^t\right\|^2.
\end{equation}
At a kink of~${}y(\cdot)$, the implicit objective~$\mathcal{F}$ is in general not differentiable, and~$\nabla\mathcal{F}$, where the derivative exists, jumps across the kink, so it has no Lipschitz constant.
Assumptions~$(\ref{ass:f})$ and~$(\ref{ass:solution_map})$ make~$\mathcal{F}$ locally Lipschitz, but this alone is not enough.
It is well known that for a general Lipschitz function, no first-order method can guarantee an approximate Clarke stationary point in finitely many iterations~\cite{Kornowski2021,Zhang2020}.
A convergence rate to approximate Clarke stationarity therefore needs a structure on~$\mathcal{F}$ beyond Lipschitz continuity.
We use the strong semismoothness concept on~$\mathcal{F}$ along the hypergradients that \gls{GAID} approximates.
The following theorem shows that the strong semismoothness of~$\phi$, assumed in~$(\ref{ass:phi_semismooth})$, is sufficient to provide this.

\begin{theorem}
    \label{thm:F_is_strongly_semismooth}
    Let~$(\ref{ass:f})$--$(\ref{ass:nondegeneracy})$ hold.
    For every fixed~$\hat{\leader}\in\mathcal{X}$,
    every perturbation~$\xibold$ with $\|\xibold\| < \delta_{\phi}(\hat{\leader})$,
    and every generalised Jacobian~$A\in \CompSub{\phi}{\graphmap}\left(\hat{\leader}+\xibold\right)$,
    the hypergradient selected by the AID formula~\aidformula{} $h_{\xibold}=h(\hat{\leader}+\xibold,A)$, which by Theorem~\ref{thm:generalised_hypergradient} is an element of $\partial^{\Clarke}\mathcal{F}(\hat{\leader}+\xibold)$, satisfies
    \begin{equation}
    \label{eq:semismooth_condition}
    \left|
        \mathcal{F}(\hat{\leader}+\xibold) - \mathcal{F}(\hat{\leader}) - h_{\xibold}^\top \xibold
    \right|
    \;\leq\;
    M_{\mathcal{F}} \left\|\xibold\right\|^2,
    \end{equation}
    where the modulus/constant does not depend on $\hat{\leader}$ and is
    \begin{equation}
    \label{eq:semismooth_constant}
    M_{\mathcal{F}}\coloneqq
    \Lambda_{f_x} +
    \varpi C_{\phi_x}\Lambda_{f_y} +
    \varpi C_{f_y}M_{\phi}\left(1+K_{y}^2\right) +
    \tfrac{1}{2}\left(
        \bar{L}_{f_x} +
        \left(L_{f_x}+\bar{L}_{f_y}\right)K_y +
        L_{f_y}K_y^2
    \right)
    \end{equation}
    with~$\Lambda_{f_x}$ and~$\Lambda_{f_y}$ respectively defined as
    \begin{equation*}
    \Lambda_{f_x}\coloneqq\bar{L}_{f_x}+L_{f_x}K_y
    \quad
    \text{ and }
    \quad
    \Lambda_{f_y}\coloneqq\bar{L}_{f_y}+L_{f_y}K_y.
\end{equation*}
\end{theorem}


\begin{proof}
% ...
Fix~$\hat{\leader}\in\mathcal{X}$.
% ...
Pick any perturbation~$\xibold$ of size~$\|\xibold\|<\delta_{\phi}(\hat{\leader})$.
By the choice of the radius in~$(\ref{ass:phi_semismooth})$, $\hat{\leader}+\xibold\in\mathcal{X}$.
% ...
We write the corresponding optimal lower-level decision variables as~$\follower^*\coloneqq{}y(\hat{\leader})$,
and $\follower^*_{\xibold}\coloneqq{}y(\hat{\leader}+\xibold)$,
the vector between them as $\Delta\follower\coloneqq\follower^*_{\xibold}-\follower^*$,
and the two graph points as~$\zzz\coloneqq(\hat{\leader},\follower^*)$ and~$\zzz'\coloneqq(\hat{\leader}+\xibold,\follower^*_{\xibold})$.
See Figure~\ref{fig:graph_points_z_and_zp}.
Note that we have~$\|\Delta\follower\|\leq K_y\|\xibold\|$ by the Lipschitz assumption on the solution mapping~$(\ref{ass:solution_map})$.
% ...
Pick any generalised Jacobian~$A=\blockrow{A_{\leader}}{A_{\follower}}\in \CompSub{\phi}{\graphmap}\left(\hat{\leader}+\xibold\right)$.
Since~$A\in\partial^{\Bouligand}\phi(\zzz')$ by~\eqref{eq:composite_inclusions}, keep in mind the bounds~$\|A_{\leader}\|\leq C_{\phi_x}$
and~$\|A_{\follower}^{\inv}\|\leq\varpi$ given by assumptions $(\ref{ass:phi_semismooth})$ and $(\ref{ass:regular})$ at~$\hat{\leader}+\xibold$, respectively.
% ...
The proof proceeds in the following manner.
In part~\rom{1} we expand~$\mathcal{F}(\hat{\leader}+\xibold)-\mathcal{F}(\hat{\leader})$.
Then in part~\rom{2}  we expand~$h(\hat{\leader}+\xibold,A)^\top\xibold$.
Finally  we show that the two expressions agree up to an error of~$M_{\mathcal{F}}\|\xibold\|^2$.

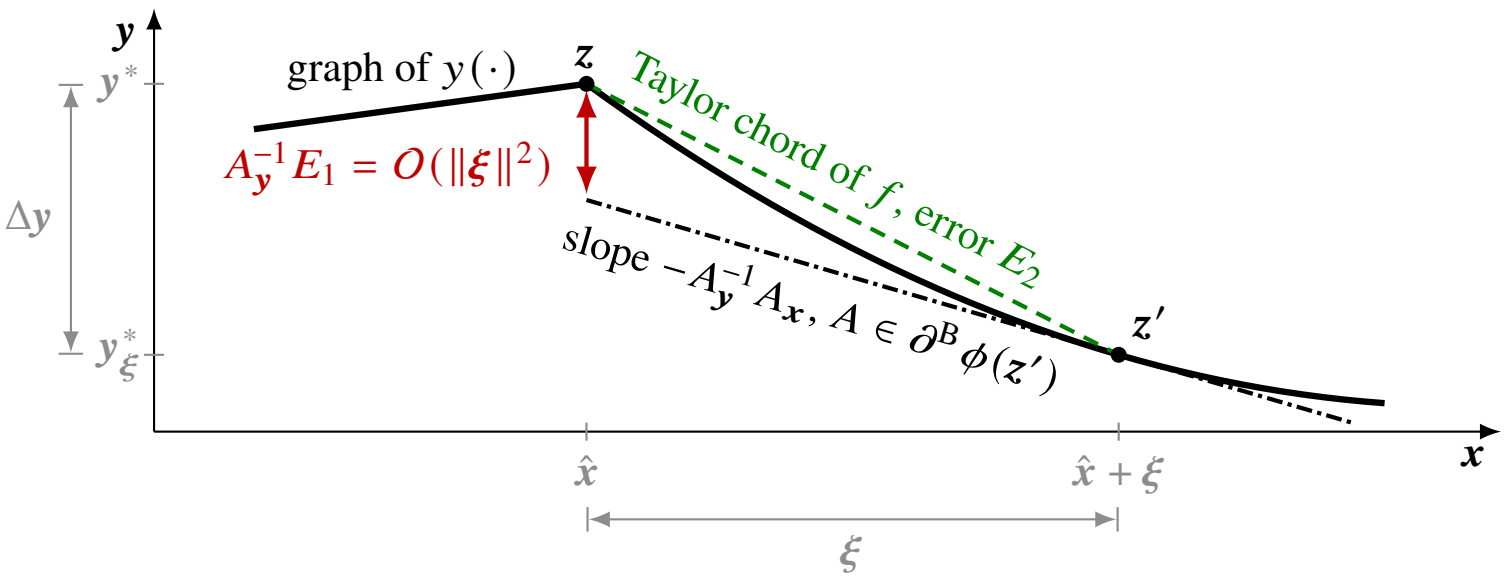
\begin{figure}[t]
\centering
\colorlet{cEa}{red!75!black}      
\colorlet{cEb}{green!50!black}    
\begin{tikzpicture}[x=22mm,y=20mm,>=latex,every node/.style={font=\footnotesize}]
    \draw[->] (-1.3,0.35) -- (2.75,0.35) node[below left] {$\leader$};
    \draw[->] (-1.3,0.35) -- (-1.3,1.75) node[below left] {$\follower$};
    \draw[very thick] plot[domain=-1.0:0,samples=2] (\x,{1.5+0.15*\x});
    \draw[very thick] plot[domain=0:2.4,samples=40] (\x,{1.5-0.8*\x+0.15*\x*\x});
    \node[anchor=south] at (-0.55,1.43) {graph of~${}y(\cdot)$};
    \coordinate (z)  at (0,1.5);
    \coordinate (zp) at (1.6,0.604);
    \draw[thick,densely dashdotted] (0,1.116) -- (2.3,0.380)
        node[pos=0.31,sloped,below] {slope~$-A_{\follower}^{\inv}A_{\leader}$, $A\in\partial^{\Bouligand}\phi(\zzz')$};
    \draw[cEa,<->,thick] (0,1.48) -- (0,1.135);
    \node[cEa,align=right,anchor=east] at (-0.05,1.22) {$A_{\follower}^{\inv}E_1=\mathcal{O}(\|\xibold\|^2)$};
    \draw[cEb,thick,densely dashed] (z) -- (zp)
        node[pos=0.44,sloped,above] {Taylor chord of~$f$, error~$E_2$};
    \fill (z)  circle (1.5pt) node[above] {$\zzz$};
    \fill (zp) circle (1.5pt) node[above right] {$\zzz'$};
    \draw[|<->|][gray!90] (0,0.06) -- (1.6,0.06) node[midway,below] {$\xibold$};
    \draw[|<->|][gray!90] (-1.55,1.5) -- (-1.55,0.604) node[midway,left] {$\Delta\follower$};
    \draw[gray!90] (0,0.32) -- (0,0.38) node[pos=0,below,text height=1.5ex,text depth=.25ex] {$\hat{\leader}$};
    \draw[gray!90] (1.6,0.32) -- (1.6,0.38) node[pos=0,below,text height=1.5ex,text depth=.25ex] {$\hat{\leader}+\xibold$};
    \draw[gray!90] (-1.33,1.5) -- (-1.27,1.5);
    \draw[gray!90] (-1.33,0.604) -- (-1.27,0.604);
    \node[gray!90] at (-1.4,1.5) {$\follower^*$};
    \node[gray!90] at (-1.4,0.604) {$\follower^*_{\xibold}$};
\end{tikzpicture}
\caption{A visualisation of the two graph points~$\zzz$ and~$\zzz'$ in the proof of Theorem~\ref{thm:F_is_strongly_semismooth}}
\label{fig:graph_points_z_and_zp}
\end{figure}

\emph{Part~\rom{1}}
Both graph points~$\zzz$ and~$\zzz'$ are lower-level optimal and so are zeros of~$\phi$ by~\eqref{eq:graph_characterisation}.
Applying the strong semismoothness of $\phi$ directly as it is written in equation~\eqref{eq:phi_semismooth_residual} gives
\begin{equation}
    \label{eq:first_eq_of_semismooth_proof}
    %
    \boldsymbol{0}_{n_y} =
    \phi(\zzz')-\phi(\zzz)
    =
    A_{\leader}\xibold+A_{\follower}\Delta\follower+E_1
    %
    \;\;
    \text{ with }
    \;\;
    %
    \|E_1\|
    \leq 
    M_{\phi}\bigl(\|\xibold\|^2+\|\Delta\follower\|^2\bigr)
    \leq 
    M_{\phi}(1+K_y^2)\|\xibold\|^2.
\end{equation}
Now premultiply the equality in~\eqref{eq:first_eq_of_semismooth_proof} by~$A_{\follower}^{\inv}$ and rearrange so that $\Delta\follower$ is the subject.
Rearrange the error bound likewise.
This gives the nonsmooth analogue of implicit differentiation between two graph points:
\begin{equation}
\label{eq:delta_y}
    %
    \Delta\follower
    =
    -A_{\follower}^{\inv}A_{\leader}\xibold-A_{\follower}^{\inv}E_1
    %
    \;\;
    \text{ with }
    \;\;
    %
    \|A_{\follower}^{\inv}E_1\|
    \leq 
    \varpi M_{\phi}(1+K_y^2)\|\xibold\|^2.
\end{equation}
% ...
Next take the first-order Taylor expansion of~$f$ at~$\zzz$ along the segment to~$\zzz'$, that is along the joint perturbation~$(\xibold,\Delta\follower)$, with the remainder written in integral form and each gradient increment bounded across both arguments by~$(\ref{ass:f})$,
\begin{equation*}
    \mathcal{F}(\hat{\leader}+\xibold)-\mathcal{F}(\hat{\leader})
    =
    \Dx{}f(\hat{\leader},\follower^*)^\top\xibold
    +
    \Dy{}f(\hat{\leader},\follower^*)^\top\Delta\follower
    +
    E_2,
\end{equation*}
with
\begin{align*}
    |E_2|
    &=
    \left|
    \int_0^1
    \begin{array}{@{}l@{}}
        \bigl[\Dx{}f(\hat{\leader}+t\xibold,\follower^*+t\Delta\follower)-\Dx{}f(\hat{\leader},\follower^*)\bigr]^\top\xibold\;+\\
        \bigl[\Dy{}f(\hat{\leader}+t\xibold,\follower^*+t\Delta\follower)-\Dy{}f(\hat{\leader},\follower^*)\bigr]^\top\Delta\follower
    \end{array}
    \;\mathrm{d}t
    \right|
    \\
    &\leq
    \int_0^1 t\Bigl[
        \bigl(\bar{L}_{f_x}\|\xibold\|+L_{f_x}\|\Delta\follower\|\bigr)\|\xibold\|
        +
        \bigl(\bar{L}_{f_y}\|\xibold\|+L_{f_y}\|\Delta\follower\|\bigr)\|\Delta\follower\|
    \Bigr]\mathrm{d}t
    \\
    &\leq
    \tfrac{1}{2}\Bigl(
        \bar{L}_{f_x} + \left(L_{f_x}+\bar{L}_{f_y}\right)K_y + L_{f_y}K_y^2
    \Bigr)\|\xibold\|^2.
\end{align*}
% ...
Finally, substitute the expression for $\Delta\follower$~\eqref{eq:delta_y} into the above, accumulate the error~$E_3\coloneqq E_2-\Dy{}f(\hat{\leader},\follower^*)^\top A_{\follower}^{\inv}E_1$ and use the bound~$\|\Dy{}f\|\leq C_{f_y}$ which gives
\begin{equation}
    \label{eq:part_i}
    %
    \mathcal{F}(\hat{\leader}+\xibold)-\mathcal{F}(\hat{\leader})
    =
    \Dx{}f(\hat{\leader},\follower^*)^\top\xibold
    -
    \Dy{}f(\hat{\leader},\follower^*)^\top A_{\follower}^{\inv}A_{\leader} \xibold
    +
    E_3
    %
    %
%
\end{equation}
with 
\[
|E_3|
    \leq
    \varpi C_{f_y}M_{\phi}(1+K_y^2)\|\xibold\|^2+|E_2|.
\]
\emph{Part~\rom{2}}
On the other side of things, $A\in \mathcal{S}(\hat{\leader}+\xibold)$ by Proposition~\ref{thm:composite_is_compatible}, so Theorem~\ref{thm:generalised_hypergradient} applies at~$\hat{\leader}+\xibold$.
Since~$A_{\follower}$ is nonsingular, the system~\eqref{eq:system_linear_equations} has the unique solution~$\vvv_{\xibold}=A_{\follower}^{-\top}\Dy{}f\bigl(\hat{\leader}+\xibold,\follower^*_{\xibold}\bigr)$, and the~$h(\hat{\leader}+\xibold,A)$ hypergradient satisfies
\begin{equation}
    \label{eq:part_ii}
    h(\hat{\leader}+\xibold,A)^\top\xibold
    =
    \Dx{} f\left(\hat{\leader} + \xibold, \follower^*_{\xibold}\right)^\top\xibold
    -
    \Dy{}f(\hat{\leader} + \xibold, \follower^*_{\xibold})^\top
    A_{\follower}^{\inv}A_{\leader}\xibold.
\end{equation}
The same matrices~$A_{\leader}$ and~$A_{\follower}^{\inv}$ appear here as in~\eqref{eq:part_i}, so the two expressions differ only through the increments~$\delta_1\coloneqq\Dx f(\hat{\leader} + \xibold, \follower^*_{\xibold})-\Dx f(\hat{\leader}, \follower^*)$ and~$\delta_2\coloneqq\Dy f(\hat{\leader} + \xibold, \follower^*_{\xibold})-\Dy f(\hat{\leader}, \follower^*)$, which satisfy~$\|\delta_1\|\leq\Lambda_{f_x}\|\xibold\|$ and~$\|\delta_2\|\leq\Lambda_{f_y}\|\xibold\|$ by~$(\ref{ass:f})$ and~$(\ref{ass:solution_map})$.

We now bring parts~\rom{1} and~\rom{2} together.
Subtracting equation~\eqref{eq:part_ii} from~\eqref{eq:part_i} gives the required inequality where~$M_\mathcal{F}$ is as defined in equation~\eqref{eq:semismooth_constant}.
\begin{equation*}
    \bigl|
    \underbrace{\mathcal{F}(\hat{\leader}+\xibold)-\mathcal{F}(\hat{\leader})}_{\text{Part~\rom{1},~\eqref{eq:part_i}}}
    -
    \underbrace{h(\hat{\leader}+\xibold,A)^\top\xibold}_{\text{Part~\rom{2},~\eqref{eq:part_ii}}}
    \bigr|
    =
    \left|E_3-\delta_1^\top\xibold+\delta_2^\top A_{\follower}^{\inv}A_{\leader}\xibold\right|
    \leq
    |E_3|+\bigl(\Lambda_{f_x}+\varpi C_{\phi_x}\Lambda_{f_y}\bigr)\|\xibold\|^2
    \leq
    M_{\mathcal{F}}\|\xibold\|^2.
    \qedhere
\end{equation*}
This concludes the proof.
\end{proof}

Thus Theorem~\ref{thm:F_is_strongly_semismooth} has provided the required descent inequality.
At iteration~$t$ of Algorithm~\ref{alg:GAID}, \gls{GAID} approximates the hypergradient~$h(\leader^t,\AaaTrue)$, where~$\AaaTrue\in\CompSub{\phi}{\graphmap}(\leader^t)$ is the composite generalised Jacobian that~$(\ref{ass:selection})$ attaches to the Jacobian~$\AaaApprox$ of line~\ref{line:A}.
We apply the theorem with base point~$\hat{\leader}=\leader^{t+1}$ and perturbation~$\xibold=\leader^t-\leader^{t+1}$, so that the displaced point is~$\leader^t$.
This gives
\begin{equation}
    \label{eq:strongly_semismooth_descent}
    \mathcal{F}(\leader^{t+1})
    \leq
    \mathcal{F}(\leader^t)
    +h(\leader^t,\AaaTrue)^\top\left(\leader^{t+1}-\leader^t\right)
    +M_{\mathcal{F}}\left\|\leader^{t+1}-\leader^t\right\|^2,
\end{equation}
which is the descent inequality~\eqref{eq:classical_descent} with~$h(\leader^t,\AaaTrue)\in\partial^{\Clarke}\mathcal{F}(\leader^t)$ in place of~$\nabla\mathcal{F}(\leader^t)$ and~$M_{\mathcal{F}}$ in place of~$L/2$.

Next we bound the error of the approximate hypergradient calculated by \gls{GAID}.
The proof uses some of the techniques of Ji et al.~\cite[Lemma~3]{Ji2021}, extended to allow for generalised Jacobians.

\begin{theorem}
\label{thm:generalised_hypergradient_approximation_error_bound}
Let~$(\ref{ass:f})$--$(\ref{ass:regular})$ and~$(\ref{ass:selection})$ hold,
let~$\hgApprox(\leader)$ be the approximation of a hypergradient calculated by \gls{GAID}, lines~\ref{line:solve_lower_level}--\ref{line:hypergradient} of Algorithm~\ref{alg:GAID}, at the upper-level iterate~$\leader^t=\leader$ with tolerances~$\epsilon_1\leq\rho$ and~$\epsilon_2$,
and let~$\AaaTrue\in\CompSub{\phi}{\graphmap}(\leader)$ be the composite generalised Jacobian that~$(\ref{ass:selection})$ attaches to the Jacobian~$\AaaApprox$ of line~\ref{line:A}.
Then~$h(\leader,\AaaTrue)\in\partial^{\Clarke}\mathcal{F}(\leader)$, and its squared distance from this approximation is upper bounded as
\begin{equation*}
    \left\|
       \hgApprox(\leader)-h(\leader,\AaaTrue)
    \right\|^2
    \;\leq\;
    \epsilon_3,
    \quad\text{so, in particular}\quad
    d\left(
       \hgApprox(\leader),
       \partial^{\Clarke}\mathcal{F}(\leader)
    \right)^2 \leq
    \epsilon_3,
\end{equation*}
where
\begin{equation*}
\epsilon_3 \coloneqq 3\left(
L_{f_x}^2
+ L_{\phi_x}^2 \varpi^2 C_{f_y}^2
+2C_{\phi_x}^2 \left(\varpi^2 L_{\phi_y} C_{f_y} + \varpi L_{f_y} \right)^2
\right)
\epsilon_1^2
+ 6 C_{\phi_x}^2 \epsilon_2^2.
\end{equation*}
\end{theorem}


\begin{proof}
% ...
Tildes~($\sim$) mark the inexact quantities computed by \gls{GAID}:
$\followerApprox$ is the approximate solution of line~\ref{line:solve_lower_level};
$\AaaApprox=\blockrow{\AaaApprox_{\leader}}{\AaaApprox_{\follower}}$ is the Jacobian of line~\ref{line:A}; and 
$\vvvApprox$ is the the approximate solution of line~\ref{line:v};
which overall return the approximation
\begin{equation}
\label{eq:tilde_element}
\hgApprox(\leader)\coloneqq \Dx f(\leader,\followerApprox)-\AaaApprox_{\leader}^\top\vvvApprox.
\end{equation}
% ...
Asterisks~($*$) mark the exact counterparts: 
$\followerTrue=y(\leader)$ is the exact lower-level optimal solution,
$\AaaTrue=[\AaaTrue_{\leader}\,\AaaTrue_{\follower}]$ is the composite generalised Jacobian that~$(\ref{ass:selection})$ attaches to~$\AaaApprox$; and 
$\vvvTrue$ solves~$\AaaTrue_{\follower}^\top\vvvTrue=\Dy{}f(\leader,\followerTrue)$ exactly.
Together these give an exact hypergradient
\begin{equation}
    \label{eq:asterisk_elemet}
    h(\leader,\AaaTrue)=\Dx f\left(\leader, \followerTrue\right) - \AaaTrue_{\leader}^\top\vvvTrue
\end{equation}
% ...
which by Proposition~\ref{thm:composite_is_compatible} and Theorem~\ref{thm:generalised_hypergradient} is an element of $\partial^{\Clarke}\mathcal{F}(\leader)$.
Let us also record all the bounds on $A$ we have by applying assumptions~$(\ref{ass:phi_semismooth})$, $(\ref{ass:regular})$ and~$(\ref{ass:selection})$ to the $\|\followerTrue-\followerApprox\|\leq\epsilon_1$ guarantee of line~\ref{line:solve_lower_level} of Algorithm~\ref{alg:GAID}:
\begin{equation}
    \label{eq:A_A_bound}
    \|\AaaTrue_{\leader}\|,\|\AaaApprox_{\leader}\|\leq C_{\phi_x},
    \quad
    \|\AaaTrue_{\follower}^{\inv}\|,\|\AaaApprox_{\follower}^{\inv}\|\leq\varpi
    \quad
    \|\AaaApprox_{\leader}-\AaaTrue_{\leader}\|\leq L_{\phi_x}\epsilon_1,
    \quad
    \text{ and }
    \quad
    \|\AaaApprox_{\follower}-\AaaTrue_{\follower}\|\leq L_{\phi_y}\epsilon_1.
\end{equation}
% ...
Now consider the squared error between~\eqref{eq:tilde_element} and~\eqref{eq:asterisk_elemet}.
Splitting the error into three terms with a Cauchy--Schwarz-like inequality~\eqref{eq:Cauchy_Schwarz_like_inequality} gives
\begin{equation*}
\left\|\hgApprox(\leader)-h(\leader,\AaaTrue)\right\|^2
\leq
3\left\|\Dx f(\leader, \followerApprox) - \Dx f(\leader, \followerTrue)\right\|^2
+3\left\|\AaaApprox_{\leader}-\AaaTrue_{\leader}\right\|^2 \|\vvvTrue\|^2
+3\left\|\AaaApprox_{\leader}\right\|^2 \|\vvvApprox - \vvvTrue\|^2 .
\end{equation*}
% ...
The first term is at most~$3L_{f_x}^2\epsilon_1^2$ by~$(\ref{ass:f})$.
We can also bound the magnitude of $\|\vvvTrue\|\leq\|\AaaTrue_{\follower}^{\inv}\|\|\Dy{}f\|\leq\varpi C_{f_y}$.
The second term is then
at most~$3L_{\phi_x}^2\epsilon_1^2\varpi^2C_{f_y}^2$ by~\eqref{eq:A_A_bound}.
For the third term, let~$\bar{\vvv}$ solve~$\AaaApprox_{\follower}^\top\bar{\vvv}=\Dy{}f(\leader,\followerApprox)$, so that~$\|\vvvApprox-\bar{\vvv}\|\leq\epsilon_2$ by line~\ref{line:v}.
With the inequality~\eqref{eq:difference_of_inverse_matrices} for the difference of inverses, and since transposition changes neither norms nor inverse norms,
\begin{align*}
\left\|\vvvApprox - \vvvTrue\right\|^2
&\leq
2\epsilon_2^2 +
2\Bigl(
\|\AaaTrue_{\follower}^{\inv}\|\,\|\AaaTrue_{\follower}-\AaaApprox_{\follower}\|\,\|\AaaApprox_{\follower}^{\inv}\|\,\|\Dy{} f(\leader,\followerTrue)\|
+
\|\AaaApprox_{\follower}^{\inv}\|\,\|\Dy{} f(\leader,\followerTrue)-\Dy{} f(\leader,\followerApprox)\|
\Bigr)^2
\\
&\leq
2 \epsilon_2^2 +
2\left(\varpi^2 L_{\phi_y} C_{f_y} + \varpi L_{f_y} \right)^2
\epsilon_1^2 .
\end{align*}
Collecting the three terms, with~$\|\AaaApprox_{\leader}\|\leq C_{\phi_x}$ applied to the third term, gives the stated~$\epsilon_3$, and we get $d(\hgApprox(\leader),\partial^{\Clarke}\mathcal{F}(\leader))\leq\|\hgApprox(\leader)-h(\leader,\AaaTrue)\|$ because~$h(\leader,\AaaTrue)\in\partial^{\Clarke}\mathcal{F}(\leader)$.
\end{proof}

The bound is linear in the two tolerances, $\|\hgApprox(\leader)-h(\leader,\AaaTrue)\|=\mathcal{O}(\epsilon_1+\epsilon_2)$, just as for the case of an unconstrained lower-level problem; see Grazzi et al.~\cite[Theorem~2.2]{Grazzi2020}.
The bound does not require the lower-level program or the linear system to be solved exactly, in contrast to~\cite{Xu_2023}.
Since~$h(\leader,\AaaTrue)\in\partial^{\Clarke}\mathcal{F}(\leader)$, the bound gives a computable certificate of approximate Clarke stationarity,
\begin{equation*}
    d\bigl(\boldsymbol{0},\partial^{\Clarke}\mathcal{F}(\leader)\bigr)
    \leq
    \|\hgApprox(\leader)\|+\sqrt{\epsilon_3}.
\end{equation*}
% ...
The strong semismoothness modulus (Theorem~\ref{thm:F_is_strongly_semismooth}) and this error bound (Theorem~\ref{thm:generalised_hypergradient_approximation_error_bound}) combine to give the convergence rate of Algorithm~\ref{alg:GAID}.

\begin{theorem}
    \label{thm:deterministic_convergence_rate}
    Under the assumptions of Theorems~\ref{thm:F_is_strongly_semismooth} and~\ref{thm:generalised_hypergradient_approximation_error_bound}, let $\left(\leader^t\right)_{t=1,\dots,T}$ be the sequence generated by Algorithm~\ref{alg:GAID} with fixed tolerances $\epsilon_1,\epsilon_2>0$ and step size $\eta\leq\frac{1}{8M_{\mathcal{F}}}$, small enough that every step stays inside the radius of~$(\ref{ass:phi_semismooth})$, that is
    \begin{equation*}
        \eta\|\hgApprox(\leader^t)\|<\delta_{\phi}(\leader^{t+1})
        \qquad\text{for each }t,
    \end{equation*}
    and suppose that the iterates remain in~$\mathcal{X}$.
    Then
    \begin{equation*}
        \min_{t=1,\dots,T}\, d\!\left(\mathbf{0},\,\partial^{\Clarke}\mathcal{F}(\leader^t)\right)^2
        \;\leq\;
        \frac{4\!\left(\mathcal{F}(\leader^1)-\mathcal{F}^*\right)}{\eta\,T}
        +\; 3\epsilon_3
        \;=\;
        \frac{32M_{\mathcal{F}}\!\left(\mathcal{F}(\leader^1)-\mathcal{F}^*\right)}{T}
        +\; 3\epsilon_3
        \quad\text{for }\eta=\tfrac{1}{8M_{\mathcal{F}}},
    \end{equation*}
    where $\mathcal{F}^*\coloneqq\inf_{\leader}\mathcal{F}(\leader)$ is assumed finite and $\epsilon_3$ is as defined in Theorem~\ref{thm:generalised_hypergradient_approximation_error_bound}.
\end{theorem}


\begin{proof}
% ...
Fix an iteration $t$ and let~$\AaaTrue$ be the composite generalised Jacobian at~$\leader^t$ that~$(\ref{ass:selection})$ attaches to the Jacobian~$\AaaApprox$ of line~\ref{line:A}, so that~$\HgTrue$ is the exact hypergradient~\eqref{eq:asterisk_elemet} of Theorem~\ref{thm:generalised_hypergradient_approximation_error_bound}.
By Theorem~\ref{thm:generalised_hypergradient} we have that $\HgTrue$ lies in~$\partial^{\Clarke}\mathcal{F}(\leader^t)$.
% ...
Theorem~\ref{thm:F_is_strongly_semismooth} bounds the semismooth remainder using the hypergradient taken at the \emph{displaced} point, so we apply it at base point~$\leader^{t+1}$ with the perturbation~$\xibold=\leader^{t}-\leader^{t+1}$ pointing back to~$\leader^t$.
The displaced point is then~$\leader^{t+1}+\xibold=\leader^{t}$, the generated hypergradient is~$\HgTrue$, and the strong semismoothness of $\mathcal{F}$~\eqref{eq:semismooth_condition} reads
\begin{equation*}
    \left|
    \mathcal{F}\left(\leader^{t}\right)-\mathcal{F}\left(\leader^{t+1}\right)
    -\HgTrue^\top(\leader^{t}-\leader^{t+1})
    \right|
    \leq
    M_{\mathcal{F}}\left\|\leader^{t+1}-\leader^{t}\right\|^2 ,
\end{equation*}
which holds provided the step satisfies~$\|\leader^{t+1}-\leader^{t}\|<\delta_{\phi}(\leader^{t+1})$, as Theorem~\ref{thm:F_is_strongly_semismooth} requires.
Rearranging gives the descent inequality~\eqref{eq:strongly_semismooth_descent}.
Consider the gradient descent iterate rule $\leader^{t+1}=\leader^{t}-\eta\hgApprox(\leader^t)$ given in line~\ref{line:update} of Algorithm~\ref{alg:GAID}. Rearrange this to form the identity
\begin{equation*}
\leader^{t+1}-\leader^{t}=
\eta\left(
- \HgTrue 
+ \HgTrue
- \HgApprox
\right).
\end{equation*}
% ...
Substitute this into the descent inequality~\eqref{eq:strongly_semismooth_descent},
denote the inner product as $\langle\cdot|\cdot\rangle{}$ for clarity,
and apply a parallelogram-like inequality~\eqref{eq:parallelogram_law_like_inequality} which gives the bound that $\mathcal{F}\left(\leader^{t+1}\right)$ is less than or equal to
\begin{align*}
&\begin{aligned}
\leq\quad
&\mathcal{F}\left(\leader^t\right)
+ \innerBig{\HgTrue}{
    \eta\left(-\HgTrue+\HgTrue-\HgApprox\right)
}\\
&\quad
+ M_{\mathcal{F}}\left\|
    \eta\left(-\HgTrue+\HgTrue-\HgApprox\right)
\right\|^2
\end{aligned}\\[2pt]
&\begin{aligned}
\leq\quad
&\mathcal{F}\left(\leader^t\right)
- \frac{\eta}{2}\|\HgTrue\|^2
+ \frac{\eta}{2}\|\HgTrue-\HgApprox\|^2\\
&\quad
+ 2M_{\mathcal{F}}\eta^2\|\HgTrue\|^2
+ 2M_{\mathcal{F}}\eta^2
  \|\HgTrue-\HgApprox\|^2.
\end{aligned}
\end{align*}
% ...
Factorise and bound~$\|\HgTrue-\HgApprox\|^2$ by~$\epsilon_3^t$, which is the bound provided by Theorem~\ref{thm:generalised_hypergradient_approximation_error_bound}, giving 
\begin{align*}
\mathcal{F}\left(\leader^{t+1}\right)
\leq\;
& \mathcal{F}\left(\leader^t\right)
- \eta\left(\frac{1}{2} - 2M_{\mathcal{F}} \eta\right)
    \left\|\HgTrue\right\|^2
+ \eta\left(\frac{1}{2} + 2M_{\mathcal{F}} \eta\right)  \epsilon_3^t.
\end{align*}
 % ...
Now summing both sides from $t=1$ to $T$ and allowing the left-hand side to telescope gives
\begin{align*}
\mathcal{F}\left(\leader^{T+1}\right) -
\mathcal{F}\left(\leader^1\right)
\leq\;
- \sum_{t=1}^{T}  \eta\left(\frac{1}{2} - 2M_{\mathcal{F}} \eta\right)
    \left\|\HgTrue\right\|^2
+ \sum_{t=1}^{T} \eta\left(\frac{1}{2} + 2M_{\mathcal{F}} \eta\right)  \epsilon_3^t,
\end{align*}
and, since $\mathcal{F}(\leader^{T+1})\geq\mathcal{F}^*$,
\begin{align*}
\sum_{t=1}^{T}  \eta\left(\frac{1}{2} - 2M_{\mathcal{F}} \eta\right)
    \left\|\HgTrue\right\|^2
\leq\;
\mathcal{F}\left(\leader^1\right) - \mathcal{F}^*
+ \sum_{t=1}^{T} \eta\left(\frac{1}{2} + 2M_{\mathcal{F}} \eta\right)  \epsilon_3^t.
\end{align*}
% ...
Since $\eta \leq \frac{1}{8M_{\mathcal{F}}}$ we have $\frac{1}{2} - 2M_{\mathcal{F}}\eta \geq \frac{1}{4}$ and $\frac{1}{2} + 2M_{\mathcal{F}}\eta \leq \frac{3}{4}$, so:
\begin{align*}
\sum_{t=1}^{T}
    \left\|\HgTrue\right\|^2
\leq\;
\frac{4}{\eta}\Big(
    \mathcal{F}\left(\leader^1\right) - \mathcal{F}^*
\Big)
+ 3\sum_{t=1}^{T} \epsilon_3^t.
\end{align*}
% ...
Since $\epsilon_3^t = \epsilon_3$ is constant (fixed tolerances $\epsilon_1,\epsilon_2$), dividing by $T$ gives
\begin{equation*}
    \frac{1}{T}\sum_{t=1}^{T}\left\|\HgTrue\right\|^2
    \;\leq\;
    \frac{4\!\left(\mathcal{F}(\leader^1)-\mathcal{F}^*\right)}{\eta\,T}
    + 3\epsilon_3,
\end{equation*}
and the choice $\eta=\frac{1}{8M_{\mathcal{F}}}$ gives the constant $32M_{\mathcal{F}}$.
Taking the minimum over $t$ on the left and recalling $\HgTrue\in\partial^{\Clarke}\mathcal{F}(\leader^t)$ so that $\|\HgTrue\|^2 \geq d(\mathbf{0},\partial^{\Clarke}\mathcal{F}(\leader^t))^2$, we obtain the stated bound.
\end{proof}

For an unconstrained, strongly convex lower-level problem, Theorem~\ref{thm:deterministic_convergence_rate} recovers the step size and the~$\mathcal{O}(1/T)$ rate of deterministic \gls{AID} gradient descent~\cite[Theorem~1]{Ji2021}, with~$M_{\mathcal{F}}$ in place of the gradient Lipschitz constant of~$\mathcal{F}$~\cite[Lemma~2.2]{Ghadimi2018}.
The term~$3\epsilon_3=\mathcal{O}(\epsilon_1^2+\epsilon_2^2)$ is the price of fixed tolerances, which Ji et al.~\cite{Ji2021} avoid by warm-starting the inner solvers.
For constrained lower-levels problems, Giovannelli et al.~\cite{Giovannelli2025} bound~$\|\nabla\mathcal{F}\|$ under strict complementarity at every parameter, which excludes the kinks of~$\mathcal{F}$; Xu and Zhu~\cite{Xu_2023} prove asymptotic convergence to the weaker Goldstein $\epsilon$\nobreakdash-stationarity with exact lower-level solutions; and Bolte et al.~\cite[Theorem~3]{Bolte2021} obtain Clarke-critical limit points only asymptotically and for almost every initialisation.
Our rate is non-asymptotic, measures Clarke stationarity of~$\mathcal{F}$ at points where it need not be differentiable, and allows inexact solves.

Section~\ref{sec:applications} verifies the assumptions of those theorems for four applications, and Subsection~\ref{sec:experiment_theory} tests the semismooth model~\eqref{eq:semismooth_condition} and the error bound of Theorem~\ref{thm:generalised_hypergradient_approximation_error_bound} numerically.

\section{Applications to machine learning}
\label{sec:applications}


In the following four subsections we present a selection of problems from machine learning by formulating them as lower-level constrained bilevel programs that we shall refer to as:
\emph{Bilevel SVM}~(\ref{sec:svm_tuning});
\emph{Bilevel Elastic Net}~(\ref{sec:elastic_tuning});
\emph{Poisoning Attack}~(\ref{sec:poisoning_attack}); and
\emph{Representation Learning}~(\ref{sec:representation_learning}).
These problems are quite different in nature and challenging in different ways. Nevertheless, they can all be tackled by the machinery we have developed in this manuscript, as this section and the computational experiments in the following one illustrate. All four are built using similar notation, so we first describe this.


The symbols~$\leader$ and~$\follower$ are reserved throughout this paper for the upper- and lower-level decision variables, so we cannot use them for the features and the labels of a data set as would normally be done in the ML literature.
Instead, we write the data matrix as~$\dataMat$ whose $i$th row consists of the feature vector~$\data_i\in\R^d$, paired with a label vector~$\targetVec$ whose $i$th entry is the individual label~$\target_i$.
To evaluate overfitting and the out-of-sample effect of hyperparameters we use a $K$\emph{-fold cross-validation} procedure.
The individual data examples are organised into $k=1,\dots,K$ possibly overlapping subsets, which leads to the training sub-matrices~$\dataMat_k$, with~$m_k$ rows, the $i$th of which consists of the features~$\data_{ki}$ with label~$\target_{ki}$.
The overbar denotes the validation sub-matrices~$\dataMatBar_k$, with~$\bar{m}_k$ rows, e.g.~$\dataBar_{ki}$ and label~$\targetBar_{ki}$.
The exact selection of these folds is left to the user who may wish to use a stratified or randomised approach.


Each lower-level program is chosen to satisfy~\gls{LICQ} and either strong convexity or Robinson's strong regularity~\cite{Robinson1980} so that it has a single unique minimum and a unique multiplier vector.
For each application we construct a stationarity function~$\phi$ in different ways according to the geometry of the constraints.
For two of the applications this allows  us to avoid Lagrange multipliers but for the other two $\follower$ is taken to mean the primal-dual solution.
In all four cases~$\phi$ is piecewise smooth, with pieces~$\phi^J$ indexed by a vector~$J$ as in Subsection~\ref{sec:piecewise}.
% ...
The aim of each subsection is to build up to a proposition which establishes three things:
\begin{enumerate}[label=(\roman*),leftmargin=2\parindent]
\itemsep0em
\item The zeros of~$\phi(\leader, \follower)$ are exactly the lower-level solutions and are unique for each $\leader$.
\item All of the pieces $\phi^J$ are smooth, with bounded derivatives on a tube about the graph.
\item The Jacobian~$\Dy{}\phi^J$ of every active piece is nonsingular, with the inverse bounded by a constant~$\varpi$.
\end{enumerate}
These are exactly the requirements of Proposition~\ref{thm:piecewise_smooth} and so give us Assumptions~%
$(\ref{ass:solution_map})$,
$(\ref{ass:phi_semismooth})$,
$(\ref{ass:regular})$ and
$(\ref{ass:selection})$
on every bounded convex~$\mathcal{X}$, and~$(\ref{ass:nondegeneracy})$ as soon as the parameters at which the lower-level is strictly complementary are dense.
The table below summarises the key information about the four programs.
% ...
\begin{center}
\small
\begin{tabular}{lccccccc}
\toprule
& Program
& $n_x$
& $n_y$
& $\mathcal{Y}(\leader)$
& $\phi$
& Nonsmooth
& $\varpi$ degrades as
\\
\midrule
\ref{sec:svm_tuning}
& \eqref{eq:svm_bilevel}
& $2$
& $\sum_k(m_k+1)$
& Box + hyperplane
&\eqref{eq:svm_phi}
& projection
& $\gamma\searrow0$
\\
\ref{sec:elastic_tuning}
& \eqref{eq:elastic_bilevel}
& $d+1$
& $2dK$
& Orthant
& \eqref{eq:elastic_phi}
& $\min$
& $\varrho\searrow0$
\\
\ref{sec:poisoning_attack}
& \eqref{eq:poison_bilevel}
& $md$
& $d+1$
& Ball
& \eqref{eq:poison_phi}
& \gls{KKT}
& never
\\
\ref{sec:representation_learning}
& \eqref{eq:representation_bilevel}
& $n_x$
& $K(r+1)$
& Simplex
& \eqref{eq:representation_phi}
& $\min$
& $\varrho\searrow0$
\\
\bottomrule
\end{tabular}
\end{center}

In three of the four applications (\ref{sec:svm_tuning}, \ref{sec:elastic_tuning}, and~\ref{sec:representation_learning}) the $K$ folds are decoupled.
This means that~$\phi$ is block diagonal~$\phi=\diag(\phi_1, \dots, \phi_K)$ and instead of solving one large linear system~\eqref{eq:system_linear_equations} we solve $K$ smaller systems, one per fold.
For this reason the constants of Proposition~\ref{thm:piecewise_smooth} are per fold (e.g.\ $\varpi_1, \dots, \varpi_K$), but this is not a problem as the constant for the whole program is simply the maximum of its values over the folds (e.g.\ $\varpi=\max_k\varpi_k$).
\subsection{Support vector machine hyperparameter tuning}
\label{sec:svm_tuning}


The dual formulation of the \emph{Support Vector Machine}~\eqref{eq:svm} was introduced by Boser et al.~\cite[page 146]{Boser1992}, for separable data, and extended to the soft-margin case, in which the dual variables are bounded above by~$C$, by Cortes and Vapnik~\cite{Cortes1995}.
This will become the lower-level of our formulation.
We define it here for training fold~$k$ and hyperparameters~$C>0$, $\gamma>0$, as the following quadratic program
\begin{equation}
\label{eq:svm}
\tag{SVM$_{k,C,\gamma}$}
\begin{aligned}
\minimise_{\abluebold{_k}\in\R^{m_k}}\quad
    &g_k\left(\gamma,\abluebold{_k}\right)\coloneqq\tfrac{1}{2}\abluebold{_k}^\top Q_k(\gamma)\abluebold{_k}
    - \boldsymbol{1}^\top\abluebold{_k}\\
\subjectto \quad
    & \boldsymbol{0}\leq \abluebold{_k}\leq C\boldsymbol{1},
    \qquad
    \targetVec_k^\top\abluebold{_k} = 0,
\end{aligned}
\end{equation}
% ...
where~$Q_k(\gamma)_{ij}\coloneqq \target_{ki}\target_{kj}\exp\left(-\gamma\|\data_{ki}-\data_{kj}\|^2\right)$ is the label-weighted Gaussian kernel matrix and~$\target_{ki}\in\{+1,-1\}$ are the class labels.
% ...
We shall make two assumptions on every fold of data throughout this subsection.
First, that the matrix~$Q_k(\gamma)$ is positive definite and second, that at the optimal solution $\abluebold{_k^*}$, at least one dual variable is free:
\begin{align}
    \label{eq:svm_assumption}
    &Q_k(\gamma)\succ0,&
    &\exists i\in\{1,\dots,m_k\}:\; 0<\ablue{_{ki}^*}<C.&
\end{align}
These assumptions are very mild.
The first holds so long as the training points of the fold are distinct~\cite{Ward2025}.
The second holds consistently for all $C$ above a threshold that depends on~$\gamma$ and the data~\cite{KeerthiLin2003asymptotic}.
Importantly they ensure that \eqref{eq:svm} satisfies \gls{LICQ}, is strongly convex and so has a unique global minimiser~\cite{Ward2025}.

The upper-level will seek to choose optimal hyperparameters~$C$ and~$\gamma$ over the validation data.
To ensure the upper-level feasible set is open, as Algorithm~\ref{alg:GAID} requires, and as is often done in practice, we optimise the two hyperparameters on a logarithmic scale.
Let~$n_x=2$ and~$\leader\in\mathcal{X}=\R^{2}$ and set
\begin{equation}
    \label{eq:svm_reparameterisation}
    C(\leader)\coloneqq e^{x_1},
    \qquad
    \gamma(\leader)\coloneqq e^{x_2}.
\end{equation}
% ...
The lower-level feasible set, for each fold $k$, is a box intersected with a single hyperplane,
\begin{equation*}
    \mathcal{Y}_k(\leader)
    \coloneqq
    \left\{
        \abluebold{}\in\R^{m_k}:\;
        \boldsymbol{0}\leq\abluebold{}\leq C(\leader)\boldsymbol{1},
        \;\;\targetVec_k^\top\abluebold{}=0
    \right\}.
\end{equation*}
This is non-empty, convex and compact, and depends on~$\leader$.

The gradient of the objective is $\nabla_{\abluebold{}}{}g_k(\leader,\abluebold{_k})=Q_k(\gamma) \abluebold{_k}-\boldsymbol{1}$.
The projection onto the box~$[0,C]^{m_k}$, denoted~$P_{[0,C]}$, is available in closed form, so the~$2m_k$ multipliers of the bounds can be eliminated as in Remark~\ref{remark:natural_residual}, and only the multiplier~$\muu{_k}\in\R$ of the hyperplane is kept.
If we collect the lower-level variables of the fold as~$\follower_k\coloneqq\bigl(\abluebold{_k},\muu{_k}\bigr)\in\R^{m_k+1}$, then we can write the \emph{stationarity function} in the form of~\eqref{eq:natural_residual} as
\begin{equation}
\label{eq:svm_phi}
\tag{$\phi_{\text{SVM}}$}
    \phi_k(\leader,\follower_k)
    \coloneqq
    \begin{pmatrix}
        \abluebold{_k}-P_{[0,C]}\bigl(\abluebold{_k}-\nabla_{\abluebold{}}{}g_k(\leader,\abluebold{_k})-\muu{_k}\targetVec_k\bigr)\\[3pt]
        \targetVec_k^\top\abluebold{_k}
    \end{pmatrix}
    \in\R^{m_k+1}.
\end{equation}
% ...
Stacking the~$K$ folds as~$\follower=(\follower_1,\dots,\follower_K)$ gives~$n_y=\sum_{k}\left(m_k+1\right)$.

Let ${}y_k(\leader)\coloneqq\bigl(\abluebold{_k^*}(\leader),\muu{_k^*}(\leader)\bigr)$ be the map sending a pair of hyperparameters to the optimal solution of~\eqref{eq:svm}.
The multiplier $\muu{_k^*}$ is the bias of the fitted classifier.
The upper-level prediction for example~$i$ of validation fold~$k$ is
\begin{equation*}
    s_{ki}(\leader,\follower_k)
    \coloneqq
    \sum_{j=1}^{m_k}\target_{kj}\ablue{_{kj}}\exp\left(-\gamma\left\|\dataBar_{ki}-\data_{kj}\right\|^2\right)
    +\muu{_k}.
\end{equation*}
The \emph{Bilevel SVM}~\eqref{eq:svm_bilevel} chooses the hyperparameters so as to minimise the average validation loss over the~$K$ folds,
\begin{equation}
\label{eq:svm_bilevel}
\tag{BSVM}
\begin{aligned}
\minimise_{\leader\in\R^2}\quad
    &f\left(\leader,\follower\right)\coloneqq
    \sum_{k=1}^{K}\frac{1}{\bar{m}_k}\sum_{i=1}^{\bar{m}_k}
    \loss\bigl(\targetBar_{ki}\,s_{ki}(\leader,\follower_k)\bigr)\\
\subjectto \quad
    & \follower_k={}y_k(\leader)\ \text{ for } k=1,\dots,K,
\end{aligned}
\end{equation}
where the~$\loss$ is any twice continuously differentiable, non-increasing margin loss with bounded derivative.
For example, in Section~\ref{sec:numerical_experiments} we take the logistic loss~$\loss(t)=\log(1+e^{-t})$.

In the following proposition we shall exploit the piecewise smooth nature of~$\phi_k$.
To describe its pieces, write~$\tau_{ki}\coloneqq\ablue{_{ki}}-\bigl(Q_k(\gamma)\abluebold{_k}-\boldsymbol{1}+\muu{_k}\targetVec_k\bigr)_i$ for the~$i$\nobreakdash-th argument of the projection in~\eqref{eq:svm_phi}, and let~$J\in\{1,2,3\}^{m_k}$ be the vector indexing the pieces, as in Subsection~\ref{sec:piecewise}.
For each index~$i\in\{1,\dots,m_k\}$ the entry~$J_i$ selects the lower bound of the box ($J_i=1$), no projection ($J_i=2$) or the upper bound of the box ($J_i=3$), so there are~$3^{m_k}$ pieces.
Each vector~$J$ then defines the piece
\begin{equation}
\label{eq:svm_pieces}
    \phi^J_k(\leader,\follower_k)_i
    \coloneqq
    \begin{cases}
        \ablue{_{ki}} &
        \text{if } J_i=1
        \quad (\text{i.e. }\tau_{ki}\leq0),
        \\
        \bigl(Q_k(\gamma)\abluebold{_k}-\boldsymbol{1}+\muu{_k}\targetVec_k\bigr)_i &
        \text{if } J_i=2
        \quad (\text{i.e. }0\leq\tau_{ki}\leq{}C),
        \\
        \ablue{_{ki}}-C &
        \text{if } J_i=3
        \quad (\text{i.e. }\tau_{ki}\geq C),
        \\
        \targetVec_k^\top\abluebold{_k} &
        \text{if } i=m_k+1.
    \end{cases}
\end{equation}
By construction, at least one piece~$J$ is always active at~$(\leader,\follower_k)$, that is~$\phi_k(\leader,\follower_k)=\phi^J_k(\leader,\follower_k)$.
If~$s$ indices have~$\tau_{ki}=0$ or~$\tau_{ki}=C$, then up to~$2^s$ pieces are active, and every element of~$\partial^\Bouligand\phi_k$ is the Jacobian of one of them.

\begin{proposition}
\label{thm:svm}
Fix~$k$ and~$\leader\in\mathcal{X}$, write~$C\coloneqq C(\leader)$ and~$\gamma\coloneqq\gamma(\leader)$, and assume~\eqref{eq:svm_assumption}.
Then
\begin{enumerate}[label=(\roman*),leftmargin=2\parindent]
\itemsep0em
    % ...
    \item \label{item:svm_unique}
    $\phi_k\bigl(\leader,(\abluebold{_k^*},\muu{_k^*})\bigr)=\boldsymbol{0}$ if and only if~$\abluebold{_k^*}$ is the global minimiser of~\eqref{eq:svm} and~$\muu{_k^*}$ is the multiplier of its equality constraint, and both are unique.
    % ...
    \item \label{item:svm_semismooth}
    Every piece~$\phi^J_k$ is~$C^\infty$ in~$(\leader,\follower_k)$ and affine in~$\follower_k$, so that~$L_{\phi_y}=0$ in Proposition~\ref{thm:piecewise_smooth}, and on a tube of radius~$\rho$ about the graph its derivative~$\Dx{}\phi^J_k$ is bounded and Lipschitz, uniformly on every bounded~$\mathcal{X}$.
    % ...
    \item \label{item:svm_regular}
    For every active piece~$J$, the Jacobian~$\Dy{}\phi^J_k(\leader,\follower_k)$ is nonsingular at every~$\follower_k$, with~$\left\|\Dy{}\phi^J_k(\leader,\follower_k)^\inv\right\|\leq\varpi_k$ for a constant~$\varpi_k$ that depends only on the smallest eigenvalue of the kernel matrix~$\lambda_{\min}\bigl(Q_k(\gamma)\bigr)$, $\left\|Q_k(\gamma)\right\|_2$ and~$m_k$.
\end{enumerate}
\end{proposition}

The constants are derived in Proposition~\ref{thm:svm_constants} of the additional material.
The bound~$\varpi_k$ degrades as~$\lambda_{\min}\bigl(Q_k(\gamma)\bigr)\searrow0$.
For a Gaussian kernel this happens as~$\gamma\searrow0$, when every pair of points looks alike and the kernel matrix approaches the rank-one matrix~$\targetVec_k\targetVec_k^\top$.
On a bounded~$\mathcal{X}$, however, $\gamma(\leader)=e^{x_2}$ stays in a subinterval of~$(0,\infty)$, so~$\varpi_k$ is uniformly bounded.

\subsection{Elastic net hyperparameter tuning}
\label{sec:elastic_tuning}

The elastic net~\cite{Zou2005} aims to learn weights~$\boldsymbol{\beta}$ that form a linear model over a loss function that penalises both the $\ell_1$ and $\ell_2$ norms of the weights as well as the empirical error.
We write the program for training fold~$k$ with hyperparameters~$\boldsymbol{\lambda}\in\R^d_{>0}$ and $\varrho>0$ as follows:
\begin{equation}
\label{eq:elastic_net}
\tag{EN$_{k,\boldsymbol{\lambda},\varrho}$}
    \minimise_{\boldsymbol{\beta}\in\R^{d}}\quad
    \tfrac{1}{2}\left\|\dataMat_k\boldsymbol{\beta}-\targetVec_k\right\|_2^2
    +\sum_{j=1}^{d}\lambda_j\left|\beta_j\right|
    +\tfrac{\varrho}{2}\left\|\boldsymbol{\beta}\right\|_2^2 .
\end{equation}
% ...
Traditionally, all~$d$ coordinates of~$\boldsymbol{\lambda}$ are set equal to a single scalar.
This allows them to be selected by grid search, which would otherwise be computationally infeasible.
However, our gradient-based method allows us to keep one hyperparameter per coordinate.
Three prominent papers in the literature test implicit methods on a bilevel elastic net formulation: Pedregosa~\cite{Pedregosa2016} considers smooth $\ell_2$-regularisation, Bertrand et al.~\cite{Bertrand2020} the Lasso and weighted Lasso, and Grazzi et al.~\cite{Grazzi2024} the elastic net with a single pair of scalar hyperparameters. 
Each of these works treats the lower-level as an unconstrained problem. In contrast, we reformulate it as a smooth, constrained problem, which lets us keep a separate $\ell_1$ hyperparameter for every coordinate and so tune $d+1$ hyperparameters rather than one or two.

To do so, we remove the non-differentiable $\ell_1$ norm $|\beta_j|$ in the usual way, by splitting the coefficient vector into its positive and negative parts.
Writing~$E\coloneqq\left[\,I_d\;\; -I_d\,\right]\in\R^{d\times2d}$, the lower-level variables will be~$\follower\coloneqq(\boldsymbol{\beta}^{+};\boldsymbol{\beta}^{-})\in\R^{2d}$, with~$\boldsymbol{\beta}=E\follower=\boldsymbol{\beta}^{+}-\boldsymbol{\beta}^{-}$.
The penalty term~$\sum_j\lambda_j|\beta_j|$ is now the linear function~$\boldsymbol{\varlambda}^\top\follower$ with~$\boldsymbol{\varlambda}\coloneqq(\boldsymbol{\lambda};\boldsymbol{\lambda})\in\R^{2d}$.
The nonsmooth program has been reformulated into a smooth problem by adding~$2d$ constraints~$\follower\geq\boldsymbol{0}$.

To ensure the upper-level feasible set is open, as Algorithm~\ref{alg:GAID} requires, we optimise the penalties on a logarithmic scale, taking~$\leader\in\mathcal{X}=\R^{d+1}$ and
\begin{equation}
    \label{eq:elastic_reparameterisation}
    \lambda_j(\leader)\coloneqq e^{x_j}\ \text{ for }j=1,\dots,d,
    \qquad
    \varrho(\leader)\coloneqq e^{x_{d+1}}.
\end{equation}
The lower-level objective and feasible set for fold~$k$ are then
\begin{equation}
    \label{eq:elastic_lower_level}
    g_k(\leader,\follower)
    \coloneqq
    \tfrac{1}{2}\left\|\dataMat_kE\follower-\targetVec_k\right\|_2^2
    +\tfrac{\varrho(\leader)}{2}\left\|E\follower\right\|_2^2
    +\boldsymbol{\varlambda}(\leader)^\top\follower,
    \qquad
    \mathcal{Y}=\R^{2d}_{\geq0}.
\end{equation}

The upper-level program seeks to choose the best hyperparameters that minimise the loss over the validation folds.
Stacking the~$K$ folds as~$\follower=(\follower_1,\dots,\follower_K)$, the \emph{Bilevel Elastic Net}~\eqref{eq:elastic_bilevel} is
\begin{equation}
\label{eq:elastic_bilevel}
\tag{BEN}
\begin{aligned}
\minimise_{\leader\in\R^{d+1}}\quad
    & f\left(\leader,\follower\right)
    \coloneqq
    \sum_{k=1}^{K}\frac{1}{2\bar{m}_k}
    \left\|\dataMatBar_kE\follower_k-\targetVecBar_k\right\|_2^2\\
\subjectto\quad
    & \follower_k\in
    \argmin_{\follower'\geq\boldsymbol{0}}\ g_k(\leader,\follower')
    \quad\text{ for }k=1,\dots,K.
\end{aligned}
\end{equation}
Note that~$\Dx{}f\equiv\boldsymbol{0}$ because the upper-level variables only effect the validation loss indirectly through the optimal coefficients, so the hypergradient is simply computed as~$-A_{\leader}^\top\vvv$; see~\eqref{eq:hypergradient}.

The feasible set is the non-negative orthant, so no multiplier is needed and the natural residual~\eqref{eq:natural_residual} is the componentwise minimum
\begin{equation}
\label{eq:elastic_phi}
\tag{$\phi_{\text{EN}}$}
    \phi_k(\leader,\follower_k)
    \coloneqq
    \min\left\{\follower_k,\,\Dy{}g_k(\leader,\follower_k)\right\}
    \in\R^{2d},
\end{equation}
whose pieces are indexed by the vectors~$J\in\{1,2\}^{2d}$, with~$J_i=1$ taking the branch~$y_{ki}$ and~$J_i=2$ the gradient branch.

\begin{proposition}
\label{thm:elastic}
Fix~$k$ and let~$\lambda_j(\leader)>0$ for all~$j$ and~$\varrho(\leader)>0$.
Then
\begin{enumerate}[label=(\roman*),leftmargin=2\parindent]
\itemsep0em
    % ...
    \item%
    \label{item:elastic_unique}%
    The lower-level of~\eqref{eq:elastic_bilevel} has the unique solution~$\follower_k=\bigl((\hat{\boldsymbol{\beta}}_k)_+;(-\hat{\boldsymbol{\beta}}_k)_+\bigr)$, where~$\hat{\boldsymbol{\beta}}_k$ is the unique solution of~\eqref{eq:elastic_net}, and~$\phi_k(\leader,\follower_k)=\boldsymbol{0}$ characterises it.
    % ...
    \item%
    \label{item:elastic_semismooth}%
    Every piece of~$\phi_k$ is~$C^\infty$ in~$(\leader,\follower_k)$ and affine in~$\follower_k$, so that~$L_{\phi_y}=0$ in Proposition~\ref{thm:piecewise_smooth}, and on a tube of radius~$\rho$ about the graph its derivative~$\Dx{}\phi^J_k$ is bounded and Lipschitz, uniformly on every bounded~$\mathcal{X}$.
    % ...
    \item%
    \label{item:elastic_regular}%
    For every piece~$J$ active at the graph point, the Jacobian~$\Dy{}\phi^J_k(\leader,\follower_k)$ is nonsingular at every~$\follower_k$, with~$\left\|\Dy{}\phi^J_k(\leader,\follower_k)^\inv\right\|\leq\varpi_k$ for a constant~$\varpi_k$ that depends only on~$\left\|\dataMat_k\right\|_2$ and~$\varrho(\leader)$.
\end{enumerate}
\end{proposition}

The constants are given in Proposition~\ref{thm:elastic_constants} of the additional material.
The bound~$\varpi_k$ degrades as~$\varrho\searrow0$.
This is expected, since at~$\varrho=0$ the estimator is the Lasso, for which the invertibility condition that implicit differentiation requires is well known to need additional assumptions; see for example Bertrand et al.~\cite[Subsection~3.1]{Bertrand2020}.

\subsection{Poisoning attack}
\label{sec:poisoning_attack}

\emph{Data poisoning} describes maliciously perturbing the training data to cause the model to learn the wrong distribution~\citep{Biggio2012,Mei2015,MunozGonzalez2017}.
The perturbation should be within a small budget so that it is unidentifiable but maximise the model's empirical loss on held-out validation data.
This forms a bilevel optimisation problem where the attacker goes first and chooses the perturbation and the learner responds by solving its training problem on the corrupted data.

We chose this as a good companion to the previous subsections, because in Subsections~\ref{sec:svm_tuning} and~\ref{sec:elastic_tuning} there was only a small number of upper-level variables (hyperparameters) and a large number of lower-level variables (model weights);
whereas here there are many upper-level ($md$, one perturbation coordinate per training feature) and very few lower-level variables (just $d$ weights).
No zeroth-order or grid-based method can cope with this dimension, so a first-order method is essential.

For this application, there is only a single fold, so we drop the index~$k$.
Let~$\left(\data_i,\target_i\right)_{i=1}^{m}$ be the clean training set,
and let~$\left(\dataBar_i,\targetBar_i\right)_{i=1}^{\bar{m}}$ be the clean validation set, with class labels~$\target_i,\targetBar_i\in\{-1,+1\}$.
When the feature vector is poisoned by $\leader$ we denote it~$\data^{\text{P}}_i(\leader)$.
The learner will fit a regularised logistic regression with the constraint that the squared $\ell_2$ norm of its weight vector must not exceed a cap $R>0$.
This is a natural defence against data poisoning as the cap bounds the Lipschitz constant of the fitted classifier and hence the leverage that any single training point can exert.
For~$\varrho>0$, the learner (follower) solves
\begin{equation}
\label{eq:poison_capped_logistic}
\tag{CLR$_{\leader}$}
\begin{aligned}
\minimise_{\boldsymbol{w}\in\R^{d}}\quad
    & g(\leader,\boldsymbol{w})\coloneqq
    \frac{1}{m}\sum_{i=1}^{m}
    \loss\Bigl(\target_i\,\boldsymbol{w}^\top\data^{\text{P}}_i(\leader)\Bigr)
    +\frac{\varrho}{2}\left\|\boldsymbol{w}\right\|_2^2\\
\subjectto\quad
    & u(\boldsymbol{w})\coloneqq R-\left\|\boldsymbol{w}\right\|_2^2\geq0,
\end{aligned}
\end{equation}
where~$\loss(t)\coloneqq\log(1+e^{-t})$ is the logistic loss.

To keep the attack small, we bound each perturbation by~$\epsilon$ in the~$\infty$\nobreakdash-norm.
Rather than impose this as an upper-level constraint, which Algorithm~\ref{alg:GAID} would have to project onto, we use a standard trick from the adversarial literature~\citep{Carlini2017}.
For upper-level decision variable~$\leader=(\leader_1,\dots,\leader_m)\in\mathcal{X}=\R^{md}$ indexed by data example $i$, define the perturbed training feature vector
\begin{equation*}
    \data^{\text{P}}_i(\leader)\coloneqq\data_i+\epsilon\tanh\left(\leader_i\right),
    \qquad i=1,\dots,m,
\end{equation*}
so the perturbation satisfies~$\|\epsilon\tanh\left(\leader_i\right)\|_\infty<\epsilon$ automatically and~$\mathcal{X}$ is open.
The attacker maximises the learner's validation loss, which gives the \emph{Bilevel Poisoning Attack}~\eqref{eq:poison_bilevel}
\begin{equation}
\label{eq:poison_bilevel}
\tag{BPA}
\begin{aligned}
\minimise_{\leader\in\R^{md}}\quad
    & f\left(\leader,\follower\right)\coloneqq
    -\frac{1}{\bar{m}}\sum_{i=1}^{\bar{m}}
    \loss\Bigl(\targetBar_i\,\boldsymbol{w}^\top\dataBar_i\Bigr)\\
\subjectto\quad
    & \follower=\left(\boldsymbol{w},\lambda\right)\text{ solves }\eqref{eq:poison_capped_logistic}\text{ together with its multiplier.}
\end{aligned}
\end{equation}
Since the validation data is not affected by the poison, $\Dx{}f\equiv\boldsymbol{0}$ and the hypergradient is simply~$-A_{\leader}^\top\vvv$; cf.~\eqref{eq:hypergradient}.
% ...
There is a single inequality constraint and no equality constraint, so~\eqref{eq:kkt_stationarity_function} with~$\pi=\pi_{\min}$ gives the system of dimension~$n_y=d+1$ in the variable~$\follower=(\boldsymbol{w},\lambda)$,
\begin{equation}
\label{eq:poison_phi}
\tag{$\phi_{\text{PA}}$}
    \phi(\leader,\follower)
    \coloneqq
    \begin{pmatrix}
        -\nabla_{\boldsymbol{w}}g(\leader,\boldsymbol{w})-2\lambda\boldsymbol{w}\\[2pt]
        \min\left\{\lambda,\;R-\left\|\boldsymbol{w}\right\|_2^2\right\}
    \end{pmatrix}.
\end{equation}
Its two pieces~$J\in\{1,2\}$ take the branch~$\lambda$ or $R-\|\boldsymbol{w}\|_2^2$ of the minimum respectively.
The derivative required in line~\ref{line:automatic_differentiation} of Algorithm~\ref{alg:GAID} is available in closed form,~\eqref{eq:poison_Dx_phi} of the additional material, and for each training point it is a rank-one update of a scaled identity.
The product with~$\vvv$ costs only~$\mathcal{O}(d)$ per training point, and the whole vector-Jacobian product therefore costs~$\mathcal{O}(md)$, one pass over the training set.

\begin{proposition}
\label{thm:poison}
Let~$\varrho>0$ and~$R>0$.
Then for every~$\leader\in\R^{md}$, it holds that:
\begin{enumerate}[label=(\roman*),leftmargin=2\parindent]
\itemsep0em
    % ...
    \item \label{item:poison_unique}
    The lower-level of~\eqref{eq:poison_bilevel} satisfies Slater's condition,~\gls{LICQ} and the~\gls{SSOSC}, with~$\nabla^2_{\boldsymbol{w}\boldsymbol{w}}\mathcal{L}\succeq\varrho I_d$ at every~\gls{KKT} point; its solution~$(\boldsymbol{w},\lambda)$ is unique, and~$\phi(\leader,\follower)=\boldsymbol{0}$ characterises it.
    % ...
    \item \label{item:poison_smooth}
    Both pieces of~$\phi$ are~$C^\infty$ in~$(\leader,\follower)$, and on a tube of radius~$\rho$ about the graph the derivative~$\Dx{}\phi^J$ of either piece is bounded uniformly in~$\leader$.
    % ...
    \item \label{item:poison_regular}
    The hypotheses of Proposition~\ref{thm:piecewise_smooth} hold on~$\mathcal{X}=\R^{md}$ for some~$\rho>0$ and~$\varpi<\infty$, so that the assumptions~$(\ref{ass:f})$--$(\ref{ass:regular})$ and~$(\ref{ass:selection})$ are satisfied at every parameter; and the parameters at which strict complementarity fails, those with~$\lambda=0$ and~$\|\boldsymbol{w}\|_2^2=R$, form a Lebesgue measure zero set with dense complement, so that~$(\ref{ass:nondegeneracy})$ holds.
\end{enumerate}
\end{proposition}

The two qualifications, \gls{LICQ} and \gls{SSOSC}, that Proposition~\ref{thm:kkt_stationarity_admissible} asks for hold for free at every parameter, for every data set, with no assumption on the design.
Strict complementarity only fails on the set of attacks for which the learner's weight vector sits exactly on the cap with a vanishing multiplier.
This is a Lebesgue-null set, and on it both pieces of the $\min$ operator are active, each with a nonsingular Jacobian.
The attack is therefore a bilevel program for which all of our hypotheses can be verified. Because of the cap, its lower-level is not covered by any previous AID convergence analysis, but it is covered by ours.

\subsection{Representation learning}
\label{sec:representation_learning}

The core idea of this fourth model is to allow a deep neural network to utilise classical machine learning tools, such as ridge regression, as the final layer (head) of its structure.
This has been shown to be effective on datasets with few examples~\cite{Bertinetto2019}.
The neural network sits in the upper-level of the bilevel formulation, learning a feature encoding.
This is sometimes called a feature network or representation network.
The lower-level learns $K$ ridge regression heads, each of which takes as input the features produced by the single representation network shared across tasks and learned at the upper-level.
This application is well established (see e.g.~\cite{Lee2019,Amos2017optnet}), 
but prior work assumes unconstrained heads. Here we allow the head to be constrained, so that structural properties, such as simplex constraints, can be built directly into the lower-level problem.

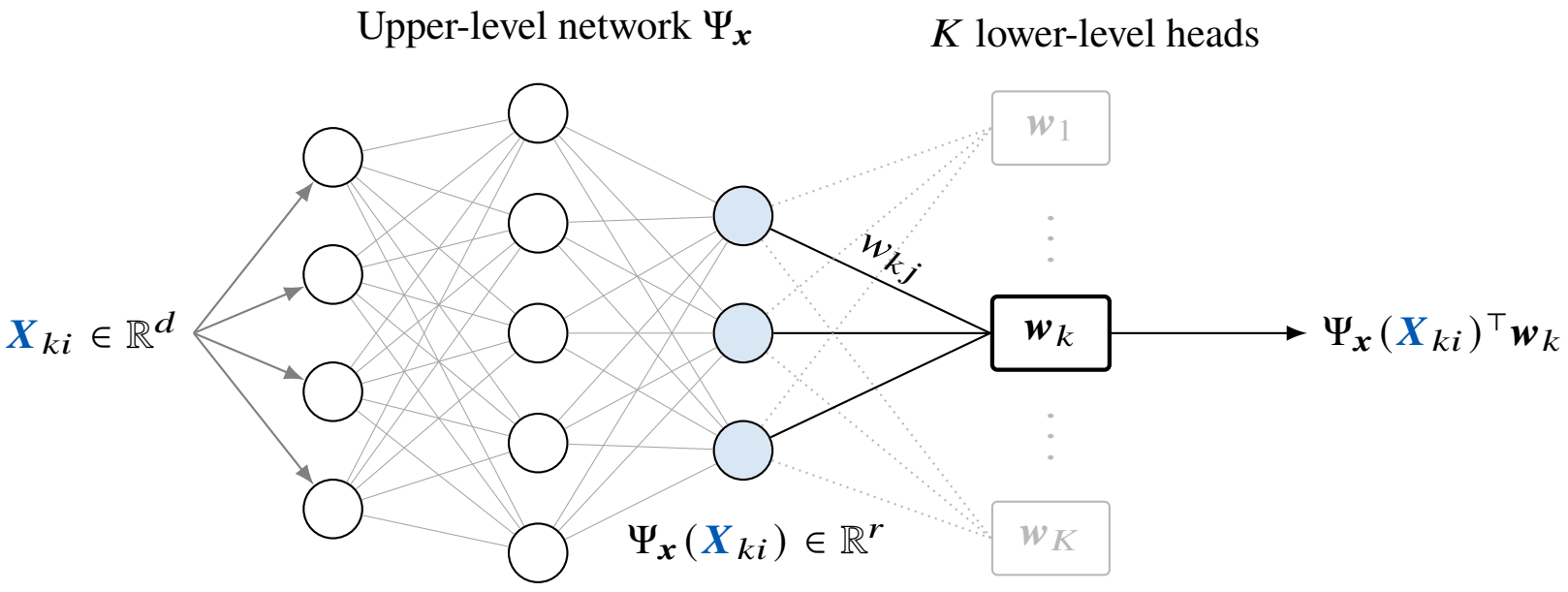
\begin{figure}[t]
\centering
\colorlet{cOff}{gray!55}
\begin{tikzpicture}[
    >=latex,
    every node/.style={font=\footnotesize},
    neuron/.style={circle,draw,inner sep=0pt,minimum size=4mm,fill=white},
    feature/.style={neuron,fill=colour_data!15},
    head/.style={rectangle,rounded corners=1pt,draw,inner sep=2pt,minimum width=8mm,minimum height=5mm,fill=white},
]
    \node[anchor=south,align=center] at (3.125,1.85)
        {Upper-level network~$\Psi_{\leader}$};
    \node[anchor=south,align=center] at (6.8,1.85)
        {$K$ lower-level heads};
    \foreach \i/\y in {1/1.2,2/0.4,3/-0.4,4/-1.2}
        \node[neuron] (a\i) at (1.6,\y) {};
    \foreach \i/\y in {1/1.5,2/0.75,3/0,4/-0.75,5/-1.5}
        \node[neuron] (b\i) at (3.0,\y) {};
    \foreach \j/\y in {1/0.8,2/0,3/-0.8}
        \node[feature] (f\j) at (4.4,\y) {};
    \foreach \i in {1,...,4}
        \foreach \l in {1,...,5}
            \draw[gray!70,very thin] (a\i) -- (b\l);
    \foreach \l in {1,...,5}
        \foreach \j in {1,2,3}
            \draw[gray!70,very thin] (b\l) -- (f\j);
    \node[anchor=east] (in) at (0.65,0) {$\data_{ki}\in\R^{d}$};
    \foreach \i in {1,...,4}
        \draw[->,gray] (in.east) -- (a\i);
    \node[anchor=north,align=center] at (4.5,-1.2)
        {$\Psi_{\leader}(\data_{ki})\in\R^{r}$};
    \node[head,draw=cOff,text=cOff] (h1) at (6.5,1.4)  {$\boldsymbol{w}_1$};
    \node[text=cOff]                     at (6.5,0.75) {$\vdots$};
    \node[head,thick]               (hk) at (6.5,0)    {$\boldsymbol{w}_k$};
    \node[text=cOff]                     at (6.5,-0.6) {$\vdots$};
    \node[head,draw=cOff,text=cOff] (hK) at (6.5,-1.4) {$\boldsymbol{w}_K$};
    \foreach \j in {1,2,3} {
        \draw[cOff,densely dotted] (f\j) -- (h1.west);
        \draw[cOff,densely dotted] (f\j) -- (hK.west);
        \draw (f\j) -- (hk.west);
    }
    \path (f1) -- (hk.west) node[midway,above,sloped,inner sep=1pt] {$w_{kj}$};
    \draw[->] (hk.east) -- (8.25,0)
        node[anchor=west,align=left]
        {$\Psi_{\leader}(\data_{ki})^\top\boldsymbol{w}_k$};
\end{tikzpicture}
\caption{The model of Subsection~\ref{sec:representation_learning} where the upper-level network~$\Psi_{\leader}$ encodes the data, and the~$K$ lower-level heads~$\boldsymbol{w}_k$ make the regression predictions}
\label{fig:representation_network}
\end{figure}

Let~$\Psi_{\leader}:\R^{d}\rightarrow\R^{r}$ be a representation network with parameters $\leader\in\R^{n_x}$ and smooth activations. 
Given a data example $\data_{ki}$ the network outputs the encoding $\Psi_{\leader}\left(\data_{ki}\right)$.
We now write the new data matrices after passing the original training~$\dataMat_k$ and validation~$\dataMatBar_k$ data matrices through the encoding $\Psi$.
We write these as a function of the upper-level network parameters $\leader$ to make the derivative notation neater.
\begin{align*}
    &\text{Training fold }k\text{ encoding}&
    &\text{Validation fold }k\text{ encoding}
    \\
    &\Phi_k(\leader)\coloneqq 
    \begin{bmatrix}
        \Psi_{\leader}\left(\data_{k1}\right)^\top\\
        \vdots\\
        \Psi_{\leader}\left(\data_{km_k}\right)^\top
    \end{bmatrix}
    \in\R^{m_k\times r},&
    &\bar{\Phi}_k(\leader)\coloneqq 
    \begin{bmatrix}
        \Psi_{\leader}\left(\dataBar_{k1}\right)^\top\\
        \vdots\\
        \Psi_{\leader}\left(\dataBar_{k\bar{m}_k}\right)^\top
    \end{bmatrix}
    \in\R^{\bar{m}_k\times r}.  
\end{align*}
The $k$th head takes a convex combination of the~$r$ encoded features to predict the dependent variable.  
Thus the feasible set is the unit simplex~$\Delta^{r-1}$.
Figure~\ref{fig:representation_network} shows how the network and the heads fit together.
% ...
Given a ridge weight~$\varrho>0$ and fold~$k$, the head solves the following strictly convex quadratic program
\begin{equation}
\label{eq:representation_simplex_head}
\tag{HEAD$_{k,\leader}$}
\begin{aligned}
\minimise_{\boldsymbol{w}_k\in\R^{r}}\quad
    & g_k(\leader,\boldsymbol{w}_k)
    \coloneqq
    \frac{1}{2m_k}\left\|\Phi_k(\leader)\boldsymbol{w}_k-\targetVec_k\right\|_2^2
    +\frac{\varrho}{2}\left\|\boldsymbol{w}_k\right\|_2^2\\
\subjectto\quad
    & \boldsymbol{w}_k\geq\boldsymbol{0},
    \qquad
    \boldsymbol{1}^\top\boldsymbol{w}_k=1.
\end{aligned}
\end{equation}
% ...
The upper-level objective is the loss over validation data.
The upper-level program is to minimise this over the choice of network parameters $\leader$ given an optimal choice of $K$ heads, which gives the \emph{Bilevel Representation Learning}~\eqref{eq:representation_bilevel}
\begin{equation}
\label{eq:representation_bilevel}
\tag{BRL}
\begin{aligned}
\minimise_{\leader\in\R^{n_x}}\quad
    & f\left(\leader,\follower\right)
    \coloneqq
    \sum_{k=1}^{K}\frac{1}{2\bar{m}_k}
    \left\|\bar{\Phi}_k(\leader)\boldsymbol{w}_k-\targetVecBar_k\right\|_2^2\\
\subjectto\quad
    & \boldsymbol{w}_k\text{ solves }\eqref{eq:representation_simplex_head}
    \quad\text{ for }k=1,\dots,K.
\end{aligned}
\end{equation}

Deriving a lower-level stationarity system directly from the KKT conditions, as in~\eqref{eq:kkt_stationarity_function} of Subsection~\ref{sec:kkt_stationarity}, would introduce unnecessary Lagrange multipliers.
Instead the multipliers of the bounds~$\boldsymbol{w}\geq\boldsymbol{0}$ can be eliminated in the same way as for the Bilevel SVM of Subsection~\ref{sec:svm_tuning}, keeping only the multiplier~$\mu_k\in\R$ of the equality constraint.
With~$\follower_k\coloneqq(\boldsymbol{w}_k,\mu_k)\in\R^{r+1}$ the stationarity function is therefore 
\begin{equation}
\label{eq:representation_phi}
\tag{$\phi_{\text{RL}}$}
    \phi_k(\leader,\follower_k)
    \coloneqq
    \begin{pmatrix}
        \Bigl(
            \min\bigl\{
                w_{kj},\;
                \nabla_{\boldsymbol{w}}g_k(\leader,\boldsymbol{w}_k)_j-\mu_k
            \bigr\}
        \Bigr)_{j=1}^{r}\\[4pt]
        1-\boldsymbol{1}^\top\boldsymbol{w}_k
    \end{pmatrix}
    \in\R^{r+1}
\end{equation}
with the same number of variables as components, and 
whose pieces are indexed by the vectors~$J\in\{1,2\}^{r}$, where~$J_j=1$ taking the branch~$w_{kj}$ and~$J_j=2$ the gradient branch.

\begin{proposition}
\label{thm:representation}
Let~$\varrho>0$ and let~$\Psi_{\leader}$ be twice continuously differentiable in~$\leader$ with locally Lipschitz second derivatives.
Fix~$k$ and~$\leader\in\mathcal{X}$.
Then it holds that:
\begin{enumerate}[label=(\roman*),leftmargin=2\parindent]
\itemsep0em
    % ...
    \item
    \label{item:representation_unique}
    \eqref{eq:representation_simplex_head} has a unique solution, \gls{LICQ} holds at it unconditionally, the multiplier~$\mu_k$ is unique, and~$\phi_k(\leader,\follower_k)=\boldsymbol{0}$ characterises the pair.
    % ...
    \item
    \label{item:representation_semismooth}
    Every piece of~$\phi_k$ is affine in~$\follower_k$, so that~$L_{\phi_y}=0$ in Proposition~\ref{thm:piecewise_smooth}, and continuously differentiable in~$\leader$ with a locally Lipschitz derivative, so that~$C_{\phi_x}$ and~$L_{\phi}$ are finite on every bounded set of network parameters.
    % ...
    \item
    \label{item:representation_regular}
    For every piece~$J$ active at the graph point, the Jacobian~$\Dy{}\phi^J_k(\leader,\follower_k)$ is nonsingular at every~$\follower_k$, with~$\left\|\Dy{}\phi^J_k(\leader,\follower_k)^\inv\right\|\leq\varpi_k$ for a constant~$\varpi_k$ that depends only on~$\varrho$, $r$ and~$\left\|\Phi_k(\leader)\right\|_2$.
\end{enumerate}
\end{proposition}

The constants are derived in Proposition~\ref{thm:representation_constants} of the additional material.
% ...
For this model, line~\ref{line:automatic_differentiation} of Algorithm~\ref{alg:GAID} is particularly cheap.
The network parameters~$\leader$ enter~\eqref{eq:representation_phi} only through the training features~$\Phi_k(\leader)$, and~$g_k$ is quadratic in these features and so the product~$\vvv^\top\Dx{}\phi^J_k$ takes only one backward pass through the network, which costs the same as one training step.

\section{Numerical experiments}
\label{sec:numerical_experiments}
% ...
We test two questions.
% ...
Do the semismoothness and error bounds of Sections~\ref{sec:methodology} and~\ref{sec:AID_convergence} hold up in practice?
-- see Subsection~\ref{sec:experiment_theory}.
% ...
How does Algorithm~\ref{alg:GAID} compare with the~\gls{KKT} and value-function reformulations, and with the hypergradient methods of Xu and Zhu~\cite{Xu_2023} and of Giovannelli et al.~\cite{Giovannelli2025}, in run time and in the objective value it reaches, and how does that comparison change as the number of upper-level or lower-level variables grows?
-- see Subsection~\ref{sec:experiment_comparison}.
% ...
We first provide details of the implementation.

\subsection{Implementation of Algorithm~\ref{alg:GAID}}
\label{sec:experiment_implementation}
% ...
Everything is implemented in \textsc{PyTorch}~\citep{Paszke2019} in double precision.
Regarding hardware, all experiments are run on a desktop PC with a single CPU thread for the small instances 
and on an NVIDIA GeForce RTX 3080 Ti for the medium and large ones.
The code generates every number quoted in this section and is available on request; see the Statements and Declarations.
All four applications of Section~\ref{sec:applications} are used, each with~$K=2$ folds.
% ...

Each application is parameterised by~10 small, 5--10 medium and 5--10 large independent data sets.
The instances are a mix of synthetic and real-world data including the MNIST digits~\cite{LeCun1998}, Kuzushiji characters~\cite{Clanuwat2018}, Fashion clothing~\cite{Xiao2017}, and rcv1 news stories~\cite{Lewis2004}.
In each case a random subsample of its data set is selected to match the dimensions in the table below:
\begin{center}
\setlength{\tabcolsep}{3pt}
\begin{tabular}{llccc}
\toprule
&\multirow{2}{*}{Application}
& Small
& Medium
& Large
\\
&
& $(n_x,n_y)$
& $(n_x,n_y)$
& $(n_x,n_y)$
\\
\midrule
% ...
\ref{sec:svm_tuning}
& SVM
& $\SvmSmallDims$
& $\SvmMediumDims$
& $\SvmLargeDims$
\\
% ...
\ref{sec:elastic_tuning}
& Elastic net
& $\ElasticSmallDims$
& $\ElasticMediumDims$
& $\ElasticLargeDims$
\\
% ...
\ref{sec:poisoning_attack}
& Poisoning attack
& $\PoisonSmallDims$
& $\PoisonMediumDims$
& $\PoisonLargeDims$
\\
% ...
\ref{sec:representation_learning}
& Representation learning
& $\RepresentationSmallDims$
& $\RepresentationMediumDims$
& $\RepresentationLargeDims$
\\
\bottomrule
\end{tabular}
\end{center}

% ...
\noindent
We shall describe the implementation of each line of Algorithm~\ref{alg:GAID}.

% ...
Line~\ref{line:solve_lower_level}.
To solve the lower-level,
we first run up to one hundred steps of accelerated projected gradient descent on~$\mathcal{Y}(\leader)$ followed by a damped semismooth Newton method on~$\phi(\leader,\cdot)=\boldsymbol{0}$.
In the theory sections, we proved for all four applications that $\phi(\leader,\cdot)$ is strongly semismooth and its Jacobian has a nonsingular~$\follower$\nobreakdash-block at the solution; cf.~\eqref{eq:piece_conditions}.
Therefore semismooth Newton converges quadratically~\citep{Qi1993}, and we see this in practice as it reaches~$\|\phi\|\leq10^{-13}$ in just a few steps.
Each solve is warm-started from the previous upper-level iterate.
For the Bilevel SVM the box bound moves with~$\leader$, so the previous iterate is not feasible for the current one.
This can be repaired easily by rescaling: if~$\abluebold{_k}\in\mathcal{Y}_k(\leader)$ and~$\leader'$ is any other parameter, then~$\left(C(\leader')/C(\leader)\right)\abluebold{_k}\in\mathcal{Y}_k(\leader')$, 
which preserves both the sign pattern of the box constraints and the homogeneous equality~$\targetVec_k^\top\abluebold{_k}=0$.
For the large lower-levels in the table above, the implementation is slightly different, the Newton system is never formed.
The variables that the active piece holds at a bound fix their own step, and the remaining system, the~\gls{KKT} matrix of the lower-level on its current face, is solved by MINRES~\citep{Paige1975} from Jacobian-vector products alone; this is the primal-dual active-set method~\citep{Hintermuller2002}.

% ...
Line~\ref{line:A}.
Here we implement the method of Subsection~\ref{sec:piecewise}.
For most iterations the graph point lies on one smooth piece~$\phi^J$ of the stationarity function, and so the generalised Jacobian is a singleton and automatic differentiation returns exactly~$\AaaApprox=\nabla\phi^J(\leader,\followerApprox)$.
In our implementation a component~$\phi_i=\min\{a_i,b_i\}$ counts as tied when the relative gap~$|a_i-b_i|/(1+\max\{|a_i|,|b_i|\})$ falls below a tolerance; see line~\ref{line:sel_ties} of Algorithm~\ref{alg:selection}.
We set that tolerance to~$10^3\epsilon_1$.
This seems generous, but a false positive costs only one extra lower-level solve, whereas a false negative may give an incorrect hypergradient.
At a tie, the rule~\eqref{eq:selection_rule} is applied literally.
The lower-level is re-solved once at~$\leader+t\boldsymbol{d}$ with~$t=10^{-6}$, warm-started from~$\followerApprox$, rescaled as above for the Bilevel SVM, which is what makes that solve cheap.
The direction~$\boldsymbol{d}$ is the descent direction of the previous iterate, or a random one at the first.
This follows the idea of Proposition~\ref{thm:piecewise_smooth}\ref{item:pw_selection}, and its price is one warm-started solve at the~\SmallImplicitTies{} of iterations of Subsection~\ref{sec:experiment_comparison} at which a tie was detected.

% ...
Line~\ref{line:v} solves a linear system, for example~\eqref{eq:kkt_adjoint_system}, whose matrix is in general not symmetric.
The system is solved by matrix-free BiCGSTAB~\citep{VanDerVorst1992}, each product with~$\AaaApprox_{\follower}^\top$ being one reverse-mode sweep through~$\phi$.

% ...
Line~\ref{line:automatic_differentiation} computes~$\AaaApprox_{\leader}^\top\vvvApprox$ with one more reverse-mode sweep.
No Jacobian is ever formed, which lends the implementation to GPU parallelisation.
On all four applications the calculated hypergradients agree with a central difference of~$\mathcal{F}$ to within~\FdErrMax{} of their norm.

% ...
Line~\ref{line:update}.
In the comparison of Subsection~\ref{sec:experiment_comparison}, the fixed step of line~\ref{line:update} is replaced by an Adam step~\citep{Kingma2015} along~$\hgApprox(\leader^t)$, as it is for the bilevel stochastic gradient method (BSG) of Giovannelli et al.~\cite{Giovannelli2025} and the first-order reformulations there.

\subsection{Experiments on the error bounds}
\label{sec:experiment_theory}
% ...
The novelty of this paper lies at the points where the implicitly defined upper-level objective $\mathcal{F}(\leader)\coloneqq f(\leader,y(\leader))$ is non-differentiable.
In this subsection we study naturally occurring parameters where this is the case.
They are found by forming a ray between two iterates between which the active set changes and bisecting it to find the kink.
Subsection~\ref{sup:error_bounds} of the additional material gives the details of these studies.
\begin{center}
\begin{tikzpicture}[every node/.style={font=\small}]
    \draw[line width=.3mm, -{Latex[length=2mm]}] (0,0) -- (7.6,0) node[right] {ray};
    \fill (0,0) circle (2pt) node[below=3pt, align=center] {$u_i(\leader^1,\boldsymbol{w}^1)=0$\\$\lambda_i^1>0$};
    \fill (7,0) circle (2pt) node[below=3pt, align=center] {$u_i(\leader^2,\boldsymbol{w}^2)>0$\\$\lambda_i^2=0$};
    \draw[line width=.3mm, colour_mu] (3.5,.18) -- (3.5,-.18) node[below, align=center] {Kink\\ $u_i=\lambda_i=0$};
    \node[above] at (1.2,0) {$\phi^{1}$};
    \node[above] at (5.8,0) {$\phi^{2}$};
    \draw[-{Latex[length=1.8mm]}, line width=.25mm, colour_data] (3.6,.3) -- (4.4,.3) node[right, font=\footnotesize] {$+t\boldsymbol{d}$};
    \draw[-{Latex[length=1.8mm]}, line width=.25mm, colour_data] (3.4,.3) -- (2.6,.3) node[left, font=\footnotesize] {$-t\boldsymbol{d}$};
\end{tikzpicture}
\end{center}

\begin{figure}[t]
    \centering
    \includegraphics[width=\textwidth]{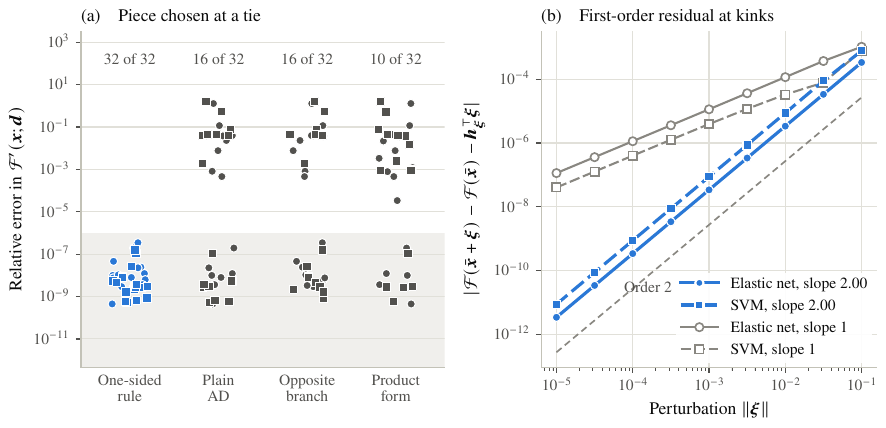}
    \caption{For kinks found along rays from iterates of the elastic net and the SVM applications.
    (a)~The error of~$h(\leader,A)^\top\boldsymbol{d}$ against~$\mathcal{F}'(\leader;\boldsymbol{d})$ for three choices of piece, and for the product form of the~\gls{KKT} system of Giovannelli et al.~\cite{Giovannelli2025}, at~\SelectKinks{} kinks.
    Each dot is one kink and one direction; the shaded band is the accuracy of the reference derivative.
    (b)~The residual~\eqref{eq:semismooth_condition} for various perturbations.
    The blue lines are medians over the cases.
    The grey lines are the same residual with the hypergradient of the piece on the other side of the kink, taken at the kink itself}
    \label{fig:exp_kinks}
\end{figure}

First we investigate the directional selection rule of Subsection~\ref{sec:piecewise}.
Recall that this amounts to choosing the correct piece $\phi^{J}$ or $\phi^{J'}$ of the piecewise smooth stationarity function $\phi$ from which we form the Jacobian $\lim_{t\searrow0}\nabla\phi^{J}(\leader+t\boldsymbol{d},y(\leader+t\boldsymbol{d}))=\nabla\phi^{J}(\leader,y(\leader))\in\partial^{\Bouligand}\phi(\leader,y(\leader))$ according to Definition~\ref{def:selection_rule}.
In practice this reproduces the directional derivative in all~\SelectSelectedExact{} of~\SelectCases{} cases we tested.
This is compared to plain unaltered automatic differentiation and deliberately selecting the opposite piece $\phi^{J'}$ to our selection rule, which both fail to reproduce the directional derivative in half the instances.
The adjoint gradient of Giovannelli et al.~\cite{Giovannelli2025}, which writes complementarity as a product and so needs no choice of piece, reproduces it in only~\SelectProductExact{} of the~\SelectCases{} cases, its Jacobian being singular at a kink.
A piece taken from the wrong side of a kink results in a jump in the relative error of~\SelectJumpMedian{} (median) when compared with the directional derivative~$\mathcal{F}'(\leader;\boldsymbol{d})$.
Figure~\ref{fig:exp_kinks} panel~(a) presents these results.
Applying our selection rule not only satisfies Assumption~$(\ref{ass:selection})$ theoretically but also reduces error numerically.

Second, we test the strong semismoothness bound of Theorem~\ref{thm:F_is_strongly_semismooth} at further kinks of the elastic net and the SVM, found in the same way.
This is done by choosing different size perturbations $\xibold$ ranging from $10^{-5}$ to $10^{-1}$ in both directions along the ray and in each case evaluating the remainder in the Taylor-like expansion~\eqref{eq:semismooth_condition}.
Figure~\ref{fig:exp_kinks} panel~(b) presents these results.
The residual~\eqref{eq:semismooth_condition} has order~\ElasticSemismoothSlope{} in the size of the perturbation for the elastic net and~\SvmSemismoothSlope{} for the SVM, where Lipschitz continuity alone would give order one.
Built instead from the piece that the graph leaves, as the grey lines are, the residual is of order~\ElasticSemismoothContrastSlope{} and~\SvmSemismoothContrastSlope: the jump in the slope of~$\mathcal{F}$ enters at first order, which is why the theorem takes its Jacobian at the displaced point.

Third, varying the lower-level tolerance~$\epsilon_1$ and the linear system tolerance~$\epsilon_2$ in turn, the error in the approximated hypergradient~$\hgApprox(\leader)$ has order~\ElasticTolEpsOneSlope{} and~\SvmTolEpsOneSlope{} in~$\epsilon_1$ and~\ElasticTolEpsTwoSlope{} and~\SvmTolEpsTwoSlope{} in~$\epsilon_2$ for the elastic net and the SVM, which matches the bound~$\epsilon_3=\mathcal{O}(\epsilon_1^2)+\mathcal{O}(\epsilon_2^2)$ on the squared error of Theorem~\ref{thm:generalised_hypergradient_approximation_error_bound}; see Figure~\ref{fig:exp_bounds} of the additional material.

\subsection{Implementation of single-level reformulations and other hypergradient methods}
% ...
By replacing the lower-level by its~\gls{KKT} conditions
one is left with a single-level \gls{NLP} with the problematic complementarity constraint $u_i\lambda_i=0$.
% ...
\emph{Scholtes relaxation} is a solution method that deals with this complementarity by replacing it with the inequality constraint $u_i\lambda_i\leq \tau$ for which the parameter $\tau\searrow0$ is sequentially driven towards zero~\cite{Scholtes2001}.
% ...
The \emph{partial penalisation} method deals with the complementarity by adding to the objective~$\pi\boldsymbol{\lambda}^\top\boldsymbol{u}(\leader,\boldsymbol{w})$ for which the parameter $\pi\nearrow\infty$ is sequentially increased~\cite{Hu2004,Ralph2004}.  
% ...
\begin{align}
    \multicolumn{2}{l}{\emph{Scholtes relaxation}}
    &
    \multicolumn{2}{l}{\emph{Partial penalisation}}
    \nonumber
    \\
    \minimise_{\leader,\,\boldsymbol{w},\,\boldsymbol{\lambda},\,\boldsymbol{\mu}}\;
    & f(\leader,\boldsymbol{w})
    & \minimise_{\leader,\,\boldsymbol{w},\,\boldsymbol{\lambda},\,\boldsymbol{\mu}}\;
    & f(\leader,\boldsymbol{w})+\pi\boldsymbol{\lambda}^\top\boldsymbol{u}(\leader,\boldsymbol{w})
    \nonumber
    \\
    \subjectto\;
    & \nabla_{\boldsymbol{w}}\mathcal{L}(\leader,\boldsymbol{w},\boldsymbol{\lambda},\boldsymbol{\mu})=\boldsymbol{0},
    & \subjectto\;
    & \nabla_{\boldsymbol{w}}\mathcal{L}(\leader,\boldsymbol{w},\boldsymbol{\lambda},\boldsymbol{\mu})=\boldsymbol{0},
    \nonumber
    \\
    & \boldsymbol{v}(\leader,\boldsymbol{w})=\boldsymbol{0},
    \;\; \boldsymbol{\lambda}\geq\boldsymbol{0},
    \;\; \boldsymbol{u}(\leader,\boldsymbol{w})\geq\boldsymbol{0},
    &
    & \boldsymbol{v}(\leader,\boldsymbol{w})=\boldsymbol{0},
    \;\; \boldsymbol{\lambda}\geq\boldsymbol{0},
    \;\; \boldsymbol{u}(\leader,\boldsymbol{w})\geq\boldsymbol{0},
    \nonumber\\
    & \lambda_i u_i(\leader,\boldsymbol{w})\leq\tau, \;\; i=1,\dots,p,
    &
    &
    \label{eq:single-level}
\end{align}
% ...
The above smooth \gls{NLP}s may be solved with a first- or second-order solver.
% ...
For the \emph{first-order} solver, we again use Adam which ensures that the comparison with Algorithm~\ref{alg:GAID} is between formulations and not between solvers.
To accommodate Adamm, for both formulations in~\eqref{eq:single-level}, we move the equality constraints into the objective as a quadratic penalty and remove the inequality constraints, projecting onto them instead.
% ...
For the \emph{second-order} implementation, our approach is more traditional.
We use the interior point implementation of IPOPT~\cite{Wachter2006} with exact Jacobians as described in Algorithms~1 and~2 of~\cite{Ward2025} to solve the two nonlinear programs of~\eqref{eq:single-level}.

The value-function reformulation~\cite{YeZhu1995} instead forms a single-level program via the inequality constraint~$g(\leader,\boldsymbol{w})\leq g^*(\leader)$.
We implement this method according to~\cite[Algorithm~4]{Shen2025}.
The lower-level optimal objective value $g^*$ is evaluated by an inner solve at every iterate and differentiated by
Danskin's theorem, for which the assumptions are satisfied by~$(\ref{ass:solution_map})$.
We then solve the following \emph{value-function reformulation}
\begin{align*}
    \minimise_{\leader,\,\boldsymbol{w}}\;
    & f(\leader,\boldsymbol{w})+\pi\bigl(g(\leader,\boldsymbol{w})-g^*(\leader)\bigr)
    \\
    \subjectto\;
    & \boldsymbol{v}(\leader,\boldsymbol{w})=\boldsymbol{0},
    \;\; \boldsymbol{u}(\leader,\boldsymbol{w})\geq\boldsymbol{0},
\end{align*}

We also compare with the two hypergradient methods of Subsection~\ref{sec:related_work} that treat the same constrained lower-levels.
% ...
Firstly, the gradient approximation method (GAM) of Xu and Zhu~\cite[Algorithm~1]{Xu_2023}, which solves a~\gls{KKT} system for every set of constraints that may change from being active to inactive within a ball of radius~$\epsilon$ about~$\leader$. 
As we shall see later, this works very effectively.
% ...
Secondly, the bilevel stochastic gradient method (BSG) of Giovannelli et al.~\cite{Giovannelli2025}, which differentiates complementarity written as the product~$\lambda_iu_i=0$ and solves its adjoint system by GMRES.
% ...
Both use our lower-level solver; BSG is driven by Adam, as our implementation of Algorithm~\ref{alg:GAID} is, and GAM by its own line search, whose first trial step is tuned on the same grid.
In this way BSG differs from Algorithm~\ref{alg:GAID} only in replacing the hypergradient of \gls{GAID} by its own, and GAM in the hypergradient and also its step.
All other settings are detailed in Subsection~\ref{sup:comparison} of the additional material.

\begin{table}[t]
    \centering
    \footnotesize
    \setlength{\tabcolsep}{3.5pt}
    \caption{Medians over the small instances.
    The gap~$(\mathcal{F}(\leader^K)-\mathcal{F}^\star)/(\mathcal{F}(\leader^0)-\mathcal{F}^\star)$ is one minus~\eqref{eq:improvement}, taken at the end of the budget, so that zero is best and one is no progress at all.
    The time~$t$ is the median in seconds until~\eqref{eq:improvement} reaches the~\TargetPercent\% target, over the instances on which it was reached, a superscript such as~$^{*80\%}$ giving the percentage of instances where the target was reached, and a dash meaning none}
    \label{tab:exp_summary}
    \begin{tabular}{lrrr@{}lrrr@{}lrrr@{}lrrr@{}l}
\toprule
& \multicolumn{4}{c}{elastic net} & \multicolumn{4}{c}{SVM} & \multicolumn{4}{c}{poisoning} & \multicolumn{4}{c}{representation}\\
\cmidrule(lr){2-5}\cmidrule(lr){6-9}\cmidrule(lr){10-13}\cmidrule(lr){14-17}
Method & $\mathcal{F}$ & gap & \multicolumn{2}{c}{$t$} & $\mathcal{F}$ & gap & \multicolumn{2}{c}{$t$} & $\mathcal{F}$ & gap & \multicolumn{2}{c}{$t$} & $\mathcal{F}$ & gap & \multicolumn{2}{c}{$t$}\\
\midrule
Generalised \gls{AID} & 0.291 & 0.013 & 0.07 & $^{*80\%}$ & 1.171 & 0.001 & 1.60 & $^{*90\%}$ & -1.088 & 0.004 & 2.53 & $^{*80\%}$ & 0.107 & 0.001 & 0.36 & \\
\gls{KKT} penal., 1st order & 0.346 & 0.072 & 0.32 & $^{*20\%}$ & 1.260 & 1.000 & -- &  & -1.073 & 0.038 & 0.48 & $^{*60\%}$ & 0.123 & 0.022 & 0.09 & $^{*90\%}$\\
\gls{KKT} penal., 2nd order & 0.276 & 0.007 & 0.35 & $^{*90\%}$ & 1.195 & 0.012 & 9.17 & $^{*60\%}$ & -1.018 & 0.063 & 2.59 & $^{*50\%}$ & 0.105 & 0.000 & 0.37 & \\
\gls{KKT} relax., 1st order & 0.334 & 0.067 & 0.19 & $^{*30\%}$ & 1.262 & 1.000 & -- &  & -0.962 & 0.115 & 0.07 & $^{*10\%}$ & 0.132 & 0.039 & 0.09 & $^{*80\%}$\\
\gls{KKT} relax., 2nd order & 0.265 & 0.000 & 0.22 &  & 1.191 & 0.034 & 7.59 & $^{*70\%}$ & -1.029 & 0.016 & 3.75 & $^{*70\%}$ & 0.120 & 0.011 & 0.31 & $^{*90\%}$\\
Value function & 0.361 & 0.105 & -- &  & 1.235 & 0.695 & -- &  & -0.494 & 0.794 & -- &  & 0.165 & 0.090 & 1.14 & $^{*10\%}$\\
GAM~\cite{Xu_2023} & 0.291 & 0.013 & 3.71 & $^{*90\%}$ & 1.169 & 0.000 & 0.92 &  & -1.091 & 0.000 & 0.36 &  & 0.111 & 0.007 & 0.48 & \\
BSG~\cite{Giovannelli2025} & 0.292 & 0.018 & 0.26 & $^{*80\%}$ & 1.170 & 0.004 & 2.11 & $^{*90\%}$ & -1.091 & 0.002 & 2.30 & $^{*80\%}$ & 0.107 & 0.002 & 0.52 & \\
\bottomrule
\end{tabular}

\end{table}

Each run of each method is given a fixed budget of between~\PoisonSmallBudget{} and~\LowerScaledBudget{} seconds, the step sizes are tuned on a held-out instance, and all methods are scored on the implicit objective~$\mathcal{F}(\leader)$, evaluated by an accurate lower-level solve.
All methods start from the same parameter~$\leader^0$, the final point~$\leader^K$ of a method is the iterate with the lowest value of~$\mathcal{F}$ that it reached within its budget, and~$\mathcal{F}^\star$ denotes the lowest such value over all methods.
A method is then scored by its fraction of the best improvement,
\begin{equation}
    \label{eq:improvement}
    \frac{
        \mathcal{F}\left(\leader^0\right)
        -
        \mathcal{F}\left(\leader^K\right)
    }{
        \mathcal{F}\left(\leader^0\right)
        -
        \mathcal{F}^\star
    }\;\in[0,1],
\end{equation}
and an instance counts as solved when~\eqref{eq:improvement} is at least~\TargetPercent\%.
The gap reported in Table~\ref{tab:exp_summary} is one minus~\eqref{eq:improvement}, so that zero is best and one is no progress at all.

The \emph{small} instances allow the second-order methods to form and factorise the full Hessian of the Lagrangian of the reformulations~\eqref{eq:single-level}, and there the classical methods for mathematical programs with complementarity constraints are the strongest competitors of Algorithm~\ref{alg:GAID}.
Furthermore, at this size the cost of launching many small operations on a GPU outweighs the gains from parallelisation, so all methods run fastest on one CPU thread.

On the other hand, the \emph{large} instances involve matrices too large to store in memory, so IPOPT is given its limited-memory quasi-Newton approximation of the Hessian and the sparsity pattern of the constraint Jacobian.
At this size all methods run on, and benefit from, the GPU, including the function evaluations, gradients and Jacobians that IPOPT requests.
The one exception is IPOPT's outer loop linear algebra, which stays on one CPU thread because it runs faster that way.

\subsection{Numerical comparison to other methods}
\label{sec:experiment_comparison}
In this subsection we describe how the instances are pooled into various subsets based on their dimension and real vs synthetic data to assess the performance of each method.

% ...

% ...
On the small instances run on the CPU, five methods stand apart from the rest: Algorithm~\ref{alg:GAID}, the two second-order~\gls{KKT} reformulations, GAM and BSG.
They reach~99\% of the best improvement on~\SmallImplicitNear, \SmallKktRelSecondNear, \SmallKktPenSecondNear, \SmallGamNear{} and~\SmallBsgNear{} of the~\SmallInstances{} instances respectively, whereas the two first-order~\gls{KKT} reformulations and the value function fail to do so on more than one.
The second-order methods are the best here, finding the lowest objective values most often.
In terms of speed, GAM is the fastest on the SVM and the poisoning attack, with a median of~\SvmSmallGamTimeMedian{} and~\PoisonSmallGamTimeMedian{} seconds to the target against~\SvmSmallImplicitTimeMedian{} and~\PoisonSmallImplicitTimeMedian{} for Algorithm~\ref{alg:GAID}, and the slowest of the five on the elastic net, where its line search, at one lower-level solve per trial step, takes~\ElasticSmallGamLineSearchShare{} of its time.
Its advantage comes from pairing each direction with an Armijo line search.
BSG takes the same steps as Algorithm~\ref{alg:GAID} wherever strict complementarity holds, but its adjoint systems are far worse conditioned: on the elastic net and the SVM they take a median of~\ElasticSmallBsgProductsPerIterMedian{} and~\SvmSmallBsgProductsPerIterMedian{} products with the Jacobian per iteration, against~\ElasticSmallImplicitProductsPerIterMedian{} and~\SvmSmallImplicitProductsPerIterMedian{} for Algorithm~\ref{alg:GAID}.
The first-order reformulations are sometimes the quickest to a first good answer, but they often stall, failing to reach the~\TargetPercent\% target.

\begin{figure}[t]
    \centering
    \includegraphics[width=\textwidth]{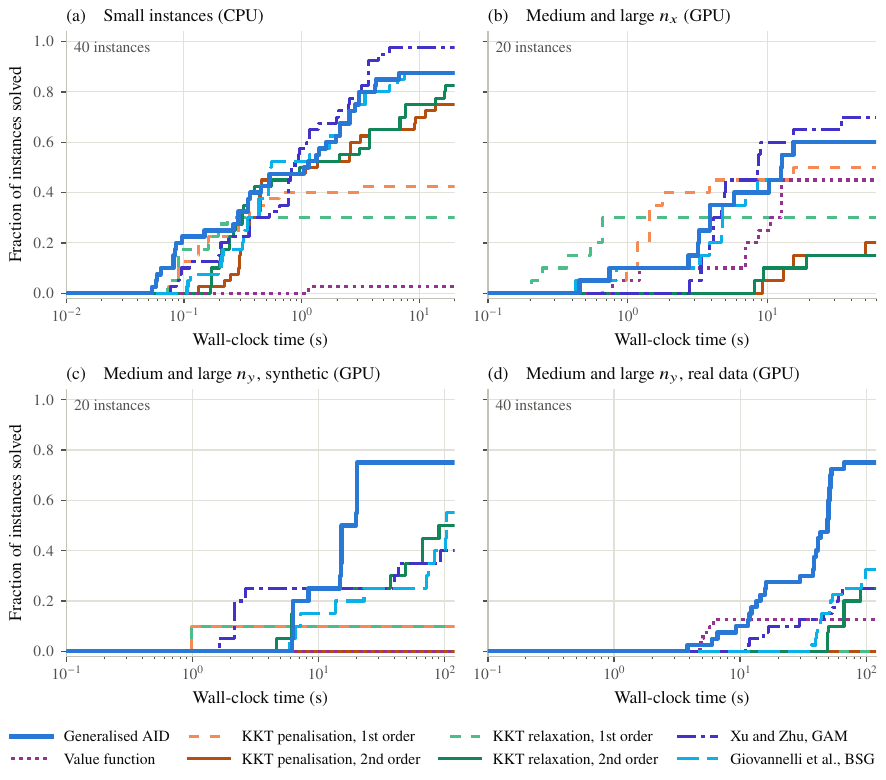}
    \caption[Larger instances]{The fraction of instances on which each method has reached the~\TargetPercent\% target in~\eqref{eq:improvement} by a given time, where the instances are pooled in the following way:
    (a)~the~\SmallInstances{} small instances, on one CPU thread;
    (b)~the~\UpperScaledInstances{} medium and large upper-level instances;
    (c)~the~\LowerSyntheticInstances{} medium and large lower-level instances formed from synthetic data;
    (d)~the~\LowerRealInstances{} medium and large lower-level instances formed from real-world data}
    \label{fig:exp_scaling}
\end{figure}

Large upper-levels are studied with the representation learning and poisoning applications, keeping the lower-level small ($n_y=\RepresentationLargeNy$ and $n_y=\PoisonLargeNy$ respectively) while taking a much wider hidden layer and a much larger poisoned training set, so that $n_x$ ranges from~$\RepresentationMediumNx$ to~$\PoisonLargeNx$.
At this large size an iteration of Algorithm~\ref{alg:GAID} costs a median of~\UpperLargeImplicitMsPerIterMedian{} milliseconds while one of IPOPT costs between~\UpperLargeKktRelSecondMsPerIterMedian{} and~\UpperLargeKktPenSecondMsPerIterMedian, so that IPOPT completes only~\UpperLargeKktPenSecondItersMedian{} to~\UpperLargeKktRelSecondItersMedian{} iterations in the~\UpperScaledBudget{} second budget.
This is too few, and the second-order methods reach the target on none of these instances.
On the networks, Algorithm~\ref{alg:GAID}, BSG and GAM solve every instance, Algorithm~\ref{alg:GAID} the fastest, in a median of~\RepresentationLargeImplicitTimeMedian{} seconds against~\RepresentationLargeGamTimeMedian{} for GAM at~$n_x=\RepresentationLargeNx$, where an iteration of GAM costs~\RepresentationLargeGamMsPerIterMedian{} milliseconds against~\RepresentationLargeImplicitMsPerIterMedian, since it solves a median of~\RepresentationScaledGamSystemsPerIterMedian{} systems where Algorithm~\ref{alg:GAID} solves one.
On the poisoning attack specifically, the first-order~\gls{KKT} reformulations remain the fastest.
However, overall GAM reaches the target on~\UpperScaledGamSolved{} of the instances, Algorithm~\ref{alg:GAID} and BSG on~\UpperScaledImplicitSolved{} and~\UpperScaledBsgSolved, and the first-order penalisation on~\UpperScaledKktPenFirstSolved{}.
See Figure~\ref{fig:exp_scaling}, panel~(b).

Large lower-levels are studied with the SVM and the elastic net, taking many more data points and features respectively, so that $n_y$ ranges from~$\SvmMediumNy$ to~$\ElasticLargeNy$, on synthetic and on real-world data.
Here IPOPT is limited by the dimension~$n_y$, since it must factorise a dense Hessian formed from the kernel matrix at every iteration, whereas Algorithm~\ref{alg:GAID} only requires Hessian-vector products.
At~$n_y\approx10^3$ this is still affordable and the second-order relaxation outperforms Algorithm~\ref{alg:GAID}.
At~$n_y\approx10^4$, however, this changes.
IPOPT takes~\LowerLargeKktRelSecondMsPerIterMedian{} milliseconds per iteration, nearly the whole \LowerScaledBudget{} second budget, against~\LowerLargeImplicitMsPerIterMedian{} milliseconds per iteration for Algorithm~\ref{alg:GAID} and so for the very largest problems the second-order methods never reach the target.
Overall Algorithm~\ref{alg:GAID} reaches the target on~\LowerScaledImplicitSolved{} of the large lower-levels, against~\LowerScaledKktRelSecondSolved{} for the best reformulation, \LowerScaledBsgSolved{} for BSG and~\LowerScaledGamSolved{} for GAM.
The two methods from the literature pay here for their~\gls{KKT} systems.
On the SVM and the elastic net, BSG needs a median of~\SvmScaledBsgProductsPerIterMedian{} and~\ElasticScaledBsgProductsPerIterMedian{} products with the Jacobian per iteration to solve its product form, against~\SvmScaledImplicitProductsPerIterMedian{} and~\ElasticScaledImplicitProductsPerIterMedian{} for Algorithm~\ref{alg:GAID}, so that at~$n_y\approx10^4$ an iteration of BSG takes~\LowerLargeBsgMsPerIterMedian{} milliseconds.
GAM solves a median of~\SvmScaledGamSystemsPerIterMedian{} systems per iteration on the SVM, and on the elastic net with~$n_x=\ElasticLargeNx$ it does not complete one iteration, because its test of which constraints are uncertain needs one linear solve per upper-level variable.
On the real-world data, Algorithm~\ref{alg:GAID} reaches the target on~\LowerRealImplicitSolved, BSG on~\LowerRealBsgSolved, GAM on~\LowerRealGamSolved{} and the second-order relaxation on~\LowerRealKktRelSecondSolved.
See Figure~\ref{fig:exp_scaling}, panels~(c) and~(d), and Table~\ref{tab:exp_real} of the additional material, which lists every data set separately.

\begin{figure}[t]
    \centering
    \includegraphics[width=\textwidth]{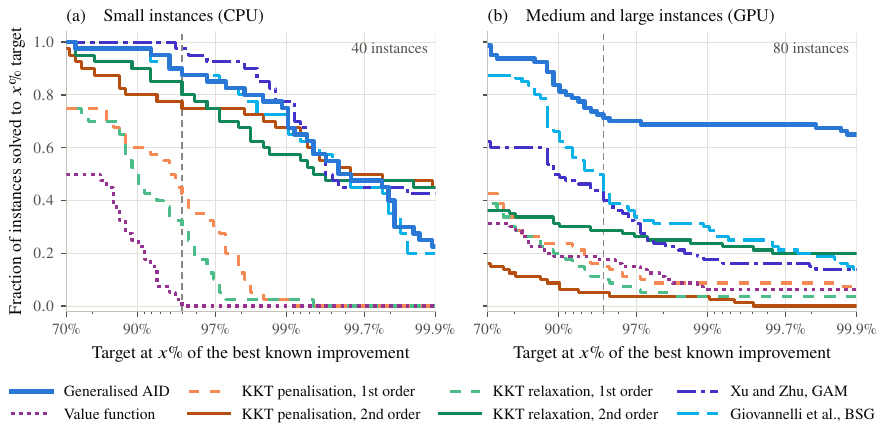}
    \caption[Accuracy profiles]{The fraction of instances on which each method reaches~$x\%$ of the best improvement, in the sense of~\eqref{eq:improvement}, as the target~$x$ is tightened, (a)~for the~\SmallInstances{} small instances and (b)~for the~\ScaledInstances{} medium and large instances of Figure~\ref{fig:exp_scaling}.
    The vertical grey dashed line marks the~\TargetPercent\% target}
    \label{fig:exp_accuracy}
\end{figure}

None of these conclusions are reliant on the choice of the~\TargetPercent\% target.
Figure~\ref{fig:exp_accuracy} repeats the comparison at every target from a loose one to a very tight one.
On the small instances GAM leads at the looser targets and the second-order reformulations at the tightest, as in Table~\ref{tab:exp_summary}.
On the~\ScaledInstances{} medium and large instances pooled together, Algorithm~\ref{alg:GAID} leads at every target.
% ...
Overall the main takeaway is this:
\begin{itemize}
    \item On small data sets, when the overhead costs of GPU scaling outweigh the gains from parallelisation, a second-order interior-point method (IPOPT) applied to the~\gls{KKT} reformulation with sequential relaxations or penalisations achieves the best objective values;
    see Figure~\ref{fig:exp_accuracy} pannal~(a), target~99.9\%.
    \item When the number of upper-level parameters $n_x$ is large, GAM~\cite{Xu_2023} is the most competitive.
    \item When the lower-level is large, Algorithm~\ref{alg:GAID} convincingly outperforms both the single-level reformulations and the other hypergradient methods at all target improvements; see Figure~\ref{fig:exp_accuracy} pannal~(b).
\end{itemize}

\section{Conclusion}
\label{sec:conclusion}

We have extended \gls{AID}\nobreakdash-style bilevel gradient descent to lower-level problems with constraints, without smoothing~$\phi$ or the optimal solution mapping.
The stationarity function~$\phi$ of Subsection~\ref{sec:stationarity_function} carries everything the theory needs of the lower-level, and the assumptions reduce to those commonly made in the unconstrained literature when~$\phi=-\Dy{}g$.
Because~$\phi(\leader,\follower)$ may fail to be differentiable at the graph points~$\left(\leader, y(\leader)\right)$, we use generalised Jacobians, but not all such elements lead to the computation of a correct hypergradient, as Example~\ref{example:alice_mixes_rabbit} shows.
We propose building them according to the composite mapping of Subsection~\ref{sec:generalised_Jacobian_calculus}, which the selection rule of Definition~\ref{def:selection_rule} selects at the cost of one warm-started lower-level solve.
Along these hypergradients~$\mathcal{F}$ is strongly semismooth (Theorem~\ref{thm:F_is_strongly_semismooth}), and Algorithm~\ref{alg:GAID} reaches approximate Clarke stationarity at the rate~$\mathcal{O}(1/T)$; see Theorem~\ref{thm:deterministic_convergence_rate}.
This is a tighter stationarity result than conservative Jacobians alone provide.

We note four limitations that mark the boundaries of our results.
First, assumption~$(\ref{ass:regular})$ plays the role that strong convexity usually plays in the unconstrained theory.
We have shown it holds under~\gls{LICQ} and the~\gls{SSOSC}, but its uniformity over~$\mathcal{X}$ is a genuine restriction; for example it fails for the Bilevel SVM as~$\gamma\searrow0$, by the bound~\eqref{eq:svm_varpi} of the additional material.
Second, the density assumption~$(\ref{ass:nondegeneracy})$ is hard to prove directly.
We give a proof that holds for the poisoning attack; for the other three applications we can only show that it holds whenever the strictly complementary parameters are dense.
Third, the error bounds are set by fixed tolerances.
The tolerances are cheap to lower, since~$\epsilon_3=\mathcal{O}(\epsilon_1^2)+\mathcal{O}(\epsilon_2^2)$, but a schedule~$\epsilon_1^t,\epsilon_2^t\searrow0$ that would turn the rate into a complexity bound is not established here.
Fourthly, a Clarke-stationary point may neither be a local minimum nor close to one.

There is a clear direction for future work.
Theorem~\ref{thm:F_is_strongly_semismooth} painstakingly established a strong semismoothness modulus of $\mathcal{F}$.
This opens the way to applying a semismooth Newton method at the upper-level, with the prospect of locally quadratic convergence.

\section*{Statements and Declarations}

\vspace{-.5em}
\subsection*{Funding}
\vspace{-1em}
The work of the first author is jointly funded by \href{https://www.das-ltd.co.uk/}{DAS Ltd} and the School of Mathematical Sciences at the University of Southampton through a PhD studentship grant.
The second author's research is partly funded by the Engineering and Physical Sciences Research Council (EPSRC) through grant EP/X040909/1.

\vspace{-1em}
\subsection*{Competing interests}
\vspace{-1em}
The authors have no competing interests to declare that are relevant to the content of this article.

\vspace{-1em}
\subsection*{Data and code availability}
\vspace{-1em}
The real data sets used in Section~\ref{sec:numerical_experiments} are publicly available from the sources cited there, and the synthetic instances are generated by the experiment code.
The code is available from the corresponding author on reasonable request.

\vspace{-1em}
\subsection*{Use of large language models}
\vspace{-1em}
LLM have been used for spelling, grammar and notation checking as well as \LaTeX formatting.
Proofs and counter examples were passed through the LLMs to help the authors identify mistakes.
All the core ideas were conceptualised by the authors in person around a whiteboard and all text is written by the authors.


\vspace{-1em}

\ifsnjnl
    \begin{appendices}
\else
    \appendix
\fi

\section{Proof of the composite calculus}
\label{app:composite_calculus}

In this section we prove the seven properties \ref{item:composite_compact}--\ref{item:composite_osc} given in Proposition~\ref{thm:composite_calculus}. 
Recall that~$h:\R^n\rightarrow\R^m$ is Lipschitz near~$\hat{\leader}$, the functions $g,g_1,g_2:\R^m\rightarrow\R$ are Lipschitz near~$h(\hat{\leader})$ with Lipschitz modulus~$L_g$, and~$\mathcal{D}_{g,h}$ is the set~\eqref{eq:composite_witness_set} of witness points.


\begin{proof}
% ...
\ref{item:composite_compact}
To prove compactness we shall show it is closed and bounded.
For \emph{boundedness} we shall take a neighbourhood $N\bigl(h(\hat{\leader})\bigr)$ of~$h(\hat{\leader})$ on which~$g$ is~$L_g$\nobreakdash-Lipschitz and consider the sequence that defines the Jacobian 
$\leader^k\rightarrow\hat{\leader}$.
For all $\leader^k$ close to $\hat{\leader}$ we have, by the continuity of~$h$, that~$h(\leader^k)\in N\bigl(h(\hat{\leader})\bigr)$. 
Therefore $\|\nabla g(h(\leader^k))\|\leq L_g$
and this bound passes to the limit, so that
$\|A\|=\|\lim_{k\rightarrow\infty}\nabla g(h(\leader^k))\|\leq L_g$ and thus all elements are bounded.
For \emph{closedness} we shall show that for all $\aaa^j\in\CompSub{g}{h}(\hat{\leader})$ that form a convergent sequence, the limit~$\aaa^j\rightarrow\aaa$ also lies within $\CompSub{g}{h}(\hat{\leader})$.
Each~$\aaa^j$ carries a witness sequence, so we may choose~$\leader^j\in\mathcal{D}_{g,h}$ with~$\|\leader^j-\hat{\leader}\|<1/j$ and~$\|\nabla g(h(\leader^j))-\aaa^j\|<1/j$.
Then~$\leader^j\rightarrow\hat{\leader}$ and~$\nabla g(h(\leader^j))\rightarrow\aaa$, so~$\{\leader^j\}$ is itself a witness sequence for~$\aaa$ and so $\aaa\in\CompSub{g}{h}(\hat{\leader})$; the set is therefore closed.

% ...
\ref{item:composite_nonempty}
For the forward implication, notice that a witness sequence lies in~$\mathcal{D}_{g,h}$ and converges to~$\hat{\leader}$, so~$\hat{\leader}$ lies in the closure of~$\mathcal{D}_{g,h}$.
For the backwards implication take~$\leader^k\in\mathcal{D}_{g,h}$ with~$\leader^k\rightarrow\hat{\leader}$.
The gradients~$\nabla g(h(\leader^k))$ are bounded by~$L_g$, see~\ref{item:composite_compact}, so the Bolzano--Weierstrass theorem gives a convergent subsequence, and its limit lies in~$\CompSub{g}{h}(\hat{\leader})$ by construction.
Therefore $\CompSub{g}{h}(\hat{\leader})$ is nonempty.

% ...
\ref{item:composite_smooth}
The map~$h$ is Lipschitz near~$\hat{\leader}$ and therefore, by Rademacher's theorem, differentiable at almost every parameter nearby, while~$g$ is differentiable at every point of a neighbourhood of~$h(\hat{\leader})$.
Hence~$\mathcal{D}_{g,h}$ has full measure near~$\hat{\leader}$ and~\ref{item:composite_nonempty} applies.
Along any witness sequence~$h(\leader^k)\rightarrow h(\hat{\leader})$ by continuity of~$h$, and~$\nabla g$ is continuous, so~$\nabla g(h(\leader^k))\rightarrow\nabla g(h(\hat{\leader}))$ and no other limit is available.

% ...
\ref{item:composite_submersion}
The inclusion (i.e. $\CompSub{g}{h}(\hat{\leader})\subseteq\partial^{\Bouligand}g(h(\hat{\leader}))$) is clear; see~\eqref{eq:composite_inclusions}.
For the reverse (i.e. $\CompSub{g}{h}(\hat{\leader})\supseteq\partial^{\Bouligand}g(h(\hat{\leader}))$), $h$ is continuously differentiable near~$\hat{\leader}$ with~$\nabla h(\hat{\leader})$ of full row rank~$m$, so the implicit function theorem supplies a neighbourhood~$N\bigl(h(\hat{\leader})\bigr)$ of~$h(\hat{\leader})$ and a continuously differentiable right inverse~$s:N\bigl(h(\hat{\leader})\bigr)\rightarrow\R^n$ with~$h(s(\zzz))=\zzz$ for all~$\zzz\in N\bigl(h(\hat{\leader})\bigr)$ and~$s(h(\hat{\leader}))=\hat{\leader}$.
Given~$\aaa\in\partial^{\Bouligand}g(h(\hat{\leader}))$, let~$\zzz^k\rightarrow h(\hat{\leader})$ be a witness sequence for it in the sense of~\eqref{eq:Bouligand}, and put~$\leader^k\coloneqq{}s(\zzz^k)$.
Then~$\leader^k\rightarrow\hat{\leader}$ by continuity of~$s$; $h$ is differentiable at~$\leader^k$; $g$ is differentiable at~$h(\leader^k)=\zzz^k$; and~$\nabla g(h(\leader^k))=\nabla g(\zzz^k)\rightarrow\aaa$.
So~$\aaa\in\CompSub{g}{h}(\hat{\leader})$.

% ...
\ref{item:composite_scalar}
For~$\lambda\neq0$ the function~$\lambda g$ is differentiable exactly where~$g$ is, and~$\nabla(\lambda g)=\lambda\nabla g$ there.
The two sets are therefore built from the same witness sequences and their limits differ by the factor~$\lambda$.

% ...
\ref{item:composite_sum}
Since~$g_2$ is continuously differentiable near~$h(\hat{\leader})$, the sum~$g_1+g_2$ is differentiable at a point of that neighbourhood if and only if~$g_1$ is, so both sets are built from the same witness sequences; and~$\nabla(g_1+g_2)(h(\leader^k))=\nabla g_1(h(\leader^k))+\nabla g_2(h(\leader^k))$, whose second term converges to~$\nabla g_2(h(\hat{\leader}))$ by continuity.
The limits of the two families of gradients therefore differ by exactly~$\nabla g_2(h(\hat{\leader}))$, as claimed.

% ...
\ref{item:composite_osc}
Local boundedness is~\ref{item:composite_compact} applied at each parameter of a neighbourhood of~$\hat{\leader}$, the modulus~$L_g$ being common to all of them.
For the closed graph take~$\leader^j\rightarrow\hat{\leader}$ and~$\aaa^j\in\CompSub{g}{h}(\leader^j)$ with~$\aaa^j\rightarrow\aaa$, and repeat the diagonal extraction of~\ref{item:composite_compact}, this time choosing the~$j$\textsuperscript{th} witness point within~$1/j$ of~$\leader^j$ rather than of~$\hat{\leader}$.
\end{proof}

\section{Inequalities}
\label{app:inequalities}

Here we state the Cauchy--Schwarz-like inequality used in the proof of Theorem~\ref{thm:generalised_hypergradient_approximation_error_bound}.
\begin{equation}
\label{eq:Cauchy_Schwarz_like_inequality}
\begin{aligned}
\left\|
    \left(
        \tilde{\boldsymbol{a}}-
        \tilde{B}\tilde{\boldsymbol{p}}
    \right)
    -
    \left(
        \accentset{\ast}{\boldsymbol{a}}-
        \accentset{\ast}{B}\accentset{\ast}{\boldsymbol{p}}
    \right)
\right\|^2
=&
\left\|
    \left(
        \tilde{\boldsymbol{a}}-
        \accentset{\ast}{\boldsymbol{a}}
    \right)
    -
    \left(
        \tilde{B}\tilde{\boldsymbol{p}}
        - \tilde{B}\accentset{\ast}{\boldsymbol{p}}
        + \tilde{B}\accentset{\ast}{\boldsymbol{p}}
        - \accentset{\ast}{B}\accentset{\ast}{\boldsymbol{p}}
    \right)
\right\|^2\\
\leq&
\left(
\left\|
    \tilde{\boldsymbol{a}}-
    \accentset{\ast}{\boldsymbol{a}}
\right\| +
\left\|
    \tilde{B}-
    \accentset{\ast}{B}
\right\|
\left\|
    \accentset{\ast}{\boldsymbol{p}}
\right\| +
\left\|
    \tilde{B}
\right\|
\left\|
    \tilde{\boldsymbol{p}} - \accentset{\ast}{\boldsymbol{p}}
\right\|
\right)^2\\
\leq&
3\left\|
    \tilde{\boldsymbol{a}}-
    \accentset{\ast}{\boldsymbol{a}}
\right\|^2 +
3\left\|
    \tilde{B}-
    \accentset{\ast}{B}
\right\|^2
\left\|
    \accentset{\ast}{\boldsymbol{p}}
\right\|^2 +
3\left\|
    \tilde{B}
\right\|^2
\left\|
    \tilde{\boldsymbol{p}} - \accentset{\ast}{\boldsymbol{p}}
\right\|^2
\end{aligned}
\end{equation}
Next we state the parallelogram-like inequality used in the proof of Theorem~\ref{thm:deterministic_convergence_rate} with inner products denoted $\langle\cdot|\cdot\rangle{}$.
\begin{equation}
\label{eq:parallelogram_law_like_inequality}
\newcommand{\avec}{\boldsymbol{a}}
\newcommand{\bvec}{\boldsymbol{b}}
\begin{alignedat}{3}
\langle \avec| \avec-\bvec \rangle 
  &=    &\;& \|\avec\|^2 - \langle \avec| \bvec \rangle \\
  &\leq     && \|\avec\|^2 - \langle \avec| \bvec \rangle + \frac{1}{2}\|\bvec\|^2 \\
  &=        && \frac{1}{2}\|\avec\|^2 + \frac{1}{2}\Big(\|\avec\|^2 - 2 \langle \avec| \bvec \rangle + \|\bvec\|^2 \Big)\\
  &=        && \frac{1}{2} \|\avec\|^2 + \frac{1}{2}\|\avec-\bvec\|^2
\end{alignedat}
\end{equation}
The norm inequality for the difference of inverse matrices is
\begin{equation}
    \label{eq:difference_of_inverse_matrices}
    \|A^\inv - B^\inv\|\leq\|A^\inv\|\|A - B\|\|B^\inv\|,
\end{equation}
which follows from $A^\inv-B^\inv=A^\inv(B-A)B^\inv$.

\ifsnjnl
    \end{appendices}
\fi

\preprintbibliography{main}{}


\startadditionalmaterial
\vspace{-5em}

This document supplements the paper \emph{\paperTitle}.
Tables~\ref{tab:notation}, \ref{tab:notation_constants} and~\ref{tab:notation_data} provide a list of each mathematical symbol and its meaning.
Table~\ref{tab:Lipschitz_assumptions} compares the Lipschitz assumptions of prominent papers to ours. 
Section~\ref{sup:generalised_hypergradient} provides a lemma and two examples that may be of interest to readers who wish to investigate nonsmooth AID further.
Section~\ref{sup:applications}  gives the explicit constants for the four applications of Section~\ref{sec:applications} and proves the propositions stated there.
Section~\ref{sup:numerical_experiments} adds some additional details to the numerical experiments.
Section, equation, theorem and algorithm numbers without the prefix~S refer to the paper.


\begin{table}[H]
\small
\centering
\caption{Notation}
\label{tab:notation}
\begin{tabular}{ll|p{.55\linewidth}}
\toprule
Notation & Space & Meaning\\
\midrule
$\leader$ & $\in\R^{n_x}$ & Leader's decision variable.\\
$\follower$ & $\in\R^{n_y}$ & Follower's decision variable.\\
$y(\leader)$ & $\in\R^{n_y}$ & Optimal follower decision variable as a function of $\leader$.\\
$\boldsymbol{w}$, $\boldsymbol{\lambda}$, $\boldsymbol{\mu}$ & $\in\R^{n_w}\times\R^{p}\times\R^{q}$ & Primal block and inequality and equality multipliers of a constrained lower-level; $\follower=(\boldsymbol{w},\boldsymbol{\lambda},\boldsymbol{\mu})$ by~\eqref{eq:augmented_follower}, and $y(\leader)$ is then the primal-dual solution~\eqref{eq:primal_dual_map}.\\
$\partial^{\Clarke}y(\leader)$ & $\subseteq\R^{n_y\times n_x}$ & Clarke generalised Jacobian of ${}y(\cdot)$ w.r.t. $\leader$; the convex hull of the Bouligand generalised Jacobian $\partial^{\Bouligand}y(\leader)$.\\
$\followerApprox$ & $\in\R^{n_y}$ & Approximate lower-level solution, $\|\followerApprox-{}y(\leader)\|\leq\epsilon_1$.
\\\\
$f(\leader,\follower)$ & $\in\R^{1}$ & Upper-level objective function for arguments $\leader$ and $\follower$.\\
$\Dx{} f(\leader,\follower)$ & $\in\R^{n_x}$ & Gradient of $f$ w.r.t. $\leader$ for fixed $\follower$.\\
$\Dy{} f(\leader,\follower)$ & $\in\R^{n_y}$ & Gradient of $f$ w.r.t. $\follower$ for fixed $\leader$.
\\\\
$\mathcal{F}(\leader) \coloneqq f(\leader,{}y(\leader))$ & $\in\R$ & $f$ in a single argument $\leader$ where $y(\leader)$ is implicitly defined by $\leader$.\\
$\partial^{\Clarke}\mathcal{F}(\leader)$ & $\subseteq\R^{n_x}$&  Generalised hypergradient, the Clarke subdifferential of $\mathcal{F}$; equals $\Dx{} f(\leader, \followerTrue)
    + \partial^{\Clarke}{}y(\leader)^\top
    \Dy{}f(\leader, \followerTrue)$, $\followerTrue={}y(\leader)$, by~\eqref{eq:chain_rule_1}.\\
$h(\leader,A)$ &$\in\R^{n_x}$& Hypergradient generated by the AID formula~\aidformula{} from a generalised Jacobian~$A$; in~$\partial^{\Clarke}\mathcal{F}(\leader)$ if and only if~$A\in \mathcal{S}(\leader)$, Theorem~\ref{thm:generalised_hypergradient}.\\
$h(\leader,\AaaTrue)$ &$\in\R^{n_x}$& Exact hypergradient for the composite generalised Jacobian~$\AaaTrue$ that~$(\ref{ass:selection})$ pairs with the Jacobian~$\AaaApprox$ of Algorithm~\ref{alg:GAID};~\eqref{eq:asterisk_elemet}.\\
$\hgApprox(\leader)$ &$\in\R^{n_x}$& Approximation of~$h(\leader,\AaaTrue)$ calculated by~\gls{GAID}; it also depends on~$\followerApprox$, $\AaaApprox$ and~$\vvvApprox$, which the notation suppresses.
\\\\
$\phi(\leader,\follower)$ & $\in\R^{n_y}$ & Stationarity function of the lower-level program.\\
$\phi^J(\leader,\follower)$, $J\in\mathcal{J}$ & $\in\R^{n_y}$ & Smooth piece of a piecewise smooth~$\phi$; the entry~$J_i$ of the vector~$J$ is the number of the branch taken in the~$i$\nobreakdash-th row with a kink; Subsection~\ref{sec:piecewise}.\\
$\varphi(\leader)\coloneqq\phi(\leader,y(\leader))$ & $\in\R^{n_y}$ & The stationarity function along the graph of ${}y(\cdot)$; identically zero.\\
$\CompSub{g}{h}(\leader)$ & $\subseteq\R^{l\times m}$ & \CompositMap{} of $g$ and $h$ at $\leader$; Definition~\ref{def:composite_subdifferential}.\\
$\CompSub{\phi}{\graphmap}(\leader)$ & $\subseteq\R^{n_y\times(n_x+n_y)}$ & The same for~$\phi$ along the graph map $\graphmap:\leader\mapsto(\leader,y(\leader))$; \eqref{eq:composite_jacobian}.\\
$\mathcal{S}(\leader)$ & $\subseteq\R^{n_y\times(n_x+n_y)}$ & Implicit-differentiation compatible generalised Jacobians; \eqref{eq:choice_of_AB}.\\
$A=\blockrow{A_{\leader}}{A_{\follower}}$ & & A generalised Jacobian of~$\phi$ partitioned into column blocks w.r.t.~$\leader$ and~$\follower$; $\AaaApprox$ when returned by line~\ref{line:A} at~$\followerApprox$.\\
$B$ & $\in\R^{n_y\times n_x}$ & An element of $\partial^{\Clarke}{}y(\leader)$; the partner of $A$ in \eqref{eq:pairing}.\\
$B_A$ & $\in\R^{n_y\times n_x}$ & The matrix $-A_{\follower}^{\inv}A_{\leader}$ that implicit differentiation builds from $A$; \eqref{eq:B_A}.
\\\\
$\vvvTrue$&$\in\R^{n_y}$& Solution to the linear system \eqref{eq:system_linear_equations} parametrised by $\leader$ and $\follower$.\\
$\vvvApprox$&$\in\R^{n_y}$& Approximate solution of the linear system \eqref{eq:system_linear_equations} as found by line~\ref{line:v} of Algorithm~\ref{alg:GAID}.\\
\bottomrule
\end{tabular}
\end{table}

\vspace{-1em}
\begin{table}[H]
\small
\centering
\caption{Constants appearing in the assumptions and the rates}
\label{tab:notation_constants}
\begin{tabular}{ll|p{.55\linewidth}}
\toprule
Constant & Introduced in & Meaning\\
\midrule
$K_y$ & $(\ref{ass:solution_map})$ & Lipschitz modulus of the lower-level solution mapping.\\
$M_{\phi}$& $(\ref{ass:phi_semismooth})$ & Strong-semismoothness modulus of~$\phi$.\\
$C_{\phi_x}$ & $(\ref{ass:phi_semismooth})$ & Bound on~$A_{\leader}$.\\
$\varpi$ & $(\ref{ass:regular})$ & Bound on~$\|A_{\follower}^{\inv}\|$ at the graph points.  Plays the role of $1/\mu_g$.\\
$\rho$, $L_{\phi_x}$, $L_{\phi_y}$ & $(\ref{ass:selection})$ & Calmness-like constants.\\
$L_{\phi}$ & Prop.~\ref{thm:piecewise_smooth} & Lipschitz modulus of the derivatives of the pieces of a piecewise smooth~$\phi$.\\
$C_{f_y}$, $L_{f_x}$, $L_{f_y}$, $\bar{L}_{f_x}$, $\bar{L}_{f_y}$ & $(\ref{ass:f})$ & Bound on $\Dy{}f$ and the four Lipschitz moduli of $\Dx{}f$ and $\Dy{}f$; see Table~\ref{tab:Lipschitz_assumptions}.\\
$M_{\mathcal{F}}$ & \eqref{eq:semismooth_constant} & Strong-semismoothness modulus of $\mathcal{F}$, valid on the radius~$\delta_{\phi}(\leader)$.\\
$\epsilon_1$, $\epsilon_2$ & Algorithm~\ref{alg:GAID} & Tolerances of the lower-level solve and of the linear solve.\\
$\epsilon_3$ & Theorem~\ref{thm:generalised_hypergradient_approximation_error_bound} & Squared bias of the hypergradient approximation; $\mathcal{O}(\epsilon_1^2)+\mathcal{O}(\epsilon_2^2)$.\\
$\eta$, $T$ & Algorithm~\ref{alg:GAID} & Step size and iteration count of the outer loop.\\
\bottomrule
\end{tabular}
\end{table}

\vspace{-1em}
\begin{table}[H]
\small
\centering
\caption{Data symbols used in Sections~\ref{sec:applications} and~\ref{sec:numerical_experiments}.  The letters $\leader$ and $\follower$ being reserved for the decision variables, features and labels are written $\data$ and $\target$; see the opening of Section~\ref{sec:applications}}
\label{tab:notation_data}
\begin{tabular}{ll|p{.6\linewidth}}
\toprule
Notation & Space & Meaning\\
\midrule
$\dataMat$, $\dataMat_k$, $\dataMatBar_k$ & $\in\R^{m\times d}$ & Design matrix of the whole data set, of training fold $k$, of validation fold $k$.\\
$\data_{i}$, $\data_{ki}$, $\dataBar_{ki}$ & $\in\R^{d}$ & The corresponding feature vectors.\\
$\targetVec$, $\targetVec_k$, $\targetVecBar_k$ & & Label vector; entries $\target_i\in\R$ for regression, or $\{+1,-1\}$ for classification.\\
$K$, $m_k$, $\bar{m}_k$ & $\in\N$ & Number of folds; sizes of training and validation fold $k$.\\
$Q_k(\gamma)$ & $\in\R^{m_k\times m_k}$ & Label-weighted Gaussian kernel matrix of fold $k$; Subsection~\ref{sec:svm_tuning}.\\
$\abluebold{_k}$, $\muu{_k}$ & $\in\R^{m_k}\times\R$ & Dual variables and bias of the support vector machine; together they form $\follower_k$.\\
\bottomrule
\end{tabular}
\end{table}

\vspace{-1em}
\begin{table}[H]
    \centering
    \setlength{\tabcolsep}{1.5pt}
    \caption{This table allows the reader to compare the assumptions and notation used by prominent papers.
    The leftmost column lists the assumptions.
    Along the row there is then a tick under each paper that requires that assumption.
    Where the assumption is stated with a modulus or constant, e.g. the Lipschitz assumptions, the tick is replaced by the symbol the corresponding paper uses in their notation.
    A dash denotes an assumption that the paper in question does not require.
    $(\dagger)$~--~denotes that we generalise the unconstrained special case~$\phi=-\Dy{}g$; there~$L_{\phi_x},L_{\phi_y}$ of~$(\ref{ass:selection})$ are the Lipschitz moduli of~$\Dxy g$ and~$\Dyy g$ in~$\follower$, and~$M_{\phi}$ of~$(\ref{ass:phi_semismooth})$ is the semismooth modulus of~$\phi$.
    $(\ddagger)$~--~denotes the link to the strong convexity assumption on $g$, discussed at the end of Subsection~\ref{sec:assumptions}}
    \label{tab:Lipschitz_assumptions}
    \begin{tabular}{p{140px} | c c c c c c c}
    \toprule
    \multicolumn{1}{c|}{Assumption} &
    \multicolumn{7}{c}{Paper Specific Notation}\\
    &
    \begin{minipage}{34px}{\centering\scriptsize Ghadimi \& Wang 2018 \cite{Ghadimi2018}\par}\end{minipage} &
    \begin{minipage}{34px}{\centering\scriptsize Grazzi et al. 2020 \cite{Grazzi2020}\par}\end{minipage} &
    \begin{minipage}{34px}{\centering\scriptsize Ji, Yang \& Liang 2021 \cite{Ji2021}\par}\end{minipage} &
    \begin{minipage}{34px}{\centering\scriptsize Arbel \& Mairal 2022 \cite{Arbel2022}\par}\end{minipage} &
    \begin{minipage}{34px}{\centering\scriptsize Hong et al. 2023 \cite{Hong2023}\par}\end{minipage} &
    \begin{minipage}{34px}{\centering\scriptsize Shi, Chang \& Gu 2024 \cite{Shi2024}\par}\end{minipage} &
    \begin{minipage}{34px}{\centering\scriptsize{This paper}\par}\end{minipage}
    \\
    \midrule
    % ...
    \multicolumn{8}{l}{\emph{Upper-level objective $f$; our~$(\ref{ass:f})$.}}\\
    \addlinespace[2pt]
    $f$ cont. differentiable in both $\leader$  and $\follower$.
    & \checkmark & \checkmark & \checkmark & \checkmark & \checkmark & \checkmark & \checkmark\\
    $\Dx f(\bar{\leader}, \cdot)$ Lipschitz w.r.t. $\follower$, $\forall\bar{\leader}$.
    & $L_{f_x}$ & $\eta_{2,\lambda}$ & $L$ & $L_f$ & $L_{fx}$ & $L_f$ & $L_{f_x}$\\
    $\Dy f(\bar{\leader}, \cdot)$ Lipschitz w.r.t. $\follower$, $\forall\bar{\leader}$.
    & $L_{f_y}$ & $\eta_{1,\lambda}$ & $L$ & $L_f$ & $L_{fy}$ & $L_f$ & $L_{f_y}$\\
    $\Dy f(\cdot, \bar{\follower})$ Lipschitz w.r.t. $\leader$, $\forall\bar{\follower}$.
    & $\bar{L}_{f_y}$ & - & $L$ & $L_f$ & $\bar{L}_{fy}$ & $L_f$ & $\bar{L}_{f_y}$\\
    $\|\Dy f(\leader,\follower)\|$ bounded $\forall\leader,\follower$.
    & $C_{f_y}$ & $L_{E,\lambda}$ & $M$ & $B$ & $C_{fy}$ & $C_{fy}$ & $C_{f_y}$\\
    % ...
    \addlinespace[6pt]
    \multicolumn{8}{l}{\emph{Lower-level objective $g$; ours are carried by $\phi$ instead.}}\\
    \addlinespace[2pt]
    $g$ is $\mu$\nobreakdash-strongly convex w.r.t $\follower$
    & $\mu_g$ & $\mu_\ell(\lambda)$ & $\mu$ & $\mu_g$ & $\mu_g$ & $\mu_g$ & - $^{(\ddagger)}$\\
    $g$ twice cont. differentiable in $\leader$ and $\follower$.
    & \checkmark & \checkmark & \checkmark & \checkmark & \checkmark & \checkmark & \checkmark\\
    $\Dx g(\bar{\leader}, \cdot)$ Lipschitz w.r.t. $\follower$, $\forall\bar{\leader}$.
    & $L_{g_x}$ & $L_{\ell,\lambda}$ & $L$ & $L_g$ & $L_{gx}$ & - & -\\
    $\Dy g(\bar{\leader}, \cdot)$ Lipschitz w.r.t. $\follower$, $\forall\bar{\leader}$.
    & $L_{g_y}$ & $L_\ell(\lambda)$ & $L$ & $L_g$ & $L_{gy}$ & $L_g$ & -\\
    $\Dy g(\cdot,\bar{\follower})$ Lipschitz w.r.t. $\leader$, $\forall\bar{\follower}$.
    & $\bar{L}_{g_y}$ & - & $L$ & $L'_g$ & $\bar{L}_{gy}$ & $L_g$ & -\\
    % ...
    \addlinespace[6pt]
    \multicolumn{8}{l}{\emph{Second-order regularity of $g$; ours are carried by $\phi$ instead.}}\\
    \addlinespace[2pt]
    $\Dxy g(\bar{\leader}, \cdot)$ Lipschitz w.r.t. $\follower$, $\forall\bar{\leader}$.
    & $L_{g_{xy}}$ & $\hat{\rho}_{2,\lambda}$ & $\tau$ & $M_g$ & $L_{gxy}$ & $L_{gxy}$ & {${L_{\phi_x}}^{\ (\dagger)}$}\\
    $\Dyy g(\bar{\leader}, \cdot)$ Lipschitz w.r.t. $\follower$, $\forall\bar{\leader}$.
    & $L_{g_{yy}}$ & $\hat{\rho}_{1,\lambda}$ & $\rho$ & $M_g$ & $L_{gyy}$ & $L_{gyy}$ & {${L_{\phi_y}}^{\ (\dagger)}$}\\
    $\Dxy g(\cdot,\bar{\follower})$ Lipschitz w.r.t. $\leader$, $\forall\bar{\follower}$.
    & $\bar{L}_{g_{xy}}$ & - & $\tau$ & $M_g$ & $\bar{L}_{gxy}$ & $L_{gxy}$ & {${M_{\phi}}^{\ (\dagger)}$}\\
    $\Dyy g(\cdot,\bar{\follower})$ Lipschitz w.r.t. $\leader$, $\forall\bar{\follower}$.
    & $\bar{L}_{g_{yy}}$ & - & $\rho$ & $M_g$ & $\bar{L}_{gyy}$ & $L_{gyy}$ & {${M_{\phi}}^{\ (\dagger)}$}\\
    $\|\Dxy g(\leader,\follower)\|$ bounded $\forall\leader,\follower$.
    & $C_{g_{xy}}$ & $L_{\ell,\lambda}$ & $L$ & $L_g$ & $C_{gxy}$ & $C_{gxy}$ & {${C_{\phi_x}}^{\ (\dagger)}$}\\
    \bottomrule
    \end{tabular}
\end{table}
\newpage
\section{Additional material on the generalised hypergradient}
\label{sup:generalised_hypergradient}

This section supplements Section~\ref{sec:methodology} of the paper.
\subsection{Global Lipschitz continuity of the solution mapping}
\label{sup:global_lipschitz}

Theorem~\ref{thm:F_is_strongly_semismooth} requires the Lipschitz modulus~$K_y$ of the lower-level solution mapping as a hypothesis.
A single~$K_y$ valid globally on the whole of~$\mathcal{X}$ can be exhibited in terms of the problem data, at the cost of a growth condition on the stationarity function.
The condition generalises strong convexity, as shown below.
We say that a stationarity function $\phi$ satisfies a \emph{global error bound} with modulus~$\mu>0$ if
% ...
\begin{equation}
    \label{eq:error_bound}
    \left\|\phi(\leader,\follower^1)-\phi(\leader,\follower^2)\right\|
    \;\geq\;
    \mu\left\|\follower^1-\follower^2\right\|
    \qquad
    \text{for all }\leader\in\mathcal{X}\text{ and all }\follower^1,\follower^2\in\R^{n_y}.
\end{equation}

\begin{lemma}

\label{thm:global_lipschitz_solution_map}
Suppose the stationarity function satisfies the condition~\eqref{eq:error_bound} with modulus~$\mu>0$ and that~$\phi(\cdot,\follower)$ is $C_{\phi_x}$\nobreakdash-Lipschitz on~$\mathcal{X}$ for every~$\follower\in\R^{n_y}$, as it is when~$\mathcal{X}$ is convex and~$\|\Dx{}\phi(\leader,\follower)\|\leq C_{\phi_x}$ uniformly.
Then the lower-level solution mapping is Lipschitz on the whole of~$\mathcal{X}$, and one may take
\begin{equation}
    \label{eq:global_lipschitz_modulus}
    K_y\;=\;\frac{C_{\phi_x}}{\mu}
    \qquad\text{in}\qquad
    \left\|{}y(\hat{\leader}+\xibold)-{}y(\hat{\leader})\right\|
    \;\leq\;
    K_y\left\|\xibold\right\|,
\end{equation}
for every~$\hat{\leader}\in\mathcal{X}$ and every perturbation~$\xibold$ with~$\hat{\leader}+\xibold\in\mathcal{X}$.
\end{lemma}

\begin{proof}
Fix~$\hat{\leader}\in\mathcal{X}$ and a perturbation~$\xibold$ with~$\hat{\leader}+\xibold\in\mathcal{X}$.
Write~$\follower^*\coloneqq{}y(\hat{\leader})$ and~$\follower^*_{\xibold}\coloneqq{}y(\hat{\leader}+\xibold)$.
Both lie on the graph of the solution mapping, so by~\eqref{eq:graph_characterisation}
\begin{equation}
    \label{eq:both_stationary}
    \phi(\hat{\leader},\follower^*)=\boldsymbol{0}_{n_y}
    \qquad\text{and}\qquad
    \phi(\hat{\leader}+\xibold,\follower^*_{\xibold})=\boldsymbol{0}_{n_y}.
\end{equation}
Apply the error bound~\eqref{eq:error_bound} at the single parameter value~$\hat{\leader}+\xibold$ to the pair~$\follower^*_{\xibold},\follower^*$ and then use~\eqref{eq:both_stationary} twice
\begin{equation*}
    \mu\left\|\follower^*_{\xibold}-\follower^*\right\|
    \;\leq\;
    \left\|
        \underbrace{\phi(\hat{\leader}+\xibold,\follower^*_{\xibold})}_{=\,\boldsymbol{0}_{n_y}}
        -\phi(\hat{\leader}+\xibold,\follower^*)
    \right\|
    \;=\;
    \left\|
        \phi(\hat{\leader}+\xibold,\follower^*)
        -\underbrace{\phi(\hat{\leader},\follower^*)}_{=\,\boldsymbol{0}_{n_y}}
    \right\|.
\end{equation*}
The right-hand side is now a variation in~$\leader$ alone, at the fixed point~$\follower^*$, and is at most~$C_{\phi_x}\|\xibold\|$ by the Lipschitz continuity of~$\phi(\cdot,\follower^*)$.
Dividing by~$\mu>0$ yields~\eqref{eq:global_lipschitz_modulus}.
\end{proof}

It remains to connect~\eqref{eq:error_bound} to strong convexity.
In the unconstrained case, where~$\phi=-\Dy{}g$, the implication is immediate:
$\mu$\nobreakdash-strong convexity of~$g(\leader,\cdot)$ is equivalent to $\mu$\nobreakdash-strong monotonicity of its gradient,
\begin{equation*}
    \bigl\langle
        \Dy{}g(\leader,\follower)-\Dy{}g(\leader,\follower'),\,
        \follower-\follower'
    \bigr\rangle
    \;\geq\;
    \mu\left\|\follower-\follower'\right\|^2,
\end{equation*}
and Cauchy\nobreakdash--Schwarz applied to the left-hand side gives exactly~\eqref{eq:error_bound}.
Note that the reverse implication fails, so~\eqref{eq:error_bound} is strictly weaker than strong convexity; it is the natural constrained-lower-level extension.
The resulting modulus~$K_y=C_{\phi_x}/\mu$ is precisely the one obtained for the unconstrained case by~\cite[Lemma~2.2]{Ghadimi2018} and used throughout the literature, under the~$(\dagger)$ correspondence of Table~\ref{tab:Lipschitz_assumptions}.            
\subsection{The example of Dempe and Dutta}
\label{sup:dempe_dutta}

The \gls{KKT} reformulation of~\eqref{eq:bilevel} minimises~$f$ jointly over~$(\leader,\boldsymbol{w},\boldsymbol{\lambda},\boldsymbol{\mu})$ on the zero set of~\eqref{eq:kkt_stationarity_function}, and it can have artificial local minimisers even for a convex lower-level satisfying a constraint qualification at every feasible point~\citep{DempeDutta2012}.
The standard example, see~\cite[Example~3.4]{DempeDutta2012} and~\cite[Example~4.4]{DempeMehlitz2025}, has a linear lower-level with a non-unique multiplier.
Here we work though it by hand in the context of our generalised AID formulation. 
% ...
\begin{example}
\label{example:dempe_dutta}
Let~$n_x=n_w=1$, $p=2$, $q=0$, and consider the bilevel program 
\begin{equation}
    \begin{aligned}
    \label{eq:dd_problem}
    \minimise_{x\in\R}\quad
     &(x-1)^2+(w-1)^2\\
    \subjectto\quad
    & w\in\argmin_{w'}\bigl\{-w':\ 1-x-w'\geq0,\ 1+x-w'\geq0\bigr\}.
    \end{aligned}
\end{equation}
The primal solution is~$w(x)=1-|x|$, so~$\mathcal{F}(x)=2x^2-2x+1$ with~$\mathcal{F}'(x)=4x-2$ and the unique stationary point and global minimiser~$x=\tfrac{1}{2}$.
Taking~$\pi=\pi_{\min}$ in~\eqref{eq:kkt_stationarity_function}, the lower-level variable is~$\follower=(w,\lambda_1,\lambda_2)\in\R^3$ and
\begin{equation*}
    \phi(x,\follower)
    =
    \begin{pmatrix}
        1-\lambda_1-\lambda_2\\
        \min\{\lambda_1,\,1-x-w\}\\
        \min\{\lambda_2,\,1+x-w\}
    \end{pmatrix}.
\end{equation*}

For~$x>0$ the unique zero of~$\phi(x,\cdot)$ is~${}y(x)=(1-x,1,0)$, and for~$x<0$ it is~${}y(x)=(1+x,0,1)$.
At~$x=0$ both constraints are active with the dependent gradients~$\nabla_wu_1=\nabla_wu_2=-1$, \gls{LICQ} fails, and the zeros of~$\phi(0,\cdot)$ form the segment~$\{(1,t,1-t):t\in[0,1]\}$.
So the primal block~$w(\cdot)$ is~$1$\nobreakdash-Lipschitz on~$\R$ while the multiplier block jumps across~$0$, and~$(\ref{ass:solution_map})$ holds on~$\mathcal{X}=(0,\infty)$, which contains the minimiser, but on no open set containing~$0$.

On~$\mathcal{X}=(0,\infty)$ a single piece is active at every graph point, namely~$J=(2,1)$, taking the branch~$u_1$ in the first~$\min$ row and~$\lambda_2$ in the second, with
\begin{equation*}
    \Dy{}\phi^J
    =
    A_{+}\coloneqq
    \begin{pmatrix}0&-1&-1\\-1&0&0\\0&0&1\end{pmatrix},
    \qquad
    \Dx{}\phi^J=\begin{pmatrix}0\\-1\\0\end{pmatrix}.
\end{equation*}
All the pieces are affine, so Proposition~\ref{thm:piecewise_smooth} gives~$(\ref{ass:solution_map})$--$(\ref{ass:selection})$ on~$\mathcal{X}$ with~$M_{\phi}=L_{\phi_x}=L_{\phi_y}=0$, $C_{\phi_x}=1$ and~$\varpi=\|A_{+}^{\inv}\|=\tfrac{1+\sqrt{5}}{2}$, and~$(\ref{ass:f})$ holds on its bounded subsets.

At~${}y(x)$ one has~$\Dy{}f=(2(w-1),0,0)=(-2x,0,0)$, the adjoint system~$A_{+}^\top\vvv=\Dy{}f$ gives~$\vvv=(0,2x,0)$, and with~$A=(\Dx{}\phi^J,A_{+})$ the AID formula~\aidformula{} returns
\begin{equation*}
    h(x,A)=\Dx{}f-(\Dx{}\phi^J)^\top\vvv=2(x-1)+2x=4x-2=\mathcal{F}'(x),
\end{equation*}
as Theorem~\ref{thm:generalised_hypergradient} promises.
The case~$x<0$ is symmetric, with the branches of the two rows exchanged, and gives the same formula.

The one parameter excluded, $x=0$, is precisely where the \gls{KKT} reformulation of~\eqref{eq:dd_problem} has its artificial local minimiser, at~$(x,w,\boldsymbol{\lambda})=(0,1,(0,1))$~\citep{DempeMehlitz2025}.
Nothing of the kind happens to~$\mathcal{F}$, for which~$\mathcal{F}'(0)=-2\neq0$: the kink of~$w(\cdot)$ leaves no trace because~$\nabla_wf(0,w(0))=0$, and the jump of the multipliers leaves none because~$f$ does not read them.
Even at~$0$ the selection rule~\eqref{eq:selection_rule} is well defined, since it reads the graph only along the ray~$t\boldsymbol{d}$, $t>0$: for~$\boldsymbol{d}=\pm1$ it returns the Jacobian of the right- or left-hand branch, and either gives~$h(0,A)=\Dx{}f(0,1)=-2=\mathcal{F}'(0)$.
\end{example}
\subsection{Strict complementarity failing at every parameter}
\label{sup:weakly_active}

\begin{example}
    \label{example:weakly_active}
    Let~$f(\leader,\follower)=(\leader-3)^2$ and let the lower-level problem be~$\min_{y}\,(y-4)^2$ subject to~$y\geq4$.
    Taking the~\gls{KKT} stationarity function~\eqref{eq:kkt_stationarity_function} on the pair~$\follower=(y,\lambda)$, with~$\pi=\pi_{\min}$, gives
    \begin{equation*}
        \phi(\leader,\follower)
        \coloneqq
        \left(\begin{matrix}
            -2y+8+\lambda\\
            \min\left\{\lambda,\,y-4\right\}
        \end{matrix}\right),
    \end{equation*}
    whose unique zero is~$\follower=(4,0)$ for every~$\leader$, so~${}y(\leader)\equiv(4,0)$.
    The constraint is active at the solution while its multiplier vanishes, which is a failure of strict complementarity, and it is a failure that no perturbation of~$\leader$ can remove.
    The point~$(4,0)$ lies on the kink~$\{\lambda=y-4\}$ of the~$\min$ at every parameter, so~$\phi(\leader,\cdot)$ is nowhere differentiable along the graph, $\mathcal{D}=\emptyset$, and~$(\ref{ass:nondegeneracy})$ fails outright.
    % ...
    Corollary~\ref{thm:constant_solution_compatible} nevertheless applies, because the solution mapping is constant and~$\phi$ does not depend on~$\leader$.
   For every element of~$\partial^{\Clarke}\phi(\leader,(4,0))$,
    \begin{equation*}
    A_{\leader}=\boldsymbol{0},\quad    A_{\follower}=\left(\begin{matrix}-2&1\\ t&1-t\end{matrix}\right)
        \; \mbox{ for }\; t\in[0,1],
    \end{equation*}
    with determinant~$t-2\in[-2,-1]$; each is compatible with~$B_A=B=\boldsymbol{0}$, and the AID formula~\aidformula{} returns~$\vvv=\boldsymbol{0}$ and the correct hypergradient~$h(\leader,A)=2(\leader-3)$, as Theorem~\ref{thm:generalised_hypergradient} guarantees.
    The degeneracy here is a coincidence in the lower-level data (the unconstrained minimiser of~$(y-4)^2$ sits exactly on the constraint) that~$\leader$ is powerless to disturb.
\end{example}
\section{Additional material on the applications to machine learning}
\label{sup:applications}

This section gives the explicit constants of the propositions of Section~\ref{sec:applications} and proves them, in the notation introduced there, one subsection per application in the order of the paper.
\subsection{Support vector machine hyperparameter tuning}
\label{sup:svm}

For Lagrange multipliers $\mlowerbold{},\mupperbold{}\in\R^{m_k}$ of the bounds and $\muu{_k}\in\R$ of the hyperplane, the \emph{Karush--Kuhn--Tucker} conditions~\eqref{eq:svm_KKT} of \eqref{eq:svm} are~\cite[page 1891]{Fan2005}
\begin{equation}
\label{eq:svm_KKT}
\tag{KKT$_\text{SVM}$}
\begin{aligned}
& \nabla_{\abluebold{}}{}g_k(\leader,\abluebold{_k}) - \mlowerbold{} + \mupperbold{} + \muu{_k} \targetVec_k = \boldsymbol{0},\\
& 0 \leq \mlower{_i} \bot  \ablue{_{ki}} \geq 0
&\text{ for } i=1,\dots,m_k,\\
& 0 \leq \mupper{_i} \bot (C - \ablue{_{ki}}) \geq 0  \quad
&\text{ for } i=1,\dots,m_k,\\
&\targetVec_k^\top\abluebold{_k}=0.
\end{aligned}
\end{equation}
The stationarity function~\eqref{eq:svm_phi} eliminates~$\mlowerbold{}$ and~$\mupperbold{}$ from this system, and its pieces~\eqref{eq:svm_pieces} are written in terms of the argument~$\tau_{ki}$ of the projection.

\begin{proposition}
\label{thm:svm_constants}
Under the assumptions of Proposition~\ref{thm:svm},
for every active piece~$J$ and 
for every~$\follower_k$,
we have
$\left\|\Dy{}\phi^J_k(\leader,\follower_k)^\inv\right\|\leq\varpi_k$, where
    \begin{equation}
    \label{eq:svm_varpi}
        \varpi_k\coloneqq 1+
        \left(
            \frac{1}{\lambda_{\min}\bigl(Q_k(\gamma)\bigr)}
            +\left\|Q_k(\gamma)\right\|_2\left(1+\frac{\sqrt{m_k}}{\lambda_{\min}\bigl(Q_k(\gamma)\bigr)}\right)^{\!2}
        \right)
        \left(1+\left\|Q_k(\gamma)\right\|_2+\sqrt{m_k}\right).
    \end{equation}
    Moreover, the derivative~$\Dx{}\phi^J_k$ of every piece is Lipschitz in~$\follower_k$ and, on a tube of radius~$\rho$ about the graph,
    \begin{equation}
    \label{eq:svm_Cx}
        \left\|\Dx{}\phi^J_k(\leader,\follower_k)\right\|
        \;\leq\;
        C\sqrt{m_k}\left(1+\frac{m_k}{e}\right)+\frac{\rho\, m_k}{e}
        \eqqcolon C_{\phi_x,k}.
    \end{equation}
For the Bilevel SVM as a whole the constants of assumption~$(\ref{ass:selection})$ can therefore be taken as the maximum over the per fold constants~$\varpi=\max_k\varpi_k$,\ 
$C_{\phi_x}=\max_kC_{\phi_x,k}$,\  
$L_{\phi_y}=0$ 
and~$L_{\phi_x}\leq\max_km_k/e$.
\end{proposition}

\begin{proof}[Proof of Propositions~\ref{thm:svm} and~\ref{thm:svm_constants}]
\label{proof:svm}
Our treatment of the Dual SVM's KKT system is similar to that of Fan et al.~\cite{Fan2005} so we import their results into our context. 
For~\ref{item:svm_unique}, let~$\abluebold{_k^*}\in\mathcal{Y}_k(\leader)$ and consider the three statements:
(a)~$\abluebold{_k^*}$ is the global minimiser of~\eqref{eq:svm};
(b)~there exist unique Lagrange multipliers~$\mlowerbold{},\mupperbold{},\muu{_k}$ such that~$\left(\abluebold{_k^*}, \mlowerbold{},\mupperbold{},\muu{_k}\right)$ satisfies~\eqref{eq:svm_KKT};
(c)~$\phi_k\bigl(\leader,(\abluebold{_k^*},\muu{_k})\bigr)=\boldsymbol{0}$ for a unique~$\muu{_k}\in\R$.
Any zero of~$\phi_k$ is feasible, since its first block places~$\abluebold{_k^*}$ in the box and its last row is the equality constraint, so~\ref{item:svm_unique} follows once (a), (b) and (c) are shown to be equivalent.
Since \eqref{eq:svm} is convex, the KKT conditions are sufficient \cite[Theorem~2]{Kuhn1951}, so (b) $\implies$ (a).
Furthermore, the constraints of~\eqref{eq:svm} are affine, so no constraint qualification is needed and the KKT conditions are also necessary \cite[Theorem~1]{Kuhn1951}, so (a) $\implies$ (b).
For (b) $\iff$ (c), fix~$\muu{_k}$ and write~$\boldsymbol{r}\coloneqq Q_k(\gamma)\abluebold{_k^*}-\boldsymbol{1}+\muu{_k}\targetVec_k$.
With~$\muu{_k}$ in the role of the bias~$b$ and~$\mlowerbold{},\mupperbold{}$ in the roles of~$\boldsymbol{\lambda},\boldsymbol{\mu}$, Fan et al.~\cite[page~1891, equations~(4)--(5)]{Fan2005} rewrite~\eqref{eq:svm_KKT} at a feasible~$\abluebold{_k^*}$ as~$r_i\geq0$ whenever~$\ablue{_{ki}^*}<C$ and~$r_i\leq0$ whenever~$\ablue{_{ki}^*}>0$, that is,
\begin{equation}
    \label{eq:svm_branches}
    r_i
    \;
    \begin{cases}
        \geq0 & \text{if } \ablue{_{ki}^*}=0,\\
        =0 & \text{if } 0<\ablue{_{ki}^*}<C,\\
        \leq0 & \text{if } \ablue{_{ki}^*}=C,
    \end{cases}
\end{equation}
with the multipliers recovered as~$\mlower{_i}=\max\{r_i,0\}$ and~$\mupper{_i}=\max\{-r_i,0\}$, since complementarity and~$C>0$ leave at most one of them non-zero.
The projection onto the box acts coordinatewise as~$t\mapsto\min\{\max\{t,0\},C\}$, and checking the three cases shows that~$\ablue{_{ki}^*}=\min\{\max\{\ablue{_{ki}^*}-r_i,0\},C\}$ exactly when~$\ablue{_{ki}^*}\in[0,C]$ and~\eqref{eq:svm_branches} holds in coordinate~$i$.
So the first block of~\eqref{eq:svm_phi} vanishes precisely when~$\abluebold{_k^*}\in[0,C]^{m_k}$ and~\eqref{eq:svm_branches} holds, while its last row is the equality constraint; this is (b) $\iff$ (c).
For uniqueness, whenever one of the three statements holds~$\abluebold{_k^*}$ is the minimiser of~\eqref{eq:svm}, which is unique because~$Q_k(\gamma)\succ0$~\cite[Theorem~6]{Fan2005}.
By~\eqref{eq:svm_assumption} some coordinate~$i$ is free, and there~\eqref{eq:svm_branches} gives~$r_i=0$, so~$\muu{_k}=-\target_{ki}\bigl(Q_k(\gamma)\abluebold{_k^*}-\boldsymbol{1}\bigr)_i$ is determined by~$\abluebold{_k^*}$ alone; this is the usual recovery of the bias from a free support vector, compare~\cite[equation~(27)]{Fan2005}.
That fixes the~$\muu{_k}$ of both~(b) and~(c), and with it~$\boldsymbol{r}$ and hence~$\mlowerbold{},\mupperbold{}$.

For the smoothness claims of~\ref{item:svm_semismooth}, the three pieces~\eqref{eq:svm_pieces} of each row of the first block are~$\ablue{_{ki}}$, $(Q_k(\gamma)\abluebold{_k}-\boldsymbol{1}+\muu{_k}\targetVec_k)_i$ and~$\ablue{_{ki}}-C(\leader)$; the gradient~$Q_k(\gamma)\abluebold{_k}-\boldsymbol{1}+\muu{_k}\targetVec_k$ is affine in~$\follower_k$ and smooth in~$\leader$, and so is every piece.
For~\ref{item:svm_regular} and~\eqref{eq:svm_varpi}, write~$\mathcal{A}\coloneqq\{i:J_i\neq2\}$ for the coordinates that the piece~$J$ assigns to a bound and~$\mathcal{I}\coloneqq\{i:J_i=2\}$ for the free ones.
A piece active at the graph point has~$\mathcal{I}\neq\emptyset$: by~\eqref{eq:svm_assumption} some coordinate has~$0<\ablue{_{ki}^*}<C$, so its entry of~$Q_k(\gamma)\abluebold{_k^*}-\boldsymbol{1}+\muu{_k^*}\targetVec_k$ vanishes by~\eqref{eq:svm_branches}, the argument of the projection in that coordinate is~$\ablue{_{ki}^*}\in(0,C)$, and only the free branch is active there.
Now let~$J$ be any piece with~$\mathcal{I}\neq\emptyset$.
A row in~$\mathcal{A}$ reads~$\ablue{_{ki}}$ or~$\ablue{_{ki}}-C$ and a row in~$\mathcal{I}$ reads~$(Q_k(\gamma)\abluebold{_k}-\boldsymbol{1}+\muu{_k}\targetVec_k)_i$, so differentiating the piece row by row gives, at every~$\follower_k$,
\begin{equation*}
    \Dy{}\phi^J_k(\leader,\follower_k)
    =
    \begin{pmatrix}
        I_{\mathcal{A}} & 0 & 0\\
        Q_{k,\mathcal{I}\mathcal{A}} & Q_{k,\mathcal{I}\mathcal{I}} & \targetVec_{k,\mathcal{I}}\\
        \targetVec_{k,\mathcal{A}}^\top & \targetVec_{k,\mathcal{I}}^\top & 0
    \end{pmatrix}.
\end{equation*}
Write that matrix as~$\left(\begin{smallmatrix}I&0\\P&M\end{smallmatrix}\right)$ with
$M=\left(\begin{smallmatrix}Q_{k,\mathcal{I}\mathcal{I}}&\targetVec_{k,\mathcal{I}}\\\targetVec_{k,\mathcal{I}}^\top&0\end{smallmatrix}\right)$
and~$\|P\|\leq\|Q_k\|+\sqrt{m_k}$.
Since~$\mathcal{I}\neq\emptyset$, eigenvalue interlacing gives~$\lambda_{\min}(Q_k)I\preceq Q_{k,\mathcal{I}\mathcal{I}}\preceq\|Q_k\|_2I$ for the principal submatrix, so~$Q_{k,\mathcal{I}\mathcal{I}}$ is nonsingular.
The Schur complement of~$Q_{k,\mathcal{I}\mathcal{I}}$ in~$M$ is the scalar~$S=-\targetVec_{k,\mathcal{I}}^\top Q_{k,\mathcal{I}\mathcal{I}}^{\inv}\targetVec_{k,\mathcal{I}}$, which satisfies~$|S|\geq\|\targetVec_{k,\mathcal{I}}\|^2/\|Q_k\|_2=|\mathcal{I}|/\|Q_k\|_2\geq1/\|Q_k\|_2$, using~$\target_{ki}^2=1$; hence~$M$ is nonsingular and, bounding its inverse blockwise with~$\|Q_{k,\mathcal{I}\mathcal{I}}^{\inv}\|\leq\lambda_{\min}(Q_k)^{\inv}$ and~$\|\targetVec_{k,\mathcal{I}}\|\leq\sqrt{m_k}$,
\begin{equation*}
    \left\|M^{\inv}\right\|
    \leq
    \left\|Q_{k,\mathcal{I}\mathcal{I}}^{\inv}\right\|
    +\left|S\right|^{\inv}\left(1+\left\|Q_{k,\mathcal{I}\mathcal{I}}^{\inv}\targetVec_{k,\mathcal{I}}\right\|\right)^2
    \leq
    \frac{1}{\lambda_{\min}(Q_k)}+\|Q_k\|_2\left(1+\frac{\sqrt{m_k}}{\lambda_{\min}(Q_k)}\right)^{\!2}.
\end{equation*}
Inverting the block triangular matrix gives~$\left(\begin{smallmatrix}I&0\\-M^{\inv}P&M^{\inv}\end{smallmatrix}\right)$, whose norm is at most~$1+\|M^{\inv}\|(1+\|P\|)$, and~\eqref{eq:svm_varpi} follows.
For the derivative in~$\leader$, claimed in~\ref{item:svm_semismooth} and quantified in~\eqref{eq:svm_Cx}, differentiate the piece row by row: a row assigned to the lower bound reads~$\ablue{_{ki}}$ and does not depend on~$\leader$; one assigned to the upper bound reads~$\ablue{_{ki}}-C(\leader)$, contributing~$-C$ in the first column by~\eqref{eq:svm_reparameterisation}; a free row reads~$(Q_k(\gamma)\abluebold{_k}-\boldsymbol{1}+\muu{_k}\targetVec_k)_i$, which depends on~$\leader$ only through~$\gamma$, contributing~$\gamma\,\partial_\gamma\bigl(Q_k(\gamma)\abluebold{_k}\bigr)_i$ in the second column; and the last row is free of~$\leader$.
Hence
\begin{equation*}
    \Dx{}\phi^J_k(\leader,\follower_k)
    =
    \Bigl[\;
    -C\sum_{i:J_i=3}\boldsymbol{e}_i
    \;\Bigm|\;
    \gamma\,\Pi_{\mathcal{I}}\,Q_k'(\gamma)\abluebold{_k}
    \;\Bigr]\in\R^{(m_k+1)\times2},
\end{equation*}
where~$Q_k'(\gamma)_{ij}\coloneqq-\left\|\data_{ki}-\data_{kj}\right\|^2Q_k(\gamma)_{ij}$ and~$\Pi_{\mathcal{I}}$ zeroes every entry outside~$\mathcal{I}$.
For the bound, the first column has at most~$m_k$ non-zero entries, each of modulus~$C$, so its norm is at most~$C\sqrt{m_k}$.
For the second, $t\mapsto\gamma te^{-\gamma t}$ is bounded by~$e^{-1}$ on~$t\geq0$, so every entry of~$\gamma Q_k'(\gamma)$ has modulus at most~$e^{-1}$ and~$\|\gamma Q_k'(\gamma)\|\leq\|\gamma Q_k'(\gamma)\|_{\mathrm{F}}\leq m_k/e$, which is also the Lipschitz modulus of the second column in~$\abluebold{_k}$; on the tube~$\|\abluebold{_k}\|\leq\|\abluebold{_k^*}\|+\rho\leq C\sqrt{m_k}+\rho$, since~$\abluebold{_k^*}\in[0,C]^{m_k}$, and adding the two columns gives~\eqref{eq:svm_Cx}.
Both columns are smooth in~$\leader$, so~$C_{\phi_x,k}$ and the Lipschitz modulus of~$\Dx{}\phi^J_k$ in~$\leader$ are finite on every bounded~$\mathcal{X}$.
\end{proof}
\subsection{Elastic net hyperparameter tuning}
\label{sup:elastic_net}

The gradient of~\eqref{eq:elastic_lower_level} in~$\follower$ is affine,
\begin{equation}
    \label{eq:elastic_gradient}
    \Dy{}g_k(\leader,\follower)=H_k(\leader)\follower+\boldsymbol{q}_k(\leader),
    \qquad
    \begin{aligned}
    H_k(\leader)&\coloneqq E^\top\!\left(\dataMat_k^\top \dataMat_k+\varrho(\leader)I_d\right)\!E,\\
    \boldsymbol{q}_k(\leader)&\coloneqq-E^\top \dataMat_k^\top\targetVec_k+\boldsymbol{\varlambda}(\leader).
    \end{aligned}
\end{equation}

\begin{proposition}
\label{thm:elastic_constants}
Under the hypotheses of Proposition~\ref{thm:elastic}, for every piece~$J$ active at the graph point, and at every~$\follower_k$,
    \begin{equation}
    \label{eq:elastic_varpi}
        \left\|\Dy{}\phi^J_k(\leader,\follower_k)^\inv\right\|
        \;\leq\;
        \varpi_k\coloneqq
        1+\frac{1+2\left\|\dataMat_k\right\|_2^2+2\varrho(\leader)}{\varrho(\leader)}.
    \end{equation}
    Moreover, the derivative~$\Dx{}\phi^J_k$ of every piece~$J$ is~$2\varrho$\nobreakdash-Lipschitz in~$\follower_k$ and, on a tube of radius~$\rho$ about the graph,
    \begin{equation}
    \label{eq:elastic_Cx}
        \left\|\Dx{}\phi^J_k\right\|
        \leq
        \sqrt{2}\left(\left\|\boldsymbol{\lambda}(\leader)\right\|_\infty+\sqrt{\varrho(\leader)}\left\|\targetVec_k\right\|_2\right)+2\varrho(\leader)\rho
        \eqqcolon C_{\phi_x,k},
    \end{equation}
    which is finite on every bounded~$\mathcal{X}$.
\end{proposition}

\begin{proof}[Proof of Propositions~\ref{thm:elastic} and~\ref{thm:elastic_constants}]
\label{proof:elastic}
Since~$\dataMat_k^\top \dataMat_k+\varrho I_d\succ0$ the objective of~\eqref{eq:elastic_net} is strictly convex and~$\hat{\boldsymbol{\beta}}_k$ is unique.
Any feasible~$\follower$ with~$E\follower=\hat{\boldsymbol{\beta}}_k$ has the same value of the first two terms of~\eqref{eq:elastic_lower_level} and value~$\boldsymbol{\varlambda}^\top\follower=\sum_j\lambda_j(\beta^+_j+\beta^-_j)$ of the third, which for~$\lambda_j>0$ is minimised uniquely by~$\min\{\beta^+_j,\beta^-_j\}=0$; the split is therefore the positive-part split, and it is optimal for~\eqref{eq:elastic_lower_level}.
Property~\eqref{property:zeros} for~$\mathcal{Y}=\R^{2d}_{\geq0}$ is the complementarity system~$\boldsymbol{0}\leq\follower\perp\Dy{}g_k(\leader,\follower)\geq\boldsymbol{0}$, which by~\eqref{def:ncp_function} is exactly~$\phi_k=\boldsymbol{0}$.
The solution mapping is continuous because~$\hat{\boldsymbol{\beta}}_k$ is the solution of a strongly convex program with continuous data.
The smoothness claims of~\ref{item:elastic_semismooth} hold because the pieces~$y_{ki}$ and~$\bigl(H_k(\leader)\follower_k+\boldsymbol{q}_k(\leader)\bigr)_i$ are affine in~$\follower_k$ and smooth in~$\leader$.
For~\ref{item:elastic_regular} and~\eqref{eq:elastic_varpi}, write~$\mathcal{A}\coloneqq\{i:J_i=1\}$ and~$\mathcal{I}\coloneqq\{i:J_i=2\}$; a piece~$J$ is active at the graph point exactly when~$\Dy{}g_k(\leader,\follower_k)_i=0$ for~$i\in\mathcal{I}$ and~$y_{ki}=0$ for~$i\in\mathcal{A}$.
By~\eqref{eq:elastic_gradient} the entries~$j$ and~$j+d$ of~$\Dy{}g_k$ sum to~$2\lambda_j>0$, so at most one of them vanishes, and~$\mathcal{I}$ contains at most one of the indices~$j$ and~$j+d$ for each feature~$j$.
Ordering the rows and columns as~$(\mathcal{A},\mathcal{I})$,
\begin{equation*}
    \Dy{}\phi^J_k(\leader,\follower_k)
    =
    \begin{pmatrix}
        I_{\mathcal{A}} & 0\\
        H_{k,\mathcal{I}\mathcal{A}} & H_{k,\mathcal{I}\mathcal{I}}
    \end{pmatrix}
\end{equation*}
at every~$\follower_k$.
The columns of~$E$ indexed by~$\mathcal{I}$ are distinct signed unit vectors, so~$E_{\cdot\mathcal{I}}$ has orthonormal columns; hence
$H_{k,\mathcal{I}\mathcal{I}}=E_{\cdot\mathcal{I}}^\top(\dataMat_k^\top \dataMat_k+\varrho I_d)E_{\cdot\mathcal{I}}\succeq\varrho I_{\mathcal{I}}$
and the matrix is nonsingular.
Splitting the inverse into its three nonzero blocks and using~$\|E\|_2^2=2$,
\begin{equation*}
    \left\|\bigl(\Dy{}\phi^J_k\bigr)^\inv\right\|
    \leq
    1+\left\|H_{k,\mathcal{I}\mathcal{I}}^\inv\right\|\left(1+\left\|H_{k,\mathcal{I}\mathcal{A}}\right\|\right)
    \leq
    1+\frac{1+\left\|H_k\right\|}{\varrho},
    \qquad
    \left\|H_k\right\|\leq2\left(\left\|\dataMat_k\right\|_2^2+\varrho\right).
\end{equation*}
For the derivative in~$\leader$, claimed in~\ref{item:elastic_semismooth} and quantified in~\eqref{eq:elastic_Cx}, the derivative of the piece~$J$ in the upper-level variable consists of the rows indexed by~$\mathcal{I}$ of
\begin{equation*}
    \Dx{}\!\left(\Dy{}g_k(\leader,\follower_k)\right)
    =
    \left[\;
    \begin{matrix}\diag\boldsymbol{\lambda}(\leader)\\\diag\boldsymbol{\lambda}(\leader)\end{matrix}
    \;\middle|\;
    \varrho(\leader)
    \begin{matrix}\left(\ \ E\follower_k\right)\\\left(-E\follower_k\right)\end{matrix}
    \;\right]
    \in\R^{2d\times(d+1)}
\end{equation*}
and zeros elsewhere, as differentiating~\eqref{eq:elastic_gradient} using~\eqref{eq:elastic_reparameterisation} shows: the first~$d$ columns come from~$\partial\boldsymbol{\varlambda}/\partial x_j=\lambda_j(\boldsymbol{e}_j;\boldsymbol{e}_j)$ and the last from~$\varrho E^\top E\follower_k=\varrho(E\follower_k;-E\follower_k)$, whose Lipschitz modulus in~$\follower_k$ is~$\varrho\|E^\top E\|=2\varrho$.
The rows of the piece outside~$\mathcal{I}$ read~$y_{ki}$ and do not depend on~$\leader$.
For the bound, $\tfrac{\varrho}{2}\|\hat{\boldsymbol{\beta}}_k\|^2\leq\tfrac{1}{2}\|\targetVec_k\|^2$ by comparing the value of~\eqref{eq:elastic_net} at~$\hat{\boldsymbol{\beta}}_k$ with its value at the origin, and on the tube~$\|E\follower_k\|\leq\|\hat{\boldsymbol{\beta}}_k\|+\sqrt{2}\rho$.
\end{proof}
\subsection{Poisoning attack}
\label{sup:poisoning_attack}

Write~$\sigma(\theta)\coloneqq\left(1+e^{-\theta}\right)^{\inv}$ for the logistic link and~$\theta_i\coloneqq-\target_i\boldsymbol{w}^\top\data^{\text{P}}_i(\leader)$, so that the gradient in the first block of~\eqref{eq:poison_phi} is
\begin{equation*}
    \nabla_{\boldsymbol{w}}g(\leader,\boldsymbol{w})
    =\varrho\boldsymbol{w}-\frac{1}{m}\sum_{i=1}^{m}\sigma(\theta_i)\,\target_i\,\data^{\text{P}}_i(\leader).
\end{equation*}
The derivative required in line~\ref{line:automatic_differentiation} of Algorithm~\ref{alg:GAID} is then, for each training point~$i$,
\begin{equation}
    \label{eq:poison_Dx_phi}
    \begin{aligned}
    % ...
    &\nabla_{\leader_i}\phi(\leader,\follower)_{1:d}
    =
    -\frac{\epsilon}{m}
    \Bigl(
        \sigma'(\theta_i)\,\data^{\text{P}}_i(\leader)\boldsymbol{w}^\top
        -\target_i\,\sigma(\theta_i)\,I_d
    \Bigr)
    \diag\left(1-\tanh^2\leader_i\right)
    \in\R^{d\times d},\\
    % ...
    &\nabla_{\leader_i}\phi(\leader,\follower)_{d+1}=\boldsymbol{0}.
    \end{aligned}
\end{equation}

\begin{proof}[Proof of Proposition~\ref{thm:poison}]
\label{proof:poison}
The point~$\boldsymbol{w}=\boldsymbol{0}$ is strictly feasible, giving Slater's condition, so the~\gls{KKT} conditions are necessary and sufficient.
The objective of~\eqref{eq:poison_capped_logistic} is strictly convex, since the logistic loss is convex and~$\tfrac{\varrho}{2}\|\boldsymbol{w}\|^2$ is strictly convex, so~$\boldsymbol{w}$ is unique.
The gradient of the active constraint is~$\nabla_{\boldsymbol{w}}u=-2\boldsymbol{w}$, which is nonzero whenever the constraint is active because then~$\|\boldsymbol{w}\|_2^2=R>0$; \gls{LICQ} holds and~$\lambda$ is unique.
Lemma~\ref{thm:kkt_pointwise}\ref{item:kkt_zeros} then gives the characterisation.
For the~\gls{SSOSC}, $\nabla^2_{\boldsymbol{w}\boldsymbol{w}}\mathcal{L}=\nabla^2_{\boldsymbol{w}\boldsymbol{w}}g+2\lambda I_d$ and~$\nabla^2_{\boldsymbol{w}\boldsymbol{w}}g=\tfrac{1}{m}\sum_i\sigma'(\theta_i)\,\data^{\text{P}}_i(\leader)\,\data^{\text{P}}_i(\leader)^\top+\varrho I_d\succeq\varrho I_d$, while~$\lambda\geq0$.
For~\ref{item:poison_smooth}, the pieces are those of~\eqref{eq:kkt_pieces}, and they involve~$\leader$ only through~$\tanh$ and the logistic link, both real-analytic.
For the bound on~$\Dx{}\phi^J$, only the first block depends on~$\leader$, and on the tube~$\|\boldsymbol{w}\|_2\leq\sqrt{R}+\rho$, feasibility forcing~$\|\boldsymbol{w}\|_2\leq\sqrt{R}$ at the solution; with~$\sigma\leq1$, $\sigma'\leq\tfrac{1}{4}$ and~$|1-\tanh^2|\leq1$, \eqref{eq:poison_Dx_phi} gives
$\|\nabla_{\leader_i}\phi^J\|\leq\tfrac{\epsilon}{m}\bigl(\tfrac{1}{4}(\sqrt{R}+\rho)\left(\|\data_i\|+\epsilon\sqrt{d}\right)+1\bigr)$,
so~$\|\Dx{}\phi^J\|\leq\sqrt{m}\max_i\|\nabla_{\leader_i}\phi^J\|\eqqcolon C_{\phi_x}$ uniformly in~$\leader$.
For~\ref{item:poison_regular}, the lower-level depends on~$\leader$ only through the perturbations~$\epsilon\tanh\left(\leader_i\right)\in[-\epsilon,\epsilon]^d$, and~\ref{item:poison_unique} holds for every perturbation in that compact box.
Robinson's strong regularity~\citep{Robinson1980} then makes the primal-dual solution a continuous function of the perturbations; Lemma~\ref{thm:kkt_pointwise}\ref{item:kkt_regular} makes the Jacobian of every piece active at the graph point nonsingular; and continuity and compactness, as in the proof of Proposition~\ref{thm:kkt_stationarity_admissible} with the compact box of perturbations in place of~$\overline{\mathcal{X}}$, make the bounds on the inverses, and the Lipschitz moduli of the piece derivatives, uniform on a tube of some radius~$\rho>0$.
Assumption~$(\ref{ass:f})$ follows from the smoothness of the validation loss on bounded sets of~$\boldsymbol{w}$.
For the exceptional set, $\lambda=0$ and~$\|\boldsymbol{w}\|_2^2=R$ together say that the unconstrained minimiser~$\boldsymbol{w}_0(\leader)$ of~$g(\leader,\cdot)$ has norm exactly~$\sqrt{R}$.
Since~$g$ is real-analytic in~$(\leader,\boldsymbol{w})$ and strongly convex in~$\boldsymbol{w}$, the map~$\boldsymbol{w}_0$ is real-analytic by the implicit function theorem, so the exceptional set is the zero set of the real-analytic function~$\leader\mapsto\|\boldsymbol{w}_0(\leader)\|_2^2-R$ on the connected set~$\R^{md}$: either all of~$\R^{md}$, or Lebesgue-null with dense complement, and every parameter in its complement is one at which a single piece is active.
\end{proof}
\subsection{Representation learning}
\label{sup:representation_learning}

The gradient of~\eqref{eq:representation_simplex_head} with respect to~$\boldsymbol{w}$ is affine,
\begin{equation}
    \label{eq:representation_gradient}
    \nabla_{\boldsymbol{w}}g_k(\leader,\boldsymbol{w})
    =H_k(\leader)\boldsymbol{w}-\tfrac{1}{m_k}\Phi_k(\leader)^\top\targetVec_k,
    \qquad
    H_k(\leader)\coloneqq\tfrac{1}{m_k}\Phi_k(\leader)^\top\Phi_k(\leader)+\varrho I_r.
\end{equation}
Let~$\boldsymbol{\lambda}\in\R^r$ and~$\mu\in\R$ be the Lagrange multipliers corresponding to the inequality and equality constraints respectively.
The stationarity condition of the Lagrangian of the lower-level then reads~$\nabla_{\boldsymbol{w}}g_k-\boldsymbol{\lambda}-\mu\boldsymbol{1}=\boldsymbol{0}$, and substituting~$\boldsymbol{\lambda}=\nabla_{\boldsymbol{w}}g_k-\mu\boldsymbol{1}$ into the complementarity conditions leaves
\begin{equation}
    \label{eq:representation_complementarity}
    \boldsymbol{0}\leq\boldsymbol{w}
    \;\perp\;
    \nabla_{\boldsymbol{w}}g_k(\leader,\boldsymbol{w})-\mu\boldsymbol{1}\geq\boldsymbol{0},
    \qquad
    \boldsymbol{1}^\top\boldsymbol{w}=1,
\end{equation}
which is the system that~\eqref{eq:representation_phi} writes with the~$\min$ function.

\begin{proposition}
\label{thm:representation_constants}
Under the hypotheses of Proposition~\ref{thm:representation}, for every piece~$J$ active at the graph point and every~$\follower_k$,
\begin{equation}
\label{eq:representation_varpi}
    \left\|\Dy{}\phi^J_k(\leader,\follower_k)^\inv\right\|
    \;\leq\;
    \varpi_k\coloneqq
    1+
    \frac{\left\|H_k(\leader)\right\|\left(\left(1+\varrho\right)^2+1\right)}{\varrho^{2}}
    \left(1+\left\|H_k(\leader)\right\|+\sqrt{r}\right).
\end{equation}
\end{proposition}

\begin{proof}[Proof of Propositions~\ref{thm:representation} and~\ref{thm:representation_constants}]
\label{proof:representation}
For~\ref{item:representation_unique}, $H_k\succeq\varrho I_r\succ0$, so~$g_k$ is strictly convex and, furthermore, the feasible set is the unit simplex which is compact, so the solution exists and is unique.
The gradients of the constraints active at~$\boldsymbol{w}_k$ are~$\{\boldsymbol{e}_j\}_{j:w_{kj}=0}$ together with~$\boldsymbol{1}$; since~$\boldsymbol{1}^\top\boldsymbol{w}_k=1$ some~$w_{kj}$ is positive, so~$\boldsymbol{1}$ is not in the span of the others and~\gls{LICQ} holds at every point of the simplex.
The elimination leading to~\eqref{eq:representation_complementarity} is an equivalence, so the zeros of~\eqref{eq:representation_phi} are the~\gls{KKT} pairs, which by convexity and~\gls{LICQ} form the singleton~$\{{}y_k(\leader)\}$.
The solution mapping is continuous by Robinson's strong regularity~\cite{Robinson1980}, since~\gls{LICQ} holds unconditionally and~$H_k\succ0$ gives the~\gls{SSOSC}.
For~\ref{item:representation_semismooth}, the pieces are~$w_{kj}$, $\nabla_{\boldsymbol{w}}g_k(\leader,\boldsymbol{w}_k)_j-\mu_k$ and the last row; by~\eqref{eq:representation_gradient} they are affine in~$\follower_k$, and they depend on~$\leader$ only through~$H_k(\leader)$ and~$\Phi_k(\leader)^\top\targetVec_k$, which inherit the smoothness of~$\Psi_{\leader}$.
For~\ref{item:representation_regular} and~\eqref{eq:representation_varpi}, a piece~$J$ is active at the graph point exactly when~$\nabla_{\boldsymbol{w}}g_{k,j}-\mu_k=0$ if~$J_j=2$ and~$w_{kj}=0$ if~$J_j=1$; in particular~$J_j=2$ for every~$j$ with~$w_{kj}>0$, and there is at least one such~$j$.
Differentiating the piece row by row gives, at every~$\follower_k$,
\begin{equation*}
    \Dy{}\phi^J_k(\leader,\follower_k)
    =
    \begin{pmatrix}
        I_{\mathcal{A}} & 0 & 0\\
        H_{k,\mathcal{I}\mathcal{A}} & H_{k,\mathcal{I}\mathcal{I}} & -\boldsymbol{1}_{\mathcal{I}}\\
        -\boldsymbol{1}_{\mathcal{A}}^\top & -\boldsymbol{1}_{\mathcal{I}}^\top & 0
    \end{pmatrix},
    \qquad
    \mathcal{I}\coloneqq\{j:J_j=2\},
    \quad
    \mathcal{A}\coloneqq\{j:J_j=1\}.
\end{equation*}
Write that matrix as~$\left(\begin{smallmatrix}I&0\\P&M\end{smallmatrix}\right)$ with
$M=\left(\begin{smallmatrix}H_{k,\mathcal{I}\mathcal{I}}&-\boldsymbol{1}_{\mathcal{I}}\\-\boldsymbol{1}_{\mathcal{I}}^\top&0\end{smallmatrix}\right)$
and~$\|P\|\leq\|H_k\|+\sqrt{r}$.
The Schur complement of~$H_{k,\mathcal{I}\mathcal{I}}$ in~$M$ is the scalar~$S=-\boldsymbol{1}_{\mathcal{I}}^\top H_{k,\mathcal{I}\mathcal{I}}^\inv\boldsymbol{1}_{\mathcal{I}}$, which satisfies~$|S|\geq|\mathcal{I}|/\|H_k\|>0$; hence~$M$ is nonsingular and, bounding its inverse blockwise with~$\|H_{k,\mathcal{I}\mathcal{I}}^\inv\|\leq\varrho^\inv$, $\|\boldsymbol{1}_{\mathcal{I}}\|=\sqrt{|\mathcal{I}|}$ and~$|\mathcal{I}|\geq1$,
\begin{equation*}
    \left\|M^\inv\right\|
    \leq
    \frac{1}{\varrho}
    +\frac{\left\|H_k\right\|}{\varrho^{2}}
    +\frac{2\left\|H_k\right\|}{\varrho}
    +\left\|H_k\right\|
    \leq
    \frac{\left\|H_k\right\|\left(\left(1+\varrho\right)^2+1\right)}{\varrho^{2}},
\end{equation*}
the last step using~$\varrho\leq\|H_k\|$.
Finally~$\left(\begin{smallmatrix}I&0\\P&M\end{smallmatrix}\right)^\inv=\left(\begin{smallmatrix}I&0\\-M^\inv P&M^\inv\end{smallmatrix}\right)$ gives~\eqref{eq:representation_varpi}.
Since~$\|H_k(\leader)\|\leq\|\Phi_k(\leader)\|_2^2/m_k+\varrho$, the constant~$\varpi_k$ depends only on~$\varrho$, $r$ and~$\|\Phi_k(\leader)\|_2$, as Proposition~\ref{thm:representation}\ref{item:representation_regular} states.
\end{proof}
\section{Additional material on the numerical experiments}
\label{sup:numerical_experiments}

This section supplements Section~\ref{sec:numerical_experiments} of the paper.
\subsection{Experiments on the error bounds}
\label{sup:error_bounds}

\begin{figure}[t]
    \centering
    \includegraphics[width=\textwidth]{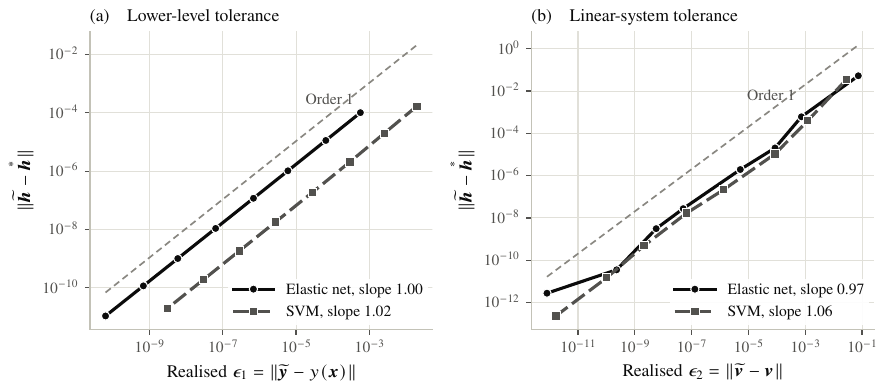}
    \caption{The hypergradient approximation error against each tolerance of~\gls{GAID}, varied in turn}
    \label{fig:exp_bounds}
\end{figure}

Figure~\ref{fig:exp_bounds} varies first the lower-level solve tolerance~$\epsilon_1$, see panel~(a), and then the linear system tolerance~$\epsilon_2$, see panel~(b), while keeping the other tolerance fixed.
The true hypergradient~$h(\leader,\AaaTrue)$ is computed by setting the lower-level tolerance to~$10^{-13}$ and solving the linear system exactly.
$\epsilon_1$ is~$\|\followerApprox-{}y(\leader)\|$, measured against a lower-level solution computed to~$10^{-13}$, and~$\epsilon_2$ is~$\|\vvvApprox-\vvv\|$, measured against an exact solve of the linear system.
The error in the approximated hypergradient~$\hgApprox(\leader)$ has order~\ElasticTolEpsOneSlope{} and~\SvmTolEpsOneSlope{} in~$\epsilon_1$ and~\ElasticTolEpsTwoSlope{} and~\SvmTolEpsTwoSlope{} in~$\epsilon_2$, which matches the bound~$\epsilon_3=\mathcal{O}(\epsilon_1^2)+\mathcal{O}(\epsilon_2^2)$ on the squared error of Theorem~\ref{thm:generalised_hypergradient_approximation_error_bound}.

\subsection{Comparison with reformulations and hypergradient methods}
\label{sup:comparison}

The same starting parameter is given to all methods.
The KKT reformulations are also given an exact lower-level~\gls{KKT} point of the starting parameter.

Now we discuss the choice of step size.
Each first-order method uses Adam~\citep{Kingma2015} with its own, independent step size.
These are selected using a grid search over held-out tuning instance.
The grid has seven points chosen uniformly along the logarithmic interval spanning~$3\times10^{-3}$ to~$3\times10^{0}$.
If one of the endpoints is chosen, e.g. $3\times10^{-3}$ or $3\times10^{0}$, the grid is extended (again logarithmic) beyond that endpoint.
This is repeated until the best step size is not at an endpoint of the interval.
Table~\ref{tab:exp_steps} lists the steps selected for the small instances.
The step sizes of the medium and large instances were tuned afresh.

\begin{table}[h]
    \centering
    \footnotesize
    \caption[Step sizes selected by tuning]{The step sizes selected on the tuning instance of each application. 
    The Adam steps of the five methods driven by Adam; the first trial step of the line search in GAM; and the two second-order methods have no step size to tune.}
    \label{tab:exp_steps}
    \begin{tabular}{lrrrr}
        \toprule
        Method & SVM & elastic net & poisoning & representation\\
        \midrule
        Generalised~\gls{AID} & \SvmSmallImplicitStep & \ElasticSmallImplicitStep & \PoisonSmallImplicitStep & \RepresentationSmallImplicitStep\\
        \gls{KKT} penalisation & \SvmSmallKktPenFirstStep & \ElasticSmallKktPenFirstStep & \PoisonSmallKktPenFirstStep & \RepresentationSmallKktPenFirstStep\\
        \gls{KKT} relaxation & \SvmSmallKktRelFirstStep & \ElasticSmallKktRelFirstStep & \PoisonSmallKktRelFirstStep & \RepresentationSmallKktRelFirstStep\\
        Value function & \SvmSmallValueFirstStep & \ElasticSmallValueFirstStep & \PoisonSmallValueFirstStep & \RepresentationSmallValueFirstStep\\
        BSG~\cite{Giovannelli2025} & \SvmSmallBsgStep & \ElasticSmallBsgStep & \PoisonSmallBsgStep & \RepresentationSmallBsgStep\\
        GAM~\cite{Xu_2023}, first trial step & \SvmSmallGamStep & \ElasticSmallGamStep & \PoisonSmallGamStep & \RepresentationSmallGamStep\\
        \bottomrule
    \end{tabular}
\end{table}

The gradient approximation method of Xu and Zhu~\cite{Xu_2023} is parameterised with, in their notation,~$\epsilon_0=0.3$, $\gamma=0.3$,~$\beta=0.5$, $\nu_0=10^{-2}\|\boldsymbol{g}^0\|$, $\theta_\nu=\theta_\epsilon=1/2$ and~$\delta=10^{-8}$.

The method of Giovannelli et al.~\cite{Giovannelli2025} is implemented to read its multipliers from the lower-level solution in closed form, and solves its adjoint system by GMRES without restarts, to the same tolerance as Algorithm~\ref{alg:GAID}, with at most~500 iterations on the small instances and~3000 on the large lower-levels.

The SVM datasets are chosen so that a linear classifier performs very poorly, which ensures the width~$\gamma$ of the kernel is positive.
On data that a linear classifier separates well, the validation loss of~\eqref{eq:svm_bilevel} keeps falling as~$\gamma\searrow0$ and~$C\nearrow\infty$, towards the linear classifier, where the kernel matrix tends to the rank-one matrix~$\targetVec_k\targetVec_k^\top$ and the bound~\eqref{eq:svm_varpi} degrades as the discussion after Proposition~\ref{thm:svm} predicts.
Alternatively, bounds on~$\mathcal{X}$ may be enforced explicitly.
For example,~$(\log C,\log\gamma)$ may be projected onto the box~$[-2,4]\times[-4,2]$.

The real-world instances are set up by selecting random subsamples from the original dataset.
A different subsample is selected for each instance and for the step size tuning instance.
MNIST~\cite{LeCun1998} and rcv1~\cite{Lewis2004} are provided by LIBSVM~\cite{Chang2011}, and Kuzushiji-MNIST~\cite{Clanuwat2018} and Fashion-MNIST~\cite{Xiao2017} are provided by their authors.
In the case of MNIST the examples are labelled~$+1$ when the digit is even and~$-1$ when the digit is odd.
Its pixels are rescaled by a common factor, so that the mean squared distance between two digits is one.
The Bilevel SVM starts at~$C=\gamma=1$, and~$\log\gamma$ remains in~$[-2,2]$.
I.e. this is a task on which a linear classifier performs worse than a Gaussian kernel.
In the case of rcv1 the news stories are labelled~$+1$ if they belong to the corporate/industrial or economics topics (CCAT, ECAT) and~$-1$ when they belong to the government/social or markets topics (GCAT, MCAT).
Stories that belong to both groups are removed.
The features are standardised.
Table~\ref{tab:exp_real} gives additional details of the results from the real world data that were not included in the main article for brevity.

\begin{table}[h]
    \centering
    \footnotesize
    \setlength{\tabcolsep}{3.5pt}
    \renewcommand{\defaultaddspace}{0.25em}
    \caption{Medians over the five instances of each real-world data set at each size, in the notation of Table~\ref{tab:exp_summary} of the paper.
    The first-order~\gls{KKT} reformulations and the second-order penalisation, which are not shown, reach the target on none of these instances.}
    \label{tab:exp_real}
    \begin{tabular}{lrrr@{}lrr@{}lrr@{}lrr@{}lrr@{}l}
\toprule
& & \multicolumn{3}{c}{Generalised \gls{AID}} & \multicolumn{3}{c}{\gls{KKT} relax., 2nd order} & \multicolumn{3}{c}{Value function} & \multicolumn{3}{c}{GAM~\cite{Xu_2023}} & \multicolumn{3}{c}{BSG~\cite{Giovannelli2025}}\\
\cmidrule(lr){3-5}\cmidrule(lr){6-8}\cmidrule(lr){9-11}\cmidrule(lr){12-14}\cmidrule(lr){15-17}
Data set & $n_y$ & gap & \multicolumn{2}{c}{$t$} & gap & \multicolumn{2}{c}{$t$} & gap & \multicolumn{2}{c}{$t$} & gap & \multicolumn{2}{c}{$t$} & gap & \multicolumn{2}{c}{$t$}\\
\midrule
MNIST & 1002 & 0.000 & 9.16 &  & 0.004 & 66.03 &  & 0.986 & -- &  & 0.000 & 15.26 &  & 0.001 & 51.01 & \\
 & 3002 & 0.000 & 37.63 &  & 0.907 & -- &  & 0.979 & -- &  & 0.747 & -- &  & 0.124 & -- & \\
 & 10\,002 & 0.000 & 41.21 &  & 1.000 & -- &  & 0.984 & -- &  & 0.124 & -- &  & 0.502 & -- & \\
\addlinespace
Kuzushiji-MNIST & 3002 & 0.000 & 49.48 &  & 0.634 & -- &  & 0.854 & -- &  & 0.516 & -- &  & 0.081 & 94.75 & $^{*40\%}$\\
 & 10\,002 & 0.000 & 50.79 &  & 1.000 & -- &  & 0.870 & -- &  & 0.683 & -- &  & 0.145 & -- & \\
\addlinespace
Fashion-MNIST & 10\,002 & 0.000 & 13.38 &  & 1.000 & -- &  & 0.969 & -- &  & 0.030 & 58.64 &  & 0.000 & 43.20 & \\
\addlinespace
rcv1 & 2000 & 0.284 & -- &  & 0.000 & 49.92 &  & 0.638 & -- &  & 0.323 & -- &  & 0.352 & -- & \\
 & 20\,000 & 0.099 & -- &  & 1.000 & -- &  & 0.000 & 5.06 &  & 1.000 & -- &  & 0.076 & 98.39 & $^{*20\%}$\\
\bottomrule
\end{tabular}

\end{table}


\preprintbibliography{additional_material}{@S}


\begin{thebibliography}{10}
\providecommand{\url}[1]{{#1}}
\providecommand{\urlprefix}{URL }
\expandafter\ifx\csname urlstyle\endcsname\relax
  \providecommand{\doi}[1]{DOI~\discretionary{}{}{}#1}\else
  \providecommand{\doi}{DOI~\discretionary{}{}{}\begingroup
  \urlstyle{rm}\Url}\fi

\bibitem{Arbel2022}
Arbel, M., Mairal, J.: Amortized implicit differentiation for stochastic
  bilevel optimization.
\newblock In: International Conference on Learning Representations (2022).
\newblock \urlprefix\url{https://openreview.net/forum?id=3PN4iyXBeF}

\bibitem{Chang2011}
Chang, C.C., Lin, C.J.: {LIBSVM}: a library for support vector machines.
\newblock ACM Transactions on Intelligent Systems and Technology (TIST)
  \textbf{2}(3), 1--27 (2011).
\newblock
  \urlprefix\url{https://www.csie.ntu.edu.tw/%7Ecjlin/papers/libsvm.pdf}

\bibitem{Clanuwat2018}
Clanuwat, T., Bober-Irizar, M., Kitamoto, A., Lamb, A., Yamamoto, K., Ha, D.:
  Deep learning for classical {J}apanese literature.
\newblock arXiv preprint arXiv:1812.01718 (2018).
\newblock \urlprefix\url{https://arxiv.org/abs/1812.01718}

\bibitem{DempeDutta2012}
Dempe, S., Dutta, J.: Is bilevel programming a special case of a mathematical
  program with complementarity constraints?
\newblock Mathematical Programming \textbf{131}, 37--48 (2012).
\newblock \urlprefix\url{https://doi.org/10.1007/s10107-010-0342-1}

\bibitem{DempeMehlitz2025}
Dempe, S., Mehlitz, P.: Duality-based single-level reformulations of bilevel
  optimization problems.
\newblock Journal of Optimization Theory and Applications \textbf{205}, 26
  (2025).
\newblock \urlprefix\url{https://doi.org/10.1007/s10957-025-02627-2}

\bibitem{Fan2005}
Fan, R.E., Chen, P.H., Lin, C.J.: Working set selection using second order
  information for training support vector machines.
\newblock Journal of Machine Learning Research \textbf{6}(63), 1889--1918
  (2005).
\newblock \urlprefix\url{http://jmlr.org/papers/v6/fan05a.html}

\bibitem{Ghadimi2018}
Ghadimi, S., Wang, M.: Approximation methods for bilevel programming.
\newblock arXiv preprint arXiv:1802.02246  (2018).
\newblock \urlprefix\url{https://doi.org/10.48550/arXiv.1802.02246}

\bibitem{Giovannelli2025}
Giovannelli, T., Kent, G.D., Vicente, L.N.: Inexact bilevel stochastic gradient
  methods for constrained and unconstrained lower-level problems.
\newblock Journal of Global Optimization \textbf{92}, 569--614 (2025).
\newblock \urlprefix\url{https://doi.org/10.1007/s10898-025-01502-8}

\bibitem{Grazzi2020}
Grazzi, R., Franceschi, L., Pontil, M., Salzo, S.: On the iteration complexity
  of hypergradient computation.
\newblock In: H.~Daum{\'e}~III, A.~Singh (eds.) Proceedings of the 37th
  International Conference on Machine Learning, \emph{Proceedings of Machine
  Learning Research}, vol. 119, pp. 3748--3758. PMLR (2020).
\newblock \urlprefix\url{https://proceedings.mlr.press/v119/grazzi20a.html}

\bibitem{Hong2023}
Hong, M., Wai, H.T., Wang, Z., Yang, Z.: A two-timescale stochastic algorithm
  framework for bilevel optimization: Complexity analysis and application to
  actor-critic.
\newblock SIAM Journal on Optimization \textbf{33}(1), 147--180 (2023).
\newblock \urlprefix\url{https://doi.org/10.1137/20M1387341}

\bibitem{Ji2021}
Ji, K., Yang, J., Liang, Y.: Bilevel optimization: Convergence analysis and
  enhanced design.
\newblock In: M.~Meila, T.~Zhang (eds.) Proceedings of the 38th International
  Conference on Machine Learning, \emph{Proceedings of Machine Learning
  Research}, vol. 139, pp. 4882--4892. PMLR (2021).
\newblock \urlprefix\url{https://proceedings.mlr.press/v139/ji21c.html}

\bibitem{Kingma2015}
Kingma, D.P., Ba, J.: Adam: A method for stochastic optimization.
\newblock In: International Conference on Learning Representations (ICLR)
  (2015).
\newblock \urlprefix\url{https://arxiv.org/abs/1412.6980}

\bibitem{Kuhn1951}
Kuhn, H.W., Tucker, A.W.: Nonlinear programming.
\newblock In: J.~Neyman (ed.) Proceedings of the Second Berkeley Symposium on
  Mathematical Statistics and Probability, pp. 481--492. University of
  California Press, Berkeley and Los Angeles (1951).
\newblock
  \urlprefix\url{https://projecteuclid.org/proceedings/berkeley-symposium-on-mathematical-statistics-and-probability/Proceedings-of-the-Second-Berkeley-Symposium-on-Mathematical-Statistics-and/Chapter/Nonlinear-Programming/bsmsp/1200500249}

\bibitem{LeCun1998}
LeCun, Y., Bottou, L., Bengio, Y., Haffner, P.: Gradient-based learning applied
  to document recognition.
\newblock Proceedings of the {IEEE} \textbf{86}(11), 2278--2324 (1998).
\newblock \urlprefix\url{https://doi.org/10.1109/5.726791}

\bibitem{Lewis2004}
Lewis, D.D., Yang, Y., Rose, T.G., Li, F.: {RCV1}: A new benchmark collection
  for text categorization research.
\newblock Journal of Machine Learning Research \textbf{5}, 361--397 (2004).
\newblock \urlprefix\url{https://www.jmlr.org/papers/v5/lewis04a.html}

\bibitem{Robinson1980}
Robinson, S.M.: Strongly regular generalized equations.
\newblock Mathematics of Operations Research \textbf{5}(1), 43--62 (1980).
\newblock \urlprefix\url{http://www.jstor.org/stable/3689393}

\bibitem{Shi2024}
Shi, W., Chang, Y., Gu, B.: Double momentum method for lower-level constrained
  bilevel optimization.
\newblock In: R.~Salakhutdinov, Z.~Kolter, K.~Heller, A.~Weller, N.~Oliver,
  J.~Scarlett, F.~Berkenkamp (eds.) Proceedings of the 41st International
  Conference on Machine Learning, \emph{Proceedings of Machine Learning
  Research}, vol. 235, pp. 44838--44864. PMLR (2024).
\newblock \urlprefix\url{https://proceedings.mlr.press/v235/shi24a.html}

\bibitem{Xiao2017}
Xiao, H., Rasul, K., Vollgraf, R.: {Fashion-MNIST}: a novel image dataset for
  benchmarking machine learning algorithms.
\newblock arXiv preprint arXiv:1708.07747 (2017).
\newblock \urlprefix\url{https://arxiv.org/abs/1708.07747}

\bibitem{Xu_2023}
Xu, S., Zhu, M.: Efficient gradient approximation method for constrained
  bilevel optimization.
\newblock Proceedings of the AAAI Conference on Artificial Intelligence
  \textbf{37}(10), 12509--12517 (2023).
\newblock \urlprefix\url{https://doi.org/10.1609/aaai.v37i10.26473}

\end{thebibliography}


\begin{thebibliography}{10}
\providecommand{\url}[1]{{#1}}
\providecommand{\urlprefix}{URL }
\expandafter\ifx\csname urlstyle\endcsname\relax
  \providecommand{\doi}[1]{DOI~\discretionary{}{}{}#1}\else
  \providecommand{\doi}{DOI~\discretionary{}{}{}\begingroup
  \urlstyle{rm}\Url}\fi

\bibitem{Amos2017optnet}
Amos, B., Kolter, J.Z.: {OptNet}: Differentiable optimization as a layer in
  neural networks.
\newblock In: Proceedings of the 34th International Conference on Machine
  Learning, \emph{Proceedings of Machine Learning Research}, vol.~70, pp.
  136--145. PMLR (2017).
\newblock \urlprefix\url{https://proceedings.mlr.press/v70/amos17a.html}

\bibitem{Arbel2022}
Arbel, M., Mairal, J.: Amortized implicit differentiation for stochastic
  bilevel optimization.
\newblock In: International Conference on Learning Representations (2022).
\newblock \urlprefix\url{https://openreview.net/forum?id=3PN4iyXBeF}

\bibitem{Benko2021}
Benko, M., Mehlitz, P.: On implicit variables in optimization theory.
\newblock Journal of Nonsmooth Analysis and Optimization \textbf{2}, 7215
  (2021).
\newblock \urlprefix\url{https://doi.org/10.46298/jnsao-2021-7215}

\bibitem{Bennett2006}
Bennett, K.P., Hu, J., Ji, X., Kunapuli, G., Pang, J.S.: Model selection via
  bilevel optimization.
\newblock In: The 2006 {IEEE} International Joint Conference on Neural Network
  Proceedings, pp. 1922--1929. {IEEE} (2006).
\newblock \urlprefix\url{https://doi.org/10.1109/IJCNN.2006.246935}

\bibitem{Bertinetto2019}
Bertinetto, L., Henriques, J.F., Torr, P.H.S., Vedaldi, A.: Meta-learning with
  differentiable closed-form solvers.
\newblock In: International Conference on Learning Representations (ICLR)
  (2019).
\newblock \urlprefix\url{https://arxiv.org/abs/1805.08136}

\bibitem{Bertrand2020}
Bertrand, Q., Klopfenstein, Q., Blondel, M., Vaiter, S., Gramfort, A., Salmon,
  J.: Implicit differentiation of {L}asso-type models for hyperparameter
  optimization.
\newblock In: Proceedings of the 37th International Conference on Machine
  Learning, \emph{Proceedings of Machine Learning Research}, vol. 119, pp.
  810--821. PMLR (2020).
\newblock \urlprefix\url{https://proceedings.mlr.press/v119/bertrand20a.html}

\bibitem{Bertrand2022}
Bertrand, Q., Klopfenstein, Q., Massias, M., Blondel, M., Vaiter, S., Gramfort,
  A., Salmon, J.: Implicit differentiation for fast hyperparameter selection in
  non-smooth convex learning.
\newblock Journal of Machine Learning Research \textbf{23}(149), 1--43 (2022).
\newblock \urlprefix\url{http://jmlr.org/papers/v23/21-0486.html}

\bibitem{Biggio2012}
Biggio, B., Nelson, B., Laskov, P.: Poisoning attacks against support vector
  machines.
\newblock In: Proceedings of the 29th International Conference on Machine
  Learning, pp. 1467--1474. Omnipress (2012).
\newblock \urlprefix\url{https://arxiv.org/abs/1206.6389}

\bibitem{Blondel2022}
Blondel, M., Berthet, Q., Cuturi, M., Frostig, R., Hoyer, S., Llinares-Lopez,
  F., Pedregosa, F., Vert, J.P.: Efficient and modular implicit
  differentiation.
\newblock In: S.~Koyejo, S.~Mohamed, A.~Agarwal, D.~Belgrave, K.~Cho, A.~Oh
  (eds.) Advances in Neural Information Processing Systems, vol.~35, pp.
  5230--5242. Curran Associates, Inc. (2022).
\newblock \urlprefix\url{https://doi.org/10.52202/068431-0378}

\bibitem{Bolte2021}
Bolte, J., Le, T., Pauwels, E., Silveti-Falls, T.: Nonsmooth implicit
  differentiation for machine-learning and optimization.
\newblock In: M.~Ranzato, A.~Beygelzimer, Y.~Dauphin, P.~Liang, J.W. Vaughan
  (eds.) Advances in Neural Information Processing Systems, vol.~34, pp.
  13537--13549. Curran Associates, Inc. (2021).
\newblock
  \urlprefix\url{https://proceedings.neurips.cc/paper/2021/hash/70afbf2259b4449d8ae1429e054df1b1-Abstract.html}

\bibitem{BoltePauwels2021}
Bolte, J., Pauwels, E.: Conservative set valued fields, automatic
  differentiation, stochastic gradient methods and deep learning.
\newblock Mathematical Programming \textbf{188}, 19--51 (2021).
\newblock \urlprefix\url{https://doi.org/10.1007/s10107-020-01501-5}

\bibitem{Bolte2024}
Bolte, J., Pauwels, E., Silveti-Falls, A.: Differentiating nonsmooth solutions
  to parametric monotone inclusion problems.
\newblock {SIAM} Journal on Optimization \textbf{34}(1), 71--97 (2024).
\newblock \urlprefix\url{https://doi.org/10.1137/22M1541630}

\bibitem{Boser1992}
Boser, B.E., Guyon, I.M., Vapnik, V.N.: A training algorithm for optimal margin
  classifiers.
\newblock In: Proceedings of the fifth annual workshop on Computational
  learning theory, pp. 144--152 (1992).
\newblock \urlprefix\url{https://doi.org/10.1145/130385.130401}

\bibitem{Byrd2006}
Byrd, R.H., Nocedal, J., Waltz, R.A.: {KNITRO}: {A}n integrated package for
  nonlinear optimization.
\newblock In: G.~Di~Pillo, M.~Roma (eds.) Large-Scale Nonlinear Optimization,
  \emph{Nonconvex Optim. Appl.}, vol.~83, pp. 35--59. Springer US, Boston, MA
  (2006).
\newblock \urlprefix\url{https://doi.org/10.1007/0-387-30065-1_4}

\bibitem{Carlini2017}
Carlini, N., Wagner, D.: Towards evaluating the robustness of neural networks.
\newblock In: 2017 IEEE Symposium on Security and Privacy (SP), pp. 39--57.
  IEEE (2017).
\newblock \urlprefix\url{https://doi.org/10.1109/SP.2017.49}

\bibitem{Clanuwat2018}
Clanuwat, T., Bober-Irizar, M., Kitamoto, A., Lamb, A., Yamamoto, K., Ha, D.:
  Deep learning for classical {J}apanese literature.
\newblock arXiv preprint arXiv:1812.01718 (2018).
\newblock \urlprefix\url{https://arxiv.org/abs/1812.01718}

\bibitem{Clarke1983}
Clarke, F.H.: Optimization and Nonsmooth Analysis.
\newblock Wiley, New York (1983).
\newblock \urlprefix\url{https://doi.org/10.1137/1.9781611971309}

\bibitem{Cortes1995}
Cortes, C., Vapnik, V.: Support-vector networks.
\newblock Machine Learning \textbf{20}, 273--297 (1995).
\newblock \urlprefix\url{https://doi.org/10.1007/BF00994018}

\bibitem{Dempe2002}
Dempe, S.: Foundations of Bilevel Programming.
\newblock Springer New York (2002).
\newblock \urlprefix\url{https://doi.org/10.1007/b101970}

\bibitem{DempeDutta2012}
Dempe, S., Dutta, J.: Is bilevel programming a special case of a mathematical
  program with complementarity constraints?
\newblock Mathematical Programming \textbf{131}, 37--48 (2012).
\newblock \urlprefix\url{https://doi.org/10.1007/s10107-010-0342-1}

\bibitem{DempeMordukhovichZemkoho2012}
Dempe, S., Mordukhovich, B.S., Zemkoho, A.B.: Sensitivity analysis for
  two‐level value functions with applications to bilevel programming.
\newblock SIAM Journal on Optimization \textbf{22}(4), 1309--1343 (2012).
\newblock \urlprefix\url{https://doi.org/10.1137/110845197}

\bibitem{dempe2020bilevel}
Dempe, S., Zemkoho, A. (eds.): Bilevel Optimization: Advances and Next
  Challenges, \emph{Springer Optimization and Its Applications}, vol. 161.
\newblock Springer, Cham (2020).
\newblock
  \urlprefix\url{https://link.springer.com/book/10.1007/978-3-030-52119-6}

\bibitem{Domke2012}
Domke, J.: Generic methods for optimization-based modeling.
\newblock In: N.D. Lawrence, M.~Girolami (eds.) Proceedings of the Fifteenth
  International Conference on Artificial Intelligence and Statistics,
  \emph{Proceedings of Machine Learning Research}, vol.~22, pp. 318--326. PMLR,
  La Palma, Canary Islands (2012).
\newblock \urlprefix\url{https://proceedings.mlr.press/v22/domke12.html}

\bibitem{Dontchev1995}
Dontchev, A.L.: Implicit function theorems for generalized equations.
\newblock Mathematical Programming \textbf{70}(1), 91--106 (1995).
\newblock \urlprefix\url{https://doi.org/10.1007/BF01585930}

\bibitem{Dontchev2009}
Dontchev, A.L., Rockafellar, R.T.: Implicit functions and solution mappings: A
  view from variational analysis.
\newblock Springer Monographs in Mathematics. Springer, New York (2009).
\newblock \urlprefix\url{https://doi.org/10.1007/978-0-387-87821-8}

\bibitem{Facchinei2003}
Facchinei, F., Pang, J.S.: Finite-Dimensional Variational Inequalities and
  Complementarity Problems.
\newblock Springer Series in Operations Research. Springer, New York (2003).
\newblock \urlprefix\url{https://doi.org/10.1007/b97543}

\bibitem{Fiacco1976}
Fiacco, A.V.: Sensitivity analysis for nonlinear programming using penalty
  methods.
\newblock Mathematical Programming \textbf{10}(1), 287--311 (1976).
\newblock \urlprefix\url{https://doi.org/10.1007/BF01580677}

\bibitem{Fischer1992}
Fischer, A.: A special {N}ewton-type optimization method.
\newblock Optimization \textbf{24}(3--4), 269--284 (1992).
\newblock \urlprefix\url{https://doi.org/10.1080/02331939208843795}

\bibitem{Franceschi2018}
Franceschi, L., Frasconi, P., Salzo, S., Grazzi, R., Pontil, M.: Bilevel
  programming for hyperparameter optimization and meta-learning.
\newblock In: J.~Dy, A.~Krause (eds.) Proceedings of the 35th International
  Conference on Machine Learning, \emph{Proceedings of Machine Learning
  Research}, vol.~80, pp. 1568--1577. PMLR (2018).
\newblock \urlprefix\url{https://proceedings.mlr.press/v80/franceschi18a.html}

\bibitem{Ghadimi2018}
Ghadimi, S., Wang, M.: Approximation methods for bilevel programming.
\newblock arXiv preprint arXiv:1802.02246  (2018).
\newblock \urlprefix\url{https://doi.org/10.48550/arXiv.1802.02246}

\bibitem{Giovannelli2025}
Giovannelli, T., Kent, G.D., Vicente, L.N.: Inexact bilevel stochastic gradient
  methods for constrained and unconstrained lower-level problems.
\newblock Journal of Global Optimization \textbf{92}, 569--614 (2025).
\newblock \urlprefix\url{https://doi.org/10.1007/s10898-025-01502-8}

\bibitem{Grazzi2020}
Grazzi, R., Franceschi, L., Pontil, M., Salzo, S.: On the iteration complexity
  of hypergradient computation.
\newblock In: H.~Daum{\'e}~III, A.~Singh (eds.) Proceedings of the 37th
  International Conference on Machine Learning, \emph{Proceedings of Machine
  Learning Research}, vol. 119, pp. 3748--3758. PMLR (2020).
\newblock \urlprefix\url{https://proceedings.mlr.press/v119/grazzi20a.html}

\bibitem{Grazzi2024}
Grazzi, R., Pontil, M., Salzo, S.: Nonsmooth implicit differentiation:
  Deterministic and stochastic convergence rates.
\newblock In: R.~Salakhutdinov, Z.~Kolter, K.~Heller, A.~Weller, N.~Oliver,
  J.~Scarlett, F.~Berkenkamp (eds.) Proceedings of the 41st International
  Conference on Machine Learning, \emph{Proceedings of Machine Learning
  Research}, vol. 235, pp. 16250--16274. PMLR (2024).
\newblock \urlprefix\url{https://proceedings.mlr.press/v235/grazzi24a.html}

\bibitem{Hintermuller2002}
Hinterm{\"u}ller, M., Ito, K., Kunisch, K.: The primal-dual active set strategy
  as a semismooth {N}ewton method.
\newblock SIAM Journal on Optimization \textbf{13}(3), 865--888 (2002).
\newblock \urlprefix\url{https://doi.org/10.1137/S1052623401383558}

\bibitem{Hong2023}
Hong, M., Wai, H.T., Wang, Z., Yang, Z.: A two-timescale stochastic algorithm
  framework for bilevel optimization: Complexity analysis and application to
  actor-critic.
\newblock SIAM Journal on Optimization \textbf{33}(1), 147--180 (2023).
\newblock \urlprefix\url{https://doi.org/10.1137/20M1387341}

\bibitem{Hu2004}
Hu, X.M., Ralph, D.: Convergence of a penalty method for mathematical
  programming with complementarity constraints.
\newblock Journal of Optimization Theory and Applications \textbf{123},
  365--390 (2004).
\newblock \urlprefix\url{https://doi.org/10.1007/s10957-004-5154-0}

\bibitem{Izmailov2003}
Izmailov, A.F., Solodov, M.V.: {K}arush--{K}uhn--{T}ucker systems: regularity
  conditions, error bounds and a class of {N}ewton-type methods.
\newblock Mathematical Programming \textbf{95}, 631--650 (2003).
\newblock \urlprefix\url{https://doi.org/10.1007/s10107-002-0346-6}

\bibitem{Ji2021}
Ji, K., Yang, J., Liang, Y.: Bilevel optimization: Convergence analysis and
  enhanced design.
\newblock In: M.~Meila, T.~Zhang (eds.) Proceedings of the 38th International
  Conference on Machine Learning, \emph{Proceedings of Machine Learning
  Research}, vol. 139, pp. 4882--4892. PMLR (2021).
\newblock \urlprefix\url{https://proceedings.mlr.press/v139/ji21c.html}

\bibitem{KeerthiLin2003asymptotic}
Keerthi, S.S., Lin, C.J.: Asymptotic behaviors of support vector machines with
  {G}aussian kernel.
\newblock Neural Computation \textbf{15}(7), 1667--1689 (2003).
\newblock \urlprefix\url{https://doi.org/10.1162/089976603321891855}

\bibitem{Khan2013}
Khan, K.A., Barton, P.I.: Evaluating an element of the {C}larke generalized
  {J}acobian of a composite piecewise differentiable function.
\newblock ACM Transactions on Mathematical Software \textbf{39}(4), 1--28
  (2013).
\newblock \urlprefix\url{https://doi.org/10.1145/2491491.2491493}

\bibitem{Kingma2015}
Kingma, D.P., Ba, J.: Adam: A method for stochastic optimization.
\newblock In: International Conference on Learning Representations (ICLR)
  (2015).
\newblock \urlprefix\url{https://arxiv.org/abs/1412.6980}

\bibitem{Kornowski2021}
Kornowski, G., Shamir, O.: Oracle complexity in nonsmooth nonconvex
  optimization.
\newblock In: Advances in Neural Information Processing Systems, vol.~34, pp.
  324--334 (2021).
\newblock
  \urlprefix\url{https://proceedings.neurips.cc/paper/2021/hash/030e65da2b1c944090548d36b244b28d-Abstract.html}

\bibitem{LeCun1998}
LeCun, Y., Bottou, L., Bengio, Y., Haffner, P.: Gradient-based learning applied
  to document recognition.
\newblock Proceedings of the {IEEE} \textbf{86}(11), 2278--2324 (1998).
\newblock \urlprefix\url{https://doi.org/10.1109/5.726791}

\bibitem{Lee2019}
Lee, K., Maji, S., Ravichandran, A., Soatto, S.: Meta-learning with
  differentiable convex optimization.
\newblock In: Proceedings of the IEEE/CVF Conference on Computer Vision and
  Pattern Recognition (CVPR), pp. 10657--10665 (2019).
\newblock \urlprefix\url{https://doi.org/10.1109/CVPR.2019.01091}

\bibitem{Lewis2004}
Lewis, D.D., Yang, Y., Rose, T.G., Li, F.: {RCV1}: A new benchmark collection
  for text categorization research.
\newblock Journal of Machine Learning Research \textbf{5}, 361--397 (2004).
\newblock \urlprefix\url{https://www.jmlr.org/papers/v5/lewis04a.html}

\bibitem{Lorraine2020}
Lorraine, J., Vicol, P., Duvenaud, D.: Optimizing millions of hyperparameters
  by implicit differentiation.
\newblock In: S.~Chiappa, R.~Calandra (eds.) Proceedings of the Twenty Third
  International Conference on Artificial Intelligence and Statistics,
  \emph{Proceedings of Machine Learning Research}, vol. 108, pp. 1540--1552.
  PMLR (2020).
\newblock \urlprefix\url{https://proceedings.mlr.press/v108/lorraine20a.html}

\bibitem{Mei2015}
Mei, S., Zhu, X.: Using machine teaching to identify optimal training-set
  attacks on machine learners.
\newblock In: Proceedings of the Twenty-Ninth AAAI Conference on Artificial
  Intelligence, pp. 2871--2877. AAAI Press (2015).
\newblock \urlprefix\url{https://doi.org/10.1609/aaai.v29i1.9569}

\bibitem{Mifflin1997}
Mifflin, R.: Semismooth and semiconvex functions in constrained optimization.
\newblock SIAM Journal on Control and Optimization \textbf{15}(6), 959--972
  (1977).
\newblock \urlprefix\url{https://doi.org/10.1137/0315061}

\bibitem{MunozGonzalez2017}
Mu{\~n}oz-Gonz{\'a}lez, L., Biggio, B., Demontis, A., Paudice, A.,
  Wongrassamee, V., Lupu, E.C., Roli, F.: Towards poisoning of deep learning
  algorithms with back-gradient optimization.
\newblock In: Proceedings of the 10th ACM Workshop on Artificial Intelligence
  and Security (AISec), pp. 27--38. ACM (2017).
\newblock \urlprefix\url{https://doi.org/10.1145/3128572.3140451}

\bibitem{Nesterov2005}
Nesterov, Y.: Lexicographic differentiation of nonsmooth functions.
\newblock Mathematical Programming \textbf{104}(2), 669--700 (2005).
\newblock \urlprefix\url{https://doi.org/10.1007/s10107-005-0633-0}

\bibitem{Nocedal2006}
Nocedal, J., Wright, S.J.: Numerical Optimization, 2 edn.
\newblock Springer, New York (2006).
\newblock \urlprefix\url{https://doi.org/10.1007/978-0-387-40065-5}

\bibitem{Paige1975}
Paige, C.C., Saunders, M.A.: Solution of sparse indefinite systems of linear
  equations.
\newblock SIAM Journal on Numerical Analysis \textbf{12}(4), 617--629 (1975).
\newblock \urlprefix\url{https://doi.org/10.1137/0712047}

\bibitem{Pang1993}
Pang, J.S., Qi, L.: Nonsmooth equations: Motivation and algorithms.
\newblock SIAM Journal on Optimization \textbf{3}(3), 443--465 (1993).
\newblock \urlprefix\url{https://doi.org/10.1137/0803021}

\bibitem{Paszke2019}
Paszke, A., Gross, S., Massa, F., Lerer, A., Bradbury, J., Chanan, G., Killeen,
  T., Lin, Z., Gimelshein, N., Antiga, L., Desmaison, A., K{\"o}pf, A., Yang,
  E., DeVito, Z., Raison, M., Tejani, A., Chilamkurthy, S., Steiner, B., Fang,
  L., Bai, J., Chintala, S.: {PyTorch}: An imperative style, high-performance
  deep learning library.
\newblock In: H.~Wallach, H.~Larochelle, A.~Beygelzimer, F.~d\textquotesingle
  Alch\'{e}-Buc, E.~Fox, R.~Garnett (eds.) Advances in Neural Information
  Processing Systems, vol.~32. Curran Associates, Inc. (2019).
\newblock
  \urlprefix\url{https://proceedings.neurips.cc/paper_files/paper/2019/file/bdbca288fee7f92f2bfa9f7012727740-Paper.pdf}

\bibitem{Pedregosa2016}
Pedregosa, F.: Hyperparameter optimization with approximate gradient.
\newblock In: M.F. Balcan, K.Q. Weinberger (eds.) Proceedings of The 33rd
  International Conference on Machine Learning, \emph{Proceedings of Machine
  Learning Research}, vol.~48, pp. 737--746. PMLR, New York, New York, USA
  (2016).
\newblock \urlprefix\url{https://proceedings.mlr.press/v48/pedregosa16.html}

\bibitem{Qi1993}
Qi, L., Sun, J.: A nonsmooth version of {N}ewton's method.
\newblock Mathematical Programming \textbf{58}(1), 353--367 (1993).
\newblock \urlprefix\url{https://doi.org/10.1007/BF01581275}

\bibitem{Ralph1995}
Ralph, D., Dempe, S.: Directional derivatives of the solution of a parametric
  nonlinear program.
\newblock Mathematical Programming \textbf{70}(1), 159--172 (1995).
\newblock \urlprefix\url{https://doi.org/10.1007/BF01585934}

\bibitem{Ralph1997}
Ralph, D., Scholtes, S.: Sensitivity analysis of composite piecewise smooth
  equations.
\newblock Mathematical Programming \textbf{76}, 593--612 (1997).
\newblock \urlprefix\url{https://doi.org/10.1007/BF02614400}

\bibitem{Ralph2004}
Ralph, D., Wright, S.J.: Some properties of regularization and penalization
  schemes for {MPEC}s.
\newblock Optimization Methods and Software \textbf{19}(5), 527--556 (2004).
\newblock \urlprefix\url{https://doi.org/10.1080/10556780410001709439}

\bibitem{Robinson1980}
Robinson, S.M.: Strongly regular generalized equations.
\newblock Mathematics of Operations Research \textbf{5}(1), 43--62 (1980).
\newblock \urlprefix\url{http://www.jstor.org/stable/3689393}

\bibitem{Robinson1991}
Robinson, S.M.: An implicit-function theorem for a class of nonsmooth
  functions.
\newblock Mathematics of Operations Research \textbf{16}(2), 292--309 (1991).
\newblock \urlprefix\url{https://doi.org/10.1287/moor.16.2.292}

\bibitem{Rockafellar1998}
Rockafellar, R.T., Wets, R.J.B.: Variational Analysis, \emph{Grundlehren der
  mathematischen Wissenschaften}, vol. 317.
\newblock Springer, Berlin (1998).
\newblock \urlprefix\url{https://doi.org/10.1007/978-3-642-02431-3}

\bibitem{Scholtes2001}
Scholtes, S.: Convergence properties of a regularization scheme for
  mathematical programs with complementarity constraints.
\newblock {SIAM} Journal on Optimization \textbf{11}(4), 918--936 (2001).
\newblock \urlprefix\url{https://doi.org/10.1137/S1052623499361233}

\bibitem{Scholtes2012}
Scholtes, S.: Introduction to Piecewise Differentiable Equations.
\newblock SpringerBriefs in Optimization. Springer, New York (2012).
\newblock \urlprefix\url{https://doi.org/10.1007/978-1-4614-4340-7}

\bibitem{Shen2025}
Shen, H., Xiao, Q., Chen, T.: On penalty-based bilevel gradient descent method.
\newblock Mathematical Programming \textbf{214}(1), 539--589 (2025).
\newblock \urlprefix\url{https://doi.org/10.1007/s10107-025-02194-4}

\bibitem{Shi2024}
Shi, W., Chang, Y., Gu, B.: Double momentum method for lower-level constrained
  bilevel optimization.
\newblock In: R.~Salakhutdinov, Z.~Kolter, K.~Heller, A.~Weller, N.~Oliver,
  J.~Scarlett, F.~Berkenkamp (eds.) Proceedings of the 41st International
  Conference on Machine Learning, \emph{Proceedings of Machine Learning
  Research}, vol. 235, pp. 44838--44864. PMLR (2024).
\newblock \urlprefix\url{https://proceedings.mlr.press/v235/shi24a.html}

\bibitem{Shimizu2012}
Shimizu, K., Ishizuka, Y., Bard, J.F.: Nondifferentiable and two-level
  mathematical programming.
\newblock Kluwer Academic Publishers, Boston (1997).
\newblock \urlprefix\url{https://doi.org/10.1007/978-1-4615-6305-1}

\bibitem{VanDerVorst1992}
van~der Vorst, H.A.: Bi-{CGSTAB}: a fast and smoothly converging variant of
  {Bi-CG} for the solution of nonsymmetric linear systems.
\newblock {SIAM} Journal on Scientific and Statistical Computing
  \textbf{13}(2), 631--644 (1992).
\newblock \urlprefix\url{https://doi.org/10.1137/0913035}

\bibitem{Wachter2006}
W{\"a}chter, A., Biegler, L.T.: On the implementation of an interior-point
  filter line-search algorithm for large-scale nonlinear programming.
\newblock Mathematical Programming \textbf{106}, 25--57 (2006).
\newblock \urlprefix\url{https://doi.org/10.1007/s10107-004-0559-y}

\bibitem{Ward2025}
Ward, S., Zemkoho, A., Ahipa{\c{s}}ao{\u{g}}lu, S.: Mathematical programs with
  complementarity constraints and application to hyperparameter tuning.
\newblock arXiv preprint arXiv:2504.13006  (2025).
\newblock \urlprefix\url{https://doi.org/10.48550/arXiv.2504.13006}

\bibitem{Xiao2017}
Xiao, H., Rasul, K., Vollgraf, R.: {Fashion-MNIST}: a novel image dataset for
  benchmarking machine learning algorithms.
\newblock arXiv preprint arXiv:1708.07747 (2017).
\newblock \urlprefix\url{https://arxiv.org/abs/1708.07747}

\bibitem{Xu_2023}
Xu, S., Zhu, M.: Efficient gradient approximation method for constrained
  bilevel optimization.
\newblock Proceedings of the AAAI Conference on Artificial Intelligence
  \textbf{37}(10), 12509--12517 (2023).
\newblock \urlprefix\url{https://doi.org/10.1609/aaai.v37i10.26473}

\bibitem{Yang2021}
Yang, J., Ji, K., Liang, Y.: Provably faster algorithms for bilevel
  optimization.
\newblock In: A.~Beygelzimer, Y.~Dauphin, P.~Liang, J.W. Vaughan (eds.)
  Advances in Neural Information Processing Systems, vol.~34, pp. 13670--13682.
  Curran Associates, Inc. (2021).
\newblock
  \urlprefix\url{https://proceedings.neurips.cc/paper/2021/hash/71cc107d2e0408e60a3d3c44f47507bd-Abstract.html}

\bibitem{YeZhu1995}
Ye, J.J., Zhu, D.L.: Optimality conditions for bilevel programming problems.
\newblock Optimization \textbf{33}(1), 9--27 (1995).
\newblock \urlprefix\url{https://doi.org/10.1080/02331939508844060}

\bibitem{Zhang2020}
Zhang, J., Lin, H., Jegelka, S., Sra, S., Jadbabaie, A.: Complexity of finding
  stationary points of nonconvex nonsmooth functions.
\newblock In: Proceedings of the 37th International Conference on Machine
  Learning, \emph{Proceedings of Machine Learning Research}, vol. 119, pp.
  11173--11182 (2020)

\bibitem{Zou2005}
Zou, H., Hastie, T.: Regularization and variable selection via the elastic net.
\newblock Journal of the Royal Statistical Society: Series B (Statistical
  Methodology) \textbf{67}(2), 301--320 (2005).
\newblock \urlprefix\url{https://doi.org/10.1111/j.1467-9868.2005.00503.x}

\end{thebibliography}
\end{document}